\documentclass[reqno,10pt]{amsart}
\UseRawInputEncoding
\usepackage{amsfonts,amsmath,amssymb,amsthm}
\usepackage{bbm,mathrsfs,booktabs}
\usepackage{microtype}
\usepackage[hidelinks]{hyperref}
\usepackage{bookmark}
\allowdisplaybreaks
\numberwithin{equation}{section}

\newtheorem{theorem}{Theorem}[section]
\newtheorem{corollary}[theorem]{Corollary}
\newtheorem{lemma}[theorem]{Lemma}
\newtheorem{proposition}[theorem]{Proposition}
\newtheorem{remark}[theorem]{Remark}

\newcommand{\rowref}[1]{\hyperref[Eq-2.25]{\textup{#1}}}

\hypersetup{
    bookmarksnumbered=true, bookmarksdepth=3,
    bookmarksopen=true, bookmarksopenlevel=1,
    pdftitle={Nonlinear Landau damping for the Vlasov-Poisson system in R3},
    pdfauthor={Feimin Huang, Jingpeng Wu, Hang Xiong},
    pdfkeywords={Vlasov-Poisson system, nonlinear Landau damping, Maxwellian equilibrium, scattering},
    pdfsubject={Nonlinear Landau damping for small perturbations in weighted Sobolev spaces}
}

\title[Nonlinear Landau damping in $\mathbb{R}^3$]%
{Nonlinear Landau damping near a Maxwellian for the Vlasov--Poisson system in $\mathbb{R}^3$}

\author[F.M. Huang]{Feimin Huang}
\address[F.M. Huang]{State Key Laboratory of Mathematical Sciences,
Academy of Mathematics and Systems Science, Chinese Academy of Sciences,
Beijing 100190, China; School of Mathematical Sciences,
University of Chinese Academy of Sciences, Beijing 100049, China}
\email{fhuang@amt.ac.cn}

\author[J.P. Wu]{Jingpeng Wu}
\address[J.P. Wu]{Department of Applied Mathematics,
Nanjing Forestry University, Nanjing 210000, China}
\email{jp.wu@njfu.edu.cn}

\author[H. Xiong]{Hang Xiong}
\address[H. Xiong]{School of Mathematics and Computational Science,
Xiangtan University, Xiangtan 411105, China}
\email{hbear0810@amss.ac.cn}

\date{}

\begin{document}

\begin{abstract}
We prove nonlinear Landau damping for the Vlasov--Poisson system in
$\mathbb{R}^3$ near a homogeneous Maxwellian $\mu$. For nonnegative data
$\mu+f_0$ with $f_0$ neutral and sufficiently small in a weighted $H^5$
space, the classical solution is global and the perturbation scatters
to free transport. The first spatial and velocity moments of $f_0$
determine the leading term of the electric field. If at least one of
these moments is nonzero, the sharp decay rates are $t^{-3/2}$ in
$L^\infty_x$ and $(\log t)^{-3/4}$ in $L^2_x$. The key estimates concern the oscillatory
field along characteristics, in particular as particles cross the resonant set.
\end{abstract}

\maketitle
\setcounter{tocdepth}{1}

\section{Introduction}\label{Sec-1}

\subsection{Landau damping}\label{Subsec-1.1}
We study the asymptotic stability of a spatially homogeneous Maxwellian
for the Vlasov--Poisson system in $\mathbb{R}^3$. The ions form a fixed,
uniform background of density one. We write the electron distribution as
\begin{equation}\label{Eq-1.1}
    F(t,x,v)=\mu(v)+f(t,x,v),\qquad
        \mu(v)=\frac{1}{(2\pi)^{3/2}}e^{-\frac{|v|^2}{2}}.
\end{equation}
The perturbation $f$ satisfies
\begin{equation}\label{Eq-1.2}
    \left\{\begin{aligned}
        &\partial_t f+v\cdot\nabla_x f+E\cdot\nabla_v\mu
            =-E\cdot\nabla_v f,\\
        &E=-\nabla_x\phi,\qquad -\Delta_x\phi=\rho,\qquad
            \rho(t,x)=\int_{\mathbb{R}^3}f(t,x,v)\,d v,\\
        &f(0,x,v)=f_0(x,v),
    \end{aligned}\right.
\end{equation}
where $t\geq 0$, $x,v\in\mathbb{R}^3$, and $\rho$ is the fluctuation
of the electron density about $1$. The electron charge-to-mass ratio
is absorbed into $E$, and the potential $\phi$ vanishes at spatial infinity.

We consider small, spatially localized perturbations satisfying
\begin{equation}\label{Eq-1.3}
    \mu(v)+f_0(x,v)\geq 0,\qquad
        \iint_{\mathbb{R}^3\times\mathbb{R}^3}f_0(x,v)\,d x\,d v=0.
\end{equation}
Since $\mu$ is independent of $x$, $F$ has infinite mass. For global existence of
classical solutions in the finite-mass case, see~\cite{Glassey-1996,Lions-Perthame-IM-1991,Pfaffelmoser-JDE-1992,Rein-HDE-2007}
and the references therein.

For the Boltzmann equation, the $H$-theorem~\cite{Boltzmann-1872,Cercignani-1988}
identifies collisions as the source of entropy production. For quantitative
estimates on the approach to equilibrium, see~\cite{Desvillettes-Villani-IM-2005,Toscani-Villani-CMP-1999}.
The Vlasov--Poisson system is collisionless and time reversible.
Nevertheless, in 1946 Landau~\cite{Landau-JPhys-1946} predicted decay of
the electric field in the system linearized about a Maxwellian.
Malmberg and Wharton~\cite{Malmberg-Wharton-PRL-1964} observed this
phenomenon, known as \emph{Landau damping}, in 1964.

Free transport illustrates the mechanism of \emph{phase mixing}.
The $L^2_{x,v}$ norm of $f_0(x-tv,v)$ is constant, yet for $\xi\neq0$,
\begin{equation}\label{Eq-1.4}
    \widehat{\rho}_{\mathrm{free}}(t,\xi)
        =\int_{\mathbb{R}^3}e^{-it\xi\cdot v}\widehat{f}_0(\xi,v)\,d v
        \longrightarrow 0\qquad\text{as }t\to\infty.
\end{equation}
In \eqref{Eq-1.4} the contributions of particles with different velocities
cancel upon integration as the oscillations in $v$ become more rapid.

The term $E\cdot\nabla_v\mu$ in \eqref{Eq-1.2} describes the linear
response to the field. Electrons moving with the phase velocity of
a wave in its direction of propagation remain in phase with it.
For a Maxwellian the resonant electrons gain energy at the expense
of the wave. As the wave number $q=|\xi|$ tends to zero, the frequency
of a Langmuir wave tends to the plasma frequency, normalized here to one.
Its phase velocity is therefore asymptotic to $1/q$. The resonant
electrons lie far out in the Maxwellian tail, which accounts for the weak
damping of long waves~\cite{Bedrossian-Masmoudi-Mouhot-JMA-2022,Nguyen-JFA-2026}.

The nonlinear term $-E\cdot\nabla_v f$ in \eqref{Eq-1.2} can bring
the oscillations in $v$ back into phase and regenerate the electric
field, giving rise to a \emph{plasma echo}~\cite{Bedrossian-TJM-2021,Grenier-Nguyen-Rodnianski-JMA-2022}.
The question of \emph{nonlinear Landau damping} is whether, for all
sufficiently small, localized perturbations of the Maxwellian, the
electric field still tends to zero and $f$ scatters to free transport.

\subsection{Previous work}\label{Subsec-1.2}
On the torus, Mouhot and Villani~\cite{Mouhot-Villani-ActaMath-2011}
first proved nonlinear Landau damping for the Vlasov--Poisson initial
value problem near Penrose-stable homogeneous equilibria. They treated
analytic perturbations and Gevrey perturbations of order close to one.
Using Bony's paraproduct decomposition, Bedrossian, Masmoudi and
Mouhot~\cite{Bedrossian-Masmoudi-Mouhot-AnnPDE-2016} extended the result to
Gevrey classes of order $1/s$, $1/3<s\leq1$.
Grenier, Nguyen and Rodnianski~\cite{Grenier-Nguyen-Rodnianski-MRL-2021}
gave a simpler proof based on pointwise bounds on the resolvent kernel.
At the endpoint $s=1/3$, Ionescu, Pausader, Wang and
Widmayer~\cite{Ionescu-Pausader-Wang-Widmayer-arXiv-2024} proved nonlinear
Landau damping in weighted Gevrey-$3$ spaces and constructed the
corresponding wave and scattering operators. See also~\cite{Gagnebin-Iacobelli-JDE-2023}
for the system with massless electrons and~\cite{Benedetto-Caglioti-Gagnebin-Iacobelli-Rossi-AIHP-2026}
for the problem with prescribed scattering data.

On the one-dimensional torus, Lin and Zeng~\cite{Lin-Zeng-CMP-2011}
constructed nontrivial BGK waves arbitrarily close in $H^s$, $0\leq s<3/2$,
to a homogeneous equilibrium. Even for smooth data one must control chains
of plasma echoes. The rapid Fourier decay of Gevrey data limits their
growth~\cite{Bedrossian-Masmoudi-Mouhot-AnnPDE-2016,Ionescu-Pausader-Wang-Widmayer-arXiv-2024}.
Bedrossian~\cite{Bedrossian-TJM-2021} constructed arbitrarily long chains
for small Sobolev perturbations of a sequence of homogeneous equilibria.
Echoes can also coexist with damping. Grenier, Nguyen and
Rodnianski~\cite{Grenier-Nguyen-Rodnianski-JMA-2022} constructed solutions
with a decaying field and infinitely many echoes of decreasing amplitude.
Weak collisions can suppress echoes~\cite{Bedrossian-AnnPDE-2017,Bedrossian-Zhao-Zi-CMP-2025,Chaturvedi-Luk-Nguyen-JAMS-2023}.

In the whole space, dispersion helps control echoes. Suppose the field
at frequency $\xi'$ interacts at time $\tau$ with the mode $\xi-\xi'$
of $f_0(x-\tau v,v)$. At time $t>\tau$ the resulting contribution
to $\widehat\rho(t,\xi)$ contains the factor
\begin{equation}\label{Eq-1.5}
    e^{-i\tau(\xi-\xi')\cdot v}e^{-i(t-\tau)\xi\cdot v}
        =e^{-i(t\xi-\tau\xi')\cdot v}.
\end{equation}
An echo can occur when $t\xi$ is close to $\tau\xi'$~\cite{Bedrossian-Masmoudi-Mouhot-AnnPDE-2016,Nguyen-arXiv-2025}.
On the torus, collinear modes alone can sustain a chain of echoes.
In $\mathbb{R}^3$ we integrate in $\xi'$, and
$|t\xi-\tau\xi'|\leq1$ confines $\xi'$ to a ball of volume $O(\tau^{-3})$.
Spatial localization limits the concentration of $\widehat f_0$
on such sets~\cite[Section~1.4]{Bedrossian-Masmoudi-Mouhot-CPAM-2018}.

Bedrossian, Masmoudi and Mouhot~\cite{Bedrossian-Masmoudi-Mouhot-CPAM-2018}
exploited this dispersion to prove nonlinear Landau damping at finite
Sobolev regularity for the screened Vlasov--Poisson system in
$\mathbb{R}^3$. Here the potential satisfies
$(1-\Delta_x)\phi=\rho$, and the initial data are small, spatially
localized perturbations of a Penrose-stable equilibrium.
Using characteristics and pointwise bounds for the linearized equation,
Han-Kwan, Nguyen and Rousset~\cite{Han-Kwan-Nguyen-Rousset-AnnPDE-2021}
lowered the regularity requirements and recovered the free transport decay
rate for the density up to a logarithm. Trinh~T.~Nguyen~\cite{Nguyen-KRM-2020}
extended the estimates to higher derivatives. Huang, Nguyen and
Xu~\cite{Huang-Nguyen-Xu-KRM-2025} removed the logarithmic loss for data
with additional H\"older regularity.
H\"ofer and Winter~\cite{Hoefer-Winter-APDE-2024} also obtained
pointwise bounds on the Green function. See~\cite{Huang-Nguyen-Xu-JMA-2025}
for the two-dimensional system with massless electrons and
\cite{Wang-Xiao-Xiong-arXiv-2026} for the two-species screened system.

Without screening, the multiplier relating $\rho$ to $E$ changes from
$-i\xi/(1+|\xi|^2)$ to $-i\xi/|\xi|^2$. The singularity at $\xi=0$
already affects the linearized problem. On a fixed torus the nonzero
wave numbers are bounded away from zero. In $\mathbb{R}^3$, each
Maxwellian mode with $q>0$ is stable, but the Penrose lower bound
degenerates near the plasma frequencies as $q\to0$~\cite{Han-Kwan-Nguyen-Rousset-CMP-2021,Nguyen-JFA-2026}.

For the linearized problem on the line, Glassey and
Schaeffer~\cite{Glassey-Schaeffer-TTSP-1994,Glassey-Schaeffer-CPDE-1995}
showed how the tail of the equilibrium affects the decay of $\|\rho(t)\|_{L^2_x}$.
For a class of algebraic tails the decay is algebraic. For a Maxwellian it
can be as slow as a negative power of $\log t$.

Even for weakly damped modes, dispersion can give pointwise decay
in physical space. For a class
of stable analytic equilibria, Han-Kwan, Nguyen and Rousset~\cite{Han-Kwan-Nguyen-Rousset-CMP-2021}
isolated the low-frequency oscillations in the density and proved
dispersive estimates for them. Independently, Bedrossian, Masmoudi and
Mouhot~\cite{Bedrossian-Masmoudi-Mouhot-JMA-2022} linearized the system
about a Maxwellian in $\mathbb{R}^3$. They decomposed the field into
a rapidly decaying regular part and a superposition of weakly damped
Langmuir waves with a dispersion relation of Klein--Gordon type.

Ionescu, Pausader, Wang and
Widmayer~\cite{Ionescu-Pausader-Wang-Widmayer-CQG-2023} determined the
damping rate of these waves for a class of analytic equilibria by
expanding the Green function at low frequencies. In particular, the
faster the equilibrium decays at large velocities, the weaker the
damping of long waves.
For a class of radial equilibria, Toan~T.~Nguyen~\cite{Nguyen-JFA-2026}
identified a critical wave number, the \emph{survival threshold},
below which Langmuir waves are undamped. This threshold is zero for
the Maxwellian and positive for equilibria with compact velocity
support. In the latter case, Li, Nguyen and Xue~\cite{Li-Nguyen-Xue-arXiv-2026}
obtained weighted pointwise bounds on the Green function. For neutral
data, they showed that the wave component of the electric field is
$O(t^{-3/2})$ in $L^\infty_x$ despite the presence of undamped modes.
For related results on plasma oscillations, see~\cite{Han-Kwan-Nguyen-Rousset-AnnPDE-2025}
for the linearized relativistic Vlasov--Maxwell system and~\cite{Nguyen-arXiv-2024a,Nguyen-arXiv-2024b}
for the nonlinear relativistic Vlasov--Klein--Gordon system.

In the nonlinear problem one must also control the cumulative effect
of the oscillatory field on particle trajectories. For the unscreened
Vlasov--Poisson system in $\mathbb{R}^3$, Ionescu, Pausader, Wang and
Widmayer~\cite{Ionescu-Pausader-Wang-Widmayer-AnnPDE-2024} first proved
nonlinear Landau damping near the Poisson equilibrium
\begin{equation*}
    \mu_{\mathrm{P}}(v)=\frac{1}{\pi^2(1+|v|^2)^2}.
\end{equation*}
Since $\widehat{\mu_{\mathrm{P}}}(\eta)=e^{-|\eta|}$, the linear response
contains the factors $e^{-qt}e^{\pm it}$. All wave numbers have the same
frequency of oscillation. The authors represented the density along
characteristics and split the field into static and oscillatory parts.
For neutral data, Nguyen, Wei and Zhang~\cite{Nguyen-Wei-Zhang-AMS-2025}
gave a shorter proof using moment identities and kernel estimates in
physical space. Ionescu and Nguyen~\cite{Ionescu-Nguyen-arXiv-2026} treated
the two-dimensional problem under the same assumption. To compensate
for the weaker dispersion, they integrated by parts in time along
characteristics and used the decay of the perturbation at large velocities. For neutral data, Bedrossian et al.~\cite{Bedrossian-Ionescu-Masmoudi-Pausader-Wang-Widmayer-prep}
have announced an extension of the three-dimensional result to
a class of analytic equilibria with algebraic tails, including
the borderline decay $|v|^{-5}$.

Does nonlinear Landau damping persist for equilibria with thin tails?
Pausader lists this question as an open problem in his 2026 ICM
survey~\cite[Section~6, Problem~5]{Pausader-ICM-2026}.
For the Maxwellian \eqref{Eq-1.1}, the decay of the electric field is
also the subject of
\href{https://github.com/MColbrook/AIM/blob/main/problems/382-maxwellian-whole-space-landau-damping.md}{Problem~382}
in the online collection \emph{AIM---Open Applied Problems}.

For the Maxwellian, the linear response at small $q$ contains
$e^{-t\gamma(q)}e^{\pm it\Omega(q)}$ in place of $e^{-qt}e^{\pm it}$,
where
(see~\cite{Bedrossian-Masmoudi-Mouhot-JMA-2022,Ionescu-Pausader-Wang-Widmayer-CQG-2023,Nguyen-JFA-2026})
\begin{equation}\label{Eq-1.6}
    \Omega(q)=1+\frac{3}{2}q^2+O(q^4),\qquad
        \gamma(q)\sim q^{-3}e^{-1/(2q^2)}
        \qquad\text{as }q\to 0.
\end{equation}
Since $\Omega(2q)-\Omega(q)\sim q^2$, waves of wave numbers $q$ and
$2q$ acquire a phase difference of order one by time $t\sim q^{-2}$.
On this time scale,
\[
    e^{-qt}\longrightarrow0,\qquad e^{-t\gamma(q)}\longrightarrow1
        \qquad(q\to0).
\]
Thus the Poisson waves have nearly died out by the time the Maxwellian
waves begin to disperse. The latter can still interact with the
transported perturbation and produce echoes through \eqref{Eq-1.5}.

Even in the absence of echoes, scattering poses a further difficulty.
Along a characteristic of \eqref{Eq-1.2},
\[
    \dot V=E(t,X),\qquad \frac{d}{d t}(X-tV)=-tE(t,X).
\]
The Klein--Gordon decay rate $O(t^{-3/2})$ suffices for $V(t)$ to
converge. In the second identity it gives only $|X(t)-tV(t)|=O(\sqrt t)$.
To prove convergence we use the oscillations of $E$ along the trajectory.

\subsection{Main results}\label{Subsec-1.3}
For a positive integer $N_*$, set
\begin{equation}\label{Eq-1.7}
    \|g\|_{X_{N_*}}:=\sum_{|\alpha|+|\beta|\leq N_*}
        \left\|\langle x\rangle^4\langle v\rangle^6
        \partial_x^\alpha\partial_v^\beta g\right\|_{L^2_{x,v}},
\end{equation}
where $\langle z\rangle=(1+|z|^2)^{1/2}$. We call a solution classical
if it satisfies \eqref{Eq-1.2} pointwise and
\begin{equation*}
    \langle v\rangle^6 f\in C([0,T];H^{N_*}(\mathbb{R}^6)),\qquad
        E\in C([0,T];H^{N_*}(\mathbb{R}^3))
\end{equation*}
on every compact interval $[0,T]$ in its interval of existence.

\begin{theorem}[Nonlinear Landau damping]\label{Thm-1.1}
Let $N_*\geq5$ be an integer. Suppose that $f_0$ satisfies
\eqref{Eq-1.3} and $\varepsilon:=\|f_0\|_{X_{N_*}}\leq\varepsilon_0$,
where $\varepsilon_0=\varepsilon_0(N_*)>0$ is sufficiently small. Then
\eqref{Eq-1.2} has a unique global classical solution $f$ with
$\mu+f\geq 0$. For all $t\geq 0$,
\begin{equation}\label{Eq-1.8}
    \|E(t)\|_{L^\infty_x}
        +\sqrt{\log(2+t)}\|\rho(t)\|_{L^\infty_x}
        \leq C_{N_*}\varepsilon(1+t)^{-3/2}.
\end{equation}

Moreover, $f$ scatters to free transport. There is a profile
$f_\infty\in L^\infty_{x,v}$ with $\langle v\rangle^6 f_\infty\in L^2_{x,v}$
and $\mu+f_\infty\geq 0$ such that, for all $t\geq 0$,
\begin{align}
    \|f(t,x,v)-f_\infty(x-tv,v)\|_{L^\infty_{x,v}}
        &\leq C_{N_*}\varepsilon(1+t)^{-\eta}, \label{Eq-1.9}\\
    \|E(t)\|_{L^2_x}
        +\left\|\langle v\rangle^6
        \big(f(t,x,v)-f_\infty(x-tv,v)\big)\right\|_{L^2_{x,v}}
        &\leq C_{N_*}\varepsilon[\log(2+t)]^{-3/4}, \label{Eq-1.10}
\end{align}
where $\eta>0$ is absolute and $C_{N_*}$ depends only on $N_*$.
\end{theorem}

The leading term of $E$ depends on two moments of $f_0$,
\begin{equation*}
    P_*=\iint_{\mathbb{R}^6}xf_0(x,v)\,d x\,d v,\qquad
        J_*=\iint_{\mathbb{R}^6}vf_0(x,v)\,d x\,d v.
\end{equation*}

For $0<q\leq q_0$, with $q_0>0$ sufficiently small, let
\begin{equation*}
    \lambda_\pm(q)=-\gamma(q)\pm i\Omega(q)
\end{equation*}
be the two roots near $\pm i$ of the dispersion relation
\begin{equation*}
    1+\int_0^\infty se^{-zs-q^2s^2/2}\,d s=0.
\end{equation*}
Recall that $\Omega$ and $\gamma$ satisfy \eqref{Eq-1.6}.
Let $\chi_0\in C_c^\infty(\mathbb{R}^3)$ be a radial cutoff supported
in $\{|\xi|\leq q_0\}$ and equal to one near the origin. Set
\begin{equation*}
    \Pi(\xi)=\frac{\xi\otimes\xi}{|\xi|^2},\qquad \xi\neq 0.
\end{equation*}

Define
\begin{align}
    E_{\mathrm{as}}(t,x)
    &=-\frac{1}{(2\pi)^3}\int_{|\xi|\leq q_0}
        e^{ix\cdot\xi-t\gamma(|\xi|)}\chi_0(\xi)\Pi(\xi) \nonumber\\
    &\qquad\qquad\times\big[P_*\cos(t\Omega(|\xi|))
        +J_*\sin(t\Omega(|\xi|))\big]\,d \xi. \label{Eq-1.11}
\end{align}
\begin{theorem}[Sharp asymptotics of the electric field]\label{Thm-1.2}
Under the assumptions of Theorem~\ref{Thm-1.1}, for each fixed $f_0$ we have
\begin{equation}\label{Eq-1.12}
    \begin{aligned}
        \|E(t)-E_{\mathrm{as}}(t)\|_{L^\infty_x}
        &=o(t^{-3/2}),\\
        \|E(t)-E_{\mathrm{as}}(t)\|_{L^2_x}
        &=o\big((\log t)^{-3/4}\big)
    \end{aligned}
    \qquad\text{as }t\to\infty.
\end{equation}
Moreover,
\begin{equation}\label{Eq-1.13}
    \lim_{t\to\infty}(2\log t)^{3/2}\|E(t)\|_{L^2_x}^2
        =\frac{|P_*|^2+|J_*|^2}{36\pi^2}.
\end{equation}

If $(P_*,J_*)\neq (0,0)$, there is a positive, continuous,
$\pi$-periodic function $\mathcal{M}$, depending only on $P_*,J_*$, such that
\begin{equation}\label{Eq-1.14}
    t^{3/2}\|E(t)\|_{L^\infty_x}=\mathcal{M}(t)+o(1)
        \qquad\text{as }t\to\infty.
\end{equation}
It is constant precisely when $P_*\cdot J_*=0$ and $|P_*|=|J_*|$.
\end{theorem}

\begin{remark}\label{Rem-1.3}
Theorem~\ref{Thm-1.1} establishes the nonlinear asymptotic stability
of the Maxwellian \eqref{Eq-1.1} in the sense of Landau damping.
The electric field and the density fluctuation decay uniformly to zero,
while $f$ scatters to free transport. In particular, Theorem~\ref{Thm-1.1} resolves
\href{https://github.com/MColbrook/AIM/blob/main/problems/382-maxwellian-whole-space-landau-damping.md}{Problem~382}
of \emph{AIM---Open Applied Problems}.
\end{remark}

\begin{remark}\label{Rem-1.4}
For each fixed initial perturbation with $(P_*,J_*)\neq (0,0)$, we have
\begin{equation*}
    \begin{aligned}
        \|E(t)\|_{L^\infty_x}&\sim t^{-3/2},\\
        \|\rho(t)\|_{L^\infty_x}&\sim t^{-3/2}(\log t)^{-1/2},\\
        \|E(t)\|_{L^2_x}&\sim (\log t)^{-3/4}
    \end{aligned}
    \qquad\text{as }t\to\infty.
\end{equation*}
Thus the rates in \eqref{Eq-1.8} and \eqref{Eq-1.10} are sharp.
If $P_*=J_*=0$, both bounds improve by a factor of
$[\log(2+t)]^{-1/2}$. In this case, the next term in the asymptotic
expansion of the electric field involves both the second moments
of the initial perturbation and a nonlinear correction.
\end{remark}

\begin{remark}\label{Rem-1.5}
Individual particles are also asymptotically free.
For each characteristic $(X(t),V(t))$ of \eqref{Eq-1.2} with
$(X(0),V(0))=(x,v)$, there exist $Z_\infty,V_\infty\in\mathbb{R}^3$
depending on $(x,v)$ such that
\begin{align*}
    |X(t)-Z_\infty-tV_\infty|+(1+t)|V(t)-V_\infty|
        \leq C_{N_*}\varepsilon[\log(2+t)]^{-1/2}
\end{align*}
for all $t\geq 0$, uniformly in $(x,v)\in\mathbb{R}^6$.
\end{remark}

Phase mixing and \eqref{Eq-1.10} also give weak convergence.

\begin{corollary}\label{Cor-1.6}
Under the assumptions of Theorem~\ref{Thm-1.1},
\begin{equation*}
    \langle v\rangle^6 f(t,x,v)\rightharpoonup 0
        \quad\text{in }L^2_{x,v}\quad\text{as }t\to\infty.
\end{equation*}
Moreover, for any $\psi$ such that $\langle v\rangle^{-6}\psi\in L^2_v$,
\begin{equation*}
    \left\|\int_{\mathbb{R}^3} f(t,x,v)\psi(v)\,d v\right\|_{L^2_x}
        \longrightarrow 0\qquad\text{as }t\to\infty.
\end{equation*}
\end{corollary}

\begin{proof}
By \eqref{Eq-1.10} it suffices to consider $f_\infty(x-tv,v)$.
For a.e.\ $\xi\neq0$, the Riemann--Lebesgue lemma gives
\[
    \int e^{-it\xi\cdot v}\widehat f_\infty(\xi,v)\psi(v)\,d v\longrightarrow0 .
\]
The integral is bounded by
$\|\langle v\rangle^6\widehat f_\infty(\xi,\cdot)\|_2
 \|\langle v\rangle^{-6}\psi\|_2\in L^2_\xi$.
Dominated convergence and Plancherel prove the second assertion.
Take $\psi=\langle v\rangle^6 h$ with $h\in L^2_v$ and use density of
finite sums of tensor products for the first.
\end{proof}

\subsection{Proof strategy}\label{Subsec-1.4}
Long Langmuir waves create two main difficulties. Near resonance, the wave phase varies slowly along a particle trajectory. Integration by parts in time may then introduce an exponentially small divisor. The particles can in turn regenerate the electric field through plasma echoes. We study both effects by following the waves along particle trajectories.

\par\medskip\noindent\textit{Step 1. Decomposition of the electric field.}
Along the characteristic through $(x,v)$ at time $t$ we write
\begin{equation*}
    f=g+h,\qquad g=f_0(X_0,V_0),\qquad h=\mu(V_0)-\mu(v).
\end{equation*}
Subtracting the linear response of the Maxwellian from $h$ gives
\begin{equation*}
    h_*=(\mathcal{U}_E-\mathcal{U}_0)*(\mu v\cdot E)
        =-\mathcal{U}_0*\operatorname{div}_v(Eh),
\end{equation*}
where $\mathcal{U}_E$ and $\mathcal{U}_0$ denote transport by $E$ and
free transport, respectively, and $*$ denotes integration in the source
time. The source in the field equation depends on $g+h_*$.

For each pole $\lambda_\sigma$ of the resolvent, integration by parts
in time along a free trajectory gives the divisor
\begin{equation*}
    d_\sigma=-\gamma(q)+i\theta_\sigma,\qquad
    \theta_\sigma=\sigma\Omega(q)+\xi\cdot v,\qquad q=|\xi|,\quad\sigma=\pm1.
\end{equation*}
For $h_*$ we avoid division near resonance, where
$|\theta_\sigma|\leq 2q^2$ implies $\mu(v)\lesssim q^3\gamma(q)$
by \eqref{Eq-1.6}. For $g$ the velocity weights are polynomial,
so we avoid division for all sufficiently fast particles. Section~\ref{Sec-2} gives
\begin{equation*}
    E=E^{\mathrm{reg}}+W+Y,\qquad
    W=\sum_{\sigma=\pm1}W_\sigma,\qquad Y=\sum_{\sigma=\pm1}Y_\sigma.
\end{equation*}
We show that
\[
\int_0^\infty t\|E^{\mathrm{reg}}(t)\|_{L^\infty_x}\,dt
\lesssim\varepsilon.
\]
Thus only the oscillatory waves require cancellation along characteristics. The principal wave $W$ gives the leading term of $E$. The resonant
wave $Y_\sigma$ has zero initial data and is driven by the resonant
velocity average $C_\sigma$ of $h_*$ in \eqref{Eq-2.14}.

Let $M$ be the bootstrap norm on $[0,t_*]$ defined in
Section~\ref{Subsec-2.5}. If $M$ is sufficiently small, the five estimates listed below, together with the local
bound, yield $M\lesssim\varepsilon$ uniformly in $t_*$.
\begin{center}
\small
\renewcommand{\arraystretch}{1.1}
\begin{tabular*}{\linewidth}{@{\extracolsep{\fill}}cllc@{}}
\toprule
Row & Main quantity & Main argument & Bound\\
\midrule
I & Pointwise estimates for $E^{\mathrm{reg}}$ and $C_\sigma$
    & Change of velocity variables & \eqref{Eq-4.4}\\
II & Energy estimate for $Y_\sigma$
    & Decomposition by damping time & \eqref{Eq-4.14}\\
III & $L^2_tH^1_x$ bound on $E^{\mathrm{reg}}$
    & Symmetrization at low frequencies & \eqref{Eq-4.16}\\
IV & Amplitude of $W_\sigma$
    & Quadratic correction & \eqref{Eq-4.18}\\
V & $Y_\sigma$ at a point and along a line
    & Two successive interactions & \eqref{Eq-5.2}\\
\bottomrule
\end{tabular*}
\end{center}

\par\medskip\noindent\textit{Step 2. The field along characteristics.}
For each characteristic, Section~\ref{Sec-3} gives
\begin{equation*}
    \frac{d}{ds}(X_s-sV_s)=-sE(s,X_s),\qquad
    \sup_X\sup_{t\leq b\leq t_*}
    \left|\int_t^b sE(s,X_s)\,d s\right|
        \lesssim\frac{M}{\sqrt{\log(2+t)}}.
\end{equation*}
For $Y$ we pass from lines to characteristics using row~V.
For $W$, the bound $C/(T\sqrt{\log T})$ on the integral of the wave
kernel over $[T,2T]$ is too weak to sum with weight $T$. For each
translate of the kernel, however, a fast particle meets the corresponding
cone on at most two consecutive large dyadic intervals. We sum along
each trajectory before taking the supremum in \eqref{Eq-3.12}.

\par\medskip\noindent\textit{Step 3. The regular field and the wave amplitudes.}
Section~\ref{Sec-4} treats rows~I--IV. In $L^2$ we compare the two
transports in $h_*$. For pointwise bounds we use the divergence form.
A velocity derivative on the free transport kernel costs $t-s$.
We choose $p$ in \eqref{Eq-4.1} so that the change $w=v-p$
removes the leading oscillatory force away from resonance.

For $Y_\sigma$ we group frequencies by damping time. In \eqref{Eq-4.11}
the effective length of integration is given by
\begin{equation*}
    \gamma(q)\sim L^{-1}
    \quad\Longrightarrow\quad
    \int_0^{2T} e^{-s\gamma(q)}\,d s\sim\min\{T,L\}.
\end{equation*}
Near resonance, the Maxwellian satisfies
\(\mu(v)\lesssim q^3\gamma(q)\).
This small factor compensates for the long integration time. At low output frequencies we symmetrize the interaction of two
principal waves of opposite signs. This gives a factor of the output
frequency or the damping rate. To control two frequency derivatives
of the amplitude of $W_\sigma$, we integrate by parts in time away
from resonance. This gives the quadratic correction in \eqref{Eq-2.20} and the amplitude equation \eqref{Eq-2.23}.
For the fast particles in $g$ we take the second derivative after
integration in time.

\par\medskip\noindent\textit{Step 4. The resonant wave and passage through resonance.}
On each dyadic time interval $I_T$, we improve row~V by proving
\begin{equation*}
    \sqrt T\,\|Y_\sigma\|_{L^\infty(I_T\times\mathbb{R}^3)}
        +[Y_\sigma]_T\lesssim M T^{-1-2\eta_0},\qquad \eta_0>0.
\end{equation*}
Here $[Y_\sigma]_T$ is the supremum over lines $x+sv$ of the
$2$-variation of the primitive of $Y_\sigma(s,x+sv)$ on $I_T$. Integrating the pointwise bound in time gives only
\[
[Y_\sigma]_T\lesssim MT^{-1/2-2\eta_0}.
\]
Oscillations along each line give the extra factor \(T^{-1/2}\).

In Section~\ref{Sec-5} we write $h$ in $\operatorname{div}_v(Eh)$
at time $s$ as an integral along characteristics. This introduces
an earlier interaction at time $u$.
\begin{equation*}
    \underset{\text{first interaction}}{u}
    \xrightarrow{\ \text{characteristic flow}\ }
    \underset{\text{second interaction}}{s}
    \xrightarrow{\ \text{free transport}\ }
    \underset{\text{velocity average}}{t_1}
    \xrightarrow{\ \text{wave propagation}\ }
    \underset{\text{observation}}{t}
\end{equation*}
For free transport the three waves cannot resonate at the same
velocity, since $\Omega(q)=1+O(q^2)$ and $\sigma-\nu'-\nu$ is odd.
For $t_1-s\gg1+s$, we split the field at a fixed frequency.
We integrate by parts in velocity along the smooth flow. In terms with
two high-frequency factors we estimate each in $L^2_x$.

Proposition~\ref{Prop-5.6} leaves two integrals involving a smooth
approximation $Z$ of $W$. When $Z$ acts at $u$, we integrate backwards
from a fixed position $y$ at time $s$. Section~\ref{Sec-6} identifies
the phase that can cancel the free oscillation in the velocity average.

At the resonance time $\tau$ on the extended ray $y+(\theta-s)v$,
let $\phi_*$ and $\kappa_\tau$ denote the phase and stationary point
of the positive wave. For the $j$th Fourier mode in $\phi_*$,
\eqref{Eq-6.8} gives, at fixed $s,y$,
\begin{equation*}
    \varphi_j=j\phi_*-(t_1-s)\xi\cdot v,\qquad
    \nabla_v\varphi_j=j(\tau-s)\kappa_\tau-(t_1-s)\xi.
\end{equation*}
Away from cancellation we integrate by parts in $v$. Near cancellation
the resonance condition restricts the volume of contributing velocities.
For short flights, integration in $t_1$ concentrates the main
contribution near a plane in velocity space.

When $Z$ acts at $s$, we integrate forwards to $s$ from $u$ or an
intermediate time. In Section~\ref{Sec-7}, summing \eqref{Eq-7.1}
and using \eqref{Eq-5.22} gives \eqref{Eq-5.2}. This closes the bootstrap.

\par\medskip\noindent\textit{Step 5. Scattering and sharp asymptotics.}
In Section~\ref{Sec-8} we prove Theorem~\ref{Thm-1.1} using the
flow estimates with $M=C_{N_*}\varepsilon$. The inverse of the limiting
flow gives $f_\infty$ in \eqref{Eq-8.4}. The upper endpoint of the
wave integral gives the logarithmic scattering rate in weighted $L^2$.
The remainder decays algebraically by \eqref{Eq-8.7}.

For Theorem~\ref{Thm-1.2} we expand the principal wave at low frequencies.
The identity $E\rho=\operatorname{div}(E\otimes E-|E|^2\mathrm{Id}/2)$
gives a factor $q$ in the quadratic source. Thus only $P_*$ and $J_*$
enter the leading term \eqref{Eq-1.11}. By \eqref{Eq-1.6},
\begin{equation*}
    r_t=(2\log t)^{-1/2},\qquad
    e^{-t\gamma(r_t u)}\longrightarrow\mathbf 1_{\{u<1\}}
    \quad\text{as }t\to\infty,\qquad u>0.
\end{equation*}
By Plancherel, the ball $|\xi|<r_t$ gives the factor
$r_t^{3/2}\sim(\log t)^{-3/4}$ in \eqref{Eq-1.10}.
For $|x|\lesssim\sqrt t$ the stationary point lies within $O(t^{-1/2})$
of the singularity of $\Pi(\xi)$ at the origin. When $(P_*,J_*)\neq(0,0)$,
treating this region and $|x|\gg\sqrt t$ separately gives the periodic
function in \eqref{Eq-1.14}.

\subsection{Notation}\label{Subsec-1.5}
We write $A\lesssim B$ or $A=O(B)$ if $|A|\leq CB$, and $A\sim B$
if $C^{-1}B\leq A\leq CB$ for $A,B\geq 0$.
Unless otherwise indicated, constants may depend on $N_*$, the
fixed cutoffs and exponents, the orders of differentiation and the
bounds on the test functions and symbols. They are uniform in the
initial data, the time interval and the dyadic scales. Subscripts
indicate additional dependence. In Remark~\ref{Rem-1.4} the constants
may depend on $f_0$ but are uniform in $t$. We define $\lesssim_*$ in
Section~\ref{Subsec-2.5}.

We use the Fourier transform
$\widehat{g}(\xi)=\int_{\mathbb{R}^3}e^{-ix\cdot\xi}g(x)\,d x$ and put
$D_x=-i\nabla_x$, $q=|\xi|$ and $\mathbf{n}=\xi/q$ for $\xi\neq 0$.
The factor $(2\pi)^{-3}$ occurs in the inverse transform and in
the Fourier transform of a product. We use $*_\xi$ for convolution
with respect to Lebesgue measure. Products of Fourier coefficients
are bilinear unless a conjugation is indicated. We use the same notation for a radial
function of $\xi$ and its profile in $q$.

We write $\nabla$ for $\nabla_x$ in physical space and for $\nabla_\xi$
in frequency space. Here $|\nabla^j g|$ denotes the sum of the absolute
values of the derivatives of order $j$. We write $\|\cdot\|_p$ for
the $L^p$ norm when the variables are clear. For vector fields we use
the Euclidean norm pointwise. For a list of functions we sum their norms.

\section{The field equation and the bootstrap argument}\label{Sec-2}
The poles near $\pm i$ give two oscillatory waves. Separating the
contribution of the Maxwellian near $\sigma\Omega(\xi)+\xi\cdot v=0$, we write
\[
    E=E^{\mathrm{reg}}+\sum_{\sigma=\pm1}(W_\sigma+Y_\sigma).
\]
Here $W_\sigma$ is the principal wave and $Y_\sigma$ the wave generated
near resonance. Proposition~\ref{Prop-2.3} gives the bootstrap estimate.

\subsection{Local theory and relative entropy}\label{Subsec-2.1}
For a force $A$ with $A,\nabla_x A$ bounded and continuous on compact
time intervals, let $\mathcal{X}_A(s,t)(x,v)=(X_{s,t},V_{s,t})$ solve
\[
    \partial_s(X_{s,t},V_{s,t})=(V_{s,t},A(s,X_{s,t})),\qquad
    (X_{t,t},V_{t,t})=(x,v).
\]
We write $(X_s,V_s)$ along a fixed characteristic and take $A=E$
unless otherwise specified. Set
\begin{align*}
    \mathcal{D}_A&=\partial_t+v\cdot\nabla_x+A\cdot\nabla_v,\\
    \mathcal{U}_A(t,s)b&=b\circ\mathcal{X}_A(s,t),\qquad
    (\mathcal{U}_A*G)(t)=\int_0^t\mathcal{U}_A(t,s)G(s)\,d s,
\end{align*}
allowing an atom at $s=0$.

To retain the localization of $f_0$ in $x$ and the Gaussian decay of
$\mu$ in $v$, we transport them separately. Since $\mathcal{D}_E(\mu+f)=0$,
\begin{equation}\label{Eq-2.1}
    f=g+h,\qquad g=f_0(X_{0,t},V_{0,t}),\qquad h=\mu(V_{0,t})-\mu(v).
\end{equation}
In particular,
\begin{equation}\label{Eq-2.2}
    \left\{\begin{aligned}
        \mathcal{D}_E g&=0,             & g(0)&=f_0,\\
        \mathcal{D}_E h&=\mu v\cdot E,  & h(0)&=0.
    \end{aligned}\right.
\end{equation}

Since $\mu+h>0$, we may use the relative entropy
\[
    \mathcal{H}(h)=\iint_{\mathbb{R}^6}
    \left[(\mu+h)\log(1+h/\mu)-h\right]\,d x\,d v
\]
without any bound on $f_0/\mu$. Let
\[
    j=\int_{\mathbb{R}^3}vf\,d v,\qquad
    (\rho_g,j_g,\mathcal{S}_g)=\int_{\mathbb{R}^3}(1,v,v\otimes v)g\,d v.
\]
By \eqref{Eq-2.2} and the continuity equation,
\begin{align*}
    \mathcal{D}_E\big[(\mu+h)\log(1+h/\mu)-h\big]&=hv\cdot E,\\
    \partial_t E&=-\Pi(D_x)j.
\end{align*}
On compact time intervals $V_{0,t}-v$ is bounded, so
$\langle v\rangle^6(g,h)\in L^\infty_t L^2_{x,v}$ and $hv\cdot E\in L^1$.
Integrating along the volume-preserving flow gives
$\frac{d}{dt}\mathcal{H}(h)=\int E\cdot(j-j_g)\,d x$.
Since $\Pi(D_x)E=E$,
\begin{align}\label{Eq-2.3}
    \mathcal{H}(h(t))+\frac{1}{2}\|E(t)\|_2^2
        =\frac{1}{2}\|E(0)\|_2^2-\int_0^t\int_{\mathbb{R}^3}E\cdot j_g\,d x\,d s.
\end{align}

In free transport coordinates $z=x-tv$, we write
\[
    b^\flat(t,z,v)=b(t,z+tv,v),\qquad
    \Xi_t(y,w)=\big(X_{t,0}-tV_{t,0},V_{t,0}\big)(y,w).
\]
The map $\Xi_t$ also preserves volume.

\bookmark[level=3,dest=theorem.2.1]{Lemma 2.1. Local existence and continuation}
\begin{lemma}[Local existence and continuation]\label{Lem-2.1}
Let $N_*\geq5$. Suppose that $f_0$ satisfies \eqref{Eq-1.3} and
$\varepsilon=\|f_0\|_{X_{N_*}}<\infty$.
Then \eqref{Eq-1.2} admits a unique maximal classical solution on $[0,t_{\max})$
with $\mu+f\geq 0$. If $t_{\max}<\infty$, then
\[
    \int_0^{t_{\max}}\|E(t)\|_{W^{3,\infty}_x}\,d t=\infty.
\]
Moreover, for integers $0\leq m\leq N_*$ and $l\geq0$, locally in time,
\begin{align}
    \langle x\rangle E&\in C_t H^m_x, \nonumber\\
    \langle x\rangle\langle v\rangle^l h&\in C_t H^m_{x,v}, \label{Eq-2.4}\\
    \langle z\rangle^4\langle v\rangle^6 g^\flat&\in C_t H^m_{z,v}. \nonumber
\end{align}
For any fixed $A>0$ and sufficiently small $\varepsilon$, we have $t_{\max}>A$, and the
norms in \eqref{Eq-2.4} on $[0,A]$ are bounded by $C_{A,N_*,l}\varepsilon$.
\end{lemma}

\begin{proof}
\noindent\textit{Step 1. Local estimates.}
By the continuity equation, Poisson's equation is equivalent to
\[
    \partial_t E=-\Pi(D_x)j,\qquad
    \widehat E(0,\xi)=-\frac{i\xi}{q^2}\widehat\rho(0,\xi).
\]
For $q\leq1$, neutrality and \eqref{Eq-1.7} give
\[
    |\widehat\rho(0,\xi)|+q|\nabla_\xi\widehat\rho(0,\xi)|
         \lesssim\varepsilon q,\qquad
    |\nabla_\xi\widehat E(0,\xi)|\lesssim\varepsilon/q .
\]
Combining this with $\|\langle x\rangle\rho(0)\|_{H^{N_*}}\lesssim\varepsilon$
gives $\|\langle x\rangle E(0)\|_{H^{N_*}}\lesssim\varepsilon$.

Given $e$, let $f_e$ solve $\mathcal{D}_e f_e=\mu v\cdot e$ with $f_e(0)=f_0$. Set
\[
    \mathcal{T}e(t)=E(0)-\int_0^t\Pi(D_x)\int vf_e(s)\,d v\,d s.
\]
Put $w=\langle v\rangle^6$ and $D=\partial_{x,v}$. For $1\leq k\leq m$, Sobolev embedding in $x$ gives
\begin{align*}
    \| \nabla_x^k e\,D^{m-k}\nabla_v(wf_e)\|_2
        &\lesssim_m\begin{cases}
            \|\nabla_x^k e\|_\infty\|wf_e\|_{H^m},&1\leq k\leq3,\\
            \|\nabla_x^k e\|_2\|wf_e\|_{H^{m-k+3}},&4\leq k\leq m .
        \end{cases}
\end{align*}
Since $H^5_x\subset W^{3,\infty}_x$, the energy estimate gives
\begin{align*}
    \frac{d}{dt}\|wf_e\|_{H^5}&\lesssim
        (1+\|e\|_{H^5})\|wf_e\|_{H^5}+\|e\|_{H^5},\\
    \|\partial_t\mathcal{T} e\|_{H^5}&\lesssim\|wf_e\|_{H^5}.
\end{align*}

Thus the iterates starting at $E(0)$ are bounded on $[0,\tau]$,
with $\tau$ depending only on $\|wf_0\|_{H^5}+\|E(0)\|_{H^5}$. Since
\[
    \mathcal{D}_e(f_e-f_{\tilde e})=(e-\tilde e)\cdot(\mu v-\nabla_v f_{\tilde e}),
\]
the same estimate at order zero gives, in $L^\infty_t L^2$,
\[
    \|w(f_e-f_{\tilde e})\|+\tau^{-1}\|\mathcal{T}e-\mathcal{T}\tilde e\|
         \leq C\tau\|e-\tilde e\|.
\]
Take $\tau$ small. For $6\leq m\leq N_*$, let $a_i$ be the sum of the
order $m$ norms at the $i$th iterate. Since $m-k+3\leq m-1$ for $k\geq4$,
induction on $m$ gives
\[
    a_{i+1}(t)\leq C+C\int_0^t(a_i+a_{i+1})(s)\,d s .
\]
Apply Gronwall's inequality to $\max_{i\leq n}a_i$ and let $n\to\infty$.
The estimates extend from smooth data by regularization.
By interpolation the iterates converge in $C_t H^{N_*-1}$, with weight
$w$ on $f$. The limit solves the system and is bounded in $H^{N_*}$.

\medskip
\noindent\textit{Step 2. Continuity and continuation.}
For $|\alpha|=N_*$ write $D^\alpha=\partial_{x,v}^\alpha$ and
$u_\alpha=wD^\alpha f$. In distributions,
\begin{align*}
    \mathcal{D}_E u_\alpha
        &=wD^\alpha(\mu v\cdot E)-w[D^\alpha,\mathcal{D}_E]f
          +(E\cdot\nabla_v\log w)u_\alpha=:R_\alpha .
\end{align*}
Step~1 gives $R_\alpha\in L^1_tL^2_{x,v}$. The initial trace follows
in distributions from convergence in $C_t H^{N_*-1}$. Testing along the
backward flow yields
\[
    u_\alpha(t)=\mathcal{U}_E(t,0)(wD^\alpha f_0)
        +(\mathcal{U}_E*R_\alpha)(t).
\]
By density and preservation of volume, $\mathcal{U}_E(t,s)$ is strongly
continuous on $L^2$. Thus $(wf,E)\in C_tH^{N_*}$, and
$H^5(\mathbb{R}^6)\subset C_b^1$ gives a classical solution.
The difference estimate gives uniqueness, and
$\mu+f=\mathcal{U}_E(t,0)(\mu+f_0)\geq0$.

Set $A_m=\|wf\|_{H^m}+\|E\|_{H^m}$. For the solution we also have
$\|\nabla_x^k E\|_2\lesssim\|wf\|_{H^{k-1}}$ for $k\geq1$. Hence
\begin{align*}
    \frac{d}{dt}A_3&\lesssim(1+\|E\|_{W^{3,\infty}})A_3,\\
    \frac{d}{dt}A_m&\lesssim_m(1+\|E\|_{W^{3,\infty}})A_m+A_{m-1}^2,
        \qquad 4\leq m\leq N_* .
\end{align*}
The local existence time depends only on $A_5$. Induction gives the
continuation criterion. Since $A_5'\lesssim(1+A_5)A_5$, small data give
$t_{\max}>A$ and $\sup_{[0,A]}A_{N_*}\lesssim_{A,N_*}\varepsilon$.

\medskip
\noindent\textit{Step 3. Propagation of weights.}
Since $h(0)=0$ and the source in \eqref{Eq-2.2} has Gaussian decay in $v$,
the energy estimate for $h$ holds with any polynomial velocity weight.
For $g$ we use
\begin{align*}
    \partial_tg^\flat+E(t,z+tv)\cdot(\nabla_v-t\nabla_z)g^\flat&=0,\\
    \partial_z^\alpha\partial_v^\beta[E(t,z+tv)]
        &=t^{|\beta|}(\partial_x^{\alpha+\beta}E)(t,z+tv).
\end{align*}
The transport field is divergence free and the logarithmic derivatives of
$\langle z\rangle^4 w$ are bounded. For the highest derivatives of $E$,
change back to $x=z+tv$ and put the weighted kinetic factor in
$L^\infty_xL^2_v$ as in Step~1. This gives the bound for $g^\flat$.

To recover the spatial weight on $E$ and $h$, we use
\begin{align*}
    \|x\Pi(D_x)j\|_{H^m_x}&\lesssim_m\|\langle x\rangle j\|_{H^m_x},\\
    \mathcal{D}_E(x_i h)&=\mu v\cdot x_i E+v_i h.
\end{align*}
The first bound follows from Hardy's inequality in $\xi$. Since $x=z+tv$,
for $l\geq3$ and $t\leq A$,
\[
    \|\langle x\rangle j\|_{H^m_x}
        \lesssim_A\|\langle z\rangle^4 w g^\flat\|_{H^m}
             +\|\langle x\rangle\langle v\rangle^l h\|_{H^m}.
\]
Use the weight $\langle v\rangle^{l+1}$ on $h$ in the term $v_i h$.
Gronwall's inequality for the iterates, weak compactness and Step~2
give \eqref{Eq-2.4}. Finally, $\widehat\phi=i\xi\cdot\widehat E/q^2$
and Hardy's inequality give $\phi\in H^{N_*+1}_x$, hence
$\phi(t,x)\to0$ as $|x|\to\infty$.
\end{proof}

\subsection{The linear response}\label{Subsec-2.2}
By \eqref{Eq-2.2}, $\mathcal{D}_0 h=\mu v\cdot E-\operatorname{div}_v(Eh)$.
Separate the linear response by setting
\begin{align}
    h_*&=h-\mathcal{U}_0*(\mu v\cdot E)=-\mathcal{U}_0*\operatorname{div}_v(Eh), \nonumber\\
    L&=-\frac{i\mathbf{n}}{q}\int_{\mathbb{R}^3}(\widehat{g}+\widehat{h}_*)\,d v. \label{Eq-2.5}
\end{align}
Since
\[
    \int_{\mathbb{R}^3}v\mu(v)e^{-ia\xi\cdot v}\,d v=-ia\xi e^{-a^2q^2/2},
\]
Poisson's equation gives
\[
    \widehat{E}(t,\xi)+\int_0^t ae^{-a^2q^2/2}\widehat{E}(t-a,\xi)\,d a=L(t,\xi).
\]
Hence $\widehat E=L+R_q*L$, where $*$ denotes time convolution on
$\mathbb{R}_+$ and
\begin{align*}
    \mathcal{L} R_q(z)=\frac{1}{D_q(z)}-1,\qquad
        D_q(z)=1+\int_0^\infty ae^{-az-q^2a^2/2}\,d a.
\end{align*}
Recall from Section~\ref{Subsec-1.3} that, for small $q>0$, $D_q$ has two zeros
\[
    \lambda_\sigma(q)=-\gamma(q)+i\sigma\Omega(q),\qquad \sigma=\pm1,
\]
near $\pm i$. We write
\begin{align*}
    c_\sigma(q)=\frac{1}{D_q'(\lambda_\sigma(q))},\qquad
        R_{q,0}(a)=R_q(a)-\sum_{\sigma=\pm1}c_\sigma(q)e^{a\lambda_\sigma(q)}.
\end{align*}
Throughout the paper, $\sigma,\nu,\nu'$ take values in $\{-1,1\}$.

\bookmark[level=3,dest=theorem.2.2]{Lemma 2.2. The resolvent kernel}
\begin{lemma}[The resolvent kernel]\label{Lem-2.2}
For all sufficiently small $q>0$, the zeros $\lambda_\pm(q)$ are simple and
$\gamma(q)$ is positive and strictly increasing. The functions $\lambda_\sigma$
and $c_\sigma$ extend smoothly across $\xi=0$. Moreover,
\begin{align}
    \Omega(q)&=1+\frac{3}{2}q^2+O(q^4),\qquad
        c_\sigma(q)=\frac{i\sigma}{2}+O(q^2), \nonumber\\
    \gamma(q)&=\sqrt{\frac{\pi}{8}}\,\frac{\Omega(q)}{q^3}
        e^{-\Omega(q)^2/(2q^2)}\big(1+O(q^2)\big), \label{Eq-2.6}\\
    |\partial_\xi^\alpha\gamma(\xi)|&\lesssim_\alpha q^{-3|\alpha|}\gamma(\xi). \nonumber
\end{align}
For small $q$, $a\geq0$, $\alpha\in\mathbb{N}_0^3$ and $j\in\mathbb{N}_0$,
\begin{align}\label{Eq-2.7}
    (1+a)^j\left|\partial_a^j\partial_\xi^\alpha e^{-a\gamma(\xi)}\right|
        \lesssim_{\alpha,j}[\log(2+a)]^{3|\alpha|/2}.
\end{align}
Furthermore, for all $a\geq 0$ and $j\in\mathbb{N}_0$,
\begin{equation}\label{Eq-2.8}
    \begin{aligned}
        \big|(q\partial_q)^j R_{q,0}(a)\big|&\lesssim_j q^3 e^{-cqa},
            &&0<q\ll 1,\\
        \big|(q\partial_q)^j R_q(a)\big|&\lesssim_{j,q_*} q^{-1}e^{-c_{q_*}qa},
            &&q\geq q_*>0,
    \end{aligned}
\end{equation}
where $c,c_{q_*}>0$.
\end{lemma}

\begin{proof}
Write
\[
    D_q(z)=1+q^{-2}H(z/q),\qquad
        H(w)=\int_0^\infty ue^{-uw-u^2/2}\,d u.
\]
The function $H$ is entire. For $\Re w>0$, integration by parts gives
\begin{align*}
    H(w)=\int_{\mathbb{R}}\frac{\mu_1(u)}{(w+iu)^2}\,d u
        =i\int_{\mathbb{R}}\frac{u\mu_1(u)}{w+iu}\,d u,
\end{align*}
where $\mu_1$ is the one-dimensional standard Gaussian. Hence, for $x>0$,
\begin{align*}
    \Im H(x+iy)=-4xy\int_0^\infty
        \frac{u^2\mu_1(u)}{(x^2+(y+u)^2)(x^2+(y-u)^2)}\,d u.
\end{align*}
Also,
\begin{align*}
    H(w)-H(-w)&=-\sqrt{2\pi}\,we^{w^2/2},\\
    \Im H(iy)&=-\sqrt{\frac{\pi}{2}}\,ye^{-y^2/2}.
\end{align*}
Since $H(x)>0$ for $x\geq 0$, $H$ avoids the negative real axis and zero on the
closed right half-plane.

Repeated integration by parts yields
\[
    H(w)=w^{-2}-3w^{-4}+15w^{-6}+O(|w|^{-8})
\]
uniformly for $\Re w\geq -1$. The expansion holds to arbitrary order and may be
differentiated term by term. The reflection identity extends it to
$|\Re w|\leq|\Im w|/2$ for large $|w|$.

By compactness $H$ has no zeros in $\Re w\geq-2c$ for some $c>0$.
Similarly, for $q\geq q_*>0$ and $\Re z\geq-2c_{q_*}q$,
\[
    |D_q(z)|\geq c_{q_*},\qquad
    |(q\partial_q)^j(D_q^{-1}-1)|\lesssim_{j,q_*}q^{-2}\langle z/q\rangle^{-2}.
\]
Differentiate at fixed $z$ and invert on $\Re z=-c_{q_*}q$ to obtain
the second bound in \eqref{Eq-2.8}.

For small $q$, write
\[
    D_q^{-1}-1=-P_q^{-1},\qquad
    P_q(z)=1+z^2+3q^2+q^2B(z/q),\qquad B(w)=H(w)^{-1}-w^2-3.
\]
The preceding expansion implies
\begin{align*}
    |(w\partial_w)^jB(w)|\lesssim_j\langle w\rangle^{-2},\qquad\Re w\geq -2c.
\end{align*}
Thus, in $\Re z\geq -2cq$,
\[
    |P_q(z)|\gtrsim\langle z\rangle^2
\]
outside two fixed small discs centered at $\pm i$. On these discs
$q^2B(z/q)=O(q^4)$, with a differentiable expansion in even powers of $q$.
Rouch\'e's theorem and implicit differentiation give
\begin{align*}
    \lambda_\sigma&=i\sigma\sqrt{1+3q^2}+O(q^4),\\
    c_\sigma&=-\frac{1}{P_q'(\lambda_\sigma)}
        =-\frac{1}{2\lambda_\sigma}+O(q^4).
\end{align*}
In particular, both functions extend smoothly across $\xi=0$.

The zeros lie in the open left half-plane. Taking imaginary parts in
$D_q(i\Omega)-D_q(\lambda_+)$, we~obtain
\begin{align*}
    \sqrt{\frac{\pi}{2}}\,\frac{\Omega}{q^3}e^{-\Omega^2/(2q^2)}
        =\gamma\int_0^1-\Im D_q'(i\Omega-\theta\gamma)\,d \theta.
\end{align*}
The integral on the right is smooth and equals $2+O(q^2)$. This proves
\eqref{Eq-2.6}. In particular,
\[
    \frac{\gamma'(q)}{\gamma(q)}=q^{-3}(1+O(q^2)).
\]

For $q\sqrt{\log(2+a)}\leq c$ with $c$ small, $(1+a)\gamma\lesssim_N q^N$
for every $N$. Otherwise $q^{-3}\lesssim[\log(2+a)]^{3/2}$.
Now \eqref{Eq-2.7} follows from \eqref{Eq-2.6} and
$\sup_{r\geq0}r^ke^{-r}<\infty$ for $k\geq0$.

It remains to prove the first bound in \eqref{Eq-2.8}. Consider
\begin{align*}
    -\frac{1}{P_q(z)}-\sum_\sigma c_\sigma
        \left(\frac{1}{z-\lambda_\sigma}-\frac{1}{1+z}\right).
\end{align*}
This function is holomorphic in $\Re z\geq -cq$. On the line $\Re z=-cq$, its
absolute value, also after applying $(q\partial_q)^j$, is bounded by
\[
    C_j\left(q^2\langle z/q\rangle^{-2}\langle z\rangle^{-4}+q^4\langle z\rangle^{-2}\right).
\]
Outside the discs, compare with the partial fractions of
$-(1+z^2+3q^2)^{-1}$. The two bounds come from the change in the
denominator and in the poles and residues, respectively. The subtraction
at $-1$ gives integrability at infinity. Inside the discs use the maximum
principle and the boundary bound $O_j(q^4)$.

The integral on $\Re z=-cq$ is $O_j(q^3)$. Inverting on this line,
held fixed locally in $q$, and subtracting
$(c_++c_-)e^{-a}=O(q^4e^{-a})$ gives the first bound in \eqref{Eq-2.8}.
At $a=0$ use right continuity.
\end{proof}

\subsection{Decomposition of the electric field}\label{Subsec-2.3}
Along $x+tv$, integration by parts in time for the pole at $\lambda_\sigma$
introduces the divisor
\[
    \lambda_\sigma+i\xi\cdot v=-\gamma+i(\sigma\Omega+\xi\cdot v).
\]
At low frequencies it can be small only for large velocities. We use
different cutoffs for $g$ and $h_*$.

By Lemma~\ref{Lem-2.2}, we may extend $\Omega$ smoothly to $\mathbb{R}^3$ so that
\[
    2\mathrm{Id}\leq\nabla^2\Omega\leq 4\mathrm{Id}.
\]
Choose $c_0>0$ so that the image under $\nabla\Omega$ of the neighborhood where the
extension agrees with $\Omega$ contains $\{|u|\leq 2c_0\}$. We take $q_0<10^{-4}$
sufficiently small that $\{q\leq 4q_0\}$ lies in this neighborhood,
Lemma~\ref{Lem-2.2} applies for $0<q\leq 4q_0$, and
\[
    |\nabla\Omega(\xi)|<c_0/4,\qquad q\leq 4q_0.
\]

We refer to $\{q\leq q_0\}$ and $\{q\leq 4q_0\}$ as the pole ball and the
enlarged ball, respectively. Let $\chi_0$ be as in \eqref{Eq-1.11}, and let
$\chi$ be a smooth even cutoff, nonincreasing on $[0,\infty)$, equal to one on
$[-1,1]$ and supported in $[-2,2]$.

\par\smallskip\noindent\emph{The resonant region.}
For the Maxwellian, we retain a neighborhood of width $q^2$ of the resonant set.
Fix $K_*=2^{12}$. For $0<q\leq 4q_0$, set
\begin{equation}\label{Eq-2.9}
    \begin{aligned}
        \theta_\sigma&=\sigma\Omega+\xi\cdot v,
            & d_\sigma&=-\gamma+i\theta_\sigma,\\
        \chi_\sigma&=\chi(\theta_\sigma/q^2),
            & \widetilde{\chi}_\sigma&=\chi(\theta_\sigma/(K_*q^2)),\\
        F_\sigma&=\frac{1-\chi_\sigma}{d_\sigma},
            & m_\sigma&=-i\chi_0c_\sigma\frac{\mathbf{n}}{q}.
    \end{aligned}
\end{equation}

For the transported initial perturbation, we have only a polynomial velocity
weight. We therefore avoid division by $d_\sigma$ for all sufficiently fast
particles. Let $a$ be smooth and nondecreasing, with $a=0$ on
$[0,1-10^{-5}]$ and $a=1$ on $[1-5\cdot10^{-6},\infty)$. Set
\begin{align}\label{Eq-2.10}
    a_g=a(q\langle v\rangle),\qquad F_\sigma^g=\frac{1-a_g}{d_\sigma},\qquad
        v_{\mathrm{f}}=\frac{1}{8q_0}.
\end{align}
In particular, $|v|\geq v_{\mathrm{f}}$ on the support of $a_g$.

The width $q^2$ in \eqref{Eq-2.9} preserves the Gaussian bound.
Indeed, on the support of $\chi_\sigma$ or $\widetilde\chi_\sigma$,
\eqref{Eq-2.6} gives
\begin{align}\label{Eq-2.11}
    |v|\geq\frac{\Omega(q)}{q}-2K_*q,\qquad
        \mu(v)\lesssim q^3\gamma(q).
\end{align}

\par\smallskip\noindent\emph{The multipliers.}
Define
\[
    m^{\mathrm{reg}}=-1+\sum_\sigma c_\sigma F_\sigma,\qquad
        m_g^{\mathrm{reg}}=-1+\sum_\sigma c_\sigma F_\sigma^g.
\]
Differentiating the two quotients in $v$, we~obtain
\begin{align*}
    \nabla_vF_\sigma&=-i\xi\beta_\sigma,\\
    \nabla_vF_\sigma^g\cdot A&=-i\xi\cdot\beta_\sigma^g A,\qquad A\in\mathbb{R}^3,
\end{align*}
where
\begin{align*}
    \beta_\sigma&=\frac{1-\chi_\sigma}{d_\sigma^2}
        -\frac{i\chi'(\theta_\sigma/q^2)}{q^2d_\sigma},\\
    \beta_\sigma^g&=\frac{1-a_g}{d_\sigma^2}\mathrm{Id}
        -\frac{i\xi\otimes\nabla_v a_g}{q^2d_\sigma}.
\end{align*}

Set $D_{\alpha l}=q^{|\alpha|}\partial_\xi^\alpha\partial_v^l$.
For $q\langle v\rangle\leq1/2$,
\begin{align*}
    d_\sigma^{-2}&=-1+O(q\langle v\rangle),\\
    \frac{c_\sigma}{d_\sigma}&=\frac{1}{2}(1-\sigma\xi\cdot v)+O(q^2\langle v\rangle^2).
\end{align*}
The terms linear in $\xi$ cancel upon summation in $\sigma$. Taylor's formula
gives the same orders after applying $D_{\alpha l}$. In the complementary region
$q^{-1}\leq 2\langle v\rangle$, and away from the resonant layer $|d_\sigma|\geq q^2$.

It follows that $\chi_\sigma,\widetilde{\chi}_\sigma,F_\sigma,\beta_\sigma$ and
\[
    (1-\chi_\sigma)d_\sigma^{-j},\qquad
        (1-\widetilde{\chi}_\sigma)d_\sigma^{-j},\qquad j=1,2,
\]
together with their derivatives, grow at most polynomially in $v$. Moreover,
\begin{align*}
    |D_{\alpha l}m^{\mathrm{reg}}|+q|D_{\alpha l}(\beta_\sigma+1)|
        \lesssim_{\alpha,l}q^2\langle v\rangle^{C_{\alpha l}}.
\end{align*}
For the multipliers acting on $g$, we have the more precise bounds
\begin{align}
    |\partial_\xi^\alpha\partial_v^l(F_\sigma^g,\beta_\sigma^g)|
        &\lesssim_{\alpha,l}\langle v\rangle^{|\alpha|}, \nonumber\\
    |D_{\alpha l}m_g^{\mathrm{reg}}|
        &\lesssim_{\alpha,l}\min\{1,q^2\langle v\rangle^2\}, \label{Eq-2.12}\\
    |D_{\alpha l}(\beta_\sigma^g+\mathrm{Id})|
        &\lesssim_{\alpha,l}\min\{1,q\langle v\rangle\}. \nonumber
\end{align}
Indeed, $|d_\sigma|$ is bounded below by a positive constant on the support of
$1-a_g$, and $\nabla_v a_g=O(q)$ there, also after differentiation in $v$.

Before applying $\Pi$, we insert a smooth cutoff supported in the enlarged ball
and equal to one in a neighborhood of the pole ball. The preceding bounds
concern the symbols before this cutoff.

\par\smallskip\noindent\emph{The principal and resonant waves.}
Set $\Pi_0=\chi_0\Pi$ and define
\begin{align}
    \mathsf{J}_\sigma&=-ic_\sigma\frac{\xi}{q^2}\int a_g\widehat{g}\,d v, \nonumber\\
    \mathcal{B}_\sigma(A,b)&=-c_\sigma\int\beta_\sigma\widehat{Ab}\,d v. \label{Eq-2.13}
\end{align}
Define $\mathcal{B}_\sigma^g$ by replacing $\beta_\sigma$ with $\beta_\sigma^g$
and put $\widehat J_\sigma=\Pi_0\mathsf{J}_\sigma$. Since
\begin{align*}
    (\partial_t+i\xi\cdot v)\widehat{h}_*&=-\operatorname{div}_v\widehat{Eh},\\
    (\partial_t+i\xi\cdot v)\widehat{g}&=-\operatorname{div}_v\widehat{Eg},
\end{align*}
multiplication by $F_\sigma,F_\sigma^g$ and integration by parts in $v$ give
\begin{align*}
    &(\partial_t-\lambda_\sigma)
        \left[m_\sigma\int (F_\sigma\widehat{h}_*+F_\sigma^g\widehat{g})\,d v\right]\\
    &\quad=\Pi_0\big(\mathsf{J}_\sigma+\mathcal{B}_\sigma(E,h)+\mathcal{B}_\sigma^g(E,g)\big)
        +m_\sigma\int\chi_\sigma\widehat{h}_*\,d v-\chi_0c_\sigma L.
\end{align*}

We therefore define the principal wave $W_\sigma$ and the resonant wave $Y_\sigma$ by
\begin{equation}\label{Eq-2.14}
    \begin{aligned}
        (\partial_t-\lambda_\sigma)\widehat{W}_\sigma
            &=\widehat{B}_\sigma=\Pi_0\big(\mathsf{J}_\sigma
                +\mathcal{B}_\sigma(E,h)+\mathcal{B}_\sigma^g(E,g)\big),\\
        (\partial_t-\lambda_\sigma)\widehat{Y}_\sigma
            &=\widehat{C}_\sigma=m_\sigma\int\chi_\sigma\widehat{h}_*\,d v,\\
        \widehat{W}_\sigma(0)&=m_\sigma\int F_\sigma^g\widehat{f}_0\,d v,\qquad
            Y_\sigma(0)=0.
    \end{aligned}
\end{equation}

We write $Y_\sigma=\mathcal{P}_\sigma C_\sigma$, where
\[
    \widehat{\mathcal{P}_\sigma A}(t,\xi)=\int_0^t e^{(t-s)\lambda_\sigma(\xi)}\widehat{A}(s,\xi)\,d s.
\]
Set
\[
    U_\sigma=W_\sigma+Y_\sigma,\qquad W=\sum_\sigma W_\sigma,\qquad Y=\sum_\sigma Y_\sigma.
\]
Then
\begin{equation}\label{Eq-2.15}
    E=E^{\mathrm{reg}}+E^{\mathrm{osc}},\qquad
    E^{\mathrm{osc}}=\sum_\sigma U_\sigma=W+Y.
\end{equation}
In physical space,
\[
    W_-=\overline{W_+},\qquad Y_-=\overline{Y_+}.
\]
To identify the regular field, we use the preceding identities to write
\begin{align*}
    \widehat{U}_\sigma(t)&=\chi_0c_\sigma\int_0^t e^{(t-s)\lambda_\sigma}L(s)\,d s\\
    &\quad +m_\sigma\int(F_\sigma\widehat{h}_*+F_\sigma^g\widehat{g})(t)\,d v.
\end{align*}
Subtracting the sum over $\sigma$ from $\widehat{E}=L+R_q*L$, we find
\begin{align}
    \widehat{E^{\mathrm{reg}}}&=(1-\chi_0)(L+R_q*L)+\chi_0R_{q,0}*L \nonumber\\
    &\quad +\chi_0\frac{i\mathbf{n}}{q}
        \int\big(m^{\mathrm{reg}}\widehat{h}_*+m_g^{\mathrm{reg}}\widehat{g}\big)\,d v. \label{Eq-2.16}
\end{align}
We denote by $E_g^{\mathrm{reg}}$ the expression in \eqref{Eq-2.16} with
$h_*=0$, including in the definition of $L$.

\par\smallskip\noindent\emph{The initial amplitude.}
Set
\[
    I_\sigma(\xi)=\int F_\sigma^g(\xi,v)\widehat f_0(\xi,v)\,d v,\qquad
    G_\sigma^0(\xi)=-ic_\sigma(\xi)\int_0^1(\nabla_\xi I_\sigma)(a\xi)\,d a
\]
with the auxiliary cutoff on $G_\sigma^0$ understood.
Since $I_\sigma(0)=0$ by neutrality, we have
\begin{align}\label{Eq-2.17}
    \widehat{W}_\sigma(0)=\Pi_0G_\sigma^0,\qquad
        \|G_\sigma^0\|_{H^2_\xi}\lesssim\varepsilon.
\end{align}
For the bound, \eqref{Eq-1.7} and \eqref{Eq-2.12} give
$\|\nabla_\xi I_\sigma\|_\infty\lesssim\varepsilon$.
For $j=1,2$, Plancherel and Cauchy--Schwarz give
\begin{align*}
    \|\nabla_\xi^j[(\nabla_\xi I_\sigma)(a\xi)]\|_{L^2(q\leq 4q_0)}&\lesssim a^{j-3/2}\sum_{b=0}^{j+1}
        \|\langle x\rangle^b\langle v\rangle^{j+3-b}f_0\|_2\\
    &\lesssim a^{j-3/2}\varepsilon.
\end{align*}
Integration in $a$ proves \eqref{Eq-2.17}.

It is important here to take both frequency derivatives before applying $\Pi_0$.
For one derivative, Hardy's inequality gives
\begin{align*}
    \|\langle x/T\rangle\Pi_0(D_x)A\|_2\lesssim\|\langle x/T\rangle A\|_2,\qquad T\geq 1.
\end{align*}
We shall frequently use the following elementary kernel bound. Suppose that a
symbol of $r$ input frequencies, $r=1,2$, is supported in a product of balls of
radius $Q$, and its derivatives of order $j\leq 2rN$ are bounded by $b(v)Q^{-j}$.
Rescaling and integrating by parts in each frequency give
\begin{align*}
    |K(y_1,\ldots,y_r,v)|\lesssim_N b(v)\prod_{i=1}^r Q^3\langle Qy_i\rangle^{-N}.
\end{align*}
In particular, summing over dyadic annuli yields
\begin{align*}
    |\mathcal{F}^{-1}\Pi_0(x)|\lesssim\langle x\rangle^{-3}.
\end{align*}

\subsection{The principal wave amplitudes}\label{Subsec-2.4}
We need two frequency derivatives of the amplitude of $W_\sigma$.
To avoid powers of $t$, we first integrate the nonresonant quadratic
terms in \eqref{Eq-2.14} by parts in time.
Separate the response away from resonance and the free response to
$W_\nu$ near resonance by setting
\begin{equation}\label{Eq-2.18}
    \begin{aligned}
        h_p[U_\nu]&=\mu v\cdot F_\nu U_\nu,&h_p&=\sum_\nu h_p[U_\nu],\\
        u_\nu&=\mathcal{U}_0*(\mu v\cdot\chi_\nu W_\nu),&u&=\sum_\nu u_\nu,\\
        \widetilde{h}&=h-h_p,&G&=\mathcal{D}_E\widetilde{h}.
    \end{aligned}
\end{equation}
Here $F_\nu$ and $\chi_\nu$ act as spatial Fourier multipliers with $v$ fixed.

Let $\varphi$ be a smooth radial cutoff, equal to one on the unit ball and
supported in the ball of radius two. With $\Lambda_t=10+\log(2+t)$, define
\begin{align}
    L_t&=\varphi(\Lambda_t^2D_x)\varphi(v/\Lambda_t), \nonumber\\
    h_{\mathrm{lo}}&=L_t\widetilde{h},\qquad
        h_{\mathrm{hi}}=\widetilde{h}-u-h_{\mathrm{lo}}, \label{Eq-2.19}\\
    H_{\mathrm{lo}}&=\mathcal{D}_0 h_{\mathrm{lo}}. \nonumber
\end{align}
In particular,
\[
    h=h_p+u+h_{\mathrm{lo}}+h_{\mathrm{hi}}.
\]
On the support of $L_t$ we have $|\xi\cdot v|\leq4/\Lambda_t<1/2$.

\par\smallskip\noindent\emph{The quadratic correction.}
For a symbol $b=b(\xi,\ell,v)$, let $\mathcal{B}_\sigma[b]$ denote the bilinear form in
\eqref{Eq-2.13} with $b$ inserted in the convolution at frequencies
$\xi-\ell,\ell$. The two divisors that arise in the integration by parts are
\begin{align*}
    \Delta_3&=\lambda_{\nu'}(\xi-\ell)+\lambda_\nu(\ell)-\lambda_\sigma(\xi),\\
    \Delta_2&=\lambda_{\nu'}(\xi-\ell)-i\ell\cdot v-\lambda_\sigma(\xi).
\end{align*}
Since $\nu'+\nu-\sigma$ is odd,
\[
    \Im\Delta_3=\nu'+\nu-\sigma+O(q_0^2),\qquad |\Delta_3|\geq1/2.
\]
On the support of $\widehat u_\nu$, $|\ell\cdot v+\nu\Omega(\ell)|\leq2|\ell|^2$,
so $|\Delta_2|\geq1/2$ as well. For $h_{\mathrm{lo}}$ we have
$|\ell\cdot v|<1/2$ and divide only when $\nu'=-\sigma$.
The quadratic correction is
\begin{align}
    \mathsf{D}_\sigma
    &=e^{-it\sigma\Omega}\Big\{
        \sum_{\nu',\nu}\mathcal{B}_\sigma[\Delta_3^{-1}](U_{\nu'},h_p[U_\nu])
        +\mathcal{B}_\sigma[\Delta_2^{-1}](W_{-\sigma},h_{\mathrm{lo}}) \nonumber\\
    &\qquad\qquad
        +\sum_{\nu',\nu}\mathcal{B}_\sigma[\Delta_2^{-1}](U_{\nu'},u_\nu)
        -\sum_{\nu',\nu}\mathcal{B}_\sigma[(\Delta_2\Delta_3)^{-1}]
        (U_{\nu'},\mu v\cdot\chi_\nu W_\nu)\Big\}, \label{Eq-2.20}\\*
    \widehat{D}_\sigma&=e^{it\sigma\Omega}\Pi_0\mathsf{D}_\sigma. \nonumber
\end{align}
All divisions are smoothly restricted to $|\Delta_i|\geq1/2$.
The last term cancels the contribution of
$\mathcal{D}_0u_\nu=\mu v\cdot\chi_\nu W_\nu$ when we differentiate the third.

\par\smallskip\noindent\emph{The equation for the amplitude.}
By \eqref{Eq-2.14},
\[
    \mathcal{D}_0(F_\nu U_\nu)=(1-\chi_\nu)U_\nu+F_\nu(B_\nu+C_\nu).
\]
Subtracting the equation for $h_p$ from \eqref{Eq-2.2}, we~obtain
\begin{align}\label{Eq-2.21}
    G&=\mu v\cdot\left[E^{\mathrm{reg}}+
        \sum_\nu\big(\chi_\nu U_\nu-F_\nu(B_\nu+C_\nu)\big)\right]
        -E\cdot\nabla_vh_p.
\end{align}
Applying $L_t$ to the equation for $\widetilde{h}$ gives
\begin{align}\label{Eq-2.22}
    H_{\mathrm{lo}}=L_t\left[\mu v\cdot\left(E^{\mathrm{reg}}
        -\sum_\nu F_\nu(B_\nu+C_\nu)\right)-\operatorname{div}_v(Eh)\right]
        +(\partial_t L_t)(\widetilde{h}-u).
\end{align}
Here we used the fact that both $L_t$ and $\partial_t L_t$ annihilate $u$ and
the resonant multipliers.

Finally, set
\[
    \mathsf{S}_\sigma=e^{-it\sigma\Omega}
        \big(\mathsf{J}_\sigma+\mathcal{B}_\sigma(E,h)+\mathcal{B}_\sigma^g(E,g)\big)
        -(\partial_t+\gamma)\mathsf{D}_\sigma.
\]
Removing the quadratic correction and the oscillation $e^{it\sigma\Omega}$ from
$W_\sigma$, we arrive at
\begin{align}
    \widehat{W}_\sigma&=\widehat{D}_\sigma+e^{it\sigma\Omega}\Pi_0\mathsf{A}_\sigma, \nonumber\\
    (\partial_t+\gamma)\mathsf{A}_\sigma&=\mathsf{S}_\sigma, \label{Eq-2.23}\\
    \mathsf{A}_\sigma(0)&=G_\sigma^0-\mathsf{D}_\sigma(0). \nonumber
\end{align}
As in \eqref{Eq-2.17}, the amplitude $\mathsf{A}_\sigma$ is defined before
applying the projection $\Pi_0$.

\subsection{The bootstrap estimate}\label{Subsec-2.5}
Fix $0\leq t_*<t_{\max}$. We use the dyadic time intervals
\[
    I_1=[0,2],\qquad I_T=[T,2T],\quad T=2,4,8,\ldots,
\]
intersected with $[0,t_*]$. Write
\[
    w_T(x)=\langle x/T\rangle,\qquad \ell_T=\sqrt{\log(2+T)}.
\]
We also use these weights for real $T>0$, and $\ell_T$ for $T=0$.

On $I_T$, we abbreviate
\[
    \|A\|_{p,r}=\|A\|_{L^p(I_T;L^r_x)},\qquad
        |A|_T=\|A\|_{2,2}.
\]
More generally, $\|A\|_{p,B}$ denotes the $L^p(I_T;B)$ norm. For Fourier
transforms the spatial variable is replaced by $\xi$.

Let $\{P_Q\}$ be a smooth dyadic partition of unity obtained by dilating a fixed
cutoff, with $P_Q$ supported in $Q/2\leq q\leq 2Q$. In sums beginning at
$Q=T^{-1}$, the first term includes the ball of lower frequencies.

\par\smallskip\noindent\emph{The principal waves.}
By \eqref{Eq-2.23}, the contribution to the amplitude generated on $I_T$ is
\begin{equation}\label{Eq-2.24}
    \mathsf{K}_{\sigma,T}(b)=\int_{\inf I_T}^b
        e^{-(b-s)\gamma}\mathsf{S}_\sigma(s)\,d s,\qquad b\in I_T.
\end{equation}
We shall estimate $\mathsf{S}_\sigma$ in $L^1_tL^2_\xi$ and
$\mathsf{K}_{\sigma,T}$ in $L^\infty_tH^2_\xi$. For the fast particles in
\eqref{Eq-2.13}, it is essential to take the two frequency derivatives after
integration in time.

\par\smallskip\noindent\emph{Time integrals along free trajectories.}
Recall that
\[
    \frac{d}{ds}(X_s-sV_s)=-sE(s,X_s).
\]
To control the displacement of the particles, we need estimates for the time
integral of the field along their trajectories. We first introduce the
corresponding norms along straight lines.

For an interval $I$, set
\begin{align*}
    [a]_{2,I}&=\sup\left(\sum_j\|a(t_j)-a(s_j)\|^2\right)^{1/2},\\
    \|a\|_{V^2(I)}&=\sup_{s\in I}\|a(s)\|+[a]_{2,I},
\end{align*}
where the supremum is taken over finite families of subintervals
$[s_j,t_j]\subset I$ with disjoint interiors. We use the norm of $B$ for
$B$-valued functions and write $V^2(I;B)$.

For a locally integrable function $A$, let
\[
    \mathcal{I}_I(A)=\sup_{J\subset I}\left|\int_J A(s)\,d s\right|,\qquad
        \operatorname{Var}_I(A)=\left[\int_{\inf I}^{\,\cdot}A(s)\,d s\right]_{2,I}.
\]
Here $J$ ranges over subintervals of $I$. We write $\operatorname{TV}_I$ for
total variation. Finally, define
\[
    [A]_T=\sup_{x,v\in\mathbb{R}^3}\operatorname{Var}_{I_T}\big(A(s,x+sv)\big).
\]
The same line is used for all subintervals in the definition of the variation.

We use pointwise representatives in time and assume measurability of the
variations appearing below. Empty intervals contribute zero. On a singleton the
integrals and variations vanish, while the supremum retains the value at that
point.

\par\smallskip\noindent\emph{The bootstrap assumptions.}
Fix
\[
    \eta_0=5\cdot10^{-5},\qquad \delta=\eta_0/100,\qquad n_0=3.
\]
We use $n_0$ derivatives of the field and two more derivatives of the data
for Sobolev embedding in velocity.

Let $M=M_{t_*}$ be the maximum of $\varepsilon$ and the suprema of the five quantities
below, taken over all dyadic $T\geq 1$ and both signs $\sigma$.
\begingroup\small\renewcommand{\arraystretch}{1.15}
\begin{equation}\label{Eq-2.25}
    \begin{array}{@{}c@{\quad}l@{\qquad}c@{}}
        \toprule
        &\text{Quantity on } I_T &\text{Estimate}\\
        \midrule
        \mathrm{I}&\|(1+t)^{3/2}(E^{\mathrm{reg}},C_\sigma)\|_{\infty,\infty}
            +T^{1+\eta_0}\Big(\|C_\sigma\|_{1,\infty}
            +\sum_{j=0}^{n_0}\|\nabla^j E^{\mathrm{reg}}\|_{1,\infty}\Big)
            &\eqref{Eq-4.4}\\[3pt]
        \mathrm{II}&T^{1-\delta}\Big(T^{-1/2}|Y_\sigma|_T+
            \|\gamma^{-1/2}\widehat{C}_\sigma\|_{2,2}\Big)&\eqref{Eq-4.14}\\[3pt]
        \mathrm{III}&T^{1-\delta}\Big(\|E^{\mathrm{reg}}\|_{2,H^1_x}+
            \sum_{T^{-1}\leq Q\leq 1}Q^{-1/2}|P_Q E^{\mathrm{reg}}|_T\Big)&\eqref{Eq-4.16}\\[3pt]
        \mathrm{IV}&T^{1.49}\|\mathsf{S}_\sigma\|_{1,L^2_\xi}
            +T^{-0.01}\|\mathsf{K}_{\sigma,T}\|_{\infty,H^2_\xi}
            +\|(1+t)^{2.2}D_\sigma\|_{\infty,\infty}&\eqref{Eq-4.18}\\[3pt]
        \mathrm{V}&\|(1+t)^{3/2+\eta_0}Y_\sigma\|_{\infty,\infty}
            +T^{1+\eta_0}[Y_\sigma]_T &\eqref{Eq-5.2}\\
        \bottomrule
    \end{array}
\end{equation}
\endgroup

The weight $\gamma^{-1/2}$ in (\rowref{II}), restricted to $0<q\leq q_0$, comes
from the energy estimate for the resonant wave. Indeed, by~\eqref{Eq-2.14},
\begin{align*}
    \partial_t|\widehat{Y}_\sigma|^2+\gamma|\widehat{Y}_\sigma|^2
        \leq\gamma^{-1}|\widehat{C}_\sigma|^2.
\end{align*}
For $T\geq 2$, we start the integration at a point in $I_{T/2}$ where the energy
does not exceed its average. For $T=1$, we start at zero. Since
$\sqrt{\gamma}\lesssim q$, (\rowref{II}) gives
\begin{align}\label{Eq-2.26}
    \|Y_\sigma\|_{\infty,2}+\|\sqrt{\gamma}\,\widehat{Y}_\sigma\|_{2,2}
        +\|q^{-1}\widehat{C}_\sigma\|_{2,2}\lesssim MT^{-1+\delta}.
\end{align}

Interpolation in (\rowref{IV}) gives the summable bound
\[
    \|\mathsf{K}_{\sigma,T}\|_{\infty,H^{1.52}_\xi}\lesssim MT^{-0.35}.
\]
Integrating the pointwise bound in (\rowref{V}) would give only
$[Y_\sigma]_T\lesssim MT^{-1/2-\eta_0}$. The extra factor $T^{-1/2}$
in the variation estimate controls the displacement of the particles.

\bookmark[level=3,dest=theorem.2.3]{Proposition 2.3. Bootstrap}
\begin{proposition}[Bootstrap]\label{Prop-2.3}
Let $(f,E)$ be the solution in Lemma~\ref{Lem-2.1}. There exist constants
$c_{N_*},C_{N_*}>0$ such that, for all $0\leq t_*<t_{\max}$,
\begin{align}\label{Eq-2.27}
    M_{t_*}\leq c_{N_*}\quad\Longrightarrow\quad
        M_{t_*}+\sup_{0\leq t\leq t_*}
        (1+t)^{3/2}\|E(t)\|_\infty\leq C_{N_*}\varepsilon.
\end{align}
\end{proposition}
We defer the proof of Proposition~\ref{Prop-2.3} to Section~\ref{Subsec-7.3}.

\par\smallskip\noindent\emph{Continuity of the bootstrap norm.}
On compact time intervals, \eqref{Eq-2.4}, Sobolev embedding and the
bounded Fourier support of the waves give finiteness in (\rowref{I}).
Since $V_s-v$ is bounded, \eqref{Eq-2.2} and \eqref{Eq-2.5} give
\[
    \mu(v)^{-3/4}\mu(V_s)\lesssim\mu(V_s)^{1/8},\qquad
    \mu^{-3/4}h_*\in L^\infty_tL^2_{x,v}.
\]
On $\operatorname{supp}\chi_\sigma$, \eqref{Eq-2.11} gives
$q^{-1}\gamma^{-1/2}\mu^{3/4}\lesssim q^{1/2}\mu^{1/4}$.
Cauchy--Schwarz in $v$ now gives finiteness in (\rowref{II}).

By \eqref{Eq-2.4}, $E,h,h_*$ have one spatial weight on compact time intervals.
For $xg$, we use $x=z+tv$ and retain five velocity weights. It follows from
\eqref{Eq-2.11}--\eqref{Eq-2.14}, \eqref{Eq-2.17} and Hardy's inequality that
$W,Y,E^{\mathrm{reg}}$ and their time derivatives also have one spatial weight.

To estimate two frequency derivatives of the quadratic terms in
$\mathsf{S}_\sigma$, we distribute the two spatial weights between the inputs
before applying $\Pi_0$. For example, in a bilinear convolution we write
\[
    x_ix_j=\big((x-y_1)_i+(y_1)_i\big)\big((x-y_2)_j+(y_2)_j\big).
\]
The kernel bound in Section~\ref{Subsec-2.3} and Sobolev embedding then suffice.
For the term involving $g$, \eqref{Eq-2.12} costs at most two velocity weights.
By \eqref{Eq-2.4} and \eqref{Eq-2.18}, the other kinetic factors admit arbitrary
polynomial velocity weights.

For $\mathsf{J}_\sigma$, the derivatives of order $j=0,1,2$ of the multiplier in
\eqref{Eq-2.13} are bounded by $C\langle v\rangle^{1+j}$. Since $x=z+tv$,
\[
    \langle x\rangle^{2-j}\langle v\rangle^{1+j}
        \lesssim_A\langle z\rangle^2\langle v\rangle^3
        \qquad(0\leq t\leq A).
\]
The local $H^2_\xi$ bound follows from \eqref{Eq-2.4} and
$\langle v\rangle^{-3}\in L^2_v$.

Finally, $\mathsf{K}_{\sigma,T}$ vanishes at the left endpoint of $I_T$.
Extending an interval changes $[Y_\sigma]_T$ by at most the integral of
$\|Y_\sigma\|_\infty$ over the added interval. At a new dyadic endpoint, only
point values enter, with the same weights as on the preceding interval. This
proves continuity. Moreover, by Lemma~\ref{Lem-2.1}, for any fixed $A>0$ and
sufficiently small data,
\[
    M_A\lesssim_{A,N_*}\varepsilon.
\]

\par\smallskip\noindent\emph{Global continuation.}
Take $\varepsilon$ so small that $M_0,C_{N_*}\varepsilon<c_{N_*}/2$.
By continuity, \eqref{Eq-2.27} holds for every $t_*<t_{\max}$.
Since $E^{\mathrm{osc}}$ has bounded Fourier support, Bernstein's
inequality and (\rowref{I}) yield
\begin{align*}
    \int_0^{t_*}\|E(t)\|_{W^{3,\infty}_x}\,d t
    &\lesssim\int_0^{t_*}\big(\|E^{\mathrm{reg}}(t)\|_{W^{3,\infty}_x}
                         +\|E(t)\|_\infty\big)\,d t\\
    &\lesssim\varepsilon\sum_T\big(T^{-1-\eta_0}+T^{-1/2}\big)
    \lesssim\varepsilon.
\end{align*}
Lemma~\ref{Lem-2.1} gives $t_{\max}=\infty$.

We estimate the characteristics in Section~\ref{Sec-3} and improve
(\rowref{I})--(\rowref{IV}) in Section~\ref{Sec-4}.
Sections~\ref{Sec-5}--\ref{Sec-7} are devoted to (\rowref{V}).

Throughout Sections~\ref{Sec-3}--\ref{Sec-7}, we assume
\[
    M=M_{t_*}\leq c_{N_*}\leq 1.
\]
We write $A\lesssim_* B$ or $A=O_*(B)$ if
\[
    |A|\leq C_\iota T^\iota B
\]
for every $\iota>0$, where $T$ is the largest scale in the estimate. We use
$C_*,\gtrsim_*$ and $\sim_*$ with the same convention. For any prescribed loss in
the conclusion, the losses in the hypotheses are taken sufficiently small,
independently of the scales. The same convention applies to enlargements of
sets. A rapid error is bounded by any prescribed inverse power of the indicated
scale.

We differentiate the flow of $E$ at most three times. For fields with
bounded Fourier support, including the approximations in
Section~\ref{Subsec-3.4}, we use any fixed finite number of derivatives.
The smallness threshold may depend on these orders and on the prescribed
losses. Only finitely many are needed for Proposition~\ref{Prop-2.3}.

\section{Waves and characteristics}\label{Sec-3}
Along a characteristic of \eqref{Eq-1.2},
\[
    \dot V_s=E(s,X_s),\qquad \frac{d}{ds}(X_s-sV_s)=-sE(s,X_s).
\]
The decay $\|E(s)\|_\infty\lesssim M(1+s)^{-3/2}$ controls $V_s$.
For $X_s-sV_s$ it gives only $O(M\sqrt T)$ on $I_T$. Integration by parts gives
\[
    \sup_{J\subset I_T}\left|\int_J sE(s,X_s)\,d s\right|
        \lesssim T\mathcal{I}_{I_T}(E;X),\qquad
    \mathcal{I}_I(A;X)=\sup_{J\subset I}\left|\int_J A(s,X_s)\,d s\right|.
\]
Here $J$ ranges over subintervals. By \eqref{Eq-3.12},
$\sup_X\sum_T T\mathcal{I}_{I_T}(E;X)\lesssim M$.

\subsection{Dispersive estimates along curves}\label{Subsec-3.1}

\par\smallskip\noindent\emph{Products and changes of variables.}
Let $|I|\leq L$ and $0<h\leq L$. If $A\in L^2(I)$ and $a\in V^2(I)$, then
\begin{align}\label{Eq-3.1}
    \operatorname{Var}_I(aA)\lesssim\|a\|_{V^2(I)}
        \big(\log(2L/h)\operatorname{Var}_I(A)+\sqrt{h}\,\|A\|_{L^2(I)}\big).
\end{align}
The product may be any bilinear map of norm one. Freeze $a$ at the left
endpoints of the test intervals, at cost $\|a\|_\infty\operatorname{Var}_I(A)$.
Bisect each $J=[l_J,r_J]$ of length $>h$ at $m_J$. The change at each level is bounded by
\begin{align*}
    \sum_J\|a(m_J)-a(l_J)\|\,
        \Big\|\int_{m_J}^{r_J}A\,d s\Big\|
        \leq [a]_{2,I}\operatorname{Var}_I(A).
\end{align*}
There are at most $1+\log_2(L/h)$ levels. The remainder is bounded by
\[
    \sqrt h\sum_J [a]_{2,J}\|A\|_{L^2(J)}
        \leq \sqrt h\,[a]_{2,I}\|A\|_{L^2(I)}.
\]
For $a$ of bounded variation, integration by parts gives
\begin{align*}
    \operatorname{Var}_I(aA)
        \leq\big(\|a\|_\infty+\operatorname{TV}_I a\big)\operatorname{Var}_I(A).
\end{align*}

For an absolutely continuous path $p$,
\begin{align}\tag{\ref*{Eq-3.1}a}\label{Eq-3.1a}
    [p]_{2,I}^2\lesssim\int_I |p|\,|\dot p|\,d s.
\end{align}
Indeed, set $b=\max(|p_u|,|p_w|)$ on a test interval $[u,w]$.
If $|p|\geq b/2$, use $|\Delta p|^2\leq2b\int_u^w|\dot p|$.
Otherwise $\operatorname{TV}_{[u,w]}|p|^2\geq3b^2/4$.

For the same $p$ and $B_I=\mathcal{I}_I$ or $\operatorname{Var}_I$,
\begin{align}\tag{\ref*{Eq-3.1}b}\label{Eq-3.1b}
    B_I(G(s,p_s))\leq\sup_{y\in p(I)} B_I(G(s,y))
        +\operatorname{TV}_I(p)\sup_{y\in p(I)} B_I(\nabla_yG(s,y)).
\end{align}
Indeed, for $G$ of class $C^1$ in $y$ with locally integrable bounds
on $G,\nabla_yG$, apply Minkowski's inequality to
\[
    G(s,p_s)=G(s,p_{\inf I})+\int_{\inf I}^s\nabla_yG(s,p_r)\dot p_r\,d r.
\]

If $[p]_{2,I}<\infty$ and $p$ takes values in $\mathbb{R}^6$, then
\begin{align}\label{Eq-3.2}
    \|G(s,p_s)\|_{V^2(I)}
        \lesssim_r(1+[p]_{2,I})\max_{|j|\leq 4}
        \sup_{y\in\mathcal{U}}\|\partial_y^jG(\cdot,y)\|_{V^2(I)},
\end{align}
where $G(s,\cdot)$ is $C^4$ on the $2r$-neighborhood $\mathcal{U}$ of $p(I)$.
Normalize the maximum to one. Group consecutive endpoints until $p$
moves more than $r$ from its starting value. There are at most
$1+r^{-2}[p]_{2,I}^2$ groups. Crossings cost $O(1)$ each. Within a group
the spatial increment is $O(|\Delta_i p|)$, while Sobolev embedding gives
\begin{align*}
    \sum_i\sup_{B_r}\|\Delta_i G\|^2
        \lesssim_r\sum_{|j|\leq 4}\int_{B_{2r}}\sum_i
        \|\Delta_i\partial_y^j G\|^2\,d y\lesssim_r1.
\end{align*}
For Banach-valued $G$ test each increment against a unit functional.
Summing proves \eqref{Eq-3.2}.

Let $F_s=\mathrm{Id}+B_s$ on $\mathbb{R}^6$ with
$\sup_y\sum_{j=0}^m\|\partial_y^j B_s(y)\|_{V^2(I)}\leq b\ll1$, $m\geq5$.
Then
\begin{align}\tag{\ref*{Eq-3.2}a}\label{Eq-3.2a}
    \sum_{j\leq m-4}\|(\partial_y^j(F_s^{-1}-\mathrm{Id}))(p_s)\|_{V^2(I)}
        \lesssim_m b(1+[p]_{2,I}).
\end{align}
For $y_s=F_s^{-1}(p_s)=p_s-B_s(y_s)$, \eqref{Eq-3.2} on finite time sets gives
$[y]_2\leq[p]_2+Cb(1+[y]_2)$, hence $[y]_{2,I}\lesssim[p]_{2,I}+b$.
Now differentiate $F_s\circ F_s^{-1}=\mathrm{Id}$.
Since $\nabla F_s^{-1}(p_s)=(\mathrm{Id}+\nabla B_s(y_s))^{-1}$,
\eqref{Eq-3.2} gives \eqref{Eq-3.2a} by induction, taking the variation
of one factor at a time.

\par\smallskip\noindent\emph{Oscillatory integrals.}
For $T\geq2$, $I\subset[T/8,8T]$, $0\leq r\leq\inf I$ and $|\ell|\leq CT^{-1/2}$, set
\begin{align*}
    K(s,x)=(2\pi)^{-3}\int e^{i\xi\cdot x+is\sigma\Omega(\xi)-(s-r)\gamma(\xi-\ell)}
        a(s,\xi)\,d \xi.
\end{align*}
On $\operatorname{supp}a$, both $\xi$ and $\xi-\ell$ lie in the enlarged ball.
Assume $a$ is absolutely continuous in $s$ and, for some $\xi'$,
\begin{align*}
    |\nabla_\xi^j a|&\lesssim T^{0.27j}+|\xi-\xi'|^{-j},\\
    |\nabla_\xi^j\partial_s a|&\lesssim |b(s)|(T^{0.27j}+|\xi-\xi'|^{-j}),
       \qquad 0\leq j\leq3,\quad \|b\|_{L^1(I)}\leq1.
\end{align*}

\bookmark[level=3,dest=theorem.3.1]{Lemma 3.1. Dispersion along curves}
\begin{lemma}[Dispersion along curves]\label{Lem-3.1}
There exist $C_1,c_1>0$ such that, for $s\in I$,
\[
    \|K(s)\|_\infty\lesssim T^{-3/2},\qquad
    \sup_{|x|\geq C_1T}|K(s,x)|\lesssim T^{-13/6}.
\]
If $\dot x$ is absolutely continuous and $|\ddot x_s|\leq CT^{-1.4}$ on $I$, then
\begin{align*}
    \operatorname{Var}_I(K(s,x_s))+\ell_T\mathcal{I}_I(K;x)&\lesssim T^{-1},\\
    \mathcal{I}_I(K;x)&\lesssim T^{-5/4}
        \quad\text{if }\sup_{s\in I}|\dot x_s|\leq c_1\ell_T.
\end{align*}
The same estimates hold for any fixed positive multiple of $\gamma$.
For $\gamma=0$ the spatial bounds still hold. The bounds along curves
then require $q\leq C_2/\ell_T$ on $\operatorname{supp}a$ and small $c_1(C_2)$.
For the first bound alone it suffices that $|\nabla_\xi^j a|\lesssim T^{j/2}$,
$0\leq j\leq4$.
\end{lemma}
\begin{proof}
Write $a(s)=a(\inf I)+\int_{\inf I}^s\partial_\tau a(\tau)\,d\tau$.
By Minkowski's inequality on the resulting subintervals, conjugation
and reflection, we may take $a$ independent of $s$ and $\sigma=+$.
With the convex extension of $\Omega$ from Section~\ref{Subsec-2.3}, set
\[
    \Phi_s(\xi)=x_s\cdot\xi+s\Omega(\xi),\qquad
    \nabla\Omega(\kappa_s)=-x_s/s.
\]

\medskip
\noindent\textit{Step 1. The spatial integral.}
Convexity gives $|\nabla_\xi\Phi_s|\sim T|\xi-\kappa_s|$.
Derivatives of the damping cost powers of $\ell_T$ by \eqref{Eq-2.7}.
For $|x_s|\lesssim T$ the ball $|\xi-\kappa_s|\leq T^{-1/2}$ contributes $O(T^{-3/2})$.
On $|\xi-\kappa_s|\sim b=H/\sqrt T$, $1\leq H\lesssim\sqrt T$ dyadic,
discard $|\xi-\xi'|\leq b/H^2$ at a cost of $O(T^{-3/2}H^{-3})$.
Three integrations by parts with $\nabla_\xi\Phi_s/|\nabla_\xi\Phi_s|^2$ give
\begin{align*}
    C(Tb)^{-3}\big(b^3(T^{0.27}+b^{-1})^3+\log(2H)\big)
        \lesssim T^{-3/2}H^{-4/3}.
\end{align*}
Here the $L^1$ cost of $|\xi-\xi'|^{-j}$ and the cutoff derivatives is
$O(b^{3-j})$ for $j<3$ and $O(\log(2H))$ for $j=3$. This allows
additional multipliers with derivatives $O_j(b^{-j})$.
Sum in $H$. For $|x_s|\geq C_1T$ take $b=1$, $H=\sqrt T$
and use $|\nabla_\xi\Phi_s|\gtrsim |x_s|$ to get
\[
    |K(s,x_s)|\lesssim T^{-3}+T^{-3}\big(T^{0.81}+\log(2T)\big)
        \lesssim T^{-13/6}.
\]
Under the alternative derivative bounds, four integrations per shell give
\[
    Cb^3\left(\frac{\sqrt T+b^{-1}}{Tb}\right)^4\lesssim T^{-3/2}H^{-1}.
\]

\medskip
\noindent\textit{Step 2. Slow curves.}
Let $V=\sup_I|\dot x_s|\leq c_1\ell_T$. Step~1 gives
$\int_{I\cap[r,r+T^{1/4}]}|K(s,x_s)|\,d s\lesssim T^{-5/4}$.
On the remaining interval $I'$ insert a smooth cutoff to $q\leq C_2/\ell_T$.
For large $C_2$, \eqref{Eq-2.6} gives $\gamma(\xi-\ell)\gtrsim T^{-1/8}$
outside this ball, hence a rapidly decreasing error.
For $\gamma=0$ the restriction holds by assumption.
Taking $c_1$ small, we have
\[
    m_s=-\gamma(\xi-\ell)+i\big(\Omega(\xi)+\xi\cdot\dot x_s\big),
    \qquad |m_s|\geq 1/2.
\]
Write $\Phi_s^\gamma=i\Phi_s-(s-r)\gamma(\xi-\ell)$. For $[u,w]\subset I'$,
\[
    \int_u^w e^{\Phi_s^\gamma}\,d s
        =\left.\frac{e^{\Phi_s^\gamma}}{m_s}\right|_u^w
          -\int_u^w e^{\Phi_s^\gamma}\partial_s(m_s^{-1})\,d s.
\]
The $\xi$-derivatives of $m_s^{-1}$ cost powers of $\ell_T$,
with a factor $T^{-1.4}$ after one time derivative. Step~1 gives
\begin{align*}
    \mathcal{I}_{I'}(K;x)&\lesssim T^{-3/2}(1+T^{-0.4}),\\
    \operatorname{Var}_{I'}(K(s,x_s))^2
        &\leq \mathcal{I}_{I'}(K;x)\int_{I'}|K(s,x_s)|\,d s
        \lesssim T^{-2}.
\end{align*}
Adding the short interval gives the two estimates.

\medskip
\noindent\textit{Step 3. Fast curves.}
Suppose $V=\sup_I|\dot x_s|\geq c_1\ell_T$. We may take $T$ large.
Let $I_0$ be the closed convex hull of $\{s\in I:|x_s|\leq C_1T\}$.
By Step~1 the $L^1_s$ bound outside $I_0$ is $CT^{-7/6}$.
On $I_0$ the velocity varies by $O(T^{-0.4})$ and the curve differs
from its chord by $O(T^{0.6})$. Thus $|\kappa_s|\lesssim1$.
Set $A_s=\dot x_s-x_s/s$ and $\Theta_s=\Omega(\kappa_s)+\kappa_s\cdot\dot x_s$. Then
\begin{align*}
    \dot\kappa_s&=-\big(s\nabla^2\Omega(\kappa_s)\big)^{-1}A_s,\\
    -\dot\Theta_s&=A_s\cdot\big(s\nabla^2\Omega(\kappa_s)\big)^{-1}A_s
        -\kappa_s\cdot\ddot x_s\sim V^2/T.
\end{align*}
Indeed, $|A_s|\sim V$. The region $|\Theta_s|\leq V/\sqrt T$ has
length $O(\sqrt T/V)$ and contributes $O((TV)^{-1})$ by Step~1.
Each component $J_H$ of $|\Theta_s|\sim HV/\sqrt T$ has length
$O(H\sqrt T/V)$, $1\leq H\lesssim\sqrt T$ dyadic.
Split at $|\xi-\kappa_s|=cH/\sqrt T$. By Step~1,
\[
    \int_{J_H}|K_{\mathrm{out}}(s,x_s)|\,d s
        \lesssim \frac{H\sqrt T}{V}\,T^{-3/2}H^{-4/3}
        =\frac{H^{-1/3}}{TV}.
\]
For $c$ small, $|m_s|\gtrsim HV/\sqrt T$ on the inner region.
The cutoff and $HV/(\sqrt T\,m_s)$ have $j$th $\xi$-derivatives
$O_j((\sqrt T/H)^j)$. One time derivative costs, respectively,
$O(V/(H\sqrt T))$ and $O(T^{-1.4}\sqrt T/(HV))$, both integrable
uniformly on $J_H$. Integrating once in $s$ gives
\begin{align*}
    \mathcal{I}_{J_H}(K_{\mathrm{in}};x)&\lesssim (HTV)^{-1},
        &\int_{J_H}|K_{\mathrm{in}}(s,x_s)|\,d s&\lesssim H/(TV).
\end{align*}
As in Step~2,
\[
    \operatorname{Var}_{J_H}(K_{\mathrm{in}}(s,x_s))^2
         \leq\mathcal{I}_{J_H}(K_{\mathrm{in}};x)
              \int_{J_H}|K_{\mathrm{in}}(s,x_s)|\,d s
         \lesssim (TV)^{-2}.
\]
At most two test intervals cross the endpoints of $J_H$.
Sum $(HTV)^{-1}$ over $H$ for these pieces. Thus
\begin{align*}
    \mathcal{I}_I(K;x)&\lesssim T^{-7/6}+(TV)^{-1},\\
    \operatorname{Var}_I(K(s,x_s))^2
        &\lesssim T^{-7/3}+\frac{\log(2+T)}{(TV)^2}.
\end{align*}
Since $V\geq c_1\ell_T$, the proof is complete.
\end{proof}

\par\smallskip\noindent\emph{Space-time estimates.}
Let $(\partial_t-\lambda_\sigma(D_x))u=A$ on $I=[a,a+h]$,
$h\leq2T$, $T\geq1$. If $\widehat u,\widehat A$ are supported in the pole ball, then
\begin{align}\label{Eq-3.3}
    \|u\|_{L^2(I;L^\infty_x)}
        +\ell_T^{-1}\|u\|_{L^2(I;L^6_x)}
        \lesssim \|u(a)\|_2+\|\gamma^{-1/2}\widehat{A}\|_{L^2(I\times\mathbb{R}^3_\xi)}.
\end{align}
Take a smooth cutoff $p$ to the enlarged ball, equal to one on the pole ball.
For $S(t)=e^{t\lambda_\sigma(D_x)}$ put
\begin{align*}
    \mathcal{T}(b,F)(t)=p(D_x)\left[S(t-a)b+
        \int_a^t S(t-r)\sqrt{2\gamma(D_x)}F(r)\,d r\right].
\end{align*}
Then $u=\mathcal{T}(u(a),(2\gamma(D_x))^{-1/2}A)$. Since
\[
    e^{-(t+s-2a)\gamma}+
        \int_a^{\min(t,s)}2\gamma e^{-(t-r)\gamma-(s-r)\gamma}\,d r
        =e^{-|t-s|\gamma},
\]
the kernel of $\mathcal{T}\mathcal{T}^*$ has multiplier
$|p|^2e^{i(t-s)\sigma\Omega-|t-s|\gamma}$.
By Lemma~\ref{Lem-3.1} and interpolation with the $L^2$ bound,
\[
    \|(\mathcal{T}\mathcal{T}^*)(t,s)\|_{L^{r'}\to L^r}
        \lesssim \langle t-s\rangle^{-3(1/2-1/r)},\qquad r=6,\infty .
\]
The time kernels have $L^1([-2T,2T])$ norms $O(\ell_T^2),O(1)$,
respectively. Duality on $L^2_x\oplus L^2_{t,x}$ gives \eqref{Eq-3.3},
using $L^2_tL^1_x$ tests for $r=\infty$.

For $\operatorname{supp}\widehat b\subset\{q\leq q_0\}$, $0<p\leq1$,
$\psi\in C_c^\infty(\mathbb{R}^3)$ and any measurable $\xi'_s$,
\begin{align}\label{Eq-3.4}
    \left\|\mathcal{F}^{-1}\!\left(e^{is\sigma\Omega(\xi)}
        \psi((\xi-\xi'_s)/p)\widehat{b}(\xi)\right)\right\|_{L^2(\mathbb{R}_s;L^\infty_x)}
        \lesssim_\psi \sqrt{p}\,\|b\|_2.
\end{align}
Let $\mathcal{T}$ denote the operator in \eqref{Eq-3.4} with a smooth cutoff equal to one on the pole ball.
Use the support volume for $|t-s|\leq p^{-2}$ and Lemma~\ref{Lem-3.1} otherwise. Uniformly in the centers,
\[
    \|(\mathcal{T}\mathcal{T}^*)(t,s)\|_{L^1\to L^\infty}\lesssim\min(p^3,|t-s|^{-3/2}),\qquad
    \int_{\mathbb{R}}\min(p^3,|t-s|^{-3/2})\,d t\lesssim p.
\]

\par\smallskip\noindent\emph{The principal waves.}
For $s\in I_T$, \eqref{Eq-2.23} and \eqref{Eq-2.24} give
\begin{align}\label{Eq-3.5}
    \mathsf{A}_\sigma(s)=e^{-s\gamma}\mathsf{A}_\sigma(0)
        +\sum_{R<T} e^{-(s-2R)\gamma}\mathsf{K}_{\sigma,R}(2R)
        +\mathsf{K}_{\sigma,T}(s).
\end{align}
By interpolation in (\rowref{IV}),
\begin{align}\label{Eq-3.6}
    \sup_{s\in I_T}\|\mathsf{K}_{\sigma,T}(s)\|_{H^{1.52}_\xi}
        +\sup_{s\in I_T}
        \|\langle y\rangle^{1/100}\mathcal{F}^{-1}\mathsf{K}_{\sigma,T}(s)\|_{L^1_y}
        \lesssim M T^{-0.35}.
\end{align}
Indeed, $1.49(0.24)-0.01(0.76)=0.35$ and $\langle y\rangle^{-1.51}\in L^2_y$.

At $t=0$, \eqref{Eq-2.17}, Hardy's inequality and bounded Fourier support give
\[
    \|\langle x\rangle W_\sigma(0)\|_2
        +\|\langle x\rangle W_\sigma(0)\|_\infty\lesssim\varepsilon.
\]
Since $Y=u=0$ and $h_{\mathrm{lo}}=-L_0h_p$ at $t=0$, put one weight
on each factor in \eqref{Eq-2.20}. The kernels in Section~\ref{Subsec-2.3}
absorb the weights on the translations. Thus
\[
    \|\mathsf{D}_\sigma(0)\|_{H^2_\xi}\lesssim\varepsilon^2,
    \qquad \|\mathsf{A}_\sigma(0)\|_{H^2_\xi}\lesssim\varepsilon.
\]

Write $\|F\|_{2;R}$ for the $L^2$ norm on $|x|\geq R$, including all
velocities. For $0\leq b\leq\min(s,t_*)$, $s\leq8T$ and $R\geq1$ set
$a=e^{-(s-b)\gamma}\mathsf{A}_\sigma(b)$. Then
\begin{align}\label{Eq-3.7}
    \|a\|_{H^2_\xi}\lesssim_* MT^{0.01},\qquad
        \|\mathcal{F}^{-1}(\Pi_0 a)\|_{2;R}\lesssim_* MR^{-3/2}.
\end{align}
The first bound follows from \eqref{Eq-2.7}, \eqref{Eq-3.5} and (\rowref{IV}).
By \eqref{Eq-3.6}, $\|a\|_{H^{1.52}_\xi}\lesssim_*M$.
For $b_0=\mathcal{F}^{-1}a$, splitting at $|y|=R/2$ gives
\begin{align*}
    \|\Pi_0(D_x)b_0\|_{2;R}
        &\lesssim \|b_0\|_{2;R/2}
          +\|\mathcal{F}^{-1}\Pi_0\|_{2;R/2}\|b_0\|_1\\
        &\lesssim_* M\big(R^{-1.52}+R^{-3/2}\big).
\end{align*}

\par\smallskip\noindent\emph{The electric field along characteristics.}
By \eqref{Eq-3.1b} and bounded Fourier support, for $a_s$ absolutely continuous and $j\geq0$,
\begin{align}\label{Eq-3.8}
    \operatorname{Var}_{I_T}\big(\nabla^j Y_\sigma(s,x+sv+a_s)\big)
        \lesssim_j [Y_\sigma]_T(1+\operatorname{TV}_{I_T}a)
        \quad(x,v\in\mathbb{R}^3).
\end{align}
Here convolution with a Schwartz kernel gives $[\nabla^jY_\sigma]_T\lesssim_j[Y_\sigma]_T$.

Write $a_\psi=\int\psi(v)a(v)\,d v$ for smooth tests with polynomial
bounds on $\psi$ and its derivatives. By \eqref{Eq-2.18},
\begin{align*}
    (u_\nu)_\psi(t)&=\int_0^t K_{\nu,\psi}(a)*W_\nu(t-a)\,d a,\\
    |K_{\nu,\psi}(a,x)|&\lesssim_N\langle a\rangle^{-N}\langle x\rangle^{-N},
        \qquad a\geq0.
\end{align*}
Indeed, up to a smooth cutoff to the enlarged ball,
\[
    \widehat K_{\nu,\psi}(a,\xi)
        =\int e^{-ia\xi\cdot v}\mu(v)v\,\chi_\nu(\xi,v)\psi(v)\,d v.
\]
Integrate by parts first in $v$, then in $\xi$. On
$\operatorname{supp}\chi_\nu$, $q^{-1}\lesssim|v|$, so the Gaussian
absorbs all powers of $q^{-1}$, also after differentiation in $\xi$.

For the first two terms in \eqref{Eq-3.5}, Lemma~\ref{Lem-3.1} gives only
$O(M/(T\ell_T))$ along a characteristic. Since $\sum_T\ell_T^{-1}=\infty$,
we sum before taking the supremum in \eqref{Eq-3.12}. A fast particle meets
each translated cone on only a bounded number of dyadic intervals.

\bookmark[level=3,dest=theorem.3.2]{Proposition 3.2. The electric field along characteristics}
\begin{proposition}[The electric field along characteristics]\label{Prop-3.2}
\textup{(i)} For every dyadic $T\geq1$,
\begin{equation}\label{Eq-3.9}
    \begin{aligned}
        \|(W_\sigma,E,(u_\nu)_\psi)\|_{\infty,2}
            +\sup_{t\in I_T}\|\mu^{-1/4}h(t)\|_2&\lesssim M,\\
        \|(E,(u_\nu)_\psi)\|_{\infty,\infty}&\lesssim MT^{-3/2}.
    \end{aligned}
\end{equation}
If $\dot x$ is absolutely continuous and $|\ddot x_s|\leq CT^{-1.4}$
on $I_T$, then for each integer $j\geq0$,
\begin{equation}\label{Eq-3.10}
    \begin{aligned}
        \|\widehat W_\sigma\|_{\infty,\infty}
            +T\operatorname{Var}_{I_T}(\nabla^j W_\sigma(s,x_s))&\lesssim_j M,\\
        \|\nabla^j W_\sigma\|_{\infty,\infty}
            +\|D_\sigma\|_{\infty,2}&\lesssim_j MT^{-3/2}.
    \end{aligned}
\end{equation}
\textup{(ii)} For $0\leq i\leq n_0$,
\begin{align}
    \sup_X\operatorname{Var}_{I_T}\big(\nabla^i E(s,X_s)\big)
        &\lesssim MT^{-1},\qquad T\geq1,\label{Eq-3.11}\\
    \sup_X\sum_{T\geq R}T\mathcal{I}_{I_T}(\nabla^i E;X)
        &\lesssim M/\ell_R,\qquad R\geq1,\label{Eq-3.12}
\end{align}
where $X$ ranges over all characteristics of $E$.

\textup{(iii)} Let $C_1$ be as in Lemma~\ref{Lem-3.1}, $T\geq2$ and
$0<\omega<1$. If a characteristic $(X,V)$ satisfies
\[
    \min_{0\leq r\leq t_*}|V_r|^2\leq 2(1-\omega)\log T
    \quad\text{or}\quad
    \inf_{s\in I_T}|X_s|\geq2C_1 T,
\]
then
\begin{align}\label{Eq-3.13}
    \mathcal{I}_{I_T}(E;X)\lesssim_\omega MT^{-1-\eta_0}.
\end{align}
\end{proposition}
\begin{proof}
For $T=1$ use \eqref{Eq-3.5}--\eqref{Eq-3.6} and bounded Fourier support
in Step~1. Assume $T\geq2$.

\medskip
\noindent\textit{Step 1. The principal waves on $I_T$.}
By \eqref{Eq-3.6} and the initial estimate,
\[
    \sum_r\|\langle y\rangle^{1/100}b_r\|_1\lesssim M,\qquad
    b_r=\begin{cases}
        \mathcal{F}^{-1}\mathsf{A}_\sigma(0),&r=0,\\
        \mathcal{F}^{-1}\mathsf{K}_{\sigma,R}(2R),&r=2R,\ R<T.
    \end{cases}
\]
Multiply \eqref{Eq-3.5} by $e^{is\sigma\Omega}(i\xi)^j\Pi_0$ and invert
the Fourier transform. The first two terms give
\[
    \sum_r\int K_r(s,x_s-y)b_r(y)\,d y,
\]
with $K_r$ as in Lemma~\ref{Lem-3.1}, $\ell=0$, $a=(i\xi)^j\Pi_0$.
Thus the supremum and variation are $O_j(MT^{-3/2})$ and $O_j(M/T)$.
For the last term take $r=s$ and use \eqref{Eq-3.6} for the pointwise bound.
By (\rowref{IV}) and Bernstein's inequality,
\[
    \|\nabla^jD_\sigma\|_{\infty,\infty}
        +T^{-1}\operatorname{Var}_{I_T}(\nabla^jD_\sigma(s,x_s))
        \lesssim_j MT^{-2.2}.
\]

For the variation of $\mathsf{K}_{\sigma,T}$ after restoring the phase,
split $I_T$ into $O(T^{1/5})$ intervals of length $\leq T^{4/5}$. On each, with left endpoint $a$,
\[
    \mathsf{K}_{\sigma,T}(s)=e^{-(s-a)\gamma}\mathsf{K}_{\sigma,T}(a)
        +\int_a^s e^{-(s-r)\gamma}\mathsf{S}_\sigma(r)\,d r.
\]
The first term contributes $O_j(MT^{-1.35})$ per interval by
Lemma~\ref{Lem-3.1} and \eqref{Eq-3.6}.
For each $r$ use the homogeneous bound \eqref{Eq-3.3} and
Cauchy--Schwarz in $s$. Extending by zero and summing gives
\begin{align}
    &\operatorname{Var}_{I_T}\big(\nabla^j\mathcal{F}^{-1}
        (e^{is\sigma\Omega}\Pi_0\mathsf{K}_{\sigma,T}(s))(x_s)\big) \nonumber\\
    &\qquad\lesssim_j M T^{1/5-1.35}+T^{2/5}\|\mathsf{S}_\sigma\|_{1,L^2_\xi}
        \lesssim M T^{-1.09}. \tag{\ref*{Eq-3.13}a}\label{Eq-3.13a}
\end{align}
With (\rowref{I}) and (\rowref{V}) this yields
$|\ddot X_s|\leq\|E(s)\|_\infty\lesssim MT^{-3/2}$ on $I_T$.

\medskip
\noindent\textit{Step 2. The energy and the individual waves.}
Integration of the field bound and preservation of volume give
\begin{align*}
    \sup_{r,s}|V_s-V_r|&\lesssim M,\qquad 0<\mu+h\lesssim\mu^{1/2},\\
    \|j_g(t)\|_1&\leq\iint(|v|+CM)|f_0(x,v)|\,d x\,d v\lesssim M.
\end{align*}
Thus the work integral in \eqref{Eq-2.3} is $O(M^2)$. Since
\[
    (\mu+h)\log\frac{\mu+h}{\mu}-h
        \geq\frac{h^2}{2\max\{\mu+h,\mu\}}\gtrsim \mu^{-1/2}h^2,
\]
we obtain $\|E(t)\|_2+\|\mu^{-1/4}h(t)\|_2\lesssim M$.

Let $A_2=\sup_{t\leq t_*}\sum_\nu\|W_\nu(t)\|_2$, finite by
Lemma~\ref{Lem-2.1} and \eqref{Eq-2.14}. The kernel estimate gives
\[
    \|(u_\nu)_\psi(t)\|_2\lesssim A_2,\qquad
    \|(u_\nu)_\psi(t)\|_\infty\lesssim M(1+t)^{-3/2}.
\]
In \eqref{Eq-2.20} integrate in $v$ before taking absolute values.
The bilinear kernel times $\langle y\rangle^4\langle z\rangle^4$ is
an admissible test uniformly in the translations $y,z$.
Use \eqref{Eq-2.18}--\eqref{Eq-2.19} and \eqref{Eq-2.26} for
$h_{\mathrm{lo}}$, then pair $L^\infty_x$ with $L^2_x$. This gives
\begin{align*}
    \|D_\sigma(t)\|_2&\lesssim M(1+t)^{-3/2}(A_2+M),\\
    \|W_\sigma(t)-D_\sigma(t)\|_2&\lesssim M
        \qquad\text{by \eqref{Eq-3.5} and \eqref{Eq-3.6}}.
\end{align*}
Thus $A_2\lesssim M+MA_2$, so $A_2\lesssim M$. Taking both factors
in $L^2_x$ before projection gives $\|\widehat D_\sigma\|_{\infty,\infty}
\lesssim M^2$, proving \eqref{Eq-3.9}--\eqref{Eq-3.10}.

\medskip
\noindent\textit{Step 3. From straight lines to characteristics.}
Put $b=\inf I_T$, $a_s=X_s-X_b-(s-b)V_b$ and $B=\operatorname{Var}_{I_T}(E(s,X_s))$.
By \eqref{Eq-3.8}, \eqref{Eq-3.10}, (\rowref{I}) and (\rowref{V}),
\begin{align*}
    \operatorname{TV}_{I_T}a&\leq2T\mathcal{I}_{I_T}(E;X)\leq2TB,\\
    B&\leq CM/T+CMT^{-1-\eta_0}(1+2TB).
\end{align*}
Hence $TB+\operatorname{TV}_{I_T}a\lesssim M$ for small $M$.
Reapplying \eqref{Eq-3.8} gives \eqref{Eq-3.11} for $0\leq i\leq n_0$.

\medskip
\noindent\textit{Step 4. Summation along a fixed characteristic.}
By \eqref{Eq-3.8}, \eqref{Eq-3.13a} and (\rowref{I}), (\rowref{IV}), (\rowref{V}),
the terms $E^{\mathrm{reg}},Y_\sigma,D_\sigma$ and the last term
in \eqref{Eq-3.5} contribute to \eqref{Eq-3.12} at most
\[
    CM\sum_{T\geq R}\big(T^{-\eta_0}+T^{-0.2}+T^{-0.09}\big)
        \lesssim MR^{-\eta_0}.
\]
Fix $X,r,y$ as in Step~1. For $T\geq\max\{R,r,2\}$, Lemma~\ref{Lem-3.1} gives
\begin{align*}
    T\mathcal{I}_{I_T}(K_r;X-y)\lesssim_i
    \begin{cases}
        T^{-1/4},&\displaystyle\sup_{s\in I_T}|V_s|\leq c_1\ell_T,\\
        T^{-1/6},&\displaystyle\inf_{s\in I_T}|X_s-y|\geq C_1T,\\
        \ell_T^{-1},&\text{otherwise}.
    \end{cases}
\end{align*}
For large $T$ the last case implies $|V_0|\geq c_1\ell_T-CM>10(C_1+1)$.
If $|X_{s_j}-y|\leq C_1s_j$ for $j=1,2$ and $s_2\geq2s_1>0$, then
\begin{align*}
    (|V_0|-CM)(s_2-s_1)
        &\leq |X_{s_2}-X_{s_1}|
        \leq C_1(s_1+s_2)\leq3C_1(s_2-s_1),
\end{align*}
a contradiction. Thus at most two consecutive large dyadic intervals
fall in the last case, and
\[
    \sum_{T\geq\max\{R,r,2\}}T\mathcal{I}_{I_T}(K_r;X-y)
        \lesssim R^{-1/4}+R^{-1/6}+\ell_R^{-1}\lesssim\ell_R^{-1}.
\]
Integrate against $|b_r(y)|\,d y$ and sum in $r$.
Taking the supremum in $X$ last gives \eqref{Eq-3.12}.

\medskip
\noindent\textit{Step 5. Slow and exterior trajectories.}
The terms with $r>T/2$ contribute $O(MT^{-1.35})$ by Step~1.
Let $r\leq T/2$. If $\min_{[0,t_*]}|V_s|^2\leq2(1-\omega)\log T$,
\eqref{Eq-2.6} gives rapid decay for $q\geq(2(1-\omega/2)\log T)^{-1/2}$.
Insert a cutoff vanishing for $q\geq(2(1-3\omega/4)\log T)^{-1/2}$.
On its support Step~2 gives
\[
    |\sigma\Omega+\xi\cdot V_s|
        \geq 1-\sqrt{\frac{1-\omega}{1-3\omega/4}}-o(1)
        \gtrsim_\omega 1.
\]
Integrate once in $s$ with divisor $-\gamma+i(\sigma\Omega+\xi\cdot V_s)$.
Its reciprocal times the cutoff has $j$th derivatives bounded by
$C_\omega(1+\ell_T)^j$ for $j\leq3$, with a factor $CMT^{-3/2}$ after
one time derivative. Lemma~\ref{Lem-3.1} gives $C_\omega T^{-3/2}$
on each subinterval.

If $|X_s|\geq2C_1T$ throughout $I_T$, use the exterior bound $CT^{-7/6}$
after time integration for $|y|\leq C_1T$. Outside this ball use
$C/T$ and $\sum_r\|b_r\|_{L^1(|y|>C_1T)}\lesssim MT^{-1/100}$
from Step 1. Thus
\begin{align*}
    \mathcal{I}_{I_T}(E;X)
        \lesssim M(T^{-1-\eta_0}+T^{-7/6}+T^{-1-1/100}).
\end{align*}
This proves \eqref{Eq-3.13} in both cases.
\end{proof}

\subsection{The characteristic flow and the transported initial data}\label{Subsec-3.2}
For $(X_r,V_r)=(X_{r,s},V_{r,s})(y,v)$ and $0\leq r\leq s\leq t_*$,
\begin{align*}
    X_r-y+(s-r)v&=\int_r^s(\tau-r)E(\tau,X_\tau)\,d\tau,\\
    V_r-v&=-\int_r^s E(\tau,X_\tau)\,d\tau.
\end{align*}
Since $v\mapsto v+\Delta v$ shifts the free trajectory by $(r-s)\Delta v$,
we use $\partial_s^*=(\nabla_y,(1+s)^{-1}\nabla_v)$ at fixed $s$.

\par\smallskip\noindent\emph{Estimates for a general force.}
Fix an integer $m\geq1$. Assume $\nabla_x^i A\in C_b(I\times\mathbb{R}^3)$
for $0\leq i\leq m$ and every compact time interval $I$.
Suppose that along each trajectory $(X_l,V_l)=\mathcal{X}_A(l,r)(x_r,v_r)$,
\begin{align}\label{Eq-3.14}
    T\big(\operatorname{Var}_{I_T}(\nabla^i A(s,X_s))+
        \ell_T\mathcal{I}_{I_T}(\nabla^i A;X)\big)\lesssim M
        \qquad(0\leq i\leq m).
\end{align}
For $A=E$ take $m=n_0$ by Sobolev embedding and \eqref{Eq-3.11}--\eqref{Eq-3.12}.

On an interval of length $\leq CH$ with $1+t\sim R$ and $1\leq H\leq R$,
fix the data at $r$ and put $D_H=(\nabla_x,H^{-1}\nabla_v)$. Then
\begin{align}\label{Eq-3.15}
    \sum_{j=0}^m\|D_H^j(X_l-x_r-(l-r)v_r,H(V_l-v_r))\|_{V^2_l}
        \lesssim_{m,C} M H/R.
\end{align}

For $(P,Q)=D_H(X_l,HV_l)$ we have
\[
    \dot P=Q/H,\qquad \dot Q=H\nabla A(l,X_l)P,
    \qquad \operatorname{TV}P\lesssim \sup|Q|.
\]
By the bounded variation estimate following \eqref{Eq-3.1} and \eqref{Eq-3.14},
\begin{align*}
    \|Q-Q(r)\|_{V^2}
        &\lesssim H\operatorname{Var}(\nabla A(l,X_l))
            \big(\|P\|_\infty+\operatorname{TV}P\big)\\
        &\lesssim M(H/R)\big(|P(r)|+\sup|Q|\big).
\end{align*}
Absorb the last term and integrate $\dot P=Q/H$.
At higher orders the new terms are $H\nabla^k A(l,X_l)[P_1,\ldots,P_k]$,
$k\geq2$, with the lower derivatives $P_j$ bounded in $L^\infty$ and
in total variation. This proves \eqref{Eq-3.15} by induction.
For $j=0$ integrate directly. At fixed endpoints, replacing
$\operatorname{Var}$ by $\mathcal{I}$ gains $\ell_R^{-1}$.

For longer intervals use $(x-tv,(1+t)v)$. The free flow is diagonal
with norm $d(l,r)=\max\{1,(1+l)/(1+r)\}$, multiplicative along
ordered times. For $r\in I_R$, $l\in I_L$ and $1\leq j\leq m$, the $j$th derivative in
these coordinates, divided by $d(l,r)^j$, is bounded by
\[
    C_j\prod_{T\leq 2\max\{R,L\}}(1+C_jM/\ell_T)
        \leq C_j\exp(C_jM\ell_{\max\{R,L\}}).
\]
Indeed, at scale $T$ the chain rule multiplies the normalized top
derivative by at most $1+C_jM/\ell_T$ and products of lower derivatives
by $O_j(M/\ell_T)$. Induction gives the bound.
For $l\leq r$ this yields
\begin{align}
    |X_l-x_r-(l-r)v_r|+(1+l)|V_l-v_r|&\lesssim_* M, \nonumber\\
    |\partial_v^j(X_l,V_l)|&\lesssim_*(1+r-l)^j\qquad(1\leq j\leq m). \label{Eq-3.16}
\end{align}
Sum the dyadic displacements for the first bound. For the second,
use the product estimate if $l\leq r/2$ and \eqref{Eq-3.15} with
$H=\min(R,1+r-l)$ otherwise.

\par\smallskip\noindent\emph{Variation in the initial time.}
Here we assume $m\geq6$. Fix $l\in I_L$. For $r\in I_R$ let $(x_r,v_r)$ be absolutely continuous
with $\dot x_r=v_r$, $R[v]_{2,I_R}\lesssim_* M$. With
$a_r=(X_l,LV_l)$ and $b=\max(1,L/R)$,
\begin{align}\label{Eq-3.17}
    [a]_{2,I_R}\lesssim_* M b,\qquad
        \|(\partial_r^*)^j a\|_{V^2(I_R)}\lesssim_* b^{j+1}
        \quad(1\leq j\leq m-4).
\end{align}
Here we differentiate before evaluation at $(x_r,v_r)$.
We may replace $I_R$ by any subinterval on which the path is defined.

Put $r_0=\inf I_R$ and
\[
    \mathscr{L}_s(x,v)=(x-(s-r_0)v,Rv),\qquad z_r=\mathscr{L}_r(x_r,v_r),\qquad
    F_r=\mathscr{L}_r\circ\mathcal{X}_A(r,r_0)\circ \mathscr{L}_{r_0}^{-1}.
\]
For $r\leq s$,
\[
    z_s-z_r=\left(\int_r^s(v_u-v_r)\,d u-(s-r_0)(v_s-v_r),R(v_s-v_r)\right).
\]
Thus $|z_s-z_r|\lesssim R[v]_{2,[r,s]}$ and $[z]_{2,I_R}\lesssim_*M$.
By \eqref{Eq-3.15} and \eqref{Eq-3.2a},
\[
    [F_r^{-1}(z_r)]_{2,I_R}\lesssim_* M,\qquad
    \|(\nabla^jF_r^{-1})(z_r)\|_{V^2(I_R)}\lesssim_*1
        \quad(1\leq j\leq m-4).
\]
Now write
\[
    (X_l,V_l)=(\mathcal{X}_A(l,r_0)\circ \mathscr{L}_{r_0}^{-1})\big(F_r^{-1}(z_r)\big).
\]
Taking differences of the fixed map at order $j$ costs one more
derivative, hence a factor $b$. The change from $\mathscr{L}_r$ derivatives to
$\partial_r^*$ has bounded variation. This proves \eqref{Eq-3.17}.

For $E$, \eqref{Eq-3.12} makes the product bound uniform in time.

\bookmark[level=3,dest=theorem.3.3]{Proposition 3.3. Estimates for the characteristics}
\begin{proposition}[Estimates for the characteristics]\label{Prop-3.3}
Let $(X_r,V_r)=(X_{r,s},V_{r,s})(y,v)$, $y_0=y-sv$ and $0\leq r\leq s\leq t_*$. Then
\begin{align}\label{Eq-3.18}
    |X_r-y_0-rv|+(1+r)|V_r-v|\lesssim M/\ell_r.
\end{align}
If $0<\omega<1$, $r\geq2$ and $|v|^2\leq2(1-\omega)\log r$,
the right-hand side improves to $C_\omega Mr^{-\eta_0}$.

For $1\leq i\leq n_0$,
\begin{align}\label{Eq-3.19}
    |(\partial_s^*)^i(X_r-y_0-rv)|+
        (1+r)|(\partial_s^*)^i(V_r-v)|\lesssim M.
\end{align}
On a fixed characteristic, evaluate the derivatives at $(y,v)=(X_s,V_s)$.
For $r\in I_R$, $s\in I_S$ and $r\leq s$, each component has the form
\[
    [(\partial_s^*)^i(X_r,RV_r)]_\alpha=\sum_{k\leq C_i}a_k(r)b_k(s),
    \qquad \|a_k\|_{V^2(I_R)}+\|b_k\|_{V^2(I_S)}\leq C_i.
\]
\end{proposition}
\begin{proof}
\medskip
\noindent\textit{Step 1. Displacement and derivatives.}
Since $\frac{d}{dr}(X_r-rV_r,V_r)=(-rE,E)(r,X_r)$, integration
by parts and \eqref{Eq-3.12} give
\begin{align*}
    |X_r-y_0-rv|+(1+r)|V_r-v|
        \lesssim\sum_{T\geq r/2}T\mathcal{I}_{I_T}(E;X)\lesssim M/\ell_r.
\end{align*}
Under the velocity restriction use \eqref{Eq-3.13} with $\omega/2$,
since $|v|^2\leq2(1-\omega/2)\log T$ for $T\geq r/2$ and large $r$.
The sum is then $O_\omega(Mr^{-\eta_0})$.

Along the given characteristic replace $M/\ell_T$ in the fixed-endpoint
argument by $e_T=T\sum_{i=0}^{n_0}\mathcal{I}_{I_T}(\nabla^i E;X)$.
By \eqref{Eq-3.12}, $\sum_T e_T\lesssim M$ and
\[
    \prod_T(1+C_i e_T)\leq\exp(C_i\textstyle\sum_Te_T)=1+O_i(M).
\]
After subtraction of the free flow each term in the chain rule contains
a factor $O_i(e_T)$. Summing and using $d(r,s)=1$ gives \eqref{Eq-3.19}.

\medskip
\noindent\textit{Step 2. Separation of the time variables.}
For $b_R=\sup I_R$ and $b_S=\sup I_S$, write
\[
    \mathcal{X}_E(r,s)=\mathcal{X}_E(r,b_R)\circ
        \mathcal{X}_E(b_R,b_S)\circ\mathcal{X}_E(s,b_S)^{-1}.
\]
Use $(X,DV)$ on $I_D$. By \eqref{Eq-3.15} the first factor has derivatives
through order $n_0$ in $V^2(I_R)$. For the inverse on $I_S$ differentiate
the identity, using uniform invertibility by \eqref{Eq-3.19} and the free flow bound.
The middle factor has bounded derivatives at fixed data.
Apply the chain rule and use $\operatorname{TV}_{I_S}(S/(1+s))\lesssim1$.
\end{proof}

\par\smallskip\noindent\emph{The transported initial data.}
Write $D=\nabla_{x,v}$ and set
\[
    A(z,v)=C\|f_0\|_{H^5(B_4(z,v))},
\]
where $B_4(z,v)$ is the ball in $\mathbb{R}^6$ of radius four.
For $C$ sufficiently large and every $S$,
\begin{align}
    \|g^\flat(\cdot,z,v)\|_{V^2(I_S)}&\leq A(z,v),\nonumber\\
    \sum_{m,l\in\mathbb{Z}^3}\langle m\rangle^8\langle l\rangle^{12}
       \sup_{|z-m|,\,|v-l|\leq2} A(z,v)^2&\lesssim\varepsilon^2. \label{Eq-3.20}
\end{align}
For $s\in I_S$, $0\leq j\leq n_0$ and $p=1,2,\infty$,
\begin{align}\label{Eq-3.21}
    \left\|\langle x\rangle^b\int\langle v\rangle^m|\nabla^j g(s,\cdot,v)|\,d v\right\|_p
        \lesssim \varepsilon S^{b-3+3/p}
\end{align}
whenever $0\leq b\leq 2$, $m\geq 0$ and $m+b\leq 4$.

To prove \eqref{Eq-3.20}, put
\[
    P_s=\Xi_s^{-1}(z,v)=\mathcal{X}_E(0,s)(z+sv,v),\qquad D_S=(\nabla_z,S^{-1}\nabla_v).
\]
By \eqref{Eq-3.18}--\eqref{Eq-3.19},
\[
    |P_s-(z,v)|\lesssim M,\qquad \sum_{j=1}^3|D_S^jP_s|\lesssim1.
\]
We also need the variation bound
\begin{align}\tag{\ref*{Eq-3.20}a}\label{Eq-3.20a}
    \sum_{j=0}^2[D_S^jP]_{2,I_S}\lesssim M.
\end{align}
For $J=[r,s]\subset I_S$, write $q'=(z,Sv)$ and
\[
    B_{r,s}(q')=(X_r-rV_r,SV_r),\qquad
    (X_\tau,V_\tau)=\mathcal{X}_E(\tau,s)(z+sv,v).
\]
For $L_y(\tau)=z+\tau v-y$ we have
\begin{align*}
    \sum_{j=0}^2|\nabla_{q'}^j(B_{r,s}-\mathrm{Id})(q')|
       &\lesssim S\int_J\|E^{\mathrm{reg}}(\tau)\|_{W^{2,\infty}}\,d\tau
          +S\int\langle y\rangle^{-8}\mathcal{I}_J(E^{\mathrm{osc}};L_y)\,d y=:b_J .
\end{align*}
Differentiate $B_{r,s}-\mathrm{Id}=\int_s^r(-\tau,S)E(\tau,X_\tau)\,d\tau$.
For the waves, translate a smooth cutoff kernel by $X_\tau-z-\tau v$.
The shift and its first two $q'$-derivatives have bounded total
variation since their time derivatives are $\nabla_{q'}^j(V_\tau-v)$,
$j\leq2$, bounded by $CM/S$ by \eqref{Eq-3.15}.
Integrate against the primitive on $L_y$.

For disjoint $J$, Minkowski's inequality, \eqref{Eq-3.10} and
(\rowref{I}), (\rowref{V}) give
\[
    \Big(\sum_J b_J^2\Big)^{1/2}\lesssim
        S\|E^{\mathrm{reg}}\|_{1,W^{2,\infty}}+S[E^{\mathrm{osc}}]_S\lesssim M.
\]
In the $q'$ coordinates, $P_s=P_r\circ B_{r,s}$. The third derivative
bound for $P_r$ gives $\sum_{j=0}^2|D_S^j(P_s-P_r)|\lesssim b_J$.
This proves \eqref{Eq-3.20a}. Now \eqref{Eq-3.20} follows from
$g^\flat=f_0(P_s)$, the local embedding $H^5\subset C^1$ and finite overlap.

For \eqref{Eq-3.21}, let $(y,w)=\mathcal{X}_E(0,s)(x,v)$ and
$a(y,w)=\sum_{j=0}^3|D^jf_0(y,w)|$. First take smooth data.
By \eqref{Eq-3.19}, $|\nabla_x^j g|\lesssim a(y,w)$.
For $s\geq1$ the map $v\mapsto y$ at fixed $x$ has
$\nabla_v y=-s(\mathrm{Id}+O(M))$. Changing variables gives
\begin{align*}
    \langle x\rangle^b\int\langle v\rangle^m|\nabla_x^jg(s,x,v)|\,d v
        &\lesssim S^{b-3}\int\langle y\rangle^b
              \sup_w\langle w\rangle^{m+b}a(y,w)\,d y\\
        &\lesssim\varepsilon S^{b-3}
\end{align*}
by $H^2_w\subset L^\infty_w$ and Cauchy--Schwarz in $y$.
For $s<1$ use $v\mapsto w$ and $H^2_y\subset L^\infty_y$.
Volume preservation gives $p=1$, and interpolation gives $p=2$.
Approximate $f_0$ in $X_5$ with the flow fixed.

For $t\in I_T$ the contribution of $g$ to \eqref{Eq-2.16} satisfies
\begin{align}\label{Eq-3.22}
    \|E_g^{\mathrm{reg}}(t)\|_{W^{n_0,\infty}}\lesssim \varepsilon T^{-3},\qquad
        \|P_Q E_g^{\mathrm{reg}}(t)\|_2\lesssim \varepsilon T^{-3/2}\min(Q,Q^{-1}).
\end{align}
At $Q=T^{-1}$ the second bound includes all lower frequencies.

By \eqref{Eq-2.12} the direct multipliers and their scaled derivatives
on each annulus are $O(\min(Q,Q^{-1})\langle v\rangle^2)$.
Apply Section~\ref{Subsec-2.3} and \eqref{Eq-3.21} with derivatives on $g$.
Including $q^{-1}$ from \eqref{Eq-2.5}, \eqref{Eq-2.8} bounds the
spatial $L^1$ norm of the convolution kernel at lag $a$ by
$C\min(Q^2,Q^{-2})e^{-cQa}$. Use the same moments for $s\geq t/2$
or bounded $t$. For $s<t/2$ and $t\gg1$, $\|\widehat\rho_g(s)\|_\infty
\lesssim\varepsilon$ gives, at $Q\leq1$,
\[
    C\varepsilon Te^{-cTQ}(Q^{7/2},Q^5)
      \qquad\text{in }(L^2_x,L^\infty_x).
\]
For $Q>1$ the exponential absorbs all derivatives. Summing in $Q$
gives the supremum bound and the low-frequency estimate.

\par\smallskip\noindent\emph{Low frequencies.}
The two quadratic terms in $B_\sigma$ must be estimated together.
For $0\leq s\leq\min(2T,t_*)$, $0<q\leq4q_0$ and $N\geq0$,
\begin{align}
    |\widehat B_\sigma|&\lesssim Mq,\qquad
    |\widehat{E^{\mathrm{reg}}}|\lesssim MTq(1+Tq), \nonumber\\
    |\widehat C_\sigma|+|\widehat Y_\sigma|&\lesssim_N MT^3q^N. \label{Eq-3.23}
\end{align}
By \eqref{Eq-3.9}, \eqref{Eq-3.20} and Cauchy--Schwarz in $x$,
\begin{align*}
    \int\langle v\rangle^m\|\widehat{Eh}(\cdot,v)\|_\infty\,d v&\lesssim_m M^2
        \qquad (m\geq0),\\
    \int\langle v\rangle^m\|\widehat{Eg}(\cdot,v)\|_\infty\,d v&\lesssim M^2
        \qquad (0\leq m\leq4).
\end{align*}
The constant parts of the symbols in \eqref{Eq-2.13} give a multiple of
\[
    E\rho=\operatorname{div}\big(E\otimes E-\tfrac12|E|^2\mathrm{Id}\big).
\]
The remainders gain $q$ by Section~\ref{Subsec-2.3}. For $\mathsf{J}_\sigma$
use $q^{-1}a_g\lesssim q\langle v\rangle^2$ and $\|\langle v\rangle^2g\|_1\lesssim M$.
In $C_\sigma$ insert \eqref{Eq-2.5} and integrate by parts in $v$.
By \eqref{Eq-2.11} the Gaussian supplies any power of $q$ even for
differentiated tests. Differentiating the phase costs $O(Tq)$. Time integration for
$Y_\sigma$ costs at most $2T$.

In \eqref{Eq-2.16} the same argument gives a factor $O(q(1+Tq))$
per unit source time for the direct term in $h_*$. The regular kernel has mass
$O(q^2)$ before division by $q$, and differentiating the phase costs
$O(Tq)$. For $g$ use the second absolute moment. Away from zero
apply \eqref{Eq-2.8} with constants depending on the cutoffs.

\par\smallskip\noindent\emph{Fast particles.}
In $\mathsf{J}_\sigma$ the cutoff $a_g$ forces $|v|\geq v_{\mathrm{f}}$.
Averaging over these rays offsets the factor $T$ in $\nabla_v g^\flat$.

For $T\geq2$ and any interval $I\subset[T/4,4T]$ put
\begin{align*}
    \mathcal{R}_s a(v)=\int e^{is(\sigma\Omega(\xi)+\xi\cdot v)}a(\xi)\,d \xi,
        \qquad \operatorname{supp} a\subset\{q\leq 4q_0\}.
\end{align*}
With the complex $L^2$ pairing,
\begin{align}\tag{\ref*{Eq-3.23}a}\label{Eq-3.23a}
    \left|\int_I \langle\mathcal{R}_s a(s),b(s)\rangle_{L^2_v}\,d s\right|
        \lesssim\frac{\log^2(2+T)}{T}
        \|a\|_{V^2(I;L^2_\xi)}\|b\|_{V^2(I;L^2_v)}.
\end{align}
Set $\tau=\log(s/T)$ and extend both inputs by zero in $\tau$.
For either input $u$ and $h>0$,
\[
    \|u(\cdot+h)-u\|_{L^2_\tau}^2
     =\int_0^h\sum_{k\in\mathbb{Z}}\|u(t+(k+1)h)-u(t+kh)\|^2\,d t
     \lesssim h\|u\|_{V^2}^2.
\]
Take $h=N^{-1}$. By Plancherel, Cauchy--Schwarz and dyadic summation,
\begin{align*}
    \|\widehat u\|_{L^2(N\leq|\zeta|\leq2N)}&\lesssim N^{-1/2}\|u\|_{V^2},\\
    \|\widehat u\|_{L^1(|\zeta|\leq T)}
        &\lesssim \log(2+T)\|u\|_{V^2},\\
    \|\widehat u\|_{L^2(|\zeta|>T)}
        &\lesssim T^{-1/2}\|u\|_{V^2}.
\end{align*}
Insert $\psi(s/T)$ with $\psi\in C_c^\infty((1/8,8))$ equal to one
on $[1/4,4]$. If either input has $|\zeta|>T$, use
$\|\mathcal{R}_s\|_{2\to2}\lesssim T^{-3/2}$ and $d s=s\,d\tau$.
For $|\zeta|\leq T$ on both inputs it remains by Fourier inversion to prove
\begin{align*}
    \left\|\int_0^\infty\psi(s/T)(s/T)^{i\lambda}\mathcal{R}_s a\,d s
        \right\|_{L^2_v}\lesssim T^{-1}\|a\|_{L^2_\xi}
\end{align*}
uniformly in $\lambda\in\mathbb{R}$ for fixed $a$.
The Fourier transform in $v$ at $r\mathbf{n}$, $r>0$, is
\[
    (2\pi)^3r^{-2}\int_0^{4q_0} e^{i\sigma r\Omega(q)/q}
        \psi(r/(Tq))(r/(Tq))^{i\lambda} q\,a(q\mathbf{n})\,d q.
\]
On $q\sim Q$ we have $r\sim TQ$. Fourier inversion of
$\psi(e^\tau)$ separates $r$ and $q$ into unimodular factors
with integrable coefficients. Since $|(\Omega(q)/q)'|\sim q^{-2}$,
Plancherel in $r$ bounds the squared $L^2(r^2\,d r)$ norm by
\begin{align*}
    C (TQ)^{-2}\int_{q\sim Q}q^4|a(q\mathbf{n})|^2\,d q
        \lesssim T^{-2}\int_{q\sim Q}|a(q\mathbf{n})|^2 q^2\,d q.
\end{align*}
Integrate in $\mathbf{n}$ and sum by bounded overlap in $r$.
Density in the fixed-input estimate gives \eqref{Eq-3.23a}.

For disjoint half-open intervals $J_i(v)$ at each $v$,
\[
    b(s,v)=\sum_i c_i(v)\mathbf1_{J_i(v)}(s),\qquad
    \|b\|_{V^2(I;L^2_v)}\leq3\|c\|_{L^2_v(\ell^2)}.
\]
Dualizing in $c$ gives
\begin{align}\tag{\ref*{Eq-3.23}b}\label{Eq-3.23b}
    \|\operatorname{Var}_I(\mathcal{R}_s a(s))\|_{L^2_v}\lesssim_* T^{-1}\|a\|_{V^2(I;L^2_\xi)}.
\end{align}
Choose maximizing intervals on a finite grid with a fixed rule for ties.
Then refine the grid and use continuity of the primitives.

For $J\subset I_T$ and $\sup J\leq b\leq4T$ set
\[
    \mathcal{J}_\sigma(J,b)=
        \int_J e^{-(b-s)\gamma-is\sigma\Omega}\mathsf{J}_\sigma(s)\,d s.
\]

\bookmark[level=3,dest=theorem.3.4]{Lemma 3.4. Fast particles}
\begin{lemma}[Fast particles]\label{Lem-3.4}
For $t\in I_T$,
\begin{align}
    \|\mathsf{J}_\sigma(t)\|_2+T^{-1}\|e^{-it\sigma\Omega}\mathsf{J}_\sigma(t)\|_{H^1_\xi}
        &\lesssim \varepsilon T^{-2.495}. \label{Eq-3.24}
\end{align}
For any subinterval $J\subset I_T$ and $\sup J\leq b\leq4T$,
\begin{align}
    T^{1.99}\|\mathcal{J}_\sigma(J,b)\|_2
        +T^{-0.008}\|\mathcal{J}_\sigma(J,b)\|_{H^2_\xi}
        &\lesssim \varepsilon. \label{Eq-3.25}
\end{align}
\end{lemma}
\begin{proof}
Write $\|b\|_{L^2_{z,v}V^2(I_T)}=\|\|b(\cdot,z,v)\|_{V^2(I_T)}\|_{L^2_{z,v}}$.

\medskip
\noindent\textit{Step 1. The field along fast rays.}
For $T\geq2$, $|z|\leq T$ and $j=0,1$,
\begin{align}\tag{\ref*{Eq-3.25}a}\label{Eq-3.25a}
    \|\operatorname{Var}_{I_T}(\nabla^j E(s,z+sv))\|_{L^2(|v|\geq v_{\mathrm{f}})}
        +T^{-1}\|\nabla^j E(s,z+sv)\|_{L^2(I_T\times\mathbb{R}^3_v)}
        \lesssim_* M T^{-2+\delta}.
\end{align}
The change $x=z+sv$ gains $s^{-3/2}$ in $L^2_v$.
Proposition~\ref{Prop-3.2}, bounded wave frequencies and (\rowref{III})
give the second bound. For any velocity set $V$, Cauchy--Schwarz gives
\begin{align*}
    \|\operatorname{Var}_{I_T}(F(s,z+sv))\|_{L^2(V)}
        \lesssim T^{-1}\|\mathbf{1}_{\{x\in z+sV\}}F\|_{2,2}.
\end{align*}
This suffices for $\nabla^j E^{\mathrm{reg}}$ by (\rowref{III}).
For $|v|\geq v_{\mathrm{f}}$, $|z+sv|\geq4s$ and
$\|\nabla^j W_\nu(s)\|_{2;4s}\lesssim_* MT^{-3/2}$.
Indeed, use \eqref{Eq-3.10} for $D_\nu$.
For the other term in \eqref{Eq-2.23} split the projected amplitude
at radius $2s$ and apply \eqref{Eq-3.7} outside. The kernel restoring
the phase with a smooth cutoff decays rapidly beyond $2s$ by nonstationary phase.

For $Y_\sigma$ put $a=e^{-is\sigma\Omega}\widehat{Y}_\sigma$. By \eqref{Eq-2.14},
\begin{align*}
    \iint |a||\partial_s a|\,d \xi\,d s
        \leq\|\sqrt{\gamma}\,\widehat{Y}_\sigma\|_{2,2}
        \big(\|\sqrt{\gamma}\,\widehat{Y}_\sigma\|_{2,2}
        +\|\gamma^{-1/2}\widehat{C}_\sigma\|_{2,2}\big).
\end{align*}
By \eqref{Eq-3.1a} at each $\xi$, (\rowref{II}) and \eqref{Eq-2.26},
\begin{align*}
    \|a\|_{V^2(I_T;L^2_\xi)}
        &\lesssim \big\|\|a(\cdot,\xi)\|_{V^2(I_T)}\big\|_2
        \lesssim MT^{-1+\delta}.
\end{align*}
Now apply \eqref{Eq-3.23b} to $e^{i\xi\cdot z}(i\xi)^\alpha a$,
$|\alpha|=j$, to obtain \eqref{Eq-3.25a}.

\medskip
\noindent\textit{Step 2. A velocity derivative of the profile.}
By \eqref{Eq-3.20},
\[
    \|\langle z\rangle^4\langle v\rangle^6g^\flat\|_{L^2_{z,v}V^2(I_T)}
        \lesssim\varepsilon.
\]
Put $\mathbf{P}_s=(P_s,D_SP_s)$, with $P_s$ as in \eqref{Eq-3.20a}.
Since $\partial_s P_s=-E(s,z+sv)\cdot(\nabla_v-s\nabla_z)P_s$,
\[
    \partial_s \mathbf{P}_s=S\sum_{j=0}^1a_j(s,z,v)\nabla^j E(s,z+sv),
    \qquad \sup_{z,v}\|a_j\|_{V^2(I_S)}\lesssim1
\]
by \eqref{Eq-3.20a}. In particular $\operatorname{TV}_{I_S}\mathbf{P}\lesssim M\sqrt S$
by \eqref{Eq-3.10}, (\rowref{I}) and (\rowref{V}). For $S\geq2$, apply
\eqref{Eq-3.1} with $h=(2S)^{-20}$ and use \eqref{Eq-3.25a} to get
\begin{align}\tag{\ref*{Eq-3.25}b}\label{Eq-3.25b}
    \sup_{|z|\leq S}\big\|[\mathbf{P}]_{2,I_S}\big\|_{L^2(|v|\geq v_{\mathrm{f}})}
        \lesssim_* MS^{-1+\delta}.
\end{align}

Fix $0<\iota<1/2$. By local Sobolev embedding and \eqref{Eq-3.20},
\[
    \|f_0\|_{C^{1,1-\iota}(B_3(z,v))}\lesssim_\iota A(z,v),\qquad
    \|\langle z\rangle^4\langle v\rangle^6 A\|_{L_z^2L_v^p}
       \lesssim\varepsilon,\quad 2\leq p\leq\infty .
\]
Thus H\"older's inequality on disjoint intervals gives
\begin{align*}
    |\Delta\nabla_vg^\flat|&\lesssim_\iota S A|\Delta\mathbf{P}|^{1-\iota},\\
    [\nabla_vg^\flat]_{2,I_S}&\lesssim_\iota
        S A [\mathbf{P}]_{2,I_S}^{1-2\iota}(\operatorname{TV}_{I_S}\mathbf{P})^\iota .
\end{align*}
On $|z|\leq S$, take $p=1/\iota$ and apply \eqref{Eq-3.25b}. The $L^2_{z,v}$ norm
with weight $\langle z\rangle^2\langle v\rangle^6$ on $|v|\geq v_{\mathrm{f}}$ is at most
\[
    C_{*,\iota}\varepsilon S(MS^{-1+\delta})^{1-2\iota}(M\sqrt S)^\iota
        \lesssim_{*,\iota}\varepsilon S^{5\iota/2}(1+MS^\delta).
\]
On $|z|>S$ retain two spatial weights. By \eqref{Eq-3.20a} the bound is
$C_\iota\varepsilon S^{-1+\iota/2}$. For $S=1$ use \eqref{Eq-3.20a} throughout.
Taking $\iota$ arbitrarily small, summing the increments and adding $\nabla_v f_0$, we obtain
\begin{align*}
    \|\mathbf{1}_{\{|v|\geq v_{\mathrm{f}}\}}\langle z\rangle^2\langle v\rangle^6\nabla_v g^\flat\|_{L^2_{z,v}V^2(I_T)}
        \lesssim_* \varepsilon(1+MT^\delta).
\end{align*}

\medskip
\noindent\textit{Step 3. Frequency derivatives.}
Let $T\geq2$ and localize to $q\sim Q$, $\langle v\rangle\sim V$.
On $\operatorname{supp}a_g$, $\Lambda=QV\gtrsim1$. By \eqref{Eq-2.13},
\begin{align*}
    e^{-is\sigma\Omega}\mathsf{J}_\sigma(s,\xi)=
        -\frac{ic_\sigma \xi}{q^2}\iint
        e^{-i\xi\cdot z-is(\sigma\Omega+\xi\cdot v)}a(q\langle v\rangle)g^\flat(s,z,v)\,d z\,d v.
\end{align*}
Let $i$ of the $j\leq2$ frequency derivatives of $\mathcal{J}_\sigma$
fall on $e^{-i\xi\cdot z}$. Since $Q^{-1}\lesssim V$, factor out
$Q^{-1}|z|^i(TV)^{j-i}$. If $i=0$ gain $(TQ)^{-1}$ by integrating
once in $v$,
\[
    e^{-is\xi\cdot v}=\frac{i}{sq}\,\mathbf{n}\cdot\nabla_v e^{-is\xi\cdot v}.
\]
Step~2 controls the derivative of $g^\flat$ on $|v|\geq v_{\mathrm{f}}$.

Separate the phases, the damping and the powers of $s/T,T/s$.
At fixed $\xi$ the damping derivatives have total variation $O_*(1)$
by \eqref{Eq-2.7}. Derivatives of the cutoff $a$ require $QV\sim1$.
Thus the remaining symbols admit absolutely summable Fourier series in
$\xi/Q$, uniformly after one velocity derivative.

Apply \eqref{Eq-3.23a} on $J$ by duality. The time factors times a unit
$L^2_\xi$ test function have $V^2(J;L^2_\xi)$ norm $O_*(1)$. Use Minkowski in $z$ and
Cauchy--Schwarz with $\langle z\rangle^{-2}$ for $i=0$ and
$|z|^i\langle z\rangle^{-4}$ otherwise. By Step~2 the bounds,
up to $C_*\varepsilon$, are
\begin{align*}
    T^{-1}Q^{-1}(TV)^j(TQ)^{-1}V^{-6}T^\delta
        &=T^{j-2+\delta}\Lambda^{-2}V^{j-4} &&(i=0),\\
    T^{-1}Q^{-1}(TV)^{j-i}V^{-6}
        &=T^{j-i-1}\Lambda^{-1}V^{j-i-5} &&(i\geq1).
\end{align*}
Both series are summable in $V,\Lambda$ through order two.
Thus convergence in $H^2_\xi$ excludes a boundary term at $q=0$, and
\[
    \|\mathcal{J}_\sigma(J,b)\|_2+T^{-2}\|\mathcal{J}_\sigma(J,b)\|_{H^2_\xi}
        \lesssim_*\varepsilon T^{-2+\delta}.
\]
At fixed time Plancherel with $\xi\mapsto s\xi$ replaces $T^{-1}$
by $T^{-3/2}$. For $T=1$, Cauchy--Schwarz in $z,v$ and the annular
volume give $C\varepsilon Q^{1/2}V^{-5/2}$ through order two.
Absorbing $\delta$ and the arbitrarily small losses gives \eqref{Eq-3.24}--\eqref{Eq-3.25}.
\end{proof}

\subsection{Exterior estimates and velocity weights}\label{Subsec-3.3}
The displacement bound \eqref{Eq-3.18} does not control
$\mu(V_{0,s})/\mu(v)$ for large $|v|$. Fast particles spend little
time in a ball, so it suffices to estimate $E$ outside it.
In the local energy we replace $h$ by $h+\mu v\cdot j_g$ to recover
the full current without changing the stress. Indeed,
\[
    \int v(h+\mu v\cdot j_g)\,d v=j,\qquad
    \int v\otimes v(h+\mu v\cdot j_g)\,d v=\int v\otimes v h\,d v.
\]

\bookmark[level=3,dest=theorem.3.5]{Proposition 3.5. Exterior estimates and velocity weights}
\begin{proposition}[Exterior estimates and velocity weights]\label{Prop-3.5}
\textup{(i)} Fix $0<\theta<1$. Let $R\geq2$ and $0\leq t\leq\min\{t_*,R^{1-\theta}\}$.
For $A\in\{E,E^{\mathrm{reg}},W_\sigma,Y_\sigma\}$,
\begin{equation}\label{Eq-3.26}
    \begin{aligned}
        \|A(t)\|_{2;R}&\lesssim_* MR^{-3/2},\\
        \sum_{j=1}^{n_0}\|\nabla^j A(t)\|_{2;R}
            +\|A(t)\|_{L^\infty(|x|\geq R)}&\lesssim_* MR^{-2}.
    \end{aligned}
\end{equation}
The $L^\infty$ bound holds also for $\nabla^j A$, $1\leq j\leq n_0-2$.
For $\beta,\iota>0$ there is a decomposition $h(t)=h_1+h_2$ with
\begin{align}
    \operatorname{supp}\widehat h_1&\subset\{q\leq R^{-1+\beta}\}, \nonumber\\
    \|\mu^{-3/4}h_1\|_{L^\infty_{x,v}}+\|h_2/\sqrt{\mu}\|_{2;R}
        &\leq C_{\theta,\beta,\iota}MR^{-3/2+\iota}. \label{Eq-3.27}
\end{align}
The source terms in \eqref{Eq-2.14} satisfy
\begin{align}\label{Eq-3.28}
    R^{1/2}\|B_\sigma(t)\|_{2;R}+\|C_\sigma(t)\|_{2;R}\lesssim_* M R^{-2}.
\end{align}
Here $\lesssim_*$ allows a constant depending on $\theta$ and an arbitrarily small power of $R$.

\textup{(ii)} On $[0,t_*]$ we have
\begin{equation}\label{Eq-3.29}
    \begin{aligned}
        \sup_X\sup_{0\leq r,s\leq t_*}\big||V_r|^2-|V_s|^2\big|&\lesssim M,\\
        \sup_{0\leq s\leq t_*}\big(\|h(s)/\mu\|_\infty
            +\|h(s)/\sqrt{\mu}\|_2\big)&\lesssim M.
    \end{aligned}
\end{equation}
Here $X$ ranges over all characteristics of $E$.
\end{proposition}
\begin{proof}
We prove \eqref{Eq-3.26} for $E$ by induction on $1\leq n\leq n_0$
for all $\theta$. At step $n$ the target exponent for
$\nabla^{n-1}E,\nabla^n E$ is $p=p_n$, where $p_i=\min(2,i+1/2)$.

\medskip
\noindent\textit{Step 1. Exterior moments of $g$.}
Fix $0<\eta<\theta/8$ and $\Lambda\geq2$. Set
\begin{align*}
    B(R,t)&=R^{-p+\eta}\left(1+\frac{1+t}{R^{1-\theta}}\right)^{2(n_0+4)/\theta},\\
    A_\Lambda&=\sup_{1\leq R\leq\Lambda,\,0\leq t\leq t_*}
        \frac1{B(R,t)}\sum_{i=1}^n\|\nabla^i E(t)\|_{2;R}.
\end{align*}
We bound $A_\Lambda$ independently of $\Lambda$. By \eqref{Eq-2.2}
and \eqref{Eq-3.18}--\eqref{Eq-3.19},
$\|\mu^{-3/4}(\partial_s^*)^i h(s)\|_2\lesssim\int_0^s\|E(r)\|_{H^i}\,d r$.
Iterating from \eqref{Eq-3.9} by Poisson's equation and \eqref{Eq-3.21} gives
\begin{align}\tag{\ref*{Eq-3.29}a}\label{Eq-3.29a}
    \|\mu^{-3/4}(\partial_s^*)^i h(s)\|_2+\|\nabla^{i+1}E(s)\|_2
       \lesssim M(1+s)^{i+1},\qquad 0\leq i\leq n_0 .
\end{align}
For $t>R^{1-\theta/2}$, $B=B(R,t)\geq(1+t)^{n_0}$.
It remains to consider $1\ll R\leq\Lambda$, $t\leq\min(t_*,R^{1-\theta/2})$.
For $r\in I_D$, $s\in I_S$, $r\leq s\leq t$, $D\leq S$ and fixed $0<c<1$,
\[
    \sum_{i=1}^n\|\nabla^i E(r)\|_{2;cRD/S}
       \leq A_\Lambda B(cRD/S,r)\lesssim_c (S/D)^p A_\Lambda B ,
\]
as $1\leq cRD/S\leq R$ and $(1+r)/(cRD/S)^{1-\theta}\lesssim_c (1+t)/R^{1-\theta}$.

Let $s>0$, $V\gtrsim R/s$ and $\|\psi\|_{C^2}\leq1$, with
$\operatorname{supp}\psi\subset\{V/2\leq\langle v\rangle\leq2V\}$. Then
\begin{align}\tag{\ref*{Eq-3.29}b}\label{Eq-3.29b}
    \|\nabla^i g_\psi(s)\|_2\lesssim_* M V^{-6}s^{-1-p_i}
           (1+s^p A_\Lambda B),\qquad 0\leq i\leq n .
\end{align}
At the endpoint $(z+sv,v)$ set $\mathfrak{a}_s=a(X_0,V_0)$, with $a$ as in the
proof of \eqref{Eq-3.21}. By \eqref{Eq-3.18} and preservation of phase volume,
\begin{align*}
    \|\langle z\rangle^4\langle v\rangle^6\mathfrak{a}_s\|_2
       +V^6\|\mathbf1_{\{\langle v\rangle\sim V\}}\langle z\rangle^2
          \mathfrak{a}_s\|_{L^1_zL^2_v}\lesssim\varepsilon.
\end{align*}
For $i=0$ or $s\leq2$, changing variables to $z=x-sv$ gives
$C\varepsilon s^{-3/2}V^{-6}$. Otherwise set $b=\min(i,2)$ and
$\mathcal{J}=\nabla_v+s\nabla_x$. Integrating by parts $b$ times gives
\[
    \|\nabla^i g_\psi(s)\|_2\lesssim s^{-3/2-b}\sum_{j=0}^b
    \|\mathbf1_{\{\langle v\rangle\sim V\}}(\nabla_x^{i-b}\mathcal{J}^j g)^\flat
        (s)\|_{L^1_zL^2_v}.
\]
Since $[\mathcal{D}_E,\mathcal{J}]=-r\nabla E\cdot\nabla_v$ at time $r$,
integration along the characteristic and \eqref{Eq-3.19} give
\[
    |(\nabla_x^{i-b}\mathcal{J}^j g)^\flat(s,z,v)|
       \lesssim\mathfrak{a}_s\left(1+\sum_{D\leq S}D^{j+1}\sum_{l=1}^i
           \int_{I_D\cap[0,s]}|\nabla^l E(r,X_r)|\,d r\right).
\]
Indeed, a term with $r^k\nabla^k E\cdot\nabla_v\mathcal{J}^{j-k}g$, $k\geq1$,
uses at most $i-b+j-k+1\leq i$ derivatives of $f_0$, all at $(X_0,V_0)$.

By \eqref{Eq-3.10}, (\rowref{I}) and (\rowref{V}),
$\int_{I_D}\|E(r)\|_{W^{n_0,\infty}}\,d r\lesssim MD^{-1/2}$.
For $D=1$ or $|z|\geq DV/32$ the contribution is at most
$CM^2 V^{-6}D^{j-3/2}$ in $L_z^1L_v^2$.
Otherwise $|X_r|\gtrsim RD/S$. At fixed $X_r$, the Jacobian of
$V_r\mapsto X_0$ has absolute value comparable to $D^3$. Hence
\begin{align*}
    \int_{\langle v\rangle\sim V}\langle z\rangle^4\mathfrak{a}_s^2\,d V_r
        &\lesssim V^{-12}D^{-3}\int\langle y\rangle^4
              \sup_w\langle w\rangle^{12}a(y,w)^2\,d y
        \lesssim\varepsilon^2 V^{-12}D^{-3}.
\end{align*}
By Cauchy--Schwarz in $z$ and the change of variables $(z,v)\mapsto(X_r,V_r)$,
\begin{align*}
    \|\mathbf1_{\{\langle v\rangle\sim V,\ |X_r|\geq cRD/S\}}
        \mathfrak{a}_s\nabla^l E(r,X_r)\|_{L^1_zL^2_v}
       &\lesssim\varepsilon V^{-6}D^{-3/2}\|\nabla^l E(r)\|_{2;cRD/S}\\
       &\lesssim M V^{-6}D^{-3/2}(S/D)^p A_\Lambda B .
\end{align*}
Thus \eqref{Eq-3.29b} follows from
\[
    S^{-3/2-b}\sum_{D\leq S}\big(1+D^{b-3/2}
          +D^{b+1/2}(S/D)^p A_\Lambda B\big)
        \lesssim_* S^{-1-p_i}(1+S^p A_\Lambda B).
\]

Let $G_g=(\rho_g,j_g,\mathcal{S}_g)$. Split the velocity integrals smoothly at $s|v|\sim R/4$.
Use the weighted $L^2$ bound for $\mathfrak{a}_s$ below the cutoff and sum $V^{-4}$
in \eqref{Eq-3.29b} above it. Then
\[
    \|\nabla^i G_g(s)\|_{2;R/2}\lesssim_* M\left[R^{-4}
       +(s/R)^4s^{-1-p_i}(1+s^p A_\Lambda B)\right].
\]
Since $p\leq1+p_{n-1}$ and $(t/R)^4\leq R^{-2\theta}$, integration gives
\begin{align}\tag{\ref*{Eq-3.29}c}\label{Eq-3.29c}
    \sup_{s\leq t}\|\nabla^{n-1}G_g(s)\|_{2;R/2}
    +\int_0^t\|\nabla^n G_g(s)\|_{2;R/2}\,d s
       \lesssim_* M(R^{-p}+R^{-2\theta}A_\Lambda B).
\end{align}

\medskip
\noindent\textit{Step 2. The low frequencies.}
Set $k=R^{-1+\kappa}$, $0<\kappa<\eta/8$, $P=\varphi(D_x/k)$.
Write $L^2_\mu=L^2(\mu^{-1}\,d v)$, $\|\cdot\|_{2,\mu}=\|\cdot\|_{L^2_xL^2_\mu}$.
Let $\pi_m$ be the orthogonal projection in $L^2_\mu$ onto $\mu$ times
polynomials of degree $\leq m$. At fixed $x-sv$ use
\begin{align}\tag{\ref*{Eq-3.29}d}\label{Eq-3.29d}
    \mathcal{L}_s=\mathcal{U}_0(s,0)P\pi_m\mathcal{U}_0(0,s),
          \qquad [\mathcal{D}_0,\mathcal{L}_s]=0 .
\end{align}
For $|\alpha|=n-1$ put
\[
    u=\partial_x^\alpha(h+\mu v\cdot j_g),\qquad
    E_\alpha=\partial_x^\alpha E,\qquad
    u^\circ=(1-\mathcal{L}_s)u,\qquad e=(1-P)E_\alpha .
\]
For $a=1,v,v\otimes v$ we have
\begin{align}\tag{\ref*{Eq-3.29}e}\label{Eq-3.29e}
    \left\|\int a u^\circ\,d v-(1-P)\int a u\,d v\right\|_2
       +\|(\mathcal{L}_s-P)(\mu v\cdot E_\alpha)\|_{2,\mu}\lesssim MR^{-10}.
\end{align}
Indeed, by self-adjointness and Taylor expansion through degree $m-2$,
\begin{align*}
    \int a\,\mathcal{F}_x[(P-\mathcal{L}_s)u]\,d v
       &=\varphi(\xi/k)\left\langle e^{isv\cdot\xi}\widehat u,
            (1-\pi_m)(\mu a e^{isv\cdot\xi})\right\rangle_{L^2_\mu},\\*
    \|\mu^{-3/4}(1-\pi_m)(\mu a e^{isv\cdot\xi})\|_{L^2_v}
       &\lesssim_m (2tk)^{m-1}\qquad(q\leq2k).
\end{align*}
Use \eqref{Eq-3.9} and \eqref{Eq-3.21} on $h,j_g,E$ and take
$(m-1)(\theta/2-\kappa)>10$.

Take $w(x)=\langle k(R-|x|)_+\rangle^{-K}$, $K\kappa>4n_0+100$.
Then $w=1$ on $|x|\geq R$, $|\nabla w|\lesssim kw$ and
$w(x)/w(y)\lesssim\langle k(x-y)\rangle^K$. The kernel of $\mathcal{L}_s$ is
$\mu(v)K_m(v,v')k^3\check\varphi(k(x-y-s(v-v')))$ for a polynomial $K_m$.
Since $sk\leq1$, Young's inequality and integration by parts in $v'$ give
\begin{align*}
    \|w\mathcal{L}_s b\|_{2,\mu}&\lesssim\|wb\|_{2,\mu},\\*
    \|w\mathcal{L}_s\operatorname{div}_v b\|_{2,\mu}
       &\lesssim k^{3/2}\|wb\|_{L^1_xL^2_\mu}.
\end{align*}
By the same kernel bound and \eqref{Eq-3.10}, \eqref{Eq-3.23},
\[
    \|\mu^{-3/4}(\mathcal{L}_s u,\nabla_v\mathcal{L}_s u)\|_\infty
        +\|PE_\alpha\|_2\lesssim Mk^{3/2+|\alpha|}.
\]
For an order zero Riesz multiplier $T$ cut off smoothly below $k/2$,
\[
    |([w,T]w^{-1})(x,y)|\lesssim_N k|x-y|^{-2}\langle k(x-y)\rangle^{K-N},
    \qquad \|wTb\|_2\lesssim\|wb\|_2.
\]
This applies also to $k|D_x|^{-1}(1-P)$.

\medskip
\noindent\textit{Step 3. The local energy.}
Let $J=(1-P)\partial_x^\alpha j$, $J_\parallel=\Pi J$
and $J_\perp=(1-\Pi)J$.
Since $\rho E=\operatorname{div}(E\otimes E-\tfrac12|E|^2\mathrm{Id})$,
the moment equations give
\begin{align*}
    \partial_s e&=-J_\parallel,\qquad
    \partial_s J=e-\operatorname{div}\mathcal{S},\\
    \mathcal{S}&=(1-P)\partial_x^\alpha
        \left(\int v\otimes v\,h\,d v+\mathcal{S}_g-E\otimes E+
                \tfrac12|E|^2\mathrm{Id}\right).
\end{align*}
Let $a(s)=\|wu^\circ\|_{2,\mu}+\|we\|_2$ and
$H=M(R^{-p+\eta/2}+R^{-2\theta}A_\Lambda B)$.
We shall use the following bound with $b,d\geq0$.
\begin{align}\tag{\ref*{Eq-3.29}f}\label{Eq-3.29f}
    \|w(\mathcal{D}_E u^\circ-\mu v\cdot e)\|_{2,\mu}
       \lesssim d(s)a(s)+b(s),\qquad
    \int_0^t d(s)\,d s\lesssim1,\qquad\int_0^t b(s)\,d s\lesssim_* H .
\end{align}
To cancel $\int w^2 e\cdot J_\perp\,d x$, we use
$\partial_sJ_\parallel=e-\Pi\operatorname{div}\mathcal{S}$ and set
\begin{align}\tag{\ref*{Eq-3.29}g}\label{Eq-3.29g}
    \mathcal{E}=\int w^2\left(\tfrac12\|u^\circ\|_{L^2_\mu}^2+
       \tfrac12|e|^2-J_\parallel\cdot J_\perp\right)\,d x+M^2R^{-8}.
\end{align}
Since $4J_\parallel\cdot J_\perp\leq|J|^2$ and
$|\int vu^\circ\,d v|\leq\|u^\circ\|_{L^2_\mu}$, \eqref{Eq-3.29e} gives
$\mathcal{E}\sim a(s)^2+M^2R^{-8}$.

By \eqref{Eq-3.29c}, \eqref{Eq-3.29e} and Step~2,
\[
    \|w(J_\parallel,J_\perp)\|_2\lesssim a(s)+MR^{-10},\qquad
    \|wE_\alpha\|_2+\|w\mathcal{S}\|_2\lesssim a(s)+C_*H .
\]
On $|x|\geq R/2$ use induction with $\theta/4$ for mixed products.
Here $\|E\|_{W^{n_0,\infty}}\lesssim M$ by \eqref{Eq-2.1}, \eqref{Eq-3.19},
\eqref{Eq-3.21} and Poisson's equation for $q>1$. Inside, use
$w\lesssim R^{-K\kappa}$ and \eqref{Eq-3.29a}.

To prove \eqref{Eq-3.29f}, set $F_\alpha=\mathcal{D}_E u-\mu v\cdot E_\alpha$.
By \eqref{Eq-2.2} and \eqref{Eq-3.29d},
\begin{align*}
    F_\alpha&=\mu v\cdot\partial_x^\alpha
       (-\operatorname{div}\mathcal{S}_g+v\cdot\nabla j_g+E\rho_g)\\
       &\quad+E\cdot\nabla_v(\mu v\cdot\partial_x^\alpha j_g)
          -[\partial_x^\alpha,E]\cdot\nabla_v h,\\
    \mathcal{D}_E u^\circ-\mu v\cdot e
       &=(1-\mathcal{L}_s)(F_\alpha-E\cdot\nabla_v\mathcal{L}_s u)\\
       &\quad+\mathcal{L}_s\operatorname{div}_v(Eu^\circ)
          +(P-\mathcal{L}_s)(\mu v\cdot E_\alpha).
\end{align*}
Set
\[
    d(s)=Mk^{3/2}+\|E(s)\|_\infty+\sum_{i<|\alpha|}\sup_{|x|\geq R/2}
        \big(|\nabla^i\rho_g|+\|\nabla_v\nabla_x^i h\|_{L^2_\mu}\big).
\]
A velocity derivative of $h$ costs $C(1+s-r)$ in the characteristic
formula. For $s-r>1$, $|x|\geq R/2$ and $|v|\leq C\sqrt{\log R}$,
\eqref{Eq-3.18}--\eqref{Eq-3.19} give
\[
    \partial_v X_r=-(s-r)(\mathrm{Id}+O(M)),\qquad |X_r|\geq R/4.
\]
For $r\geq s/2$ integrate $\partial_v V$ for the first identity.
Discard the Gaussian tail. Changing variables $v\mapsto X_r$ gains
$(s-r)^{-3/2}$ in $L^2_v$. Thus \eqref{Eq-3.21} and induction give
\[
    \int_0^t d(s)\,d s\lesssim M+\int_0^t\|E(r)\|_{W^{n_0,\infty}}\,d r
       +C_*MR^{-3/2}\int_0^t\int_0^s(s-r)^{-1/2}\,d r\,d s\lesssim M .
\]
By the product rule and Step~2,
\begin{align*}
    &\|wF_\alpha\|_{2,\mu}\lesssim \|w\nabla^n G_g\|_2+d(s)(a(s)+C_*H)+MR^{-10},\\
    &\|wE\cdot\nabla_v\mathcal{L}_s u\|_{2,\mu}
        +\|w\mathcal{L}_s\operatorname{div}_v(Eu^\circ)\|_{2,\mu}
       \lesssim Mk^{3/2}\big(k^{|\alpha|}\|wE\|_2+a(s)\big).
\end{align*}
Here $\|wE\|_2\leq a(s)+CMk^{3/2}$ for $\alpha=0$ and
$\|wE\|_2\lesssim_*MR^{-3/2}$ otherwise. Thus we may take
$b=\|w\nabla^n G_g\|_2+C_*Hd+M^2k^3+MR^{-10}$.
This gives \eqref{Eq-3.29f} by \eqref{Eq-3.29c}, $tk^{3/2}\leq1$ and $tk^3\leq R^{-2}$.

Differentiating \eqref{Eq-3.29g} and using the moment equations, we get
\begin{align*}
    \frac{d\mathcal{E}}{d s}
       &=\iint\frac{w^2 u^\circ}{\mu}(\mathcal{D}_E u^\circ-\mu v\cdot e)\,d x\,d v
          +\iint\frac{(u^\circ)^2}{2\mu}v\cdot(\nabla w^2+w^2 E)\,d x\,d v\\
       &\quad+\int w^2 e\cdot\left(\int vu^\circ\,d v-J\right)\,d x\\
       &\quad-\int\mathcal{S}:\nabla\big[\Pi(w^2 J_\perp)+(1-\Pi)(w^2 J_\parallel)\big]\,d x .
\end{align*}
By \eqref{Eq-3.29a} and Step~2, the tail $|v|>C\sqrt{\log R}$ in the
second integral is $O(M^2R^{-16})$. For the third use \eqref{Eq-3.29e}.
In the last, move the Riesz multipliers onto $\mathcal{S}$ ($q\geq k$).
Since
\[
    \operatorname{div}(w^2J_\perp)=2w\nabla w\cdot J_\perp,\qquad
    \operatorname{curl}(w^2J_\parallel)=2w\nabla w\times J_\parallel ,
\]
Step~2 bounds this term by $Ck\|w\mathcal{S}\|_2\sqrt{\mathcal{E}}$.
By \eqref{Eq-3.29f},
\[
    \frac{d}{ds}\sqrt{\mathcal{E}}
       \lesssim\big[\sqrt{\log R}(k+\|E(s)\|_\infty)+d(s)\big]\sqrt{\mathcal{E}}
           + b(s)+C_* kH+MR^{-10}.
\]
By \eqref{Eq-1.7} and Step~2, $a(0)\lesssim Mk^{-1}R^{-4}$.
Since $tk\leq1$ and $e^{C\sqrt{\log R}}\lesssim_*1$, Gronwall's inequality gives $a(t)\lesssim_* H$.
Use $\operatorname{div}e=(1-P)\partial_x^\alpha\rho$, \eqref{Eq-3.29e} and Step~2 to obtain
\begin{align*}
    \|w\nabla e\|_2&\lesssim \|wu^\circ\|_{2,\mu}+\|w\partial_x^\alpha\rho_g\|_2+MR^{-10},\\*
    \|E_\alpha(t)\|_{2;R}+\sum_{i=1}^n\|\nabla^i E(t)\|_{2;R}&\lesssim_*H .
\end{align*}
At $n=2$ this improves the bound for $\nabla E$. Allowing a loss of $R^{\eta/4}$ gives
\[
    B^{-1}\sum_{i=1}^n\|\nabla^i E(t)\|_{2;R}
       \lesssim M(R^{-\eta/4}+R^{-2\theta+\eta/4}A_\Lambda).
\]
Thus $A_\Lambda\leq CM+A_\Lambda/2$. For $t\leq R^{1-\theta}$,
$B\lesssim R^{-p+\eta}$. Apply $\|F\|_\infty\lesssim\|\nabla F\|_{H^1}$
with an exterior cutoff, using $R/2,\theta/2$.

Take $h_1=\mathcal{L}_t(h+\mu v\cdot j_g)$ and $h_2=h-h_1$.
Use the same projection at $n=1,2$ with $\eta<\iota/2$,
$\kappa<\min\{\eta/8,\beta/2\}$. Since $2k<R^{-1+\beta}$ and
$\partial_x^\alpha h_2=u^\circ(t)-\mu v\cdot\partial_x^\alpha j_g(t)$,
Step~2 and \eqref{Eq-3.29c} give \eqref{Eq-3.27} and
\begin{align}\tag{\ref*{Eq-3.29}h}\label{Eq-3.29h}
    \|\nabla h_2/\sqrt\mu\|_{2;R}\leq C_{\theta,\beta,\iota}MR^{-2+\iota}.
\end{align}
For bounded $R$ take $h_1=0$ and use \eqref{Eq-3.29a}.

\medskip
\noindent\textit{Step 4. The field components.}
Let $0\leq s\leq t\leq\min\{t_*,R^{1-\theta}\}$. Set $p_*=R^{-1+\zeta}$,
$0<\zeta<\theta/8$, and $P_{\leq p_*}=\varphi(D_x/p_*)$.
By \eqref{Eq-3.10} and \eqref{Eq-3.23},
\begin{align*}
    \|P_{\leq p_*}(W_\sigma,E^{\mathrm{reg}})\|_2
        &\lesssim Mp_*^{3/2},\qquad
    \|P_{\leq p_*}(Y_\sigma,C_\sigma)\|_2\lesssim_N MR^{-N},\\*
    \|P_{\leq p_*}(\nabla W_\sigma,\nabla E^{\mathrm{reg}},B_\sigma)\|_2
        &\lesssim Mp_*^{5/2}.
\end{align*}
On $q\sim Q$, $p_*\leq Q\leq2$, localize the inputs to $|x|\geq cR$.
On the pole ball, for $0\leq a\leq t$,
\[
    \frac{1+aQ}{RQ}\lesssim R^{-\zeta}+R^{-\theta},\qquad
    \|e^{a\lambda_\sigma(D_x)}P_Q b\|_{2;R}
       \lesssim \|b\|_{2;R/2}+C_N R^{-N}\|b\|_2
\]
by Plancherel and the kernel bound in Section~\ref{Subsec-2.3}.

Let $\widehat{b_{\psi_Q}}=\int\psi_Q(\xi,v)\widehat b\,d v$.
Allow polynomial growth in $v$ for tests on $h$ and growth of order
$\langle v\rangle^2$ on $g$, also after derivatives in $(\xi/Q,v)$.
At $cR$ use $\theta/2$ and $\beta<\zeta/2$, so $P_Q h_1=0$.
For $j=0,1$, Step~1, \eqref{Eq-3.27} and \eqref{Eq-3.29h} give
\begin{align*}
    \|P_Q\nabla^j h_{\psi_Q}\|_{2;R}&\lesssim_* MR^{-p_{j+1}},\\*
    \|P_Q\nabla^j g_{\psi_Q}\|_{2;R}
       &\lesssim_* M\big[R^{-4}+(s/R)^4s^{-3/2-j}\big]
          \lesssim_* MR^{-p_{j+1}}.
\end{align*}
Here we used \eqref{Eq-3.29b} with $n=2$ and $s^2 A_\Lambda B\lesssim1$. The case $j=0$ includes $|g|$.
With bounded tests on $Eg$,
\begin{align*}
    &\|P_Q(Eh)_{\psi_Q}\|_{2;R}+\|P_Q(Eg)_{\psi_Q}\|_{2;R}\\
    &\quad\lesssim_* MR^{-3/2}\|E\|_{2;cR}
       +\|E\|_{L^\infty(|x|\geq cR)}\|h_2/\sqrt\mu\|_{2;cR}
       +M^2R^{-N}\lesssim_* M^2 R^{-3}.
\end{align*}
Split $J_\sigma$ at $s|v|\sim cR$. On $\operatorname{supp}a_g$, $V\gtrsim Q^{-1}$.
For $V\gtrsim R/s$ put two derivatives on $g$. Apply \eqref{Eq-3.29b}
before integrating the kernel and its first two velocity derivatives. Thus
\[
    \|P_Q J_\sigma(s)\|_{2;R}
       \lesssim_* M Q^{-1}R^{-4}
          +M Q^{-3}s^{-3}\sum_{V\gtrsim\max\{R/s,Q^{-1}\}} V^{-6}
       \lesssim MR^{-3}.
\]
Only the first term remains at $s=0$. By \eqref{Eq-1.7} and \eqref{Eq-2.14},
\[
    \|P_Q B_\sigma(s)\|_{2;R}\lesssim_* MR^{-3},\qquad
    \|P_Q W_\sigma(t)\|_{2;R}\lesssim_* M(Q^{-1}R^{-4}+tR^{-3})\lesssim MR^{-2}.
\]

For $h_*$ use \eqref{Eq-2.5}. Integration by parts gives
$|\int e^{-ia\xi\cdot v}\psi_Q\mu v\,d v|\lesssim_N\langle Qa\rangle^{-N}$
also after scaled frequency derivatives. Thus
$\|P_Q\nabla^j(h_*)_{\psi_Q}\|_{2;R}\lesssim_*MR^{-p_{j+1}}(1+Q^{-1})$.
In \eqref{Eq-2.16} the first term is $(1-\chi_0)\widehat E$.
The remaining multipliers are bounded by $CQ$ and $CQ^2e^{-cQa}$
by \eqref{Eq-2.8}, \eqref{Eq-2.12}. For $C_\sigma$, \eqref{Eq-2.11} gives a gain of $Q^N$. Put one derivative on $h_*$. Hence
\begin{align*}
    \|P_Q\nabla^j E^{\mathrm{reg}}\|_{2;R}
       &\lesssim_* MR^{-p_{j+1}}\big[1+Q(1+Q^{-1})\big]\lesssim MR^{-p_{j+1}},\\*
    \|P_Q C_\sigma\|_{2;R}&\lesssim_{*,N} MR^{-2}Q^{N-1}(1+Q^{-1}).
\end{align*}
Sum in $Q$ with $\zeta$ arbitrarily small. Use convolution for $q\leq1$ and $E^{\mathrm{reg}}=E$ for $q>1$.

For $Y=E-E^{\mathrm{reg}}-W$ and $s\geq1$, \eqref{Eq-2.14} gives
\[
    \begin{pmatrix}1&1\\ e^{\lambda_+}&e^{\lambda_-}\end{pmatrix}
    \begin{pmatrix}\widehat Y_+(s-1)\\ \widehat Y_-(s-1)\end{pmatrix}
    =\begin{pmatrix}\widehat Y(s-1)\\
        \widehat Y(s)-\displaystyle\sum_\sigma\int_{s-1}^s
              e^{(s-r)\lambda_\sigma}\widehat C_\sigma(r)\,d r
      \end{pmatrix}.
\]
The determinant has modulus $2e^{-\gamma}|\sin\Omega|\gtrsim1$.
The localized inverse thus has a Schwartz kernel. Evolve each sign from
$\max(0,s-1)$ and apply local Sobolev embedding through order $n_0-2$.

\medskip
\noindent\textit{Step 5. Velocity weights.}
For $V=|V_0|\gg1$, \eqref{Eq-3.18} gives
$\dot X_s\cdot V_0/V\geq V/2$. Hence
$\int_{I_T}\mathbf1_{\{|X_s|\leq R\}}|V_s|\,d s\lesssim R$.
Take $R_0=CT^{5/4}$. By \eqref{Eq-3.9} in the ball and \eqref{Eq-3.26}
with $\theta=1/10$ on the outer dyadic shells,
\[
    \int_{I_T}|V_s|\,|E(s,X_s)|\,d s
       \lesssim M\left(R_0 T^{-3/2}+\sum_{R\geq R_0} R^{-1+1/10}\right)
       \lesssim MT^{-1/4}.
\]
Sum in $T$. For $V\lesssim1$ use \eqref{Eq-3.18} directly. By \eqref{Eq-2.1}, \eqref{Eq-2.3}, \eqref{Eq-3.9} and \eqref{Eq-3.21},
\begin{align*}
    &\big||V_r|^2-|V_s|^2\big|\lesssim M,\qquad
      h(s,x,v)/\mu(v)=e^{(|v|^2-|V_{0,s}|^2)/2}-1=O(M),\\
    &\|h(s)/\sqrt\mu\|_2^2\lesssim\mathcal{H}(h(s))
       \leq\tfrac12\|E(0)\|_2^2+\sup_{r\leq t_*}\|j_g(r)\|_1
            \int_0^{t_*}\|E(r)\|_\infty\,d r\lesssim M^2 .\qedhere
\end{align*}
\end{proof}

\par\smallskip\noindent\emph{Integration in velocity.}
Let $s\in I_S$, $t\in I_T$, $0\leq s\leq t\leq t_*$.
We allow a smooth change of velocity $\mathcal{V}=\mathcal{V}(s,y,w)$ with
$\mathcal{V}=w$ for $|w|>C\ell_S$ and
\begin{align*}
    \|\partial_w \mathcal{V}-\mathrm{Id}\|_\infty+
        S\sum_{i=0}^{n_0}\|\partial_y^i(\mathcal{V}-w)\|_\infty\lesssim M.
\end{align*}
For $y=x-(t-s)w$ write
$(X_u,V_u)=(X_{u,s},V_{u,s})(y,\mathcal{V}(s,y,w))$.

\bookmark[level=3,dest=theorem.3.6]{Lemma 3.6. Integration in velocity}
\begin{lemma}[Integration in velocity]\label{Lem-3.6}
For fixed $x$, $0\leq u\leq s$ and $u<t$, the map
$w\mapsto X_u$ is a diffeomorphism of $\mathbb{R}^3$ with
\[
    \|\partial_wX_u+(t-u)\mathrm{Id}\|\lesssim M(t-u).
\]
For $0<\iota<1$, $p=1,2$ and $0\leq i\leq n_0$,
\begin{align}\label{Eq-3.30}
    \sup_x\left\|
        \mu(w)^{-1+\iota}
        \left.\partial_y^i\big[h(s,y,\mathcal{V}(s,y,w))\big]\right|_{y=x-(t-s)w}
        \right\|_{L^p_w}
        \lesssim_* M S^{-1}(S/T)^{3/p}.
\end{align}
Moreover, for all $z,v\in\mathbb{R}^3$,
\begin{align}\label{Eq-3.31}
    |h(s,z+sv,v)|\lesssim_\iota M \mu(v)^{1-\iota}\langle z\rangle^{-1+\iota}.
\end{align}
\end{lemma}
\begin{proof}
\medskip
\noindent\textit{Step 1. Change of variables.}
In any unit direction $e$,
\[
    \partial_e y=-(t-s)e,\qquad
    \partial_e[\mathcal{V}(s,y,w)]=e+O\big(M(1+(t-s)/S)\big).
\]
If $1+s\leq2(t-u)$, apply \eqref{Eq-3.19}. Otherwise
$1+r\sim1+s$ on $[u,s]$ and we integrate $\partial_e V_r=e+O(M)$.
In both cases $\partial_e X_u=-(t-u)(e+O(M))$.
Thus $w\mapsto(x-X_u)/(t-u)$ is the identity plus a contraction.

\medskip
\noindent\textit{Step 2. Velocity increments.}
For $[a,b]=I_U\cap[0,s]$ put $V_\tau^*=(1-\tau)V_b+\tau V_a$. By \eqref{Eq-2.1},
\begin{align*}
    h(s,y,\mathcal{V})&=\sum_{U\leq S}(V_a-V_b)\cdot\int_0^1\nabla\mu(V_\tau^*)\,d\tau,\\
    |V_\tau^*|^2&=(1-\tau)|V_b|^2+\tau|V_a|^2-\tau(1-\tau)|V_a-V_b|^2
        =|w|^2+O(M).
\end{align*}
Here we used \eqref{Eq-3.18}, \eqref{Eq-3.29} and the bounds on $\mathcal{V}$.
Thus $|\nabla^j\mu(V_\tau^*)|\lesssim_j\mu(w)\langle w\rangle^j$.
By \eqref{Eq-3.19}, $|\partial_y^i X_r|+U|\partial_y^i V_r|\lesssim1$
for $r\in[a,b]$, $1\leq i\leq n_0$. Integration by parts and \eqref{Eq-3.12} give
\[
    \sum_{i=0}^{n_0}|\partial_y^i(V_a-V_b)|
        \lesssim\sum_{i=0}^{n_0}\mathcal{I}_{I_U}(\nabla^i E;X)\lesssim M/U.
\]
Write $z=x-tw$. By \eqref{Eq-3.18}, $X_r=z+rw+O(M)$.
For small $\theta>0$, \eqref{Eq-3.26} gives
\[
    |V_a-V_b|\lesssim_\theta MU|z|^{-2+\theta}
       \qquad\big(|z|\geq C_\theta\langle w\rangle U^{1+\theta}\big).
\]
For $t=s$ and $\mathcal{V}=w$ split the sum at
$U=(|z|/(C_\theta\langle w\rangle))^{1/(1+\theta)}$. Then
\[
    |h(s,z+sw,w)|\lesssim_\theta M\mu(w)\langle w\rangle^C
        \langle z\rangle^{-1/(1+\theta)}.
\]
Now \eqref{Eq-3.31} follows for small $\theta$ since $\langle w\rangle^C\lesssim_\iota\mu(w)^{-\iota}$.

\medskip
\noindent\textit{Step 3. Integration in $w$.}
For $U>T/8$ use $M/U$ in Step~2. Otherwise $t\sim T$.
On $|z|\leq C_\theta\langle w\rangle U^{1+\theta}$, changing variables
$w\mapsto z$ on dyadic velocity annuli gives
\[
    \frac M U\|\mu(w)^\iota\langle w\rangle^C
        \mathbf1_{\{|z|\leq C_\theta\langle w\rangle U^{1+\theta}\}}\|_{L^p_w}
        \lesssim_* \frac M U (U/T)^{3/p}.
\]
On the remaining shells $|z|\sim R$, we have $|X_r|\gtrsim R$ and $t-r\sim T$.
Step~1 and \eqref{Eq-3.26} give, for $0\leq j\leq n_0$,
\[
    \|\nabla^j E(r,X_r)\|_{L^2_w(\text{shell})}
        \lesssim_\theta MT^{-3/2}R^{-3/2+\theta}.
\]
For $p=1$ Cauchy--Schwarz gains $\min(1,(R/T)^{3/2})$ from the Gaussian
and the volume of the shell. The outer contribution is therefore bounded by
\[
    MU T^{-3/2}\sum_{R\gtrsim U}R^{-3/2+\theta}
        \min(1,R/T)^{3/p-3/2}
    \lesssim_*
    M\begin{cases}
        UT^{-3},&p=1,\\
        U^{-1/2}T^{-3/2},&p=2.
    \end{cases}
\]
Both bounds are $\lesssim_* MU^{-1}(U/T)^{3/p}$. Sum over $U\leq S$,
using $3/p>1$, to obtain \eqref{Eq-3.30}.
\end{proof}

\par\smallskip\noindent\emph{Spatial weights.}
We write $\gamma A=\gamma(D_x)A$. The preceding estimates give
\begin{align}
    \|w_T W_\sigma\|_{\infty,2}+T^{3/2}\|w_T W_\sigma\|_{\infty,\infty}
        &\lesssim_* M,\qquad |\gamma W_\sigma|_T\lesssim M T^{-1/2},
        \label{Eq-3.32}\\
    \|w_T E^{\mathrm{reg}}\|_{2,H^{0.9}_x}+|w_T C_\sigma|_T+|w_T\gamma Y_\sigma|_T
        &\lesssim_* M T^{-1+\delta},\label{Eq-3.33}\\
    |w_T B_\sigma|_T+T^{3/2}\|B_\sigma\|_{\infty,\infty}
        &\lesssim_* M T^{-1},\qquad
        \|q^{-1}\widehat{B}_\sigma\|_{2,2}\lesssim M T^{-1}.\label{Eq-3.34}
\end{align}
Moreover, for any fixed $m\geq0$,
\begin{equation}\label{Eq-3.35}
    \begin{aligned}
        \|\langle v\rangle^m E h\|_{L^2(I_T\times\mathbb{R}^6)}
            &\lesssim_m M^2 T^{-1},\\
        \|w_T D_\sigma\|_{\infty,2}&\lesssim_* M^2 T^{-3/2}.
    \end{aligned}
\end{equation}

For $|x|\leq CT^{1+\alpha}$ use $w_T\lesssim T^\alpha$,
\eqref{Eq-3.9}--\eqref{Eq-3.10}, (\rowref{II}), (\rowref{III}) and \eqref{Eq-2.26}.
On larger shells $|x|\sim R$ use $w_T\lesssim R/T$ and
Proposition~\ref{Prop-3.5} with $0<\theta\ll\alpha\ll1$.
Use a smooth partition, the exterior $H^1$ bound for $E^{\mathrm{reg}}$
and a smooth Fourier cutoff for $\gamma Y_\sigma$.

For $T\geq2$, set $J=[T/2,2T]\cap[0,t_*]$.
By \eqref{Eq-2.14} and $\int_0^\infty\gamma e^{-a\gamma}\,d a=1$ for $q>0$,
\[
    |\gamma A|_T\lesssim T^{-1/2}\|A(T/2)\|_2+\|F\|_{L^2(J\times\mathbb{R}^3)},
    \qquad (A,F)=(Y_\sigma,C_\sigma),\ (W_\sigma,B_\sigma).
\]
For $T=1$ start at zero. This gives \eqref{Eq-3.33} and, once
$|B_\sigma|_T\lesssim M/T$, \eqref{Eq-3.32}.

The bound for $Eh$ follows from \eqref{Eq-3.29} and
$\|E\|_{2,\infty}\lesssim M/T$. As in \eqref{Eq-3.23}, the constant
parts of the two symbols in $B_\sigma-J_\sigma$ combine to give a
multiplier of order zero on
$\operatorname{div}(E\otimes E-\tfrac12|E|^2\mathrm{Id})$.
The remainders on $q\sim Q$ are $O(Q\langle v\rangle^m)$ with scaled
derivatives, with $m=1$ for $g$. Plancherel and Cauchy--Schwarz give
\begin{align*}
    \|q^{-1}(\widehat B_\sigma-\widehat J_\sigma)\|_{2,2}
        &\lesssim |E\otimes E|_T+\|\langle v\rangle^{m+2}Eh\|_{L^2_{t,x,v}(I_T)}
            +\|\langle v\rangle^3 Eg\|_{L^2_{t,x,v}(I_T)}\\
        &\lesssim M^2/T,
\end{align*}
where we used \eqref{Eq-3.20} for $g$. Since
$q^{-2}a_g\lesssim Q\langle v\rangle^3$ with scaled derivatives,
the kernel estimate in Section~\ref{Subsec-2.3} and \eqref{Eq-3.21} yield
\[
    \|\mathbf 1_{\{q\sim Q\}}q^{-1}\widehat J_\sigma(t)\|_2
        \lesssim QMT^{-3/2}.
\]
Summing in $Q$ gives the unweighted $L^2$ bound in \eqref{Eq-3.34}.
Use \eqref{Eq-3.28} for the spatial weight.
For the supremum bound, \eqref{Eq-3.9} and \eqref{Eq-3.30} at $s=t$ give
\[
    \|E\otimes E\|_{\infty,\infty}\lesssim M^2T^{-3},\qquad
    \Big\|\int\langle v\rangle^m|h|\,d v\Big\|_{\infty,\infty}\lesssim_* M/T.
\]
Apply \eqref{Eq-3.21} to $g$, also in $J_\sigma$ since
$q^{-1}a_g\lesssim Q\langle v\rangle^2$. The annular kernel bounds are summable.

Finally, in \eqref{Eq-2.20} put $w_T$ on the first field.
By \eqref{Eq-3.32}, (\rowref{V}) and Proposition~\ref{Prop-3.5}
it is $O_*(MT^{-3/2})$ in $L^\infty_x$. The second factor after
velocity integration is $O(M)$ in $L^2_x$ as in Proposition~\ref{Prop-3.2}.
Use $w_T(x)\leq2w_T(x-y)\langle y\rangle$ in the kernel estimate and
Hardy's inequality for $\Pi_0$ to obtain \eqref{Eq-3.35}.

\subsection{A smooth approximation of the principal waves}\label{Subsec-3.4}
Near resonance two frequency derivatives of $\mathsf{A}_\sigma$ no longer suffice.
We evolve the homogeneous equation from $r_0=T/16$, remove the strongly
damped frequencies and smooth at scale $T^{-\beta}$, $\beta=0.515$.

For dyadic $T\geq1$ put
\[
    I=[T/8,8T]\cap[0,t_*],\qquad I^+=[T/8,8T]\cap[0,3t_*/2].
\]
On $I^+$ set
\begin{align}
    A_{\sigma,T}(s,\xi)
        &=\chi(T\ell_T^{-4}\gamma(\xi))\Pi_0(\xi)e^{-(s-r_0)\gamma(\xi)}\mathsf{A}_\sigma(r_0,\xi), \label{Eq-3.36}\\
    \widehat{Z}_{\sigma,T}(s,\xi)
        &=e^{is\sigma\Omega(\xi)}(p_T*_{\xi}A_{\sigma,T})(s,\xi), \label{Eq-3.37}
\end{align}
where, with $\varphi$ as in \eqref{Eq-2.19},
\[
    p_T(\ell)=\frac{T^{3\beta}}{(2\pi)^3}
        \widehat\varphi(T^\beta\ell)\varphi(2\sqrt T\ell).
\]
Here $r_0\leq s/2\leq3t_*/4$. Below a fixed threshold in $T$ set $Z_{\sigma,T}=0$
to keep the Fourier support in the enlarged ball. Write
\begin{align*}
    L_{\sigma,T}&=(\partial_s-\lambda_\sigma(D_x))Z_{\sigma,T},\qquad
       \Gamma_\sigma=x+s\sigma\nabla\Omega(D_x),\\
    e^{-is\sigma\Omega}\widehat{\Gamma_\sigma Z_{\sigma,T}}
       &=i\nabla_\xi(e^{-is\sigma\Omega}\widehat Z_{\sigma,T}).
\end{align*}
In \textup{(i)} we take the time norms, including $|\cdot|_T$, on $I$,
and in \textup{(ii)} on $I^+$.

\bookmark[level=3,dest=theorem.3.7]{Proposition 3.7. Smooth approximation of the principal waves}
\begin{proposition}[Smooth approximation of the principal waves]\label{Prop-3.7}
Fix $c>0$ and let $x_s$ be a curve with absolutely continuous velocity
and $|\ddot x_s|\leq CT^{-1.4}$.
\par\nopagebreak
\textup{(i)} On $\operatorname{supp}\widehat Z_{\sigma,T}$, $\gamma\lesssim T^{-1}\ell_T^4$. Moreover,
\begin{align}
    \|W_\sigma-Z_{\sigma,T}\|_{\infty,2}
        &\lesssim MT^{-0.77}, \nonumber\\
    \|\mathbf 1_{\{q\geq cT^{-2\eta_0}\}}(\widehat W_\sigma-\widehat Z_{\sigma,T})\|_{\infty,2}
        &\lesssim_c MT^{-1.012}, \nonumber\\
    \|\mathbf 1_{\{|x|\geq cT^{1-\eta_0}\}}(W_\sigma-Z_{\sigma,T})\|_{\infty,2}
        &\lesssim_c MT^{-1.012}, \nonumber\\
    |\mathbf 1_{\{|x|\geq cT\}}W_\sigma|_T
        &\lesssim_c MT^{-0.99}, \label{Eq-3.38}\\
    \|L_{\sigma,T}\|_{\infty,\infty}&\lesssim MT^{-5/2}, \nonumber\\
    |\sqrt\gamma(W_\sigma-Z_{\sigma,T})|_T+|L_{\sigma,T}|_T&\lesssim_* MT^{-1}. \nonumber
\end{align}
\textup{(ii)} For $\alpha\in\mathbb{N}_0^3$ and $j,l\in\mathbb{N}_0$, let
\[
    Z_{\sigma,T}^{\alpha,j,l}=\partial_x^\alpha(T^{-\beta}\Gamma_\sigma)^j
          \big(T(\partial_s-i\sigma\Omega(D_x))\big)^l Z_{\sigma,T}.
\]
For every multi-index $k$,
\begin{align}
    \|Z_{\sigma,T}^{\alpha,j,l}\|_{\infty,\infty}&\lesssim MT^{-3/2}, \nonumber\\
    \operatorname{Var}_{I^+}\big(Z_{\sigma,T}^{\alpha,j,l}(s,x_s)\big)
        +\ell_T\mathcal{I}_{I^+}(Z_{\sigma,T}^{\alpha,j,l};x)&\lesssim MT^{-1}, \label{Eq-3.39}\\
    |\partial_\xi^k(e^{-is\sigma\Omega}\widehat Z_{\sigma,T}^{\alpha,j,l})(s,\xi)|
        &\lesssim_k MT^{\beta|k|}. \nonumber
\end{align}
For $s\in I^+$, $|x|\geq cT$ and $N\geq0$,
$|Z_{\sigma,T}^{\alpha,j,l}(s,x)|\lesssim_{c,N}M(T+|x|)^{-N}$.

\textup{(iii)} The Fourier bound in \eqref{Eq-3.39} holds also for $T^{1.49}L_{\sigma,T}$.
If $m(\xi)$ is supported in $c/\ell_T\leq q\leq4q_0$ and bounded,
together with its derivatives, by fixed powers of $\ell_T$, then
\begin{align}\label{Eq-3.40}
    \operatorname{Var}_I\big([m(D_x)\Gamma_\sigma^j Z_{\sigma,T}](s,x_s)\big)
        \lesssim_* M T^{j/2-1}\qquad(j=1,2).
\end{align}
\end{proposition}
\begin{proof}
\medskip
\noindent\textit{Step 1. Approximation in $L^2$.}
For large $T$, let $U$ be the wave before smoothing, $\widehat U=e^{is\sigma\Omega}A_{\sigma,T}$.
By \eqref{Eq-2.23} and \eqref{Eq-3.36},
\begin{align*}
    e^{-is\sigma\Omega}(\widehat W_\sigma-\widehat U)
        &=e^{-is\sigma\Omega}\widehat D_\sigma
            +\Pi_0\int_{r_0}^s e^{-(s-r)\gamma}\mathsf{S}_\sigma(r)\,d r\\
        &\quad+\big(1-\chi(T\ell_T^{-4}\gamma)\big)
            \Pi_0e^{-(s-r_0)\gamma}\mathsf{A}_\sigma(r_0).
\end{align*}
On the support of the last term, $(s-r_0)\gamma\geq\ell_T^4/16$.
By (\rowref{IV}), \eqref{Eq-3.35} and $\|\sqrt\gamma e^{-a\gamma}\|_{L^2_a(0,\infty)}\leq1$,
\begin{align*}
    \|W_\sigma-U\|_{\infty,2}&\lesssim MT^{-1.49},&
    |\sqrt\gamma(W_\sigma-U)|_T&\lesssim_* MT^{-1}.
\end{align*}

By \eqref{Eq-2.6}, derivatives of the cutoff in \eqref{Eq-3.36}
cost powers of $\ell_T$. Splitting its kernel at $R/2$ and using
\eqref{Eq-3.7} gives
\[
    \|\mathcal{F}^{-1}A_{\sigma,T}(s)\|_{2;R}\lesssim_* MR^{-3/2},\qquad R\geq1.
\]
Since $\beta>1/2$, we may drop $\varphi(2\sqrt T\ell)$ at cost
$O_N(T^{-N})$ in $L^1_\ell$. Convolution then amounts to multiplication
by $\varphi(y/T^\beta)$. Thus
\begin{align*}
    \|U-Z_{\sigma,T}\|_{\infty,2}
        &\lesssim \sup_{s\in I}\|\mathcal{F}^{-1} A_{\sigma,T}(s)\|_{2;T^\beta}
            +O_N(MT^{-N})\\
        &\lesssim_* MT^{-3\beta/2}\lesssim MT^{-0.77}.
\end{align*}
For $q\geq cT^{-2\eta_0}$ we may cut off below $cT^{-2\eta_0}/2$ before
convolution since $|\ell|\leq T^{-1/2}$. Two derivatives on the cutoff and
$\Pi_0$ cost $C_cT^{4\eta_0}$. By \eqref{Eq-3.7} and Plancherel,
\begin{align*}
    \|\mathbf 1_{\{q\geq cT^{-2\eta_0}\}}(\widehat U-\widehat Z_{\sigma,T})\|_{\infty,2}
        &\lesssim_* MT^{-2\beta+0.01+4\eta_0}
        \lesssim_c MT^{-1.012}.
\end{align*}

For $|x|\geq B=cT^{1-\eta_0}$ only $q\leq2T^{-2\eta_0}$ remains.
The inverse transforms of $A_{\sigma,T}$ and $p_T*_\xi A_{\sigma,T}$ are $O_*(MB^{-3/2})$
in $L^2(|y|\geq B/2)$ since $\|p_T\|_1\lesssim1$. Elsewhere integrate by parts using
\[
    |x-y+s\sigma\nabla\Omega(\xi)|\geq |x|/2-CT^{1-2\eta_0}\geq|x|/4.
\]
This proves the third bound in \eqref{Eq-3.38}.
For $B=cT$ the same argument applies on the full support $q\lesssim1/\ell_T$, giving
\[
    |\mathbf 1_{\{|x|\geq cT\}}W_\sigma|_T
        \lesssim \sqrt T\big(C_*MT^{-3/2}+CMT^{-1.49}\big)
        \lesssim MT^{-0.99}.
\]

\medskip
\noindent\textit{Step 2. The error in the equation.}
On every segment $[\xi-\ell,\xi]$ contributing to \eqref{Eq-3.37},
\[
    \gamma\lesssim T^{-1}\ell_T^4,\qquad
    |\partial_\xi^k\gamma|\lesssim_{k,\zeta}T^{-1+\zeta}
        \quad(\zeta>0).
\]
For $q\leq c_1/\ell_T$ use \eqref{Eq-2.6} with $c_1$ small. Otherwise use
$|\nabla\log\gamma|\lesssim\ell_T^3$ and $|\ell|\leq T^{-1/2}$.
Since $\sqrt\gamma$ decays rapidly in $T$ for $q\leq T^{-2\eta_0}$,
Step~1 gives
\[
    |\sqrt\gamma(U-Z_{\sigma,T})|_T
        \lesssim \ell_T^2 MT^{-1.012}+O_N(MT^{-N})\lesssim MT^{-1}.
\]
Differentiating \eqref{Eq-3.37} gives
\begin{align*}
    e^{-is\sigma\Omega}\widehat L_{\sigma,T}(s,\xi)
        =\int p_T(\ell)\big(\gamma(\xi)-\gamma(\xi-\ell)\big)
            A_{\sigma,T}(s,\xi-\ell)\,d\ell.
\end{align*}
At fixed $\ell$ the difference and its derivatives are
$O_\zeta(|\ell|T^{-1+\zeta})$. Thus
\[
    |L_{\sigma,T}|_T\lesssim_\zeta M\sqrt T\, T^{-1+\zeta}
        \int |\ell p_T(\ell)|\,d\ell
        \lesssim_\zeta MT^{-1/2-\beta+\zeta}\lesssim MT^{-1}
\]
if $0<\zeta<\beta-1/2$.

\medskip
\noindent\textit{Step 3. Differentiated waves.}
At fixed $\eta=\xi-\ell$ differentiate $p_T(\xi-\eta)$ in $\xi$.
Each normalized time derivative contributes $-T\gamma(\eta)$. Since
\[
    \|T^{-\beta|k|}\partial^k p_T\|_1\lesssim_k1,\qquad
    (T\gamma)^l e^{-(s-r_0)\gamma}\lesssim_l e^{-(s-r_0)\gamma/2},
\]
\eqref{Eq-3.5}--\eqref{Eq-3.6} give the Fourier bound in \eqref{Eq-3.39}.
For $T^{1.49}L_{\sigma,T}$ use the first moment of the differentiated kernel in Step~2.
If a derivative falls on $\gamma(\xi)-\gamma(\eta)$, use $1.49-1+\zeta<\beta$.

Expand $\mathsf{A}_\sigma(r_0)$ by \eqref{Eq-3.5}, including the interval
ending at $r_0$. For fixed $r,\ell,y$ the phase is
$\xi\cdot(x-y)+s\sigma\Omega(\xi)+\ell\cdot y$.
Keep half the damping in the kernel of Lemma~\ref{Lem-3.1}, with
singularity at $\ell$. Since $s-r\geq T/16$, \eqref{Eq-2.7} gives
\[
    \left|\partial_\eta^k\partial_s^a
        \big((T\gamma)^l e^{-(s-r)\gamma/2}\big)\right|
        \lesssim_{k,l}T^{-a}\ell_T^{3|k|},\qquad a=0,1.
\]
For $TL_{\sigma,T}$ use Step~2 to bound the extra multiplier and its derivatives at
fixed $\ell$. Integrating in $\ell,y$ and applying \eqref{Eq-3.6} gives
\begin{align*}
    \|Z_{\sigma,T}^{\alpha,j,l}\|_{\infty,\infty}+T\|L_{\sigma,T}\|_{\infty,\infty}
        &\lesssim MT^{-3/2},\\
    \operatorname{Var}_{I^+}\big(Z_{\sigma,T}^{\alpha,j,l}(s,x_s)\big)
        +\ell_T\mathcal{I}_{I^+}(Z_{\sigma,T}^{\alpha,j,l};x)
        &\lesssim MT^{-1}.
\end{align*}
For $|x|\geq cT$ and $q\lesssim1/\ell_T$,
$|x+s\sigma\nabla\Omega(\xi)|\gtrsim_c T+|x|$.
By \eqref{Eq-3.39} each integration by parts gains $C_cT^\beta/(T+|x|)$.

\medskip
\noindent\textit{Step 4. The first two moments.}
Set $a=e^{-is\sigma\Omega}\widehat Z_{\sigma,T}$, $b=m\partial_\xi^j a$, $j=1,2$.
With the lower cutoff at $c/(2\ell_T)$ in Step~1, the $H^2$ bound before
convolution is $C_*MT^{0.01}$, also after applying $T\partial_s$ since
$T\gamma\lesssim\ell_T^4$. Put further derivatives on $p_T$. Then
\begin{align*}
    \|b\|_{H^{2-j}}+T^{-j\beta}\|b\|_{H^2}
        &\lesssim_* MT^{0.01},\\
    \|\mathcal{F}^{-1}b\|_1&\lesssim_* MT^{0.01+(j-1/2)\beta}.
\end{align*}
Use Cauchy--Schwarz with weight $\langle y\rangle^{2-j}$ on
$|y|\leq T^\beta$ and $\langle y\rangle^2$ outside. The same bound holds
for $\int_I\|\mathcal{F}^{-1}\partial_s b\|_1\,d s$.
Restore the phase with a cutoff to $q\leq C/\ell_T$. Apply
Lemma~\ref{Lem-3.1} with $\gamma=0$ along $x_s-y$ to the initial
value and the time integral of $\partial_s b$. This gives
\[
    \operatorname{Var}_I\big([m(D_x)\Gamma_\sigma^j Z_{\sigma,T}](s,x_s)\big)
        \lesssim_* MT^{-1+0.01+(j-1/2)\beta}
        \lesssim_* MT^{-1+j/2},
\]
since $0.01+(j-1/2)\beta<j/2$ for $j=1,2$.
\end{proof}

\par\smallskip\noindent\emph{The smooth field.}
Set
\begin{align*}
    &\alpha_1(s)=\chi(s),\qquad \alpha_T(s)=\chi(s/T)-\chi(2s/T)\quad(T>1),\\
    &Z_\sigma=\sum_T\alpha_T Z_{\sigma,T},\qquad Z=\sum_\sigma Z_\sigma.
\end{align*}
Since $Z_-=\overline{Z_+}$, $Z$ is real. On $I_T$ only $S\sim T$ occur.
The scaled derivatives of $\alpha_S$ have bounded variation and $\sum_S\alpha'_S=0$. Thus
\begin{align*}
    (\partial_s-\lambda_\sigma(D_x))Z_\sigma
        &=\sum_S\alpha_S(\partial_s-\lambda_\sigma(D_x))Z_{\sigma,S}\\
        &\quad+\sum_S\alpha'_S(Z_{\sigma,S}-W_\sigma).
\end{align*}
By \eqref{Eq-3.10} and \eqref{Eq-3.38}--\eqref{Eq-3.39}, the last sum is
$O(MT^{-1.27})$ in $L^2_{s,x}$ and $O(MT^{-5/2})$ in $L^\infty_{s,x}$.
Thus Proposition~\ref{Prop-3.7}\textup{(i)--(ii)} holds for $Z_\sigma$, up to $3t_*/2$
in \textup{(ii)}. Since $\|Z(s)\|_\infty\lesssim MT^{-3/2}$, we may apply
\eqref{Eq-3.39} along its characteristics. This gives \eqref{Eq-3.14}--\eqref{Eq-3.17}
for any fixed $m$.

\par\smallskip\noindent\emph{The stationary point.}
For $s>0$, $|x|\leq c_0s$ define $\kappa=\kappa(s,x)$ and
$\Theta=\Theta(s,x,v)$ by
\begin{equation}\label{Eq-3.41}
    \nabla\Omega(\kappa)=-x/s,\qquad
        \Theta=\Omega(\kappa)+\kappa\cdot v.
\end{equation}
The phase $\xi\cdot x+s\nu\Omega(\xi)$ is stationary at $\nu\kappa$.
For a curve with $\dot x_s=v_s$, write $\kappa_s=\kappa(s,x_s)$ and
$\Theta_s=\Theta(s,x_s,v_s)$ as in Lemma~\ref{Lem-3.1}.
By \eqref{Eq-3.41},
$\dot\kappa_s=-s^{-1}(\nabla^2\Omega(\kappa_s))^{-1}(v_s-x_s/s)$
and, wherever $\dot v_s$ exists,
\begin{align}\label{Eq-3.42}
    \dot\Theta_s=-\frac{1}{s}(v_s-x_s/s)\cdot
        (\nabla^2\Omega(\kappa_s))^{-1}(v_s-x_s/s)+\kappa_s\cdot\dot v_s.
\end{align}
Let $a$ be smooth with $a(\nu\kappa)=0$. Denote averages on $[\nu\kappa,\xi]$
by a bar and set $m=\nu(\overline{\nabla^2\Omega})^{-1}\overline{\nabla a}$.
For $\widehat A$ supported in the enlarged ball, at the point $x$,
\begin{equation}\label{Eq-3.43}
    s\,a(D_x)A=m(D_x)\cdot\Gamma_\nu A+i(\operatorname{div}_\xi m)(D_x)A.
\end{equation}

Indeed, Taylor's formula gives $a(\xi)=m(\xi)\cdot(x/s+\nu\nabla\Omega(\xi))$.
Now use $[x_j,m_j(D_x)]=i(\partial_{\xi_j}m_j)(D_x)$ at $x$.

\subsection{Velocity averaging and comparison with free transport}\label{Subsec-3.5}
Let $I\subset I_S$, $S\leq T$. Consider a measurable volume-preserving
flow $z'\mapsto(x_s,v_s)$ on $\mathbb{R}^6$ with $x_s$ absolutely
continuous, $v_s$ continuous and
\[
    \dot x_s=v_s,\qquad S\sup_{z'}[v]_{2,I}\lesssim_*1.
\]
Restrict the labels to a measurable set on which $v_s$ stays in a fixed
ball of radius $O_*(1)$ with arbitrary center. We allow finitely many
additional restrictions
\begin{align}\label{Eq-3.44}
    |v_s-v_*|\lesssim_* a,\qquad
        |x_s+(t_i-s)v_s-x_i|\lesssim_* R_i,\qquad |t_i-s|\sim H_i>0
        \quad(s\in I),
\end{align}
with fixed centers and times. Put
\begin{align*}
    b_*=\min(1,a,\min_i R_i/H_i),\qquad
        d_S(Q)=\min\big(\sqrt{S},Q^{-1/2}(1+Q)^{1/3}\big),
\end{align*}
omitting absent restrictions. At fixed $s,x_s$ the admissible velocities have volume
$O_*(b_*^3)$, so $\|F(s,x_s)\|_{L^2_{s,z'}}\lesssim_* b_*^{3/2}\|F\|_{L^2_{s,x}}$.
Time integration improves this bound at high frequencies.

\bookmark[level=3,dest=theorem.3.8]{Lemma 3.8. Velocity averaging}
\begin{lemma}[Velocity averaging]\label{Lem-3.8}
\textup{(i)} Suppose $\operatorname{supp}\widehat F_Q(s)\subset\{q\sim Q\}$
and $\sup_{z'}\|a_\cdot(z')\|_{V^2(I)}\lesssim_*1$. Then
\begin{align}
    \big\|\operatorname{Var}_I\big(a_s(z') F_Q(s,x_s)\big)\big\|_{L^2_{z'}}
        &\lesssim_* b_*\log^2(2+Q)d_S(Q)\|F_Q\|_{L^2_{s,x}(I)}. \label{Eq-3.45}
\end{align}
For every measurable $u=u(s,z')$,
\begin{align}
    \Big\|\mathbf{1}_{\{q\sim Q\}}\int e^{-i\xi\cdot x_s}u(s,z')\,d z'\Big\|_{L^2_{s,\xi}(I)}
        &\lesssim_* b_*\log(2+Q)d_S(Q)
        \big\|\|u(\cdot,z')\|_{V^2(I)}\big\|_{L^2_{z'}}. \label{Eq-3.46}
\end{align}
We interpret \eqref{Eq-3.46} by duality if necessary.
At $Q=S^{-1}$ both bounds hold on the low-frequency ball.

\textup{(ii)} For free transport assume that the constants in the spatial bounds
of \eqref{Eq-3.44} are independent of the scales. Suppose the velocity projection of the label set
has cross-sectional area at most $Cb^2$ in every plane normal to $\xi$, $q\sim Q$.
For $\operatorname{supp}\widehat F_Q(s)\subset\{q\sim Q\}$,
\[
    \left\|\int_I F_Q(s,x_s)\,d s\right\|_{L^2_{z'}}
        \leq C Q^{-1/2}\min\{b,\min_i R_i/H_i\}\|F_Q\|_{L^2_{s,x}(I)}.
\]
The adjoint in \eqref{Eq-3.46} for $u=u(z')$ satisfies the same bound
from $L^2_{z'}$ to $L^2_{s,\xi}(I)$. Both constants are independent
of the enclosing velocity ball.
\end{lemma}
\begin{proof}
The volume bound and Cauchy--Schwarz in $s$ give $C_*b_*^{3/2}\sqrt S$
for both operators in \textup{(i)}. This suffices on the low-frequency ball.

\medskip
\noindent\textit{Step 1. Free transport.}
Write $x_s=y+(s-t_i)v$. Take $t_i=0$ if there is no spatial restriction.
The induced measure is dominated by $d y\,d v$. By duality take $g$ supported on these lines.
For $v=\tau\mathbf{n}+v_\perp$, $v_\perp\perp\mathbf{n}$, Plancherel in $s$
and Cauchy--Schwarz in $v_\perp$ give
\begin{align*}
    \int_{\mathbb{R}}\left|\int e^{-i(s-t_i)\xi\cdot v}
        \widehat g(\xi,v)\,d v\right|^2\,d s
        &=\frac{2\pi}{q}\int_{\mathbb{R}}\left|\int_{\mathbf{n}^\perp}
              \widehat g(\xi,\tau\mathbf{n}+v_\perp)\,d v_\perp\right|^2\,d\tau\\
        &\lesssim \frac{b^2}{Q}\int|\widehat g(\xi,v)|^2\,d v.
\end{align*}
Integrating in $\xi$ gives $CbQ^{-1/2}$. If $|y-x_i|\lesssim R_i$,
set $\eta=(s-t_i)\xi$. On either side of $t_i$,
\[
    d \xi\,d s=q|\eta|^{-2}\,d q\,d \eta
       \lesssim (QH_i^2)^{-1}\,d q\,d \eta.
\]
At fixed $\eta$ apply Plancherel in $q$ and Cauchy--Schwarz on
transverse $y$-disks of radius $CR_i$. Integration in $\eta$ gives
$CR_i/(H_i\sqrt Q)$, proving \textup{(ii)}.

\medskip
\noindent\textit{Step 2. The perturbed flow.}
For each label bisect $I$ until $Q|J|[v]_{2,J}\leq1$. At depth $m\geq1$
the distinct parents are disjoint and fail this test. Hence the number
$N_m(z')$ of stopping intervals at depth $m$ satisfies
\[
    N_m(z')\lesssim\min\{2^m,2^{-2m}Q^2S^2[v]_{2,I}^2\}.
\]
For $J=[b,c]$ use $(x_b,v_b)$ as labels. The line $x_b+(s-b)v_b$
inherits \eqref{Eq-3.44} at $b$. With $e_s=x_s-x_b-(s-b)v_b$,
\begin{align*}
    Q\sup_J|e_s|+Q|J|\sup_J|\dot e_s|&\leq2,\\
    e^{i\xi\cdot e_s}&=1+\int_b^s i\xi\cdot\dot e_r\,e^{i\xi\cdot e_r}\,d r.
\end{align*}
Expand in $\xi/Q$ on $q\leq CQ$. The absolute sum of the coefficients
of the integrand is bounded by
$CQ|\dot e_r|\exp(CQ|e_r|)\lesssim|J|^{-1}$.
Apply Step~1 on $[r,c]$ and integrate in $r$.

At each depth use Cauchy--Schwarz for each label, then sum the
squares over disjoint $J$. Splitting at
$2^m\sim(1+QS\sup_{z'}[v]_{2,I})^{2/3}$ gives
\[
    1+\sum_{m\geq1}\sup_{z'}N_m(z')^{1/2}
        \lesssim_* (1+Q)^{1/3}.
\]
Combining this with the volume bound yields
\[
    \left\|\int_I F_Q(s,x_s)\,d s\right\|_{L^2_{z'}}
        \lesssim_* b_*d_S(Q)\|F_Q\|_{L^2_{s,x}(I)}.
\]

\medskip
\noindent\textit{Step 3. Variation and duality.}
Bisect $I$ down to mesh $h=(2T)^{-20}(1+Q)^{-2}$. Apart from two
end pieces, each test interval is a union of at most two maximal dyadic
intervals per level. Sum the squares over each level before taking the
supremum. By Step~2,
\begin{align*}
    \|\operatorname{Var}_I(F_Q(s,x_s))\|_{L^2_{z'}}
       &\lesssim_* b_*\log(2+Q)d_S(Q)\|F_Q\|_{L^2_{s,x}}
          +\sqrt h\,\|F_Q(s,x_s)\|_{L^2_{s,z'}} .
\end{align*}
The end pieces give the last term. Apply \eqref{Eq-3.1} with the same
mesh and use the volume bound to get \eqref{Eq-3.45}.

For \eqref{Eq-3.46} pair with $F_Q$ and freeze $u$ at left endpoints.
Each refinement pairs increments of $u$ on left halves with integrals
of $F_Q$ on right halves. Cauchy--Schwarz, $V^2$ and Step~2 bound each
level by $C_* b_*d_S(Q)\|F_Q\|_2\big\|\|u\|_{V^2(I)}\big\|_2$.
The mesh error is bounded by
$\sqrt h\,\|F_Q(s,x_s)\|_{L^2_{s,z'}}\big\|\|u\|_{V^2(I)}\big\|_2$.
There are $O_*(\log(2+Q))$ levels.
\end{proof}

\par\smallskip\noindent\emph{Velocity-dependent functions.}
Cut off $F$ to a slightly larger velocity ball and set
\begin{align}\label{Eq-3.47}
    \mathcal{T}_I(F)=\sum_{|j|\leq 8}\left(T^{-8}\|\partial_v^j F\|_2+
        \sum_{Q\geq S^{-1}}\log^2(2+Q)d_S(Q)
        \|\partial_v^jP_QF\|_2\right).
\end{align}
All norms are in $L^2_{s,x,v}(I)$, with the low frequencies included
at $Q=S^{-1}$. For $F$ independent of $v$ omit $v$ and its derivatives.

Let $a_s$ be as in Lemma~\ref{Lem-3.8} and $w_s$ lie in the prescribed
ball with $[w]_{2,I}\lesssim_*1$. Set $A_s=a_s(z')F(s,x_s,w_s)$, using
the continuous representative in $v$ for a.e. $(s,x)$. Then
\begin{align}\label{Eq-3.48}
    \Big\|\operatorname{Var}_I(A)+T^{-10}\|A\|_{L^2(I)}\Big\|_{L^2_{z'}}
        \lesssim_* b_*\,\mathcal{T}_I(F).
\end{align}
Moreover, $\sum_J\mathcal{T}_J(F)^2\leq m\mathcal{T}_I(F)^2$ for
subintervals of overlap at most $m$, by Minkowski's inequality.

Expand $F$ in $v$ on a larger box of side $\geq1$. Eight integrations
by parts give $\langle l\rangle^{-8}$ on each band. The $l$th exponential
at $w_s$ times $a_s$ costs $O_*(\langle l\rangle)$ in $V^2$.
Apply \eqref{Eq-3.45} and the volume bound and sum
$\langle l\rangle^{-7}$ over $\mathbb{Z}^3$. Volume preservation
identifies the limit in $L^2_{s,z'}$, and Cauchy--Schwarz gives
convergence of the primitives in $L^2_{z'}(V^2_s)$.

\par\smallskip\noindent\emph{Velocity averages of the waves.}
Suppose $v_s$ is absolutely continuous, $|v_s|\leq C\ell_T$
and $|\dot v_s|\lesssim_* S^{-3/2}$. For $F\in H^1(I;L^2_x)$ set
\[
    m=(1-\widetilde{\chi}_\nu)/d_\nu,\quad G=(1-d_\nu m)F,\quad
        u_s=(mF)(s,x_s,v_s),\qquad A_s=a_s(z')F(s,x_s).
\]
Here $m$ acts in $x$ at fixed $v$, with the enclosing cutoff on $m$
and a smooth compactly supported extension of $\lambda_\nu$. Then
\begin{align}
    &\Big\|[u]_{2,I}+\|u\|_{L^2(I)}
        +\operatorname{Var}_I(A)+T^{-10}\|A\|_{L^2(I)}\Big\|_{L^2_{z'}} \nonumber\\
    &\qquad\lesssim_* b_*^{3/2}\big(\|F\|_2+\sqrt{S}\|(\partial_s-\lambda_\nu)F\|_2\big)
        + b_*\,\mathcal{T}_I(G). \label{Eq-3.49}
\end{align}
In $\mathcal{T}_I(G)$ insert a cutoff equal to one on the prescribed
velocities, supported in $|v|\leq2C\ell_T$, with derivatives through
order eight of size $O_*(1)$. Then $\mathcal{T}_I(G)\lesssim_*\|F\|_2$.
For $\widehat F$ supported in the pole ball, $G=\widetilde\chi_\nu F$.

To prove \eqref{Eq-3.49}, use $d_\nu=\lambda_\nu+i\xi\cdot v$. Along the flow,
\begin{align*}
    \dot u_s&=F-G+m(\partial_s-\lambda_\nu)F+
        \dot v_s\cdot\nabla_v(mF).
\end{align*}
The multipliers and their fixed velocity derivatives are $O_*(1)$
by Section~\ref{Subsec-2.3}. Plancherel, Sobolev embedding in $v$
and the volume bound give
\begin{align*}
    &\|(u,\dot u,F-G)\|_{L^2_{s,z'}}
        +\|\dot u-(F-G)\|_{L^2_{z'}L^1_s}\\
    &\qquad\lesssim_* b_*^{3/2}
        \big(\|F\|_2+\sqrt S\|(\partial_s-\lambda_\nu)F\|_2\big).
\end{align*}
By \eqref{Eq-3.1a},
\[
    [u]_{2,I}^2\lesssim\|u\|_{L^2(I)}\|\dot u\|_{L^2(I)},\qquad
    \operatorname{Var}_I(F-G)\leq[u]_{2,I}
        +\|\dot u-(F-G)\|_{L^1(I)}.
\]
Apply \eqref{Eq-3.1} with $h=T^{-20}$ to insert $a_s$, and
\eqref{Eq-3.48} to $G$. Finally, $G=0$ for $q\ll1/\ell_T$ on the
velocity support. Hence
\[
    \mathcal{T}_I(G)\lesssim_*
        \Big(T^{-8}+\sum_{Q\gtrsim1/\ell_T}\log^2(2+Q)d_S(Q)\Big)\|F\|_2
        \lesssim_*\|F\|_2.
\]

\par\smallskip\noindent\emph{Comparison with free transport.}
By \eqref{Eq-2.2} and \eqref{Eq-2.5}, $h_*=\mathcal{R}[\mu v\cdot E]$,
where we set
\begin{align}\label{Eq-3.50}
    \mathcal{R}[G]=(\mathcal{U}_E-\mathcal{U}_0)*G,\qquad
        \widehat{\mathcal{O}_a g}(\xi)=\int a(\xi,v)\widehat{g}(\xi,v)\,d v.
\end{align}
Assume $a$ is supported in $q\sim Q$ (or in the low-frequency ball
for $Q=T^{-1}$) and satisfies
\begin{align*}
    |(Q\partial_\xi)^i\partial_v^j a|\leq C\langle v\rangle^{m_0},
        \qquad |i|\leq 10,\quad |j|\leq 2.
\end{align*}
For $m\geq 0$ define
\begin{align*}
    \mathcal{N}_{D,m}(G)=\sum_{|j|\leq12}
        \|\langle v\rangle^m(1,x/D)\partial_v^jG\|_{L^2_{s,v}(I_D;H^{0.9}_x)}.
\end{align*}

\bookmark[level=3,dest=theorem.3.9]{Proposition 3.9. Comparison with free transport}
\begin{proposition}[Comparison with free transport]\label{Prop-3.9}
Suppose $\operatorname{supp}_s G\subset I_D$ and $D\leq T$.
For $a$ as above and $m>m_0+5/2$ with $m\geq0$,
\begin{align}\label{Eq-3.51}
    |\mathcal{O}_a\mathcal{R}[G]|_T
        \lesssim_* \min(\sqrt{T},Q^{-1/2}+Q^{-1/7})\frac{D}{T}\mathcal{N}_{D,m}(G).
\end{align}
For $G=\delta_0G_{\mathrm{in}}$ take $D=1$ and replace
$\mathcal{N}_{D,m}(G)$ in \eqref{Eq-3.51} by
$\|\langle v\rangle^m\langle x\rangle G_{\mathrm{in}}\|_2$.

If $0<\omega<1$ and $|v|^2\leq2(1-\omega)\log D$ on
$\operatorname{supp}G$, then
\begin{align}\label{Eq-3.52}
    |\mathcal{O}_a\mathcal{R}[G]|_T
        \lesssim_*(1+d_T(Q))\frac{D}{T} D^{-2\delta}\mathcal{N}_{D,m}(G),
\end{align}
where the implicit constant may also depend on $\omega$.
\end{proposition}
\begin{proof}
At $b=\sup I_T$ use labels $(y,w)=(X_b-bV_b,V_b)$. Write
\[
    X_s=y+sw+e_s,\qquad V_s=w+d_s,\qquad p_s=e_s-sd_s.
\]
On each $I_L$ up to $b$, \eqref{Eq-3.18}, \eqref{Eq-3.11} and $\dot e=d$ give
\begin{align*}
    \sup|e|+\operatorname{TV}e+L\|d\|_{V^2}+\|p\|_{V^2}\lesssim M.
\end{align*}
Localize $G$ smoothly to unit velocity cubes centered at $k\in\mathbb{Z}^3$.
For either flow $w$ stays in an enlarged cube. Cauchy--Schwarz absorbs the
symbol and weight factor $\langle k\rangle^{m_0+1}$ since
$\sum_k\langle k\rangle^{2(m_0+1-m)}<\infty$.
On each enlarged cube we write $a$ for
$\langle k\rangle^{-m_0}a$ and suppress a factor
$\langle k\rangle$ in the weighted source estimates below.

\medskip
\noindent\textit{Step 1. The velocity average on $I_T$.}
For $u(t,y,w)$ supported in one enlarged cube, both flows satisfy
\begin{align}\tag{\ref*{Eq-3.52}a}\label{Eq-3.52a}
    \left\|\iint e^{-i\xi\cdot X_t}a(\xi,V_t)u(t,y,w)\,d y\,d w
        \right\|_{L^2_{t,\xi}}
        \lesssim_*\log(2+Q)d_T(Q)\frac{D}{T}
        \big\|\langle y/D\rangle\|u\|_{V^2(I_T)}\big\|_{L^2_{y,w}}.
\end{align}
Expand $a$ in $\xi/Q$ with a smooth enclosing cutoff.
The coefficients at $V_t$ are summable in $V^2$. For $T>1$ and
$|y|\lesssim R$, $R\geq D$, use $|X_t-tV_t|\lesssim R$ in \eqref{Eq-3.46}.
Summing over shells gives
\[
    \sum_{R\geq D}(D/R)\min\{1,R/T\}
        \lesssim (D/T)(1+\log(T/D)).
\]
When $T=1$ we use only the velocity restriction. For $Q\leq T^{-1}$,
including the low-frequency ball, integrate the volume bound over $I_T$. For $G=\delta_0G_{\mathrm{in}}$ apply \eqref{Eq-3.52a}
with $D=1$, $\langle y\rangle\lesssim\langle X_0\rangle$.

\medskip
\noindent\textit{Step 2. The source on $I_D$.}
Fix $I\subset I_D$, $J\subset I_T$ with $\sup I\leq\inf J$.
Fourier expansion on the enlarged velocity cube reduces $G$ to
$b(v)F(s,x)$ with $\|b\|_{C^6}\leq1$. Twelve derivatives suffice
for summability. Put $N_I=\|(1,x/D)F\|_{L^2_s(I;H^{0.9}_x)}$ and
\[
    U_E(y,w)=\int_I b(V_s)F(s,X_s)\,d s,\qquad
        U(y,w)=\int_I b(w)F(s,y+sw)\,d s.
\]
For frequencies above a smooth cutoff at $P_0\geq1$, \eqref{Eq-3.45} gives
\begin{align*}
    \|\langle y/D\rangle(U_E,U)\|_2
        &\lesssim_* P_0^{-0.9} N_I
            \sum_{P\geq P_0}\log^2(2+P)P^{-1/6}
        \lesssim_* P_0^{-0.9}N_I .
\end{align*}
For the weight use $y=X_s-sw-e_s$. Commuting $x/D$ through the cutoff
costs $C/(DP_0)$ on the transition annulus. The other coefficients
are bounded in $V^2$. Apply \eqref{Eq-3.52a} separately to $U_E,U$.

For frequencies below $P_0$, $D^{-1}\leq P_0\leq1$, the volume-preserving map
\[
    (y,w)\mapsto(X_t-tV_t,V_t)=(y+p_t,w+d_t)
\]
puts both averages on the $E$ flow with input
\[
    u(t,y,w)=(U_E-U)(y,w)+U(y,w)-U(y+p_t,w+d_t).
\]
We estimate the two differences separately to obtain
\begin{align*}
    \big\|\langle y/D\rangle\|u\|_{V^2(J)}\big\|_{L^2_{y,w}}
        \lesssim_* (D^{-1/2}+\sqrt{P_0})N_I.
\end{align*}
For $b(V_s)-b(w)$, volume preservation and $|d_s|\lesssim M/D$
give $CD^{-1/2}N_I$. On $P\lesssim P_0$, expand $e^{i\xi\cdot e_s}-1$
in $\xi/P$. Since $\dot e=d$, the coefficients satisfy
\[
    \sum_j\left(\|c_j\|_\infty+\int_I\|\dot c_j(s)\|_\infty\,d s\right)
        \lesssim P.
\]
Write each coefficient as its initial value plus the integral of its
derivative. Lemma~\ref{Lem-3.8}\textup{(ii)} on the resulting intervals
gives $\sum_{P\lesssim P_0}PP^{-1/2}\lesssim\sqrt{P_0}$.
For the weight form $xF_{\mathrm{low}}/D$ before separating annuli.
The commutator costs $(DP_0)^{-1}\leq1$. Treat $sw/D$ similarly and
use $O(D^{-1/2}N_I)$ for $e_s/D$.

For the other difference write
\[
    U(y+p_t,w+d_t)-U(y,w)
        =\int_0^1(p_t,Td_t)\cdot
            (\nabla_y,T^{-1}\nabla_w)U(y+\tau p_t,w+\tau d_t)\,d\tau .
\]
A phase derivative costs $P$ in the free estimate. Direct integration costs
$\sqrt D/T$ on $b$ and $\sqrt D/D$ on the weight. Since $P_0\leq1$ we may
differentiate four more times in $(y,Tw)$. Sobolev embedding on unit boxes
in these variables and integration in the centers give
\begin{align*}
    \left\|\langle y/D\rangle
        \sup_{|p|+T|d|\leq C}
        |(\nabla_y,T^{-1}\nabla_w)U(y+p,w+d)|\right\|_2
        \lesssim_* (D^{-1/2}+\sqrt{P_0})N_I.
\end{align*}
Apply the segment formula between any two times and use
$\|(p_t,Td_t)\|_{V^2(J)}\lesssim M$.
Taking $P_0=1$ in both estimates and applying \eqref{Eq-3.52a} gives
\eqref{Eq-3.51} on $I\times J$, up to the logarithm in Step~1.

\medskip
\noindent\textit{Step 3. Smaller velocities.}
Set $P_\pm=D^{\pm20\delta}$. For $Q>P_+$ use $Q^{-1/7}\leq D^{-20\delta/7}$
in Step~1 after absorbing the logarithms. The gains in Step~2 are
\[
    P_+^{-0.9}=D^{-18\delta}\quad(P>P_+),\qquad
    \sqrt{P_-}=D^{-10\delta}\quad(P<P_-).
\]
For $P_-\leq P\leq P_+$ and $Q\leq P_+$ expand
\[
    b(V_s)e^{i\ell\cdot e_s},\qquad a(\xi,V_t)e^{-i\xi\cdot e_t}
\]
in $\ell/P$ and $\xi/Q$ before composition.
On the enlarged velocity cubes, \eqref{Eq-3.18} holds with the
improved bound for $\omega/2$ when $D$ is large. Since $\dot e=d$ and
$\int_D^b\|E(s)\|_\infty\,d s\lesssim MD^{-1/2}$, each difference $c$
from the free coefficient satisfies
\[
    \|c\|_\infty+\int_D^b\|\dot c\|_\infty\,d s
    \lesssim_*(P+Q)D^{-\eta_0}+D^{-1/2}\lesssim_*D^{-80\delta}.
\]
The same holds through six scaled frequency derivatives. The harmonics
are thus summable with one power of the index, with bound $O_*(1)$
before subtraction.

At the source use Lemma~\ref{Lem-3.8}\textup{(ii)} with
$P^{-1/2}\leq D^{10\delta}$. Translation by mode $j$ costs
$C(1+|j|/(DP))$ in the weight. Apply \eqref{Eq-3.52a} on free lines at
the output, keeping the time-dependent coefficients in $u$.
The output harmonics have modulus one and factor out of the integral.
One factor gains $D^{-80\delta}$ in each difference of products.
This proves \eqref{Eq-3.52} on $I\times J$.

\medskip
\noindent\textit{Step 4. Summing the rectangles.}
Bisect $[0,2T]$ to mesh $h=(2T)^{-20}(1+Q)^{-2}$.
Intersect left halves with $I_D$ and right halves with $I_T$.
Disjointness in each variable allows square summation at each level.
Volume preservation and weighted Cauchy--Schwarz in $v$ bound the diagonal
strip by $Ch\mathcal{N}_{D,m}(G)$. Sum over $O_*(\log(2+Q))$ levels.
Since $Q^{-1/6}\log^2(2+Q)\lesssim Q^{-1/7}$ for $Q\geq1$ and the logarithm
is bounded for $Q\leq1$, we obtain \eqref{Eq-3.51} and \eqref{Eq-3.52}.
\end{proof}

\section{The regular field and the wave amplitudes}\label{Sec-4}
We improve (\rowref{I})--(\rowref{IV}) of \eqref{Eq-2.25} using the two identities
\[
    h_*=(\mathcal{U}_E-\mathcal{U}_0)*(\mu v\cdot E)
       =-\mathcal{U}_0*\operatorname{div}_v(Eh).
\]
We use the divergence for pointwise bounds and compare the flows in
$L^2$. Throughout this section $d=1/2-\delta$ and $\zeta=10^{-8}$.

\subsection{Pointwise estimates}\label{Subsec-4.1}
A velocity derivative of the free transport kernel costs $t-s$.
To remove the leading oscillations from the velocity divergence, let
$p$ be a smooth vector field with $\|\nabla_v p\|_\infty\leq1/2$ and set
\begin{equation}\label{Eq-4.1}
    \begin{aligned}
        w&=v-p(s,x,v), & v&=\mathcal{V}(s,x,w), & J&=\det\partial_w \mathcal{V},\\
        H&=E-\mathcal{D}_E p, & H^0&=E-\mathcal{D}_0 p, & a^\sharp(s,x,w)&=a(s,x,\mathcal{V}).
    \end{aligned}
\end{equation}
In the variables $(x,w)$ we have
\[
    \dot x=w+p^\sharp,\qquad \dot w=H^\sharp,\qquad d v=J\,d w.
\]
Thus, for any smooth $a$,
\begin{align}
    (\partial_s+w\cdot\nabla_x)(Ja^\sharp)
        &=J(\mathcal{D}_Ea)^\sharp-\operatorname{div}_x(p^\sharp Ja^\sharp) \nonumber\\
        &\quad-\operatorname{div}_w(H^\sharp Ja^\sharp). \label{Eq-4.2}
\end{align}
We shall also use \eqref{Eq-2.2} in the form
\begin{equation}\label{Eq-4.3}
    \mathcal{D}_E(h-\mu v\cdot p)=\mu v\cdot H^0-E\cdot\nabla_v(\mu v\cdot p).
\end{equation}

Away from resonance, $F_\nu U_\nu$ is an approximate primitive of $U_\nu$
along free trajectories by \eqref{Eq-2.9} and \eqref{Eq-2.14}.
For $Z_{\nu,T}$ we divide by $d_\nu$ down to $|\theta_\nu|\sim a_T$,
where $a_T=T^{-b_0}$ and $b_0=0.262$. By \eqref{Eq-3.42}, a particle
spends at most $C_*Ta_T$ in this layer near the stationary point.

\bookmark[level=3,dest=theorem.4.1]{Proposition 4.1. The regular field and the resonant source}
\begin{proposition}[The regular field and the resonant source]\label{Prop-4.1}
For dyadic $T\geq1$ and $\sigma=\pm1$,
\begin{align}
    \|(E^{\mathrm{reg}},\nabla E^{\mathrm{reg}},C_\sigma)\|_{\infty,\infty}&\lesssim M T^{-1.51}, \nonumber\\
    \|C_\sigma\|_{1,\infty}+\sum_{i=0}^{n_0}\|\nabla^i E^{\mathrm{reg}}\|_{1,\infty}&\lesssim M T^{-1-2\eta_0}. \label{Eq-4.4}
\end{align}
Moreover, for $2\leq n\leq n_0$,
\begin{align}\label{Eq-4.5}
    \sum_{i=1}^n|\nabla^i E^{\mathrm{reg}}|_T\lesssim_n M T^{-1/2-0.001/n}.
\end{align}
\end{proposition}
\begin{proof}
We start with \eqref{Eq-4.5}. For \eqref{Eq-4.4}, we use
\eqref{Eq-4.3} at the earlier interaction and \eqref{Eq-4.2} at the later one.

\medskip
\noindent\textit{Step 1. High spatial derivatives.}
We argue by induction on $1\leq j\leq n_0$. For $Q\geq2$,
\[
    |P_Q\nabla^j E^{\mathrm{reg}}|_T\lesssim |P_Q\nabla^{j-1}\rho|_T,
    \qquad P_Qh_p=0,\qquad
    h-h_p=\mathcal{U}_E*(\delta_0\widetilde h(0)+G).
\]
By Proposition~\ref{Prop-3.3}, in particle labels $z$ the differentiated
source integral is a sum over $U\leq T$ of terms
\[
    c_t(z)\int_{I_U\cap[0,t]} b_s(z)\widetilde{G}(s,X_s,V_s)\,d s,\qquad
        \widetilde{G}=U^{-|l|}\partial_x^\alpha\partial_v^lG,\quad |\alpha|+|l|<j.
\]
Here $\|c\|_{V^2(I_T)}+\|b\|_{V^2(I_U)}\lesssim1$.
Each velocity derivative gains $U^{-1}$ by \eqref{Eq-3.19}.
On a velocity cube of side four centered at $v_0$,
\begin{align*}
    \mathcal{T}_{I_U}(\widetilde{G})\lesssim_\iota M e^{-c_\iota|v_0|^2}U^{-1/2+\iota}
\end{align*}
for all small $\iota>0$. Indeed, in \eqref{Eq-2.21} the extra velocity
derivatives in \eqref{Eq-3.47} act only on the explicit velocity factors.
At most $j-1$ derivatives fall on $E^{\mathrm{reg}}$.
By (\rowref{III}), \eqref{Eq-2.26} and \eqref{Eq-3.34},
\begin{align*}
    \sum_{1/U\leq Q\leq 1}d_U(Q)|P_Q(E^{\mathrm{reg}},B_\nu,C_\nu)|_U
        \lesssim M U^{-1+\delta}.
\end{align*}
For $Q>1$ use induction and $\sum_{Q>1}Q^{-1/6}\log^2(2+Q)<\infty$.
By \eqref{Eq-3.9}--\eqref{Eq-3.10} and (\rowref{V}), the product
$E\cdot\nabla_v h_p$ costs $CM^2/U$ in $L^2_{s,x}$ apart from the Gaussian.
Put differentiated $E^{\mathrm{reg}}$ in $L^2_{s,x}$ and the wave in
$L^\infty_{s,x}$. Summing costs at most $C\sqrt U$.

On $\operatorname{supp}\chi_\nu$, $q^{-1}\lesssim\langle v_0\rangle$.
By \eqref{Eq-2.11} the differentiated coefficient of $U_\nu$ is
$O_\iota(e^{-c_\iota |v_0|^2}\gamma^{1-\iota/2})$, and
\eqref{Eq-3.32}--\eqref{Eq-3.33} give
\begin{align*}
    |\gamma^{1-\iota/2}U_\nu|_U
        &\leq |\gamma U_\nu|_U^{1-\iota/2}|U_\nu|_U^{\iota/2}
        \lesssim M U^{-1/2+\iota/2}.
\end{align*}
The Gaussian absorbs the remaining powers of $\langle v_0\rangle$.

Set $b=\sup I_T$, $y=X_b-bV_b$. Localize $V_b$ to unit cubes.
Use \eqref{Eq-3.48} at the source and \eqref{Eq-3.46} at the output,
extending the primitive constantly past $I_U$. For $T\geq2$ take
$t_i=x_i=0$ in \eqref{Eq-3.44}. On $|y|\leq R_0=C_\iota\langle v_0\rangle U^{1+\iota}$
we gain $R_0/T$. On $|y|\sim R>R_0$ we gain $R/T$ and $|X_s|\gtrsim R$
on $I_U$. By \eqref{Eq-3.26}, \eqref{Eq-3.28} and Section~\ref{Subsec-2.3},
the primitive on this shell is $O_\iota(Me^{-c|v_0|^2}UR^{-3/2+\iota})$
in $L^2_z(V^2_t)$. For $\widetilde h(0)=-h_p(0)$ take $U=1$.
Summing in $R,v_0$ gives, apart from the frequency factor,
\[
    C_*M T^{-1}\left(U^{1+\iota}U^{-1/2+\iota}
        +U\sum_{R\gtrsim U} R^{-1/2+\iota}\right)
       \lesssim_* M T^{-1}U^{1/2+2\iota}.
\]
Omit the restriction on $y$ for $T=1$. By \eqref{Eq-3.21} the
contribution of $g$ is $O(MT^{-1}Q^{-1})$. Summing in $U$ gives
\[
    |P_Q\nabla^j E^{\mathrm{reg}}|_T\lesssim_* MT^{-1/2}Q^{-1/6}\log(2+Q).
\]
Use (\rowref{III}) below $Q_j=\max(2,T^{0.02/j})$. Then
\begin{align*}
    |\nabla^j E^{\mathrm{reg}}|_T
        &\lesssim_j M T^{-1+\delta}Q_j^{j-1}
            + C_{*,j} M T^{-1/2}Q_j^{-1/6}\log(2+Q_j)\\
        &\lesssim_j M T^{-1/2-0.001/j},
\end{align*}
since we can take the total loss smaller than $(0.02/6-0.001)/n_0$.
This proves \eqref{Eq-4.5}.

\medskip
\noindent\textit{Step 2. The change of velocity.}
Put
\begin{align}\tag{\ref*{Eq-4.5}a}\label{Eq-4.5a}
    \chi_{\sigma,T}=\chi_\sigma\chi(\theta_\sigma/a_T),\qquad
        F_{\sigma,T}=(\chi_\sigma-\chi_{\sigma,T})/d_\sigma.
\end{align}
On $I^+=[T/8,8T]\cap[0,3t_*/2]$ take
$A=Z_{\sigma,T}$ or $T^{1.49}L_{\sigma,T}$ as in Section~\ref{Subsec-3.4}.
Let $m=\chi_{\sigma,T}$ with $a=a_T$, or
$m=\chi_\sigma\psi(\theta_\sigma/a)a/d_\sigma$ with $a_T\lesssim a\lesssim 1$
and $\psi$ a smooth annular cutoff. For $|v|\leq C\ell_T$,
\begin{align}
    |\partial_x^i\partial_v^j m(D_x,v)A(s,x)|
        &\lesssim_* M T^{-3/2}a^{-|j|}, \nonumber\\
    \mathcal{I}_{I^+}\big(\partial_x^i[\chi_{\sigma,T}(D_x,\dot x_s)
        Z_{\sigma,T}](s,x_s)\big)&\lesssim_i M/(T\ell_T). \tag{\ref*{Eq-4.5}b}\label{Eq-4.5b}
\end{align}
Here $|\dot x_s|\leq C\ell_T$ and $|\ddot x_s|\leq CT^{-1.4}$.
The first bound improves to $C_{N,i,j}M(T+|x|)^{-N}$ if
$|x+s\sigma\nabla\Omega(\xi)|\geq T^{2/3}$ on the Fourier support
of the integrand.

By Step~2 of Proposition~\ref{Prop-3.7}, at fixed $|\ell|\leq T^{-1/2}$
the extra multiplier for $T^{1.49}L_{\sigma,T}$ satisfies
\[
    T^{1.49}\big|\partial_\xi^k\big(\gamma(\xi)-\gamma(\xi-\ell)\big)\big|
        \lesssim_k T^{-0.01+\zeta}.
\]
On the divided annulus $q^{-1}\lesssim\ell_T$ and $|d_\sigma|\gtrsim a$. Hence
\begin{align*}
    a^{|j|}|\partial_\xi^l\partial_v^j m|
        \lesssim_{j,l}\ell_T^{C_{jl}} T^{b_0|l|}.
\end{align*}
Apply Lemma~\ref{Lem-3.1} with singularity at $\ell$ and integrate
against $|p_T(\ell)|$. Use \eqref{Eq-3.5}--\eqref{Eq-3.6} for the amplitude.
For the second bound $|\chi_{\sigma,T}|\leq1$, each frequency derivative
costs $CT^{0.27}$ and differentiation through $\dot x_s$ costs
$CT^{-1.4+0.27}$, integrable on $I^+$.
Away from the stationary point each integration by parts gains
$CT^{-0.15}\langle x/T\rangle^{-1}$ by \eqref{Eq-3.39}, since $2/3-\beta>0.15$.

Fix a large $C_{\mathrm{v}}$ and let $\vartheta_{\mathrm{v}}$ be a smooth cutoff
to $s\geq 1$, $|v|\leq 2C_{\mathrm{v}}\ell_s$, equal to one for $s\geq 2$,
$|v|\leq C_{\mathrm{v}}\ell_s$, with derivatives of orders $j,l$ bounded by
$C_{jl}(1+s)^{-j}\ell_s^{-l}$. With the multipliers in \eqref{Eq-4.5a}, take $p=p_{\mathrm{loc}}$
in \eqref{Eq-4.1}, where
\begin{align}
    p_{\mathrm{loc}}&=\vartheta_{\mathrm{v}}\sum_\nu\Big(F_\nu U_\nu+
          \sum_L\alpha_L F_{\nu,L}Z_{\nu,L}\Big), \nonumber\\
    H_2&=-\sum_{\nu,L}\partial_s(\vartheta_{\mathrm{v}}\alpha_L)
        F_{\nu,L}Z_{\nu,L}, \tag{\ref*{Eq-4.5}c}\label{Eq-4.5c}\\
    H_3&=\vartheta_{\mathrm{v}}\sum_{\nu,L}\alpha_L\chi_{\nu,L}Z_{\nu,L},
    \qquad H_1=H-H_2-H_3. \nonumber
\end{align}
The terms with opposite signs are conjugate, so $p_{\mathrm{loc}}$ is real.
Fix $2\leq n\leq n_0$. For $0\leq i\leq n$ let
\[
    \omega_i=\tfrac16(1-i/n),\qquad
        R_i(s)=\sum_{j=1}^i\|\nabla^j E^{\mathrm{reg}}(s)\|_\infty.
\]
In particular $R_0=0$ and $\int_{I_S}R_i\,d s\lesssim M/S$.
Below, $m\geq 0$ and the number of velocity
derivatives of a coefficient are arbitrary and fixed.
On $I_S$,
\begin{align}
    |\partial_x^i\partial_v^l p_{\mathrm{loc}}|&\lesssim_* M S^{-3/2+(l+1)b_0}, \nonumber\\
    |\partial_x^i\partial_w^l(\mathcal{V}-w)|
         +S^{-b_0}|\partial_x^i\partial_w^l(J-1)|
         &\lesssim_* M S^{-3/2+(l+1)b_0}. \tag{\ref*{Eq-4.5}d}\label{Eq-4.5d}
\end{align}
For $F_\nu U_\nu$ use Section~\ref{Subsec-2.3}, \eqref{Eq-3.10}
and (\rowref{V}). For $F_{\nu,L}Z_{\nu,L}$ decompose $\theta_\nu$
dyadically and use \eqref{Eq-4.5b}. Each division or velocity derivative
costs $S^{b_0}$. In $(x,S^{b_0}v)$ the map differs from the identity
by $O_*(MS^{-3/2+2b_0})$ with derivatives. Inversion gives
\eqref{Eq-4.5d} and the hypotheses of Lemma~\ref{Lem-3.6}.
On the second sum $\mu(v)\lesssim S^{-1+\zeta}$ by \eqref{Eq-2.11} and
Proposition~\ref{Prop-3.7}. Since $\mu(\mathcal{V})\sim\mu(w)$,
\[
    \mu(w)^{0.7}|\partial_x^i\partial_w^l(\mathcal{V}-w,J-1)|
        \lesssim_* M S^{-3/2+b_0 l}.
\]

\medskip
\noindent\textit{Step 3. Bounds for the transformed force.}
Put $A=(H_1,E\otimes p_{\mathrm{loc}})$. The bounds we need on $I_S$ are
\begin{equation*}\tag{\ref*{Eq-4.5}e}\label{Eq-4.5e}
    \begin{gathered}
        \big\|\sup_v\langle v\rangle^m \mu(v)^\varrho
          |\partial_x^i\partial_v^l K|\big\|_{2,2}\lesssim_* M S^{-d'+b_0 l},\\[2pt]
        \arraycolsep=5pt
        \begin{array}{c|cccc}
            (K,\varrho)&(A,0.001)&((A,H_2),0.495)&(H_3,0.997)&(p_{\mathrm{loc}},0.495)\\
            \hline
            d'&0.47&1/2+\omega_i&0.49&-1/2
        \end{array}
    \end{gathered}
\end{equation*}
At weight $\varrho=0.495$ we also have
\begin{align*}
    \sup_v\langle v\rangle^m\mu(v)^{0.495}
        \|\partial_x^i\partial_v^l(A,H_2,H_3)(s,\cdot,v)\|_\infty
        &\lesssim_* S^{b_0 l}(M S^{-3/2}+R_i(s)).
\end{align*}
The same bound holds for $p_{\mathrm{loc}}$ without $R_i$. All these estimates
hold for $K^\sharp$ and $JK^\sharp$ in the $w$ variables.

To prove \eqref{Eq-4.5e}, use \eqref{Eq-2.14} and \eqref{Eq-4.5c} to write
\begin{align*}
    H_1&= E^{\mathrm{reg}}+(1-\vartheta_{\mathrm{v}})E^{\mathrm{osc}}-E\cdot\nabla_v p_{\mathrm{loc}}
        -(\partial_s\vartheta_{\mathrm{v}})\sum_\nu F_\nu U_\nu\\
    &\quad +\vartheta_{\mathrm{v}}\sum_\nu\Big(\chi_\nu Y_\nu-F_\nu(B_\nu+C_\nu)
        +\sum_L\alpha_L\{\chi_\nu(W_\nu-Z_{\nu,L})-F_{\nu,L}L_{\nu,L}\}\Big).
\end{align*}
Interpolate (\rowref{III}) and \eqref{Eq-4.5} with weights $1-i/n,i/n$.
Off the velocity cutoff take $C_{\mathrm{v}}$ large so that
$\mu^{0.001}\lesssim S^{-3}$.
By \eqref{Eq-2.6} and \eqref{Eq-2.11}, the kernel of
$\mu^{0.495}\chi_\nu\gamma^{-0.49}$ decays rapidly in $x$ and
exponentially in $|v|^2$, also after differentiation. Hence
(\rowref{II}), \eqref{Eq-3.33} and \eqref{Eq-3.38} give
\begin{align*}
    |\gamma^{0.49}Y_\nu|_S
        &\lesssim_* M S^{-0.51d-0.49(1-\delta)},\\
    |\gamma^{0.49}(W_\nu-Z_{\nu,L})|_S
        &\lesssim_* M S^{-0.02(0.27)-0.98}.
\end{align*}
At weight $0.001$ use $|Y_\nu|_S\leq MS^{-d}$ and
$q\gtrsim\ell_S^{-1}$ on the velocity cutoff. The second bound of
\eqref{Eq-3.38} then gives $O_*(M S^{-0.512})$ for the wave difference.
For $F_\nu(B_\nu+C_\nu)$ use \eqref{Eq-3.34}, \eqref{Eq-2.26}
and (\rowref{I}).

For $H_3,H_2,F_{\nu,L}L_{\nu,L}$ the spatial volume is $O(S^3)$
up to rapid tails. By \eqref{Eq-4.5b} the respective exponents $d'$ are
\[
    \varrho(1-\zeta)-\tfrac12,\qquad
    \varrho(1-\zeta)+\tfrac12-b_0,\qquad
    \varrho(1-\zeta)+0.99-b_0 .
\]
In particular $0.495(1-\zeta)+1/2-b_0>2/3\geq1/2+\omega_i$.
For $p_{\mathrm{loc}}$ use $|U_\nu|_S\lesssim M\sqrt S$ on the first sum
and $0.495(1-\zeta)>b_0$ on the second. Finally,
\begin{align*}
    |\nabla^i E|_S&\lesssim M\sqrt S,\\
    \|\mu^\varrho(p_{\mathrm{loc}},\nabla_v p_{\mathrm{loc}})\|_\infty
        &\lesssim_* M S^{-\min\{3/2,\,3/2-2b_0+(1-\zeta)\varrho\}}.
\end{align*}
This treats $E\otimes p_{\mathrm{loc}}$ and $E\cdot\nabla_v p_{\mathrm{loc}}$.
Only derivatives of $E^{\mathrm{reg}}$ require $R_i$ in the supremum bound.
In $JK^\sharp$, \eqref{Eq-4.5d} absorbs $J$ and the cost $S^{b_0}$
of each velocity derivative paired with a spatial derivative of $\mathcal{V}$.

\medskip
\noindent\textit{Step 4. The earlier interaction.}
Since $H=H^0-E\cdot\nabla_v p_{\mathrm{loc}}$, \eqref{Eq-4.3} gives
\[
    \mathcal{D}_E(h-\mu v\cdot p_{\mathrm{loc}})=\mu v\cdot H-
        [(E\cdot\nabla_v)(\mu v)]\cdot p_{\mathrm{loc}}.
\]
Both $h$ and $p_{\mathrm{loc}}$ vanish at time zero. Hence
\begin{align*}
    h&=\mu v\cdot p_{\mathrm{loc}}+\sum_{j=1}^3 h_j,\qquad h_j=\mathcal{U}_E*G_j,\\
    G_j&=\mu v\cdot H_j-\mathbf 1_{\{j=1\}}
        [(E\cdot\nabla_v)(\mu v)]\cdot p_{\mathrm{loc}}.
\end{align*}
For $s\in I_S$, $t\in I_T$, $s\leq t$, write
\[
    \|K\|_{\varrho,i,r}=
        \big\|\langle w\rangle^m\mu(w)^{-\varrho}
        (\partial_y^i K^\sharp)(s,x-(t-s)w,w)\big\|_{L^r_w}.
\]
We allow $\mathcal{V}=w$. In $h_{j,U}$ restrict the source time $u$
to $I_U$, and in $h_{j,U,B}$ impose also $B\leq t-u\leq2B$.

For $T\geq2$, $B\geq1$ and $\varrho=0.495,0.997$, we have
\begin{equation*}\tag{\ref*{Eq-4.5}f}\label{Eq-4.5f}
    \begin{aligned}
        \|h_{1,U,B}\|_{\varrho,i,2}
            &\lesssim_* B^{-3/2}\int_{I_U\cap[t-2B,t-B]}F_U(u)\,d u,\\
        \|F_U\|_2&\lesssim_* M
        \begin{cases}
            U^{-1/2-\omega_i},&\varrho=0.495,\\
            U^{-0.47},&\varrho=0.997.
        \end{cases}
    \end{aligned}
\end{equation*}
Take $F_U$ to be the sum of the spatial $L^2$ norms in \eqref{Eq-4.5e}
for $A$ at weights $0.495,0.001$, respectively, with
$\partial_x^a U^{-|l|}\partial_v^l$, $|a|+|l|\leq i$.
It is independent of $s,t,x,B$. Each velocity derivative gains $U^{-1}$
by \eqref{Eq-3.19} and \eqref{Eq-4.5d}. Use $\mu(V_u)\sim\mu(w)$ by
\eqref{Eq-3.29}. The change $w\mapsto X_u$ gives $B^{-3/2}$ by
Lemma~\ref{Lem-3.6}.

For the other terms we use
\begin{align}
    \|h_{2,U}\|_{0.997,i,2}+\|h_{3,U}\|_{0.495,i,2}
        &\lesssim_* M T^{-3/2}U^{-40\eta_0}, \tag{\ref*{Eq-4.5}g}\label{Eq-4.5g}\\
    \sum_{j=1}^3\|h_{j,U}\|_{0.495,i,1}
        &\lesssim_* M T^{-3}U^{3/2}\qquad (U\leq T/8). \tag{\ref*{Eq-4.5}h}\label{Eq-4.5h}
\end{align}
For a multiplier of width $a\gtrsim U^{-b_0}$ in \eqref{Eq-4.5b},
we may restrict to $|\xi-\nu\kappa(u,x')|\lesssim U^{-1/3}$
up to $O_N(M(U+|x'|)^{-N})$. Thus
\begin{align*}
    |x'|/u<c_0/2,\qquad 2<|v'|\lesssim\ell_U,\qquad
        |\Theta(u,x',v')|\lesssim_* a,\qquad \mu(v')\lesssim U^{-1+\zeta}.
\end{align*}
Between two such times the trajectory lies within $O(M\sqrt U)$ of
its chord and the velocity varies by $O(M/\sqrt U)$ by \eqref{Eq-3.9}.
Thus $|x'|<c_0 u$ and \eqref{Eq-3.42} gives
\[
    \dot\Theta\leq-c/U,\qquad
        \operatorname{diam}\{u\in I_U:|\Theta_u|\lesssim_*a\}
        \lesssim_* Ua
\]
on this segment. The same restriction holds on a free line since
$\mathcal{V}-w=O(M/U)$ in the multiplier.

For $h_{3,U}$ apply \eqref{Eq-4.5b} along the characteristic.
The position derivatives have bounded total variation by \eqref{Eq-3.19},
as does $\mu(V_u)/\mu(w)$ up to polynomial weights, since
$\int_{I_U}|E(u,X_u)|\,d u\lesssim MU^{-1/2}$.
For a derivative on a velocity argument use $U^{b_0-1}U^{1-b_0}=1$
and integrate absolutely. For $h_{2,U}$ the factor $(Ua)^{-1}$ cancels
the length $O_*(Ua)$. Up to polynomial factors in $w$,
\begin{align*}
    |\partial_y^i h_{3,U}^\sharp|&\lesssim_* M\mu(w) U^{-1},\\
    |\partial_y^i h_{2,U}^\sharp|&\lesssim_* M\mu(w) U^{-3/2}.
\end{align*}
Here $|x-tw|\lesssim_*U$ and $\mu(w)\lesssim U^{-1+\zeta}$ by
\eqref{Eq-3.18} and \eqref{Eq-3.29}. Taking the weighted $L^2_w$ norm
gains $(U/T)^{3/2}U^{-(1-\varrho)(1-\zeta)}$. This gives \eqref{Eq-4.5g}, since
\[
    \max\{1/2-0.505(1-\zeta),-0.003(1-\zeta)\}<-40\eta_0.
\]
For the tails use
\begin{align*}
    (U+|X_u|)^{-N}\lesssim_N\langle w\rangle^N(U+|x-tw|)^{-N}
\end{align*}
and the remaining Gaussian to retain $T^{-3/2}$.

For $U\leq T/8$, $t-u\sim T$. On
$|x-tw|\leq C_\theta\langle w\rangle U^{1+\theta}$ apply
Cauchy--Schwarz in \eqref{Eq-4.5f}--\eqref{Eq-4.5g} to gain
$(U/T)^{3/2}$ up to small losses. On the remaining shells
$|x-tw|\sim R$, $|X_u|\gtrsim R$ and $h_2,h_3$ decay rapidly.
By \eqref{Eq-3.26}, \eqref{Eq-3.28} and \eqref{Eq-4.5b}, the exterior
part of $F_U$ is $O_*(MR^{-3/2})$ with losses in $R$.
For $h_1$, changing $w$ to $X_u$ and using Cauchy--Schwarz gives
\[
    C_\iota M U T^{-3/2}
       \sum_{R\gtrsim U}R^{-3/2+\iota}\min\{1,(R/T)^{3/2}\}
       \lesssim_* M U T^{-3}.
\]
This proves \eqref{Eq-4.5h}.

\medskip
\noindent\textit{Step 5. Two interactions in the narrow layer.}
Put $y=x-(t-s)w$. At fixed $t,x$, the preceding argument with
$a=S^{-b_0}$ localizes $JH_3^\sharp$ and its derivatives, up to
$O_N(M S^{-N})$, to a set $\mathcal{E}_S$ on which
\begin{align}
    |x-tw|&\lesssim_* S,\qquad \mu(w)\lesssim S^{-1+\zeta}, \nonumber\\
    \operatorname{diam}\{s:(s,w)\in\mathcal{E}_S\}&\lesssim_* S^{1-b_0}. \tag{\ref*{Eq-4.5}i}\label{Eq-4.5i}
\end{align}
There $|\partial_y^i\partial_w^l(JH_3^\sharp)|\lesssim_* M S^{-3/2+b_0 l}$.
For $0\leq i<n$ we also have
\begin{align}\tag{\ref*{Eq-4.5}j}\label{Eq-4.5j}
    |\partial_y^i h_3^\sharp|+S^{b_0-1}|\partial_y^i\partial_w h_3^\sharp|
        \lesssim_* M \mu(w)/S.
\end{align}
Differentiate before restricting to the line. On $\mathcal{E}_S$,
$|w|>2$ and $|y|/s<1/2$. For $u\leq s/2$ we have $|X_u|\gtrsim S$
by \eqref{Eq-3.18}. For $u\geq s/2$ the position and velocity differ
from those on the line by $O(M)$ and $O(M/S)$, respectively.
Both signs give the same $\Theta$. Thus, up to rapid tails,
$0\leq s-u\lesssim_* S^{1-b_0}$.

Keep the original integration limits when differentiating.
Step~4 gives the first bound in \eqref{Eq-4.5j}. At fixed $y$,
$\partial_w\partial_y^k X_u$ vanishes at $s$ and has total variation
$O_*(S^{1-b_0})$ on the shorter interval by \eqref{Eq-3.19}.
After division by $M\mu(w)$ the two contributions are bounded by
\[
    S^{1-b_0}S^{-1}=S^{-b_0},\qquad
    S^{1-b_0}S^{b_0}S^{-3/2}=S^{-1/2}.
\]
The first uses the primitive, the second absolute integration.
In mixed terms, a $y$ derivative on the velocity gains $S^{b_0-1}$.
Only $i+1\leq n$ derivatives are needed.

\medskip
\noindent\textit{Step 6. Reduction to intermediate frequencies.}
Take $n=n_0$, $0\leq i\leq n$ and $T$ large. We use $i=0$ for
pointwise estimates. Throughout, $0\leq u\leq s\leq t\leq t_*$.
For $Q\leq T^{-0.71}$, \eqref{Eq-3.23} gives rapid decay of
$P_Q C_\sigma$ and
\[
    \sum_{Q\leq T^{-0.71}}\|P_Q E^{\mathrm{reg}}\|_{\infty,\infty}
       \lesssim M\sum_{Q\leq T^{-0.71}} TQ^4(1+TQ)
       \lesssim M T^{-1.55}.
\]
For the time integral, Bernstein's inequality and (\rowref{III})
give $O(MT^{-1+\delta+1/2-1.5(0.71)})$.

For $Q\geq T^{0.88}$ we have $P_Q E^{\mathrm{reg}}=P_Q E$ and
$P_Q C_\sigma=0$. By \eqref{Eq-3.21}, \eqref{Eq-3.30} and
Poisson's equation,
\[
    \|P_Q\nabla^i E(t)\|_\infty\lesssim_* M Q^{-1}T^{-1}.
\]
For the time integral we use
\[
    \int_{I_T}\sup_x\int|\nabla^i h(t,x,v)|\,d v\,d t
        \lesssim_* M T^{-0.14}.
\]
Take $s=t$ and $\mathcal{V}=w$ in Step~4.
By \eqref{Eq-4.5d}--\eqref{Eq-4.5g}, the terms
$h_2,h_3,\mu v\cdot p_{\mathrm{loc}}$ contribute $O_*(MT^{-1/2})$.
For $h_1$ integrate first in $t$. Use Step~3 for $t-u<T^{0.3}$
and \eqref{Eq-4.5f} for $t-u\sim B\geq T^{0.3}$. The bounds are
\[
    C_*M T^{0.3-1/2},\qquad C_* M B^{-1/2}U^{-\omega_i}.
\]
Sum in $U,B$, add $O(MT^{-2})$ for $g$ and sum $Q^{-1}$ over
$Q\geq T^{0.88}$.

It remains to consider $T^{-0.71}<Q<T^{0.88}$. By \eqref{Eq-2.14},
\eqref{Eq-2.16}, \eqref{Eq-3.22} and the multiplier bounds in
Section~\ref{Subsec-2.3}, it suffices to estimate
\[
    \int a_Q(D_x,v)\nabla^i h_*(t,x,v)\,d v,\qquad
    |Q^{|\alpha|}\partial_\xi^\alpha\partial_v^l a_Q|
        \lesssim_{\alpha,l} b_Q\langle v\rangle^{C_{\alpha l}},
    \qquad b_Q=\min(Q,Q^{-1}),
\]
on $q\sim Q$. For $C_\sigma$ use $q^{-1}\lesssim|v|$ on
$\operatorname{supp}\chi_\sigma$. By \eqref{Eq-2.8} the resolvent
kernel has space-time $L^1$ norm $O(\min(Q^2,Q^{-2}))$ and exponential
decay on scale $Q^{-1}$. We may restrict to $[T/2,2T]$ since
$TQ\geq T^{0.29}$ and $\sup_x\int|h_*|\,d v\lesssim M$
by \eqref{Eq-3.29} and \eqref{Eq-3.9}.

Let $K_Q(\cdot,v)=\mathcal{F}^{-1}_\xi a_Q(\cdot,v)$ and $u_*=Jh^\sharp$.
The proof of \eqref{Eq-4.5d} gives
$\mu(v)^{0.7}|\nabla_x^j p_{\mathrm{loc}}|\lesssim_* MT^{-3/2}$ for $j\leq i$.
Set $y=x-z$. By \eqref{Eq-4.1} and \eqref{Eq-3.30} with $p=1$,
\begin{align*}
    &\int a_Q(D_x,v)\nabla_x^i(h-u_*)(t,x,v)\,d v\\*
    &\quad=\iint\nabla_y^i\big\{[K_Q(z,v)-K_Q(z,v-p_{\mathrm{loc}}(t,y,v))]
        h(t,y,v)\big\}\,d v\,d z
    =O_*(b_Q M^2 T^{-5/2}).
\end{align*}
Here $\nabla_y$ acts at fixed $v$.
Put $h^0=\mathcal{U}_0*(\mu(w)w\cdot E)$ and $s_0=T^{0.48}$.
Integrating \eqref{Eq-4.2} from $s_0$ to $t$ gives
\begin{align}
    (u_*-h^0)(t,x,w)
        &=(u_*-h^0)(s_0,x-(t-s_0)w,w) \nonumber\\*
        &\quad+\int_{s_0}^t\big[(J\mu(\mathcal{V})\mathcal{V}-\mu(w)w)\cdot E \tag{\ref*{Eq-4.5}k}\label{Eq-4.5k}\\*
        &\qquad-\operatorname{div}_y(p_{\mathrm{loc}}^\sharp u_*)
          -\operatorname{div}_w(H^\sharp u_*)\big](s,y,w)\,d s, \nonumber
\end{align}
where $y=x-(t-s)w$ after differentiation. The boundary term
$u_*(s_0)$ contributes $O_*(M T^{-3}s_0^2)$ by \eqref{Eq-3.30}.
For $h^0(s_0)$ integrate by parts in $w$ against the free phase.
Each integration gains $(TQ)^{-1}$, since $t-u\sim T$ for $u\leq s_0$.

Moving the two divergences in \eqref{Eq-4.5k} onto the symbol and phase
costs $Cb_Q Q$ and $Cb_Q(1+Q(t-s))$, respectively.
The remaining kernels are bounded by $CQ^3\langle Qx\rangle^{-4}$
up to polynomial weights in $w$.

\medskip
\noindent\textit{Step 7. The velocity divergence.}
First consider the smooth terms in \eqref{Eq-4.5k}. These are the
first integrand and the contribution of $\mu(\mathcal{V})\mathcal{V}\cdot
p_{\mathrm{loc}}^\sharp$ to the two divergences, for $t-s\geq1$ in $w$
and $s\leq s_1=T^{0.97}$ in $y$. By \eqref{Eq-4.5d}--\eqref{Eq-4.5e},
the products before divergence, after $i$ spatial and $l$ velocity
derivatives, are bounded by
\[
    C_*M S^{-1.5}(M S^{-1.5}+R_i(s))S^{b_0 l}\langle w\rangle^{-m}.
\]
Use weight $0.495$ on each factor and $0.7$ on the inverse errors.
At fixed $y$ integrate by parts in $w$ against $e^{-i(t-s)\xi\cdot w}$.
This gains $\langle Q(t-s)/S^{b_0}\rangle^{-m}$ in the bound for $l=0$.
If $s<t/2$ use $TQ\geq T^{0.29}$ and $0.29>b_0$. Otherwise, for $m>2$,
\begin{align*}
    \int_0^\infty b_Q(1+Q+Qa)\langle Qa/S^{b_0}\rangle^{-m}\,d a
        \lesssim (b_Q/Q)((1+Q)S^{b_0}+S^{2b_0})\lesssim S^{2b_0}.
\end{align*}
Thus we get $O_*(M^2T^{-3+2b_0})$ at fixed time for $i=0$ and
$O_*(M^2T^{-2+2b_0})$ in $L^1_t$ for $0\leq i\leq n$.
For $R_i$ integrate first in $t$.

For $t-s<1$ the whole velocity divergence costs at most
$C_*M T^{-1}(M T^{-3/2}+R_i(s))$ per unit time by \eqref{Eq-3.30}.
For $t-s\sim A\geq1$, pair $H_1+H_2$ with a term $K$ of
$h-\mu v\cdot p_{\mathrm{loc}}$. Split $i=a+l$. By \eqref{Eq-4.5e}
the integrand is bounded by
\begin{align*}
    C_* A^{-1/2} z(s)\|K\|_{0.495,l,2},
        \qquad \|z\|_{L^2(I_S)}\lesssim_* M S^{-1/2-\omega_a}.
\end{align*}
Indeed, changing $w$ to $y$ gives $A^{-3/2}$, and the divergence
costs $O(A)$.

If $U\leq S^{1/4}$ use \eqref{Eq-4.5h} and the coefficient supremum.
This gives
\[
    C_*M^2 A S^{-1/2}T^{-3}U^{3/2}\lesssim_* M^2 T^{-2}S^{-1/8}.
\]
For $U>S^{1/4}$ use \eqref{Eq-4.5f} on $h_{1,U,B}$ with $B\sim T$
and \eqref{Eq-4.5g} on $h_{2,U},h_{3,U}$. Since the interval has
length $O(\min(A,S))$, we get
\begin{align*}
    &C_*M^2\left(\frac{\min(A,S)}{AS}\right)^{1/2}
        T^{-3/2}S^{-\omega_a}(U^{-40\eta_0}+U^{-\omega_l})\\
    &\qquad\lesssim_* M^2 T^{-2} S^{-10\eta_0}.
\end{align*}
Indeed, $\max(A,S)\sim T$, $U^{-40\eta_0}\leq S^{-10\eta_0}$ and
$S^{-\omega_a}U^{-\omega_l}\leq S^{-1/24}$ since
$\omega_a+\omega_l\geq1/6$.

For $B\ll T$ we have $U,S\sim T$ and $A\lesssim B$.
Young's inequality gives the $L^1_t$ bound
\begin{align*}
    A^{-1/2}B^{-3/2}
        \|\mathbf{1}_{[A,2A]}*z\|_2\|\mathbf{1}_{[B,2B]}*F_U\|_2
        \lesssim_* M^2(A/B)^{1/2}T^{-1-\omega_a-\omega_l}.
\end{align*}
At fixed $t$ take $i=0$. If $A\geq T^{2/5}$, Cauchy--Schwarz gives
\[
    A^{-1/2}B^{-3/2}\sqrt A\,\|z\|_2\sqrt B\,\|F_U\|_2
       \lesssim_* M^2B^{-1}T^{-4/3}\lesssim M^2T^{-26/15}.
\]
For $A<T^{2/5}$ use $h-\mu v\cdot p_{\mathrm{loc}}$ before splitting in $U,B$.
By \eqref{Eq-3.30} and Step~3 the bound is
$C_*M^2 A^2T^{-5/2}\lesssim_* M^2 T^{-17/10}$.

We turn to $H_3$. By \eqref{Eq-4.5i},
\[
    |\mathcal{E}_S\cap\{t-s\sim A\}|
       \lesssim_* (S/T)^3\min(A,S^{1-b_0}),\qquad
    \mu(w)^{0.997}\lesssim S^{-0.996}\quad\text{on }\mathcal{E}_S.
\]
For $h_{1,U,B}$, Cauchy--Schwarz in $(s,w)$ and \eqref{Eq-4.5f}
give, apart from $C_*M^2$,
\begin{align*}
    &A S^{-1.5-0.996}(S/T)^{3/2}
       \big(\min(A,S)\min(A,S^{1-b_0})\big)^{1/2}
       B^{-3/2}\min(B,U)^{1/2}U^{-0.47}\\
    &\qquad\lesssim
       \begin{cases}
           A T^{-3}S^{-0.097}, & B\sim T,\\
           T^{-2.097}A/B, & B\ll T.
       \end{cases}
\end{align*}
Here $-0.996+1-b_0/2+0.03=-0.097$. The first bound also applies to
$h_2$ by \eqref{Eq-4.5g}.

For $JH_3^\sharp h_3^\sharp$ keep $\partial_w$ on the product at
fixed $y$. If $i>0$, move one spatial derivative to the symbol, using
$Qb_Q\leq1$. On $\mathcal{E}_S$, \eqref{Eq-4.5j} and $b_0-1<-b_0$ give
\begin{align*}
    C_*M^2(S/T)^3 S^{1-b_0} S^{-3/2} S^{-1+\zeta} S^{-b_0}
        \lesssim_* M^2 T^{-2.023}.
\end{align*}
Outside $\mathcal{E}_S$, $JH_3^\sharp$ decays rapidly, while
\eqref{Eq-3.19} and \eqref{Eq-4.5b} bound the derivatives of
$h_3^\sharp$ by $CMS^C\sqrt{\mu(w)}$.

\medskip
\noindent\textit{Step 8. The spatial divergence.}
For $s\leq s_1$ we have $A,B\sim T$. Repeat the weighted $L^2_w$
estimate of Step 7 with $A^{-3/2}$ in place of $A^{-1/2}$ and
$\|z\|_2\lesssim_* M\sqrt S$ by \eqref{Eq-4.5e}. This gives
$C_*M^2 T^{-3}S$. For $s\geq s_1$ keep $u_*$ intact.
The second sum in $p_{\mathrm{loc}}$, with weight $\mu^{0.997}$, has supremum
$O_*(M S^{-2.23})$ by \eqref{Eq-4.5b} and \eqref{Eq-2.11}.
By \eqref{Eq-3.30} its contribution is $O_*(M^2T^{-3}S^{0.77})$.

For the first sum take a second primitive. Set
\[
    p_b=\vartheta_{\mathrm{v}}\sum_\nu F_\nu U_\nu,\quad
        q_b=\vartheta_{\mathrm{v}}\sum_\nu (1-\chi_\nu)d_\nu^{-2} U_\nu,\quad
        z_b=\mathcal{D}_E q_b-p_b.
\]
Both $p_b,q_b$ and their derivatives are $O_*(M S^{-3/2})$.
By \eqref{Eq-4.2} applied to $q_bh$,
\begin{align*}
    p_b^\sharp u_*&=\mathcal{D}_0(q_b^\sharp u_*)+\operatorname{div}_y(p_{\mathrm{loc}}^\sharp q_b^\sharp u_*)
        +\operatorname{div}_w(H^\sharp q_b^\sharp u_*)\\
    &\quad -z_b^\sharp u_*-q_b^\sharp J \mu(\mathcal{V})\mathcal{V}\cdot E.
\end{align*}
The first term gives boundary values of size $C_*M^2T^{-3}S^{1/2}$
by \eqref{Eq-3.30}. For the last term integrate by parts in $w$
as in Step 7. We have
\begin{align*}
    z_b=E\cdot\nabla_v q_b+\sum_\nu(1-\chi_\nu)d_\nu^{-2}
        \big((\partial_s\vartheta_{\mathrm{v}})U_\nu+
        \vartheta_{\mathrm{v}}(B_\nu+C_\nu)\big).
\end{align*}
The first two terms have time-integrated supremum $O_*(M S^{-3/2})$
through order $i$, also after composition. Apply \eqref{Eq-3.30}.
The last term has supremum $O_*(M S^{-3/2})$ and, with any positive
Gaussian weight, $L^2_{s,x}$ norm $O_*(M S^{-1+\delta})$ after taking
the velocity supremum. This follows from \eqref{Eq-3.34},
(\rowref{I}) and \eqref{Eq-2.26}. For $t-s\leq T^{0.3}$ the first
bound and \eqref{Eq-3.30} give $C_*M^2T^{-2.2}$. Otherwise change $w$
to $y$ and use the second bound to obtain
$C_*M^2T^{-1}A^{-1}S^{-1+\delta}$.

The additional spatial divergence costs $C_*M^3QT^{-3}$ by
\eqref{Eq-3.30} in $L^1_w$, with weight $0.495$ on $p_{\mathrm{loc}}$.
For the velocity divergence, $A\geq1$, use weight $0.997$ on $H$
in \eqref{Eq-4.5e} and \eqref{Eq-3.30} in $L^2_w$. Including
$1+QA$, Cauchy--Schwarz in $s$ gives
\begin{align*}
    C_*M^3 T^{0.88-1}S^{-1.5-0.49}\lesssim_* M^3 T^{-2.05}
        \qquad(S\gtrsim T^{0.97}).
\end{align*}
For $t-s<1$ the suprema give $C_*M^3 T^{0.88-1-3}$ at order zero.
Integrating first in $t$ in terms containing $R_i$ gives
$C_*M^3 T^{0.88-3}$ in $L^1_t$ at all orders.

The $L^1$ kernel bound in Step~6 gives the same estimates for the
convolution in \eqref{Eq-2.16}. In Step~7,
$S\gtrsim T^{0.48}$ gives $S^{-10\eta_0}\lesssim T^{-4\eta_0}$.
Taking the total loss below $2\eta_0$ proves the integral bound in \eqref{Eq-4.4}.

Finally, the pointwise bounds in Steps~6--8 give
\[
    \|(E^{\mathrm{reg}},C_\sigma)\|_{\infty,\infty}\lesssim M T^{-1.51},
    \qquad
    \|P_Q E^{\mathrm{reg}}\|_{\infty,\infty}\lesssim_* M T^{-17/10}
        \quad (2\leq Q\leq T^{2/11}).
\]
For the second bound the largest term comes from $A<T^{2/5}$ in Step~7.
By \eqref{Eq-3.21} and \eqref{Eq-3.30} with $s=t$, $p=1$ in the latter,
$\|\nabla^3\rho(t)\|_\infty\lesssim_* M/T$. Thus
\begin{align*}
    \|\nabla E^{\mathrm{reg}}\|_{\infty,\infty}
       &\lesssim \|E^{\mathrm{reg}}\|_{\infty,\infty}
          +\sum_{2\leq Q\leq T^{2/11}}Q\|P_Q E^{\mathrm{reg}}\|_{\infty,\infty}
          +T^{-6/11}\|\nabla^3\rho\|_{\infty,\infty}\\
       &\lesssim M T^{-1.51}+C_* M(T^{-17/10+2/11}+T^{-1-6/11})
        \lesssim M T^{-1.51}.
\end{align*}
\end{proof}

\subsection{Velocity averages near resonance}\label{Subsec-4.2}
Recall from \eqref{Eq-2.18} that $\widetilde{h}=h-h_p$ and
$G=\mathcal{D}_E\widetilde{h}$. With $\mathcal{R}$ as in \eqref{Eq-3.50}, set
\begin{align*}
    R_{\widetilde{h}}&=\mathcal{R}[\delta_0\widetilde{h}(0)+G],\\
    G^A&=\mu v\cdot\sum_\nu\chi_\nu A_\nu,\qquad
    \widehat{\mathcal{M}_\sigma u}=m_\sigma\int\chi_\sigma\widehat{u}\,d v.
\end{align*}
Here and in $p_A,\Phi_A,\Psi_A$, $A=(A_+,A_-)$.
We sum the two norms and write $W=W_++W_-$. By Duhamel's formula,
\begin{align}
    R_{\widetilde{h}}&=-\mathcal{U}_0*\operatorname{div}_v(E\widetilde{h}), \nonumber\\
    h_*&=R_{\widetilde{h}}-\mathcal{U}_0*(E\cdot\nabla_v h_p),\qquad C_\sigma=\mathcal{M}_\sigma h_*. \label{Eq-4.6}
\end{align}

Estimating $W$ in $L^\infty_tL^2_x$ costs $\sqrt D$ on $I_D$.
We first integrate $G^W$ along characteristics. In the average
$\mathcal{M}_\sigma$, integration in the intermediate time gains
a further $D^{-1/2}$.

For dyadic $D,N\geq1$, let $\tau_N(v)=\alpha_N(e^{|v|^2/2})$, with
$\alpha_N$ as in Section~\ref{Subsec-3.4}. Thus $\mu(v)\sim N^{-1}$
on $\operatorname{supp}\tau_N$. Fix $0<100c_*<c_0$, put
$\vartheta(x)=\varphi(x/c_*)$ and set
\begin{align}\label{Eq-4.7}
    G_{D,N}=\alpha_D(s)\vartheta(x/D)\tau_N(v)\mu v\cdot
        \sum_\nu\chi_\nu Z_{\nu,D}.
\end{align}

For the reduction in Section~\ref{Subsec-5.7} we also need the transport
difference before velocity averaging. Replace $\chi_\nu$ in \eqref{Eq-4.7}
by $\widetilde\chi_\nu$ to obtain $\widetilde G_{D,N}$. Set
\begin{align*}
    p_U&=\sum_\nu (1-\widetilde\chi_\nu)d_\nu^{-1}U_\nu,\\
    B_0(t,x,v)&=N\big[(\mathcal{U}_E*\widetilde{G}_{D,N})(t,x,v)
        -(\mathcal{U}_0*\widetilde{G}_{D,N})(t,x,v-p_U(t,x,v))\big].
\end{align*}
For dyadic $S\geq1$ with $I_S\ne\varnothing$, label the characteristics by
$(y,w)=(X_b-bV_b,V_b)$, where $b=\sup I_S$. Let
\[
    \mathcal{A}_0=\left\{(y,w): e^{|w|^2/2}\sim N,\quad
        \min_{D/2\leq r\leq2D}|y+rw|\leq4c_*D\right\},
\]
with a sufficiently large constant in $\sim$. For
$\mathcal{A}\subset\mathcal{A}_0$ denote by $b_R$ the factor $b_*$ in
Lemma~\ref{Lem-3.8} for the restrictions \eqref{Eq-3.44} on $I_R$.
Including $|X_r-rV_r|\lesssim_*D$ gives $b_R\leq\min(1,D/R)$.

\bookmark[level=3,dest=theorem.4.2]{Proposition 4.2. Transport of a resonant source}
\begin{proposition}[Transport of a resonant source]\label{Prop-4.2}
Fix $0<\tau_0<1$, $C_0>0$. Let $I_S\ne\varnothing$,
$S^{\tau_0}\leq D\leq2S$ and $N\leq S^{C_0}$.

\textup{(i)} For $a$ as in Proposition~\ref{Prop-3.9} with $T=S$ and $\sigma=\pm1$,
\begin{align}
    N|\mathcal{O}_a\mathcal{R}[G_{D,N}]|_S
        &\lesssim_* M^2(1+d_S(Q))D/S, \label{Eq-4.8}\\
    N|\mathcal{M}_\sigma\mathcal{R}[G_{D,N}]|_S
        &\lesssim_* M^2\sqrt{D}/S. \label{Eq-4.9}
\end{align}

\textup{(ii)} Assume in addition that $D\leq S/64$ and fix $C'>0$.
For $t\in I_S$ and $|w|\leq C'\ell_S$, $B_0(t,X_t,V_t)$ vanishes
unless $(y,w)\in\mathcal{A}_0$. For every measurable set
$\mathcal{A}\subset\mathcal{A}_0\cap\{|w|\leq C'\ell_S\}$,
\begin{align}
    &\|B_0(t,X_t,V_t)\|_{L^2(\mathcal{A};V^2(I_S))} \nonumber\\
    &\quad\lesssim_*\frac{M^2}{D}\min\left\{|\mathcal{A}|^{1/2},
        \frac{|\mathcal{A}|^{1/2}}{\sqrt{D}}
        +\sum_{D/4\leq R\leq S} b_R R^{0.51}
        \min\left(1,\frac{D+N}{R}\right)^{1/2}\right\}. \label{Eq-4.10}
\end{align}
The implicit constants may depend on $\tau_0,C_0$ and, in \textup{(ii)}, on $C'$.
\end{proposition}
\begin{proof}
We expand to first order in $E^{\mathrm{osc}}=W+Y$.
For $G^\circ=NG_{D,N}$ or $N\widetilde{G}_{D,N}$, set
\[
    \Psi_0=\mathcal{U}_0*G^\circ,\qquad
    \Psi_1=-\mathcal{U}_0*(E^{\mathrm{osc}}\cdot\nabla_v\Psi_0).
\]
For a shift $\varpi$ write $u^\varpi(t,x,v)=u(t,x,v-\varpi(t,x,v))$.
Set
\begin{align*}
    \mathcal{E}_0&=\mathcal{U}_E*G^\circ-\Psi_0^\varpi,\\
    \mathcal{E}_1&=\mathcal{E}_0-\varpi\cdot(\nabla_v\Psi_0)^\varpi-\Psi_1^\varpi.
\end{align*}
We choose $\varpi$ supported in $D/2\leq t\leq8D$ and $|x|\leq2c_*D$.
For $G^\circ=NG_{D,N}$ we first prove
\begin{equation*}\tag{\ref*{Eq-4.10}a}\label{Eq-4.10a}
    \begin{aligned}
        |\mathcal{O}_a\mathcal{E}_0|_S&\lesssim_* M^2(1+d_S(Q))D/S,\\
        |\mathcal{M}_\sigma\mathcal{E}_1|_S&\lesssim_* M^2\sqrt D/S.
    \end{aligned}
\end{equation*}
To remove the shift we use, for $D/2\leq t\leq\min(8D,t_*)$,
\begin{align}
    |\Psi_0|&\lesssim_* M/D, \nonumber\\
    |\Psi_1(t,x,v)|&\lesssim_* M^2D^{-3/2}+R(x-tv,v),
    \qquad \|R\|_2\lesssim_* M^2D^{-d}, \tag{\ref*{Eq-4.10}b}\label{Eq-4.10b}
\end{align}
for some nonnegative $R$. In \textup{(ii)}, $\varpi=0$ on $I_S$.
We insert $p_U$ only when proving \eqref{Eq-4.10}.

\medskip
\noindent\textit{Step 1. Crossing the resonant set.}
If $G^\circ\ne0$, then $M>0$ and $D$ is large by the convention
after \eqref{Eq-3.37}. We follow the paths up to $\sup I_S$, or
$\min(t_*,8D)$ for \eqref{Eq-4.10b}. By \eqref{Eq-2.11} and
Proposition~\ref{Prop-3.7},
\[
    N^{-1}\lesssim q^3\gamma(q)\lesssim D^{-1}\ell_D^4,\qquad
    N\gtrsim D^{1-\zeta}.
\]
Since $N\leq S^{C_0}$ and $D\geq S^{\tau_0}$, we have on $\mathcal{A}_0$
\[
    |w|\sim\ell_D,\qquad |y|\lesssim_* D,\qquad |\mathcal{A}_0|\lesssim_* D^3.
\]
Write $\|\cdot\|_V$ for the full $V^2$ norm on the interval in
question. By \eqref{Eq-3.11} and \eqref{Eq-3.18}, on $I_R$,
\begin{align}\tag{\ref*{Eq-4.10}c}\label{Eq-4.10c}
    \|X_s-sV_s-y\|_V+R\|V_s-w\|_V\lesssim M,
\end{align}
since the time derivatives are $-sE$ and $E$ along the trajectory.

Put $p_0=D^{-1/2}$. On $\mathcal{A}_0$ the condition
$|w+y/r|\leq c_0$ defines an interval in $1/r$. Write
\[
    [r_-,r_+]=\{r\in[D/2,8D]:|y+rw|\leq c_0r\},\qquad
    \Theta_r=\Theta(r,y+rw,w).
\]
Choose $r_c$ minimizing $|\Theta_r|$ there. By \eqref{Eq-3.42},
\[
    \dot\Theta_r\leq-c/D,\qquad
    |\Theta_r|\gtrsim |r-r_c|/D\qquad(r_-\leq r\leq r_+),
\]
including one-sided minima. Split $[D/2,8D]$ into
$|r-r_c|\lesssim Dp_0$ and $|r-r_c|\sim Dp$ on either side,
$p\gtrsim p_0$. Take $p=p_0$ in the center and cutoffs with
$j$th derivative $O_j((Dp)^{-j})$. We only use the lower bound
on the spatial support in \eqref{Eq-4.7}. There $|x|<c_0r$ even for
\[
    x=y'+rv',\qquad |y'-y|+D|v'-w|\leq C,
\]
and $\Theta$ changes by $O_*(D^{-1})=o(p_0)$.

Choose $R_v=C_{\mathrm{v}}\ell_D$ large enough to cover the velocities
in question and let $l$ be a smooth cutoff equal to one for
$q\leq1/(20R_v)$ and zero for $q\geq1/(10R_v)$. Consider
\[
    U(r,x)=\psi(r/D)\vartheta_1(x/D)m(D_x)(1-l)Z_{\nu,D}(r,x),
\]
with cutoffs as in \eqref{Eq-4.7}, allowing $\psi=1$ on a subinterval.
The symbol and its fixed derivatives grow at most polynomially in
$\ell_D$. Since the resonance cutoffs vanish on $\operatorname{supp}l$,
a Fourier expansion in $v$ on a cube of side $O(R_v)$ writes
$G^\circ$ as a sum of $a(v)U(r,x)$ with summable bounds.
Include $N\tau_N\mu v$ in $a$.

Along a path with $|\dot x_r|\leq 2R_v$ and $|\ddot x_r|\lesssim D^{-1.4}$,
take $\kappa_r=\kappa(r,x_r)$, $\Theta_r=\Theta(r,x_r,\dot x_r)$ and
$J=d/dr-i\nu\Theta_r$. On each subinterval $I$ in the cone,
\begin{align}\tag{\ref*{Eq-4.10}d}\label{Eq-4.10d}
    \|U\|_\infty\lesssim_* M D^{-3/2},\qquad
        \operatorname{Var}_I(J^j U)\lesssim_* M D^{-1-j/2}\quad (j=0,1)
\end{align}
also for $j=2$ on free lines. The estimates hold after any fixed
number of spatial derivatives on $U$. For $j=0$ use
Proposition~\ref{Prop-3.7} and convolution. Applying $DJ$ gives
a scaled derivative of a coefficient, $D(\partial_r-i\nu\Omega)$
or the multiplier
\[
    iD(\nu\Omega(\xi)+\xi\cdot\dot x_r-\nu\Theta_r).
\]
The latter vanishes at $\nu\kappa_r$. By \eqref{Eq-3.43} it costs
at most one $\Gamma_\nu$ since $r\sim D$. Commuting $\Gamma_\nu$
past the other multipliers differentiates their symbols, and
$[\Gamma_\nu,\partial_r-i\nu\Omega]=0$. Expand these symbols on a
fixed frequency cube, retaining a cutoff to $q\gtrsim\ell_D^{-1}$.
The coefficients have size and total variation $O_*(1)$ with rapid
decay in the Fourier index, also after scaled time derivatives on a
free line. By \eqref{Eq-3.39}--\eqref{Eq-3.40},
\[
    \operatorname{Var}_I(D^jJ^jU)\lesssim_* M D^{-1+j/2}.
\]
For the mixed term with $j=2$, \eqref{Eq-3.39} gives the stronger
bound $O_*(MD^{-1+0.515})$.

\medskip
\noindent\textit{Step 2. Estimates in the characteristic variables.}
For $D/2\leq r\leq8D$ set
\[
    A_D=\vartheta(x/D)\sum_\nu\big(lW_\nu+(1-l)Z_{\nu,D}\big)
\]
and set $A_D=0$ for $r>8D$. On $[D/2,\sup I_S]$ define
\begin{align*}
    \mathfrak{j}_{\mathrm{reg}}&=M^{-1}\sum_R R\operatorname{Var}_{I_R}(E^{\mathrm{reg}}(s,X_s)),\\
    \mathfrak{j}_F&=M^{-1}\sum_R R\sup_\omega\sum_{i\leq 20}
        \operatorname{Var}_{I_R}(\nabla^i F(s,X_s+\omega)),\qquad F=W-A_D,\ Y.
\end{align*}
Here $|\omega|\leq C\ell_S^m$, with $m$ fixed sufficiently large.
For \eqref{Eq-4.10b} on free lines, take the sums up to $\min(t_*,8D)$.
Any additional intervals have $R\sim D$ and we may take $b_R=1$ there.
Write $\mathfrak{j}=\mathfrak{j}_{\mathrm{reg}}+\mathfrak{j}_{W-A_D}+\mathfrak{j}_Y$. On $\mathcal{A}_0$ we have
\begin{equation*}\tag{\ref*{Eq-4.10}e}\label{Eq-4.10e}
    \begin{gathered}
        \|\mathfrak{j}_{\mathrm{reg}}+\mathfrak{j}_{W-A_D}\|_2\lesssim_*\sqrt{D},\qquad \|\mathfrak{j}_Y\|_2\lesssim_* D^{1-d},\\
        \|\mathfrak{j}\|_\infty\lesssim_*1,\qquad \|\mathfrak{j}_Y\|_\infty\lesssim_* D^{-\eta_0}.
    \end{gathered}
\end{equation*}
The same estimates hold on free lines. For the suprema use
(\rowref{I}), (\rowref{V}), \eqref{Eq-3.8}, \eqref{Eq-3.10} and
Proposition~\ref{Prop-3.7}. The kernel of $l$ has bounded mass.
The cutoff has total variation $O_*(1)$ since, by \eqref{Eq-3.18},
\[
    \operatorname{TV}_{I_R}(X_s-y-sw)
        \leq\int_{I_R}|V_s-w|\,d s\lesssim M .
\]

For the $L^2$ estimates, first take the supremum over constant
translations. On a unit ball $B$ apply Sobolev's inequality to the
vector of increments of a primitive $P$ on disjoint intervals,
\begin{align*}
    \sup_{\omega\in B}\sum_i|\Delta_iP(\omega)|^2
        \lesssim\sum_{|\alpha|\leq 2}\int_{2B}
        [\partial_\omega^\alpha P(\cdot,\omega)]_2^2\,d \omega.
\end{align*}
Take the supremum over the intervals, integrate in $(y,w)$ and
sum over $O_*(1)$ balls. By \eqref{Eq-3.1b} one more derivative covers
translations of total variation $O_*(1)$, in particular
$|y'-y|+R|v'-w|\leq C$ up to the end of $I_R$.

For the contributions of $I_R$, restricted to $\mathcal{A}\subset\mathcal{A}_0$, we obtain
\begin{align*}
    \|\mathfrak{j}_{\mathrm{reg},R}\|_{L^2(\mathcal{A})}
        &\lesssim_* b_R R^\delta,\\
    \|\mathfrak{j}_{W-A_D,R}\|_{L^2(\mathcal{A})}
        &\lesssim_*
        \begin{cases}
            b_R R^{1/2},&s\leq8D,\\
            b_R R^{0.01}+b_R^{3/2}R^{1/2},&s>8D,
        \end{cases}\\
    \|\mathfrak{j}_{Y,R}\|_{L^2(\mathcal{A})}
        &\lesssim_* b_R^{3/2}R^{1-d}
              +b_R\min\{R^{1-d},\sqrt N R^{2\delta}\}.
\end{align*}
For the first bound use \eqref{Eq-3.45} and (\rowref{III}).
Up to $8D$ decompose
\[
    W-A_D=(1-\vartheta(x/D))W+
        \vartheta(x/D)(1-l)\sum_\nu(W_\nu-Z_{\nu,D}).
\]
After $8D$, $|X_s|\gtrsim s$ since the line met the emitting ball.
Localize $W$ to this exterior region at scale $R$. For each resulting
component $F$ of sign $\nu$, also after spatial derivatives,
\[
    |F|_R\lesssim_* M
     \begin{cases}
         R^{-1/2}&s\leq 8D,\\
         R^{-0.99}&s>8D,
     \end{cases}
    \qquad |(\partial_s-\lambda_\nu)F|_R\lesssim_* M R^{-1}.
\]
Use \eqref{Eq-3.38} and \eqref{Eq-3.34}, with $q\gtrsim1/\ell_D$
on $1-l$. For the commutator use the first kernel moment of a smooth
extension of $\lambda_\nu$ and the energy near the cutoff.
The kernel decays rapidly away from the transition.
Apply \eqref{Eq-3.49} on either side of $8D$.

For $Y_\nu$ use \eqref{Eq-3.49} with source $C_\nu$. On a fixed
enlargement of $e^{|v|^2/2}\sim N$, \eqref{Eq-2.11} gives
$q\gtrsim1/\ell_D$ and $\gamma^{-1/2}\lesssim\sqrt N$ on
$\operatorname{supp}\widetilde\chi_\nu$. Thus (\rowref{II}) and
\eqref{Eq-2.26} give
\[
    \mathcal{T}_{I_R}(\widetilde\chi_\nu Y_\nu)
       \lesssim_* M\min\{R^{-d},\sqrt N R^{-1+2\delta}\}.
\]
Sum in $R$ with $b_R\leq\min(1,D/R)$ to obtain \eqref{Eq-4.10e}.

For part \textup{(ii)} put $p'_t=p_U(t,X_t,V_t)$. We also have
\begin{align}\tag{\ref*{Eq-4.10}f}\label{Eq-4.10f}
    \big\|\mathfrak{j}+(S/M)\|p'_t\|_V\big\|_{L^2(\mathcal{A})}
        \lesssim_*\sum_{D/4\leq R\leq S} b_R R^{0.51}
        \min\left(1,\frac{D+N}{R}\right)^{1/2}.
\end{align}
For $\mathfrak{j}$ sum the preceding bounds. For $p'_t$ use both
$u$ terms of \eqref{Eq-3.49} for $Y_\nu$ and the exterior part of
$W_\nu$. For $t\geq S/2$ the path is in the exterior. The interior
kernel decays rapidly there, even after one time derivative.
The section in velocity has volume $O_*(b_R^3)$ for $|x|\lesssim_*R$,
so the $L^2(\mathcal{A})$ estimate still gains $b_R$.
Use $L^2$ and variation on $[S-1,S]$ to bound $p'_S$, then add
the variation on $I_S$. This includes $t_*=S$.

\medskip
\noindent\textit{Step 3. The velocity correction.}
On $[D/2,8D]$ put
\begin{align*}
    T_\nu=\frac{1-\chi(\Theta/p_0)}{i\nu\Theta},\qquad
        \varpi=\vartheta(x/D)\sum_\nu
        \big(l\,d_\nu^{-1} W_\nu+T_\nu(1-l)Z_{\nu,D}\big).
\end{align*}
The signs give conjugate terms. Cut off smoothly from $R_v$ to $2R_v$
in velocity and extend by zero in time. At $D/2$ take right derivatives.
The integrals and their velocity derivatives vanish there.
On $\mathcal{A}_0$, $\varpi$ vanishes near $8D$.
By \eqref{Eq-3.10} and Proposition~\ref{Prop-3.7},
\begin{align}\tag{\ref*{Eq-4.10}g}\label{Eq-4.10g}
    \sup|\varpi|\lesssim M/D,\qquad
        |\partial_v^j\varpi|\lesssim_* M D^{-3/2}(p_0+|\Theta|)^{-1-j}\quad(0\leq j\leq 3).
\end{align}
The first bound is uniform since $l$ has uniformly bounded kernel
mass, the high coefficient is bounded by $C/p_0$, and the low divisors grow at
most polynomially in $\ell_D$.
On a shell $I$ of size $p$ on a nearby free line we have
\begin{align}
    \|\varpi\|_\infty+p\|\nabla_v\varpi\|_\infty&\lesssim_* M D^{-3/2}/p, \nonumber\\
    \|\varpi\|_V+p\|\nabla_v\varpi\|_V&\lesssim_* M/D, \tag{\ref*{Eq-4.10}h}\label{Eq-4.10h}\\
    \operatorname{Var}_I(A_D-\mathcal{D}_0\varpi)&\lesssim_*(M/D)p_0/p. \nonumber
\end{align}
Take $\nabla_v$ at fixed position. These bounds include four
derivatives in $(y',Dv')$. On trajectories they hold with
$\mathcal{D}_E$ in place of $\mathcal{D}_0$, without gradients or
parameter derivatives.

At low frequencies apply \eqref{Eq-3.1a} with supremum
$O_*(MD^{-3/2})$ and total variation $O_*(MD^{-1/2})$.
After subtracting the low wave, the divided source, cutoff derivative
and acceleration have $L^1$ norm $O_*(MD^{-3/2})$ by
\eqref{Eq-3.34} and Proposition~\ref{Prop-3.2}.

For $U=\vartheta(1-l)Z_{\nu,D}$ we have
\begin{align*}
    \frac{d}{dr}(T_\nu U)
        =(1-\chi(\Theta/p_0))U+T_\nu JU+\dot T_\nu U.
\end{align*}
Since $|\dot\Theta|\lesssim_* D^{-1}$, the size and total variation
of $T_\nu$ are $O_*(1/p)$. Hence
\begin{align*}
    \operatorname{Var}_I(T_\nu JU)
        &\lesssim_* p^{-1}M D^{-3/2},\\
    \int_I|\dot T_\nu U|\,d r
        &\lesssim_* p^{-1}M D^{-3/2}
\end{align*}
by \eqref{Eq-4.10d}. The part $\chi(\Theta/p_0)U$ is confined
to $p\lesssim p_0$ and contributes $O_*(M/D)$. This gives the last
two bounds in \eqref{Eq-4.10h} for $\varpi$.

Parameter derivatives insert spatial derivatives and powers of $r/D$.
On $\Theta$ they cost $O_*(D^{-1})$, or $O_*(D^{-2})$ after a time
derivative. For $p\nabla_v\varpi$, $p\nabla_v T_\nu$ satisfies the
bounds for $T_\nu$, and $i\nu\Theta p\nabla_v T_\nu$ has size and
total variation $O_*(1)$.

\medskip
\noindent\textit{Step 4. Velocity derivatives of the free solution.}
Let $u_i=\nabla_v^i\Psi_0$ for $0\leq i\leq2$, and put
$A=E^{\mathrm{osc}}$. On the nearby free lines the following bounds
hold up to a factor $C_*M$, also after four derivatives in $(y',Dv')$
and three further spatial derivatives.
\begin{equation*}\tag{\ref*{Eq-4.10}i}\label{Eq-4.10i}
    \arraycolsep=7pt
    \begin{array}{@{}lcc@{}}
        \toprule
        &\text{Before the crossing}&\text{At and after the crossing}\\
        \midrule
        \sup_I|u_0|& p_0/(Dp)&1/D\\
        \sup_I|u_1|+\operatorname{TV}_I u_1& p_0&p\\
        \|u_2\|_V&Dpp_0&Dp^2\\
        \bottomrule
    \end{array}
\end{equation*}
Indeed, $[\mathcal{D}_0,\nabla_v]=-\nabla_x$, so that
\begin{align*}
    \mathcal{D}_0 u_0&=G^\circ,\\
    \mathcal{D}_0 u_1&=\nabla_v G^\circ-\nabla_xu_0,\\
    \mathcal{D}_0 (u_2)_{ij}&=\partial_{v_iv_j}G^\circ
        -\partial_{x_i}(u_1)_j-\partial_{x_j}(u_1)_i.
\end{align*}
By \eqref{Eq-4.10d} the integral of $G^\circ$ on any subinterval is
$O_*(M/D)$. On a shell of size $h$ away from the center, use
\[
    U=a(\dot U-JU),\qquad a=(i\nu\Theta)^{-1},\qquad
    \|a\|_\infty+\operatorname{TV}_I a\lesssim_* h^{-1}.
\]
One integration by parts gives $C_*Mp_0/(Dh)$, also for a primitive
of $A_D$ by \eqref{Eq-4.10h}. Summing down to $p$ before the crossing
gives the first row. Integrate the equation for $u_1$ absolutely.
Each earlier shell costs at most $C_*Mp_0$.

For $u_2$ and $s\leq r_c$ use the free formula
\[
    u_2(s,x,v)=\int_{D/2}^s
        \big[(\nabla_v-(s-r)\nabla_x)^{\otimes2}G^\circ\big]
         (r,x-(s-r)v,v)\,d r.
\]
Terms with at most one factor $s-r$ are $O_*(M)$ by the primitive
bound. For the last term the central interval contributes
$C_*M(Dp_0)^3D^{-3/2}=C_*M$. On an earlier shell of size $h$,
let $c$ be $(s-r)^2$ times its cutoff. Then, for $j\leq3$,
\[
    |c^{(j)}|\lesssim_*(Dh)^{2-j},\qquad
    |a^{(j)}|\lesssim_* h^{-1}(Dh)^{-j}.
\]
Integrating twice by parts gives
\begin{align*}
    \int c U\,d r=\int\big((a(ac)')'U+
        (a(ac)'+(a^2c)')JU+a^2 c J^2 U\big)\,d r.
\end{align*}
Include the emission cutoffs in $U$. There are no boundary terms since
$c(s)=c'(s)=0$ and the source vanishes to first order at $D/2$.
Integrate the first term absolutely and apply \eqref{Eq-4.10d}
with coefficient variation to the others. The bound is
\begin{align*}
    C_*M\big(h^{-2}(Dh)D^{-3/2}
        +(D/h)D^{-3/2}+D^2D^{-2}\big)\lesssim_* M.
\end{align*}
Parameter derivatives may be taken on the original integral.
The equation for $u_2$ bounds its variation by $C_*M Dpp_0$ before
the center. From the center onward, summing up to the shell of size
$p$ gives $C_*M Dp^2$. This proves \eqref{Eq-4.10i}.

\medskip
\noindent\textit{Step 5. Cancellation in the first variation.}
Let $L_*=\nabla_v\Psi_1+u_2\varpi$. On the same lines, including the
four parameter derivatives, we have
\begin{equation*}\tag{\ref*{Eq-4.10}j}\label{Eq-4.10j}
    \begin{aligned}
        D\sup_I(|\Psi_1|+|\nabla_x\Psi_1|)
            &\lesssim_* M^2\begin{cases}
                p_0^2/p+p_0 \mathfrak{j} &\text{before the center},\\
                p_0+\mathfrak{j}         &\text{on and after the center},
            \end{cases}\\
        \|L_*\|_V&\lesssim_* M^2 p(p_0+\mathfrak{j}).
    \end{aligned}
\end{equation*}
By \eqref{Eq-4.10h}, a primitive of $A$ on a shell of size $h$ is
$O_*(M(p_0/h+\mathfrak{j})/D)$. Apply \eqref{Eq-4.10i} to
$\mathcal{D}_0\Psi_1=-A\cdot u_1$ and its spatial derivatives.
Before the crossing sum the first expression below. At and after
the crossing take $p=p_0$ in the first and add the second.
\begin{align*}
    \sum_{h\gtrsim p}p_0(p_0/h+\mathfrak{j})
        &\lesssim_* p_0^2/p+p_0\mathfrak{j},\\
    \sum_{h\lesssim p}h(p_0/h+\mathfrak{j})&\lesssim_* p_0+\mathfrak{j}.
\end{align*}
This also proves \eqref{Eq-4.10b}, since on free lines
$\|\mathfrak{j}/D\|_2\lesssim_*D^{-d}$ by \eqref{Eq-4.10e}
and the integrals vanish off $\mathcal{A}_0$.

The choice of $L_*$ gives
\begin{align*}
    \mathcal{D}_0\nabla_v\Psi_1&=-u_2 A-\nabla_x\Psi_1,\\
    \mathcal{D}_0 L_*&=u_2(\mathcal{D}_0\varpi-A)+(\mathcal{D}_0u_2)\varpi-\nabla_x\Psi_1.
\end{align*}
Apply \eqref{Eq-3.1} and \eqref{Eq-4.10i} to the first product.
Integrate the other terms absolutely. Since
\[
    D\operatorname{Var}_I(\mathcal{D}_0\varpi-A)
       \lesssim_* M(p_0/h+\mathfrak{j}),\qquad
    \int_I|\varpi|\,d r\lesssim_* Mp_0,
\]
we get
\[
    \operatorname{Var}_I(\mathcal{D}_0 L_*)\lesssim_* M^2(p_0+\mathfrak{j})
      \begin{cases}
          p_0 &\text{before the crossing},\\
          h   &\text{at and after the crossing}.
      \end{cases}
\]
Summing from $D/2$ proves \eqref{Eq-4.10j}.
In \eqref{Eq-3.1} take mesh $S^{-100}$. Each of at most two free
integrals and two velocity derivatives costs $O_*(S)$. Scaled time
derivatives and inverse widths in $\varpi$ cost $O_*(D)$.
The mesh errors are $O_*(M^2S^{-10})$.

After the line leaves the cone, $G^\circ=A_D=\varpi=0$.
For $r_+<s\leq8D$ we therefore continue $\Psi_0,\Psi_1$ by
\[
    \mathcal{D}_0\Psi_0=0,\qquad
    \mathcal{D}_0\Psi_1=-A\cdot u_1,\qquad
    \operatorname{Var}_{I}(A)\lesssim_* M\mathfrak{j}/D
\]
on each remaining shell $I$. With the values at $r_+$ as initial data, \eqref{Eq-4.10i}--\eqref{Eq-4.10j}
extend to $\min(8D,t_*)$.

For $s\in I_R$ with $s>8D$, consider the free lines with
$|y'-y|+R|v'-w|\leq C$. Up to four derivatives in $(y',Rv')$, we have
\begin{align}\tag{\ref*{Eq-4.10}k}\label{Eq-4.10k}
    \|u_i\|_V\lesssim_* M R^i/D\quad(0\leq i\leq 2),\qquad
        D\|\Psi_1\|_V+(D/R)\|\nabla_v\Psi_1\|_V\lesssim_*
        M^2(p_0+\mathfrak{j}).
\end{align}
Differentiate the free evolution of $u_0$ from $8D$ and integrate the equations for
$\Psi_1,\nabla_v\Psi_1$ above. On $I_L$ apply \eqref{Eq-3.1} with
$\operatorname{Var}_{I_L}(A)\lesssim_* M\mathfrak{j}/L$.
Estimate $\nabla_x\Psi_1$ as $\Psi_1$ and sum up to $R$.
Since $D\leq R$, the earlier parameter bounds suffice.

\medskip
\noindent\textit{Step 6. Comparison along characteristics.}
Put $\varpi_s=\varpi(s,X_s,V_s)$, $v'_s=V_s-\varpi_s$ and
$R_s=E(s,X_s)-\dot\varpi_s$. We evaluate $\mathcal{E}_i$ at $(s,X_s,V_s)$.
For $u_i,\Psi_1$ and their derivatives we use $(s,X_s,v'_s)$.
Both errors vanish at $D/2$ and off $\mathcal{A}_0$ by
\eqref{Eq-3.18}, \eqref{Eq-4.10g} and the cutoffs.
There is no jump at $8D$.
We prove
\begin{equation*}\tag{\ref*{Eq-4.10}l}\label{Eq-4.10l}
    \begin{aligned}
        D\|\mathcal{E}_0\|_V&\lesssim_* M^2\min(1,p_0+\mathfrak{j}),\\
        D\|\mathcal{E}_1\|_V&\lesssim_* M^2\min(1,p_0^2+\mathfrak{j}_{\mathrm{reg}}+\mathfrak{j}^2).
    \end{aligned}
\end{equation*}
Apply \eqref{Eq-3.2} with parameters $(X_s-sv'_s,Rv'_s)$, taking
$R=D$ on the crossing interval. Their distance from $(y,Rw)$
is bounded by \eqref{Eq-3.18} and \eqref{Eq-4.10g}. Their $2$-variation
is $O_*(1)$ by \eqref{Eq-4.10c} and \eqref{Eq-4.10h}.
In particular, on the shell of size $p$,
\begin{align*}
    \|u_1\|_V\lesssim_* M p,\qquad
        \|\nabla_v\Psi_1+u_2 \varpi_s\|_V\lesssim_* M^2 p(p_0+\mathfrak{j}).
\end{align*}
In \eqref{Eq-4.10j} the correction is evaluated at $v'_s$.
On the segment from $v'_s$ to $V_s$,
$\|\nabla_v\varpi\|_V\lesssim_*M/(Dp)$ by the same argument. Thus
\begin{align*}
    \|\varpi_s-\varpi(s,X_s,v'_s)\|_V&\lesssim_* M^2/(D^2p),\\
    \|u_2(\varpi_s-\varpi(s,X_s,v'_s))\|_V&\lesssim_* M^3p/D.
\end{align*}

At the shifted arguments the derivative along the characteristic is
$\mathcal{D}_0+\varpi_s\cdot\nabla_x+R_s\cdot\nabla_v$. Write $\Delta G^\circ$ for the value at $V_s$
minus that at $v'_s$. Direct differentiation gives
\begin{align*}
    \dot{\mathcal{E}}_0&=\Delta G^\circ-\varpi_s\cdot\nabla_x u_0-R_s\cdot u_1,\\
    \dot{\mathcal{E}}_1&=\Delta G^\circ-\varpi_s\cdot\nabla_vG^\circ(s,X_s,v'_s)
        -E^{\mathrm{reg}}(s,X_s)\cdot u_1\\
    &\quad -\varpi_s\cdot[(\varpi_s\cdot\nabla_x)u_1+\nabla_x\Psi_1]
        -R_s\cdot (\nabla_v\Psi_1+u_2 \varpi_s).
\end{align*}
Here $[\mathcal{D}_0,\nabla_v]=-\nabla_x$ cancels the term in
$\nabla_xu_0$, and $R_s+\dot\varpi_s-A(s,X_s)=E^{\mathrm{reg}}(s,X_s)$.

On a shell of size $p$, \eqref{Eq-4.10h} gives
\[
    D\operatorname{Var}_I(R_s)\lesssim_* M(p_0/p+\mathfrak{j}),\qquad
        \int_I |\varpi_s|\,d s\lesssim_* M p_0.
\]
For $\dot{\mathcal{E}}_0$ integrate the first two terms absolutely and use
\eqref{Eq-3.1} on the third. This gives
\[
    D\operatorname{Var}_I(\dot{\mathcal{E}}_0)
        \lesssim_* M^2\big(p_0+p(p_0/p+\mathfrak{j})\big)\lesssim_* M^2(p_0+\mathfrak{j}).
\]
The remainder in $G^\circ$ is $O_*(MD^{-3/2}|\varpi_s|^2)$.
After integration it contributes at most $C_*M^3D^{-5/2}/p$
to $D\operatorname{Var}_I(\dot{\mathcal{E}}_1)$.
Use \eqref{Eq-3.1} for $E^{\mathrm{reg}}$ and $R_s$ and integrate
the spatial derivatives absolutely. Thus
\begin{align*}
    D\operatorname{Var}_I(\dot{\mathcal{E}}_1)
        &\lesssim_* M^2\big(\mathfrak{j}_{\mathrm{reg}}+D^{-1}
           +p_0(p_0+\mathfrak{j})+(p_0/p+\mathfrak{j})p(p_0+\mathfrak{j})\big)\\
        &\lesssim_* M^2(p_0^2+\mathfrak{j}_{\mathrm{reg}}+\mathfrak{j}^2).
\end{align*}
For $s>r_+$,
\[
    \dot{\mathcal{E}}_0=-E\cdot u_1,\qquad
    \dot{\mathcal{E}}_1=-E^{\mathrm{reg}}\cdot u_1-E\cdot\nabla_v\Psi_1.
\]
Using \eqref{Eq-4.10i}--\eqref{Eq-4.10j} up to $8D$ and \eqref{Eq-4.10k}
thereafter, the corresponding bounds, apart from $C_*M^2$,
are $\mathfrak{j}$ and $\mathfrak{j}_{\mathrm{reg}}+\mathfrak{j}(p_0+\mathfrak{j})$. Summing and using
$\|\mathfrak{j}\|_\infty\lesssim_*1$ proves \eqref{Eq-4.10l}.

\medskip
\noindent\textit{Step 7. Velocity averaging and removal of the shift.}
For \eqref{Eq-4.10} take $G^\circ=N\widetilde G_{D,N}$. Since $D\leq S/64$,
$\varpi=0$ on $I_S$. The prescribed shift $p'_t$ satisfies
\[
    \|p'_t\|_\infty\lesssim_* M S^{-3/2},\qquad
        \int_{I_S}|\dot p'_t|\,d t\lesssim_* M S^{-1/2}
\]
by \eqref{Eq-2.14}, \eqref{Eq-3.34}, (\rowref{I}) and (\rowref{V}).
Thus $S\|p'_t\|_V\lesssim_* M$ by \eqref{Eq-3.1a}. Tracing back to the
source, the extra displacement is $O_*(MS^{-1/2})$. This proves the
support assertion by \eqref{Eq-3.18} and \eqref{Eq-3.29}.
Using \eqref{Eq-3.2} and \eqref{Eq-4.10k} on the velocity segment,
we get
\[
    \|B_0(t,X_t,V_t)\|_V\leq\|\mathcal{E}_0\|_V+C_*M(S/D)\|p'_t\|_V.
\]
Hence, by \eqref{Eq-4.10l},
\[
    \|B_0(t,X_t,V_t)\|_V\lesssim_*
        \frac{M^2}{D}\min\big\{1,D^{-1/2}+\mathfrak{j}+(S/M)\|p'_t\|_V\big\}.
\]
Taking the $L^2(\mathcal{A})$ norm and using \eqref{Eq-4.10f}
proves \eqref{Eq-4.10}.

For \textup{(i)} take $G^\circ=NG_{D,N}$. By \eqref{Eq-4.10e},
\begin{align*}
    \|\mathfrak{j}(\mathfrak{j}_{\mathrm{reg}}+\mathfrak{j}_{W-A_D})\|_2&\lesssim_*\sqrt D,\\
    \|\mathfrak{j}_Y^2\|_2&\leq\|\mathfrak{j}_Y\|_\infty\|\mathfrak{j}_Y\|_2
        \lesssim_* D^{1-d-\eta_0}\lesssim \sqrt D.
\end{align*}
Consequently, by \eqref{Eq-4.10l} and $|\mathcal{A}_0|\lesssim_*D^3$,
\begin{align*}
    \big\|\|\mathcal{E}_0\|_V\big\|_2
       &\lesssim_* (M^2/D)\big(p_0D^{3/2}+D^{1-d}\big)\lesssim M^2,\\
    \big\|\|\mathcal{E}_1\|_V\big\|_2
       &\lesssim_* (M^2/D)\big(p_0^2D^{3/2}+\sqrt D\big)\lesssim M^2D^{-1/2}.
\end{align*}
By \eqref{Eq-4.10c} we may take $b_S\leq D/S$ in \eqref{Eq-3.46}.
Expand $a$ in a Fourier series in $\xi/Q$. Each harmonic gives a fixed
spatial translation, and the $V^2$ norms of the coefficients evaluated
at $V_t$ sum to $O_*(1)$. Since $\log(2+Q)d_S(Q)\lesssim1+d_S(Q)$,
this gives the first bound in \eqref{Eq-4.10a}. For $\mathcal{M}_\sigma$,
$q\gtrsim1/\ell_D$ on the velocity support, so the same argument gives
the second bound with at most logarithmic losses.

We remove $\varpi$ only when $S\sim D$. At fixed $t,x$ put
$v_\lambda=v-\lambda\varpi(v)$. Taylor's formula gives
\begin{align*}
    u(v)-u(v_1)&=\int_0^1 \varpi(v)\cdot\nabla u(v_\lambda)\,d \lambda,\\
    u(v)-u(v_1)-\varpi(v)\cdot\nabla u(v_1)
        &=\int_0^1 \lambda \varpi(v)^{\otimes2}:\nabla^2u(v_\lambda)\,d \lambda.
\end{align*}
Use the first identity for $\Psi_0$ in \eqref{Eq-4.8} and for
$\Psi_1$ in \eqref{Eq-4.9}, and the second for $\Psi_0$ in
\eqref{Eq-4.9}. The Fourier expansion above reduces the estimate to
smooth velocity tests with summable bounds through two derivatives.

Localize to $p_0+|\Theta|\sim h$. By \eqref{Eq-4.10g},
\[
    \max_{0\leq k\leq3}\|(h\partial_v)^k(\varpi/h)\|_\infty
        \lesssim_* M D^{-3/2}h^{-2}\ll1.
\]
The scaled inverse displacement and Jacobian error obey the same
bound through two derivatives. Change variables to $v_\lambda$
and integrate by parts $j$ times, $j=1,2$. The coefficient is
$O_*((MD^{-3/2}h^{-2})^j)$. The shell and its image have volume
$O_*(h)$ since $\Theta$ is affine in $v$ and $|\kappa|\gtrsim1/\ell_D$
on small shells. The space-time volume is $O(D^4)$.
By \eqref{Eq-4.10b} the two $L^2_{t,x}$ bounds are
\begin{align*}
    C_* M^2 D^2 D^{-5/2}h^{-1}&\lesssim_* M^2,\\
    C_* M^3 D^2\big(D^{-4}h^{-3}+D^{-3}h^{-1}\big)
        &\lesssim_* M^3D^{-1/2}.
\end{align*}
For $R$ use Cauchy--Schwarz in velocity and translation in $x$ at
fixed $v_\lambda$. This gives
$C_*M^3 D^{-1-d}h^{-3/2}\lesssim_* M^3D^{-1/4-d}$.
Summing the shells proves \eqref{Eq-4.8} and reduces
\eqref{Eq-4.9} to the estimate of $\mathcal{M}_\sigma\Psi_1$.

\medskip
\noindent\textit{Step 8. The resonant average of the first variation.}
Let $r\leq s\leq t$ and put $a=t-s$, $c=s-r$.
If $a+c\leq S^{0.1}$, then $D\sim S$. At fixed $v$,
\eqref{Eq-3.10}, (\rowref{V}) and Proposition~\ref{Prop-3.7}
bound the field in $L^\infty_x$ by $CMS^{-3/2}$ and the differentiated
free translate of $NG_{D,N}$ in $L^2_x$ by $C_*M(1+c)$. Hence
\begin{align*}
    |\mathcal{M}_\sigma\Psi_1^{\mathrm{short}}|_S
        \lesssim_* M^2 S^{-3/2}S^{1/2}
        \int_{a,c\geq 0,\ a+c\leq S^{0.1}}(1+c)\,d a\,d c
        \lesssim_* M^2 S^{-0.7}\lesssim M^2\sqrt{D}/S.
\end{align*}

For $a+c>S^{0.1}$ let $\eta,\kappa$ be the frequencies of the two
waves, of signs $\nu,\nu'$, and $\omega$ the frequency shift from
the spatial cutoff at emission. We may restrict to
$|\omega|\leq D^{-1/2}$ up to a rapid error, since the rescaled
cutoff is Schwartz and $D\geq S^{\tau_0}$. Put
\[
    \xi_1=\eta+\omega,\qquad \xi=\xi_1+\kappa,\qquad
    p=a\xi+c\xi_1.
\]
With $d_{\nu'}=d_{\nu'}(\kappa,v)$ as in \eqref{Eq-2.9}, the two resonance
cutoffs give
\begin{align*}
    \eta\cdot v&=-\nu\Omega(\eta)+O(q_0^2),\qquad
    \xi\cdot v=-\sigma\Omega(\xi)+O(q_0^2),\\
    \Im d_{\nu'}&=\nu'+\nu-\sigma+O(q_0^2+D^{-1/2}\ell_S).
\end{align*}
Since $\nu'+\nu-\sigma$ is odd, $|d_{\nu'}|\geq1/2$.
Extend $1/d_{\nu'}$ smoothly off the support.

Fix components $j,k$ of $Z_{\nu,D}$ and $U_{\nu'}$, respectively.
After factoring out
\[
    (2\pi)^{-6}\alpha_D(r)D^3\widehat{\vartheta}(D\omega)
        (\widehat{Z}_{\nu,D})_j(r,\eta),
\]
the integrand is $e^{-ip\cdot v}(\widehat{U}_{\nu'})_k(s,\kappa)P(c)$,
where
\begin{align*}
    P(c)&=-m_\sigma(\xi)\chi_\sigma(\xi,v)
        \big(\partial_{v_k}-ic(\xi_1)_k\big)
        \big[N\tau_N(v)\mu(v)v_j\chi_\nu(\eta,v)\big]\\
        &=P_0+cP_1.
\end{align*}
The factor $c$ comes from differentiating $e^{-ic\xi_1\cdot v}$.
All fixed velocity derivatives of $P_0,P_1$ are $O_*(1)$ on
$|v|\lesssim\ell_S$. Suppressing $k$, set
\[
    \widetilde{P}=\frac{P}{d_{\nu'}}-\frac{P_1}{d_{\nu'}^2},\qquad
    (\partial_c+d_{\nu'})\widetilde{P}=P.
\]
Since $\partial_sp=-\kappa$ at fixed $r,t$, \eqref{Eq-2.14} gives
\begin{align*}
    e^{-ip\cdot v}\widehat{U}_{\nu'}P
        &=\partial_s\big(e^{-ip\cdot v}\widehat{U}_{\nu'}\widetilde{P}\big)
         -e^{-ip\cdot v}(\widehat{B}_{\nu'}+\widehat{C}_{\nu'})\widetilde{P}.
\end{align*}
Integration in $v$ gives $C_{*,m}(1+c)\langle p\rangle^{-m}$.
At $s=r,t$, $|p|\gtrsim(a+c)/\ell_S$ since $|\xi|,|\xi_1|\gtrsim1/\ell_S$.
Both boundary terms decay rapidly. Only now restrict to $|p|\leq S^{0.05}$.
Then $a,c\gtrsim(a+c)/\ell_S$ and $s\gtrsim S/\ell_S$ since
$s\geq\max(r,c)$ and $a+c=t-r$.
By \eqref{Eq-3.34} and \eqref{Eq-2.26},
\[
    \|\widehat{B}_{\nu'}+\widehat{C}_{\nu'}\|_{L^2_{s,\kappa}(s\gtrsim S/\ell_S)}
        \lesssim_* M S^{-1+\delta}.
\]
At fixed $a,c,\xi,\omega$ change variables from $\eta$ to $p$.
Then $d\eta=c^{-3}\,d p$ and $\kappa=(1+a/c)\xi-p/c$.
Using the Fourier supremum $CM$ of the emitting wave gives
\begin{align*}
    &C_* M c^{-3}\int (1+c)\langle p\rangle^{-5}
        \|(\widehat{B}_{\nu'}+\widehat{C}_{\nu'})(s,(1+a/c)\xi-p/c)\|_{L^2_\xi}\,d p\\
    &\qquad\lesssim_* M(1+a+c)^{-2}
          \|(\widehat{B}_{\nu'}+\widehat{C}_{\nu'})(s)\|_{L^2_\kappa}.
\end{align*}
Apply Minkowski's inequality. For $D\sim S$ use
\[
    \int_0^{2S}\frac{b\,d b}{(1+b)^2}\lesssim\log(2+S),\qquad b=a+c.
\]
For $D\ll S$, $a+c\sim S$. At fixed $t,a$, $s=t-a$ is independent
of $c$, whose range has length $O(D)$. Thus the integral in $a,c$
is $O(D/S)$. In either case,
\begin{align*}
    |\mathcal{M}_\sigma\Psi_1^{\mathrm{long}}|_S
        &\lesssim_* M^2(D/S) S^{-1+\delta}\lesssim M^2\sqrt D/S.
\end{align*}
Together with the short-time estimate this proves \eqref{Eq-4.9}.
\end{proof}

\subsection{Energy of the resonant waves}\label{Subsec-4.3}
Since $\gamma$ vanishes to infinite order at zero, we group
frequencies by damping time. For $\xi\ne0$ in the pole ball put
\[
    P_L^\gamma=\chi(L\gamma)-\chi(2L\gamma),\qquad
        L=1,2,4,\ldots,\qquad m_L=\min(T,L).
\]
On the support of $P_L^\gamma$ we have $\gamma\sim L^{-1}$
and $|\nabla_\xi^j P_L^\gamma|\lesssim_j\ell_L^{3j}$.
The effective time of integration on $[0,2T]$ is thus of order $m_L$.
Let $S\leq T$. If $A$ is supported in time on $I_S$ and in frequency
where $\gamma\sim L^{-1}$, then
\begin{align}\label{Eq-4.11}
    |\mathcal{P}_\sigma A|_T\lesssim (S/T)^{1/2}m_L
        e^{-c T\mathbf{1}_{\{S<T/4\}}/L}|A|_S.
\end{align}
The estimate holds also with weights $\langle x/(T\ell_T)\rangle$
on the left and $\langle x/(S\ell_T)\rangle$ on the right.
For $S\geq T/4$ use Young's inequality. For $S<T/4$ use
$\sqrt{ST}e^{-2cT/L}\lesssim(S/T)^{1/2}m_L e^{-cT/L}$.
For the weights apply $(T\ell_T)^{-1}\nabla_\xi$ and use
$|\nabla\lambda_\sigma|\lesssim1$.

On the support of $\mathcal{M}_\sigma P_L^\gamma$,
\eqref{Eq-2.11} and \eqref{Eq-3.29} give
$N^{-1}\lesssim q^3\gamma(q)$ for particles emitted with $\mu(v)\sim N^{-1}$.
Hence $m_L\lesssim N$. The gain in \eqref{Eq-4.9} offsets
the time integral in \eqref{Eq-4.11}, since
\[
    \left(\frac ST\right)^{1/2}\frac{m_L}{N}\frac{\sqrt D}{S}
        \lesssim T^{-1/2}\left(\frac DS\right)^{1/2}.
\]

To isolate the contribution of $Y$, set
\[
    C_\sigma^Y=\mathcal{M}_\sigma\mathcal{R}[G^Y],\qquad
    C_\sigma^0=C_\sigma-C_\sigma^Y.
\]

\par\smallskip\noindent\emph{Estimates for the sources.}
Using \eqref{Eq-2.21} and \eqref{Eq-4.7}, we write
\begin{align*}
    G&=G^r+G^W+G^Y,\qquad
    \alpha_D\tau_N G^W=G_{D,N}+G^e_{D,N},\\
    G^r&=\mu v\cdot\Big(E^{\mathrm{reg}}-\sum_\nu F_\nu(B_\nu+C_\nu)\Big)
          -E\cdot\nabla_v h_p.
\end{align*}
For sources localized by $\alpha_D$ take $\mathcal{N}_{D,m}$ and
$|\cdot|_{D,*}$, the space-time $L^2$ norm summed over signs, on
$[D/2,2D]$ ($[0,2]$ for $D=1$), intersected with $[0,t_*]$.
On $\operatorname{supp}\tau_N$, $\lesssim_*$ allows powers of $\ell_N$.
For fixed $m\geq0$,
\begin{align}
    N\|\langle v\rangle^m\langle x\rangle\tau_N\widetilde h(0)\|_2
        &\lesssim_* M, \nonumber\\
    N\mathcal{N}_{D,m}(\alpha_D\tau_N G^r)
        &\lesssim_* MD^{-1+\delta}, \nonumber\\
    N\mathcal{N}_{D,m}(\alpha_D\tau_N G^W)
        &\lesssim_* M\sqrt D, \tag{\ref*{Eq-4.11}a}\label{Eq-4.11a}\\
    N\mathcal{N}_{D,m}(G^e_{D,N})
        &\lesssim_* M\min\{D^{-1/2},\sqrt N/D\}, \nonumber\\
    N\mathcal{N}_{D,m}(\alpha_D\tau_N G^Y)
        &\lesssim_* M/D+\min\{|Y|_{D,*},M\sqrt N D^{-1+2\delta},MN D^{-1+\delta}\}. \nonumber
\end{align}
The last estimate also holds with $Y$ replaced by $(1-\chi(D^{0.01}\gamma))Y$.

On $\operatorname{supp}\tau_N$,
$N|\partial_v^j\mu|\lesssim_j\langle v\rangle^{|j|}$.
Apply \eqref{Eq-3.32}--\eqref{Eq-3.34} to $\widetilde h(0)=-h_p(0)$
and the linear part of $G^r$. In the product put $w_D$ on $h_p$.
By \eqref{Eq-3.32}, \eqref{Eq-2.26}, (\rowref{V}) and \eqref{Eq-3.26},
\[
    \|w_D U_\nu\|_{\infty,2}+D\|w_D U_\nu\|_{2,\infty}\lesssim_* M.
\]
This also holds for $\nabla U_\nu$ by frequency localization.
Pair $L^2_sL^\infty_x$ with $L^\infty_sL^2_x$ for the waves and
$L^2_sH^{0.9}_x$ with $L^\infty_sW^{1,\infty}_x$ for $E^{\mathrm{reg}}$.

On $\operatorname{supp}\tau_N\cap\operatorname{supp}\chi_\nu$,
\eqref{Eq-2.6} and \eqref{Eq-2.11} give
\[
    q^{-1}\lesssim\ell_N,\qquad \gamma^{-1}\lesssim Nq^3,\qquad
    |\partial_\xi^i\partial_v^j(\gamma^{-b}\chi_\nu)|\lesssim_* N^b
       \quad(0\leq b\leq1).
\]
For $W$ take $b=0$. For $Y$ take $b=0,1/2,1$ and use $|Y|_{D,*}$,
\eqref{Eq-2.26}, \eqref{Eq-3.33}, respectively.
For any $\alpha>0$, $w_D\lesssim_\alpha D^\alpha$ on
$|x|\leq C_\alpha D^{1+\alpha}$. Outside, \eqref{Eq-3.26} gives
\[
    M\sqrt D\sum_{R\geq C_\alpha D^{1+\alpha}}
        (R/D)R^{-3/2+\iota}\lesssim_* M/D.
\]
This also applies to the truncated $Y$, since the localized kernel
has moments bounded by powers of $\ell_D$.

For $G^e_{D,N}$ the part of $Z_{\nu,D}$ outside the spatial cutoff
is rapidly decreasing by Proposition~\ref{Prop-3.7}.
If $\ell_N\leq D^{2\eta_0}$, \eqref{Eq-3.38} gives
\[
    |\mathbf 1_{\{q\geq c/\ell_N\}}(\widehat W_\nu-\widehat Z_{\nu,D})|_{D,*}\lesssim M D^{-0.512},\qquad
    |\sqrt\gamma(W_\nu-Z_{\nu,D})|_{D,*}\lesssim_* M/D.
\]
If $\ell_N>D^{2\eta_0}$, powers of $D$ are absorbed by powers of $\ell_N$.
Taking $b=0,1/2$ as above proves \eqref{Eq-4.11a}.

\par\smallskip\noindent\emph{Truncation in $L$ and $N$.}
In $C_\sigma^0$ and $C_\sigma^Y$ discard first $L>T^{100}$ at observation
and then $N>T^{100}$ at emission. Each discarded part $H$ satisfies
\begin{align}\tag{\ref*{Eq-4.11}b}\label{Eq-4.11b}
    \|\gamma^{-1/2}\widehat H\|_{L^2([0,\min(2T,t_*)]\times\mathbb{R}^3_\xi)}
        \lesssim MT^{-8}.
\end{align}
Indeed, \eqref{Eq-2.11} and \eqref{Eq-3.29} give, on either support,
\[
    |m_\sigma|\gamma^{-1/2}\mu^{3/4}
        \lesssim q^{1/2}\mu^{1/4}\lesssim T^{-100/8}\mu^{1/8}.
\]
Both flows preserve volume and $\mu$ up to a constant by \eqref{Eq-3.29}.
With weight $\mu^{-3/4}$, the initial $L^2_{x,v}$ and source
$L^1_t L^2_{x,v}$ norms sum to at most $CMT^2$ by
Proposition~\ref{Prop-3.2} and \eqref{Eq-3.32}--\eqref{Eq-3.35}.
Cauchy--Schwarz in $v$ and bounded overlap give
$CMT^{5/2-100/8}$ in \eqref{Eq-4.11b}.

We use \eqref{Eq-4.8} for the velocity averages in Section~\ref{Subsec-4.4}
and \eqref{Eq-4.9} for $C_\sigma^0$.

\bookmark[level=3,dest=theorem.4.3]{Lemma 4.3. Velocity averages}
\begin{lemma}[Velocity averages]\label{Lem-4.3}
Let $a_Q$ be as in Proposition~\ref{Prop-3.9}, with constants independent of $Q$. Then
\begin{align}
    \sup_{0<Q\leq1}\frac{|\mathcal{O}_{a_Q}R_{\widetilde h}|_T}{d_T(Q)}
        +\sum_{Q>1}|\mathcal{O}_{a_Q}R_{\widetilde h}|_T
        &\lesssim_* MT^{-1},\label{Eq-4.12}\\
    T^{-1/2}|\mathcal{P}_\sigma C_\sigma^0|_T
        +\|\gamma^{-1/2}\widehat C_\sigma^0\|_{2,2}
        &\lesssim_* MT^{-1}\qquad(\sigma=\pm1).\label{Eq-4.13}
\end{align}
\end{lemma}
\begin{proof}
\medskip
\noindent\textit{Step 1. Estimates on one velocity band.}
Fix $S\leq T$, $D\leq2S$ and $L,N\leq T^{100}$. Let $F$ be one of
\[
    \delta_0\tau_N\widetilde h(0),\qquad
    \alpha_D\tau_N G^r,\qquad \alpha_D\tau_N G^W,\qquad \alpha_D\tau_N G^Y.
\]
Take $D=1$ for the initial term. For $a_Q$ at scale $S$ we have
\begin{equation*}\tag{\ref*{Eq-4.13}a}\label{Eq-4.13a}
    \begin{aligned}
        S|\mathcal{O}_{a_Q}\mathcal{R}[F]|_S
            &\lesssim_* M(1+d_S(Q)),\\
        NS|P_L^\gamma\mathcal{M}_\sigma\mathcal{R}[F]|_S
            &\lesssim_* M\sqrt{\min(D,N)}
                \qquad\text{for the first three terms}.
    \end{aligned}
\end{equation*}
Apply Proposition~\ref{Prop-3.9} on $I_{D'}$, $D'=D/2,D$, $D'\leq S$.
Use only $I_1$ for $D=1$. For $\mathcal{M}_\sigma$ first sum over
annuli meeting $\operatorname{supp}P_L^\gamma$, where $q^{-1}\lesssim\ell_T$.
This costs at most powers of $\ell_T$.

For the initial term and bounded $D$ use \eqref{Eq-3.51} and
\eqref{Eq-4.11a}. For large $D$ and $N<D^{0.9}$,
\[
    |v|^2\leq2\log(2N)\leq1.9\log(D/2)\leq1.9\log D'
    \qquad\text{on }\operatorname{supp}\tau_N.
\]
Thus \eqref{Eq-3.52} with $\omega=0.05$ and \eqref{Eq-4.11a} give
\begin{align*}
    \frac{NS|\mathcal{O}_{a_Q}\mathcal{R}[F]|_S}{1+d_S(Q)}
      &\lesssim_* D^{1-2\delta}N\mathcal{N}_{D,m}(F)\\
      &\lesssim_* MD^{-\delta}
        \begin{cases}
            1,& F=\alpha_D\tau_N G^r,\\
            N,& F=\alpha_D\tau_N G^Y.
        \end{cases}
\end{align*}
For $N\geq D^{0.9}$, \eqref{Eq-3.51} and \eqref{Eq-4.11a} give
\[
    \frac{NS|\mathcal{O}_{a_Q}\mathcal{R}[F]|_S}{1+d_S(Q)}
       \lesssim_* M
       \begin{cases}
           D^\delta\leq\sqrt{\min(D,N)},&F=\alpha_D\tau_N G^r,\\
           \sqrt N D^{2\delta}\leq N,&F=\alpha_D\tau_N G^Y.
       \end{cases}
\]
For $G^Y$ only the first estimate in \eqref{Eq-4.13a} is needed.

For $G^W$ choose $\tau_0>0$ small relative to the allowed loss.
If $D\leq2T^{\tau_0}$, \eqref{Eq-3.51} and \eqref{Eq-4.11a}
cost at most $D^{3/2}\lesssim T^{3\tau_0/2}$.
Otherwise $D\geq S^{\tau_0}$ and $N\leq S^{100/\tau_0}$.
For $G^e_{D,N}$ the same estimates cost
$D\min(D^{-1/2},\sqrt N/D)=\sqrt{\min(D,N)}$.
On the support of $G_{D,N}$, \eqref{Eq-2.11} and Proposition~\ref{Prop-3.7} give
\[
    N^{-1}\lesssim q^3\gamma(q)\lesssim \ell_D^4/D.
\]
Thus Proposition~\ref{Prop-4.2}\textup{(i)} gives the two bounds
in \eqref{Eq-4.13a}.

\medskip
\noindent\textit{Step 2. Summation.}
By \eqref{Eq-3.51} and \eqref{Eq-4.11a}, for every $N,Q$ we have
\[
    |\mathcal{O}_{a_Q}\mathcal{R}[F]|_T
       \lesssim_* \frac{MD^{3/2}}{TN}
       \min\{\sqrt T,Q^{-1/2}+Q^{-1/7}\}.
\]
Combine with \eqref{Eq-4.13a} for $N\leq T^{100}$ and sum in $D,N$. Then
\[
    |\mathcal{O}_{a_Q}R_{\widetilde h}|_T\lesssim_* \frac MT
       \begin{cases}
           d_T(Q) & Q\leq1,\\
           \min\{1,T^{3/2}Q^{-1/7}\} & Q>1.
       \end{cases}
\]
This proves \eqref{Eq-4.12}, since for $0<\iota<1/7$,
\[
    \sum_{Q>1}Q^\iota\min\{1,T^{3/2}Q^{-1/7}\}
        \lesssim_\iota T^{21\iota/2}.
\]

For \eqref{Eq-4.13}, recall from \eqref{Eq-4.6} that
\[
    C_\sigma^0=\mathcal{M}_\sigma\mathcal{R}[\delta_0\widetilde h(0)+G^r+G^W]
        -\mathcal{M}_\sigma[\mathcal{U}_0*(E\cdot\nabla_v h_p)].
\]
By \eqref{Eq-4.11b} and Young's inequality take $L,N\leq T^{100}$.
For $H=P_L^\gamma\mathcal{M}_\sigma\mathcal{R}[F]$ in the first term,
$L\lesssim N$. By \eqref{Eq-4.11} and \eqref{Eq-4.13a},
\begin{align*}
    T^{-1/2}|\mathcal{P}_\sigma(\mathbf1_{I_S}H)|_T
        &\lesssim_* \frac MT\frac{m_L}{N}\sqrt{\frac{\min(D,N)}{S}}
             \lesssim M/T,\\
    \sqrt L\,|H|_T
        &\lesssim_* \frac MT\sqrt{\frac LN}\lesssim M/T.
\end{align*}
Here we took $S=T$ in the second line.

For the free term, $\mu(v)\lesssim L^{-1}$ on the support of
$\chi_\sigma P_L^\gamma$. Integrating by parts in $v$ along $\xi/q$
and using \eqref{Eq-2.18} and \eqref{Eq-3.9}, we get
\begin{align*}
    |P_L^\gamma\mathcal{M}_\sigma[\mathcal{U}_0*(E\cdot\nabla_v h_p)]|_S
        &\lesssim_* \frac{M^2}{L}
        \left\|\int_0^s\langle s-u\rangle^{-3}\langle u\rangle^{-3/2}\,d u
        \right\|_{L^2_s(I_S)}
        \lesssim \frac{M^2}{LS}.
\end{align*}
Here $q^{-1}\lesssim\ell_T$ and the Gaussian absorbs the weights for
$|v|>C\ell_T$. Apply \eqref{Eq-4.11} with $N=L$ and sum in $S,D,L,N$.
\end{proof}

For $C_\sigma^Y$ we need the full gain in \eqref{Eq-2.11}.
When $T^{0.01}\leq L\leq T^{100}$, \eqref{Eq-2.6} gives
$q\sim\ell_T^{-1}$. Thus
\[
    N^{-1}\lesssim q^3\gamma(q)\lesssim L^{-1}\ell_T^{-3}.
\]
The factor $\ell_T^{-3}$ will allow us to absorb the contribution of $Y$.

\bookmark[level=3,dest=theorem.4.4]{Proposition 4.4. Energy of the resonant wave}
\begin{proposition}[Energy of the resonant wave]\label{Prop-4.4}
For dyadic $T\geq1$ and $\sigma=\pm1$, we have
\begin{align}\label{Eq-4.14}
    T^{-1/2}|\langle x/(T\ell_T)\rangle Y_\sigma|_T+
        \|\gamma^{-1/2}\widehat{C}_\sigma\|_{2,2}\lesssim_* M T^{-1}.
\end{align}
In particular,
\begin{align}\label{Eq-4.15}
    \|Y_\sigma\|_{\infty,2}+\|\sqrt{\gamma}\,\widehat{Y}_\sigma\|_{2,2}
        +\|Y_\sigma\|_{2,6}\lesssim_* MT^{-1}.
\end{align}
\end{proposition}
\begin{proof}
Fix $0<\theta\leq\delta/2$ and put $d'=1/2-\theta$,
$a=\theta/(8\delta)$. Set
\[
    \mathcal{B}_\theta=\sup_{\sigma,T}T^{d'}
        |\langle x/(T\ell_T)\rangle Y_\sigma|_T.
\]
For fixed $t_*$ this is finite by (\rowref{II}) and \eqref{Eq-3.26}.
We prove $\mathcal{B}_\theta\lesssim_\theta M$ uniformly in $t_*$. Write $B=\ell_T$.

\medskip
\noindent\textit{Step 1. Reduction to the two resonant bands.}
For $L<T^{0.01}$, \eqref{Eq-2.26} and $\gamma^{-1/2}\lesssim T^{0.005}$
give
\[
    \left|\sum_{L<T^{0.01}}P_L^\gamma Y_\sigma\right|_T
        \lesssim M T^{-1+\delta+0.005}.
\]
On the remaining bands write $Y_\sigma=\mathcal{P}_\sigma(C_\sigma^0+C_\sigma^Y)$.
Use Lemma~\ref{Lem-4.3} for $C_\sigma^0$. For $C_\sigma^Y$ discard $L>T^{100}$
and then $N>T^{100}$ at cost $CMT^{-7}$ by \eqref{Eq-4.11b}.

Let $S\leq T$ be the scale of $C_\sigma^Y$ and $D\leq2S$ the emission scale.
By \eqref{Eq-3.51}, \eqref{Eq-4.11a}, \eqref{Eq-4.11} and $m_L\lesssim N$,
each contribution to $|\mathcal{P}_\sigma C_\sigma^Y|_T$ is at most
\[
    C_*M(S/T)^{1/2}(D/S)D^{-d}
        =C_*M T^{-1/2}S^\delta(D/S)^{1-d}.
\]
If $S<T^a$, then $S^\delta\leq T^{\theta/8}$. If $D<S^{0.99}$, then
\[
    S^\delta(D/S)^{1-d}\leq S^{\delta-0.01(1/2+\delta)}\leq1.
\]
In the remaining range split the incoming wave at $\chi(D^{0.01}\gamma)$.
For the complement, \eqref{Eq-4.11a} and \eqref{Eq-2.26} replace
$D^{-d}$ by $D^{-1+2\delta+0.005}$. With losses small relative
to $\theta$, the terms set aside total $O_\theta(MT^{-1/2+\theta/4})$
in $|\cdot|_T$. It remains to consider
\[
    T^a\leq S\leq T,\quad S^{0.99}\leq D\leq2S,\quad
       T^{0.01}\leq L\leq T^{100},\quad N\leq T^{100}.
\]
Both frequencies lie in $[c/B,C/B]$ by the resonance cutoffs at
velocities $O(B)$ and the bounds on $\gamma$ in \eqref{Eq-2.6}.
Localize the retained incoming wave $A$ to a slightly larger annulus.
Multiplier derivatives cost $O(B^C)$, so $B^C/(DB)\lesssim1$ gives
\[
    |\langle x/(DB)\rangle A|_{D,*}\leq C\mathcal{B}_\theta D^{-d'}.
\]
Set $H=P_L^\gamma\mathcal{M}_\sigma\mathcal{R}[\alpha_D\tau_NG^A]$.
Writing $s,z$ for the emission and observation times, we have
\begin{align*}
    N^{-1}\sim\mu(V_s)\sim\mu(V_z)\lesssim q^3\gamma(q)
        \lesssim B^{-3}L^{-1}
\end{align*}
by \eqref{Eq-2.11} and \eqref{Eq-3.29}, also for free transport.
Thus $N\gtrsim B^3L$ whenever $H\ne0$. We prove
\begin{align}\tag{\ref*{Eq-4.15}a}\label{Eq-4.15a}
    |\langle x/(SB)\rangle H|_S\lesssim_{a,c,C}
        \frac{M B}{N}\min(1,DB/S)^{0.8}|\langle x/(DB)\rangle A|_{D,*}.
\end{align}
The constant is independent of $T$.

\medskip
\noindent\textit{Step 2. The free transport operators.}
We decompose $s<z$ into time rectangles $I\times J$.
If $D<S/8$ take the full intervals and set
$h=S$, $s_\circ=3S/4$, $s_0=0$. Otherwise bisect $[0,4S]$
repeatedly. Take the left and right halves of each interval, of
length $h$ and common endpoint $s_\circ=s_0$, and intersect with
the time supports. On each nonempty rectangle set
\[
    w=V_{s_\circ},\qquad y=X_{s_\circ}-(s_\circ-s_0)w,\qquad
        x_s^0=y+(s-s_0)w,\qquad e_s=X_s-x_s^0.
\]
By \eqref{Eq-3.18} and \eqref{Eq-3.12},
\begin{align*}
    \|\dot e\|_{L^\infty(I)}&\lesssim M/(DB),\qquad
        \|\dot e\|_{L^\infty(J)}\lesssim M/(SB),\\
    \sup_{I\cup J}|e|+\int_{I\cup J}\|\dot e_s\|_\infty\,d s
        &\lesssim Mh/(SB).
\end{align*}
For $D\sim S$ integrate over lengths at most $h$.
For $D<S/8$ use \eqref{Eq-3.18} backward from $s_\circ$, then
integrate the velocity error forward over length $O(S)$.
The integral of the supremum involves only $I,J$.

With
\[
    l(\eta,v)=N\tau_N(v)\mu(v)v\chi_\nu(\eta,v),\qquad
    m(\xi,v)=P_L^\gamma(\xi)m_\sigma(\xi)\chi_\sigma(\xi,v),
\]
the emission and observation operators are
\begin{align*}
    A_\nu&\longmapsto\int_I\alpha_D(s)
        [l(D_x,V_s)\cdot A_\nu(s)](X_s)\,d s,\\
    \varrho&\longmapsto \iint e^{-i\xi\cdot X_z}m(\xi,V_z) \varrho(y,w)\,d y\,d w
        \quad(z\in J).
\end{align*}
By volume preservation we need $1/N$ times the difference between
this composition and the one with $(X_s,V_s)$ replaced by $(x_s^0,w)$.
By \eqref{Eq-3.29} restrict to $|w|^2=2\log N+O(1)$.
Both symbols are $O(B)$ with fixed derivatives $O(B^C)$.

Take $R=DB$ and $b_*=\min(1,R/S)$. Use the $L^2$ norms with weights
$\langle x/R\rangle$, $\langle y/R\rangle$, $\langle x/(SB)\rangle$
at the input, in the labels and at the output. The two free operators
have norms bounded, respectively, by
\[
    C B^{3/2},\qquad C B^{3/2} b_*^{0.8}.
\]
Indeed, a plane at distance $|u|$ from the origin cuts the velocity
shell in a set of area at most
\[
    \pi\big[(2\log N-u^2+C)_+-(2\log N-u^2-C)_+\big]\leq2\pi C.
\]
Hence Lemma~\ref{Lem-3.8}\textup{(ii)} costs $C\sqrt B$ besides the
symbol. At emission apply Plancherel in $y$, then in the component
of $w$ parallel to $\eta$. The time frequency is $-\eta\cdot w$.
The derivative $R^{-1}\nabla_\eta$ falls on the input or symbol or
gives $(s-s_0)w/R=O(1)$.

At observation first apply $m(D_y,w)$, of weighted norm $O(B)$
since the commutator costs $CB^C/R$. If $R<S$, then $D<S/B<S/8$
for large $T$ and $x_z^0-zw=y$. Apply Lemma~\ref{Lem-3.8}\textup{(ii)}
on $|y|\leq R'$ after projecting the output to the enclosing annulus.
Summing over the inner ball and $R'=2^jR$ gives
\begin{align*}
    \sum_{j\geq 0}2^{-j}\min(1,2^jR/S)
        \lesssim b_*(1+|\log b_*|)\lesssim b_*^{0.8}.
\end{align*}
For $R\geq S$ no restriction is needed. For the output weight we estimate
\[
    (SB)^{-1}\nabla_\xi
        \big(e^{-i(z-s_0)\xi\cdot w}m(\xi,w)\widehat{\varrho}(\xi,w)\big).
\]
The phase yields the bounded factors $(z-s_0)/S,w/B$.
The other derivatives give $D/S$ and $CB^C/(SB)$, sufficient
without the spatial gain.

These bounds hold on subintervals. Writing
$a_s=a_{\inf I}+\int_{\inf I}^s\partial_r a_r\,d r$ permits a factor
$a_s(y,w)$ at cost $\sup|a|+\int_I\sup_{y,w}|\partial_s a_s|\,d s$,
and likewise on $J$.

\medskip
\noindent\textit{Step 3. The difference of the two compositions.}
First freeze the velocities at $w$ in both symbols. Expand
$e^{i\eta\cdot e_s}-1$ and $e^{-i\xi\cdot e_z}-1$ in powers
of $B\eta$ and $B\xi$. By Step 2 the sum of the coefficient bounds
is $CMh/(SB^2)$, also with one scaled derivative of the monomials.
Thus the difference has norm at most
\[
    C B^{3/2} B^{3/2}b_*^{0.8}\frac{Mh}{SB^2}
        =CM(h/S)B b_*^{0.8}.
\]

For the velocity errors use
\[
    l(\eta,V_s)-l(\eta,w)=
        \dot e_s\cdot\int_0^1\nabla_v l(\eta,w+\lambda\dot e_s)\,d\lambda
\]
and similarly for $m$. Expand the differentiated symbols in $v$ on a
cube of side $CB$. The multiplier norms through one frequency derivative
sum to $O(B^C)$. At emission apply the multiplier before the change
to $(X_s,V_s)$, at observation reverse the order. Since
\[
    \langle y/R\rangle\lesssim\langle X_s/R\rangle,\qquad
    \langle X_z/(SB)\rangle\lesssim\langle y/R\rangle,
\]
Plancherel and Cauchy--Schwarz in velocity and time give the two bounds
\[
    CM B^C |I|^{1/2}/D,\qquad CM B^C |J|^{1/2}/S.
\]
In the composition these errors contribute at most
\[
    CM B^C(h/S)^{1/2}S^{-0.49}\lesssim M(h/S)^{1/2}B b_*^{0.8},
\]
since $D\geq S^{0.99}$, $S\geq T^a$ and $b_*\geq S^{-0.01}$.
Let $\mathcal{K}_{I,J}$ denote the difference of the compositions,
before division by $N$. At each depth the intervals are disjoint
in each variable. Hence
\begin{align*}
    \sum_{I,J}\|\langle x/(SB)\rangle\,\mathcal{K}_{I,J}A\|_{L^2(J\times\mathbb{R}^3)}^2
        \lesssim M^2 (h/S)B^2 b_*^{1.6}|\langle x/(DB)\rangle A|_{D,*}^2.
\end{align*}
Take square roots and sum $(h/S)^{1/2}$. For fixed $S$ the diagonal
strip tends to zero by volume preservation and the fixed-time bounds.
Restoring $N^{-1}$ proves \eqref{Eq-4.15a}.

\medskip
\noindent\textit{Step 4. Summation and absorption.}
In \eqref{Eq-4.15a} first sum in $N$ and then in $D$. At fixed $S,L$,
\begin{align*}
    \sum_{N\gtrsim B^3L}N^{-1}&\lesssim B^{-3}L^{-1},\\
    \sum_D\min(1,DB/S)^{0.8}D^{-d'}
        &\leq (B/S)^{0.8}\sum_{D\leq S/B}D^{0.8-d'}
              +\sum_{D>S/B}D^{-d'}\lesssim (B/S)^{d'}.
\end{align*}
The bands have bounded overlap, also after a frequency derivative.
Since $m_L=\min(T,L)$,
\[
    \sum_L(m_L/L)^2
       =\sum_{L\leq T}1+\sum_{L>T}(T/L)^2\lesssim B^2.
\]
Thus \eqref{Eq-4.11} bounds the contribution for fixed $S$ in the
weighted norm on $I_T$ by
\begin{align*}
    &CM\mathcal{B}_\theta(S/T)^{1/2}S^{-d'}B^{-2+d'}
        \Big(\sum_L(m_L/L)^2\Big)^{1/2}\\
    &\qquad\lesssim M\mathcal{B}_\theta T^{-d'}(S/T)^\theta B^{-1/2-\theta}.
\end{align*}
Here $-1+d'=-1/2-\theta$ and
$\sum_{S\leq T}(S/T)^\theta\leq(1-2^{-\theta})^{-1}$.

On $|x|\leq T^{1+\theta/4}$ insert the weight in the terms set aside
in Step 1. Outside this ball apply \eqref{Eq-3.26} to the whole
$Y_\sigma$, with exterior parameter smaller than $\theta/8$. On a
shell of radius $R$ the bound is
$C_* M\sqrt T R^{-3/2}(1+R/T)$ with losses measured in $R$.
We obtain
\begin{align*}
    T^{d'}|\langle x/(T\ell_T)\rangle Y_\sigma|_T
        &\leq C_\theta M T^{-\theta/2}
             +C_\theta M\ell_T^{-1/2-\theta}\mathcal{B}_\theta.
\end{align*}
Since $M\leq1$, the coefficient of $\mathcal{B}_\theta$ is at most $1/2$
for large $T$. For bounded $T$ use (\rowref{II}) and \eqref{Eq-3.26}.
Taking the supremum gives $\mathcal{B}_\theta\lesssim_\theta M$.
Letting $\theta>0$ be arbitrarily small proves the first part of \eqref{Eq-4.14}.

\medskip
\noindent\textit{Step 5. The source and the energy inequality.}
Set $S=T$ and fix $0<\tau_0<1$. For $N\geq D^{1-\tau_0}$, apply
\eqref{Eq-3.51} and \eqref{Eq-4.11a} with the improved bound for $|Y|_{D,*}$.
Since $L\lesssim N$, each contribution to $C_\sigma^Y$ multiplied by
$\sqrt L$ is bounded by
\[
    C_*M (D/T)N^{-1/2}D^{-1/2}\lesssim_* M T^{-1+\tau_0/2}.
\]
For $N<D^{1-\tau_0}$ and $D$ large,
$2\log(2N)\leq 2(1-\tau_0/2)\log(D/2)$.
Apply \eqref{Eq-3.52} with $\omega=\tau_0/2$ on $I_{D/2}$ and $I_D$ whenever
the source precedes the observation. The $\sqrt N$ bound in \eqref{Eq-4.11a} gives
\[
    C_*M(D/T)D^{-2\delta}D^{-1+2\delta}=C_*M/T.
\]
Choose $\tau_0$ sufficiently small and sum.
Equations \eqref{Eq-4.13} and \eqref{Eq-4.11b} give the second bound in \eqref{Eq-4.14}.

Take $t_0=0$ for $T=1$. Otherwise choose $t_0\in I_{T/2}$ with
$\|Y_\sigma(t_0)\|_2\lesssim T^{-1/2}|Y_\sigma|_{T/2}$.
Integrate the energy inequality preceding \eqref{Eq-2.26} from $t_0$
and apply \eqref{Eq-3.3} on $J=[t_0,\sup I_T]$. Then
\begin{align*}
    &\|Y_\sigma\|_{\infty,2}+\|\sqrt\gamma\,\widehat{Y}_\sigma\|_{2,2}
          +\ell_T^{-1}\|Y_\sigma\|_{2,6}\\
    &\qquad\lesssim \|Y_\sigma(t_0)\|_2+
       \|\gamma^{-1/2}\widehat{C}_\sigma\|_{L^2(J\times\mathbb{R}^3)}
       \lesssim_* M T^{-1}.
\end{align*}
Since $\ell_T\lesssim_*1$, this proves \eqref{Eq-4.15}.
\end{proof}

\subsection{The regular field and the principal waves}\label{Subsec-4.4}
It remains to average $\mathcal{U}_0*(E\cdot\nabla_v h_p)$ in
\eqref{Eq-4.6}. At low output frequencies the oscillations of two
principal waves of opposite signs nearly cancel. Symmetrization
gives a factor of the output frequency or the damping rate.

\bookmark[level=3,dest=theorem.4.5]{Proposition 4.5. The regular field and the moments of h}
\begin{proposition}[The regular field and the moments of $h$]\label{Prop-4.5}
For dyadic $T\geq1$,
\begin{align}\label{Eq-4.16}
    \|E^{\mathrm{reg}}\|_{2,H^1_x}
        +\sum_{T^{-1}\leq Q\leq 1}Q^{-1/2}|P_Q E^{\mathrm{reg}}|_T\lesssim_* M T^{-1}.
\end{align}
If $\psi$ is a test function as in Section~\ref{Subsec-3.1}, then
\begin{equation}\label{Eq-4.17}
    \begin{aligned}
        \|(h_{\mathrm{lo}})_\psi\|_{\infty,\infty}
         +\sup_{T^{-1}\leq Q\leq1}Q^{1/2}|P_Q(h_{\mathrm{lo}})_\psi|_T
             &\lesssim_* M T^{-1},\\
        |(h_{\mathrm{hi}})_\psi|_T+|(H_{\mathrm{lo}})_\psi|_T
             &\lesssim_* M T^{-1}.
    \end{aligned}
\end{equation}
In \eqref{Eq-4.16} and \eqref{Eq-4.17} the term $Q=T^{-1}$ includes the low-frequency ball.
\end{proposition}
\begin{proof}
We first work on individual annuli, including those below $T^{-1}$.
For $T=1$, the estimates for $s\geq T/2$ apply from time zero.

\medskip
\noindent\textit{Step 1. The polarization term.}
For $a$ as in Proposition~\ref{Prop-3.9}, with the same bounds
through $m\geq4$ velocity derivatives, we have
\begin{align}\tag{\ref*{Eq-4.17}a}\label{Eq-4.17a}
    |\mathcal{O}_a[\mathcal{U}_0*(E\cdot\nabla_v h_p)]|_T
        \lesssim_* M^2T^{-1}\min(1,Q^{-1}).
\end{align}
Set $b=t-s$. Integrating by parts in $v$ in the direction $\xi/q$,
we bound the multiplier and its $b$-derivative on $q\sim Q$ by
\[
    C_m\langle Qb\rangle^{-m},\qquad C_m Q\langle Qb\rangle^{-m}.
\]
These bounds persist under differentiation in the frequency of $h_p$
at fixed $\xi$. For $Q\leq1$ both inputs have bounded frequencies.
Expand in the frequency of $h_p$ alone. The coefficients are summable
uniformly in $\xi$. By Plancherel it suffices to bound products of translates.

For opposite signs let $\xi=p+\ell$, $A=\widehat{W}_{-\nu}(p)$,
$A'=\widehat{W}_\nu(\ell)$. Interchanging the inputs in the flux
before taking the velocity divergence gives, apart from $\mu/2$,
\[
    (A\otimes A'-A'\otimes A)v F_\nu(\ell,v)
        +A'(v\cdot A)(F_\nu(\ell,v)+F_{-\nu}(p,v)).
\]
Write $\widehat W_\nu(\ell)=\ell w_\nu(\ell)$.
Since $q^{-1}\in L^2_{\mathrm{loc}}(\mathbb{R}^3)$, \eqref{Eq-3.10}
gives $\|w_\nu\|_{\infty,2}\lesssim M$. Thus
\[
    A\otimes A'-A'\otimes A
       =(\xi\otimes A'-A'\otimes\xi)w_{-\nu}(p).
\]
Moreover, $d_{-\nu}(-\ell,v)=\overline{d_\nu(\ell,v)}$. Thus
\begin{align*}
    F_\nu(\ell,v)+F_{-\nu}(-\ell,v)
        &=-2\gamma(\ell)\frac{1-\chi_\nu(\ell,v)}{|d_\nu(\ell,v)|^2},\\
    F_{-\nu}(p,v)-F_{-\nu}(-\ell,v)
        &=\xi\cdot\int_0^1\nabla_\xi F_{-\nu}(-\ell+\tau\xi,v)\,d\tau.
\end{align*}
This extracts $\xi$ or $\gamma(\ell)$ from a smooth symbol of polynomial growth in $v$.

For equal signs, \eqref{Eq-2.14} gives
\begin{align*}
    &(\lambda_\nu(p)+\lambda_\nu(\ell))
          \widehat{W}_\nu(p)\otimes\widehat{W}_\nu(\ell)\\
    &\quad=\partial_s(\widehat{W}_\nu(p)\otimes\widehat{W}_\nu(\ell))
           -\widehat{B}_\nu(p)\otimes\widehat{W}_\nu(\ell)
           -\widehat{W}_\nu(p)\otimes\widehat{B}_\nu(\ell).
\end{align*}
Since $|\Im(\lambda_\nu(p)+\lambda_\nu(\ell))|\gtrsim1$,
integration by parts on $[0,t]$ gains $Q$ on the differentiated kernel.

By \eqref{Eq-4.14}, \eqref{Eq-3.32}, \eqref{Eq-3.34} and (\rowref{III}),
\begin{align*}
    |(E^{\mathrm{reg}},Y_\nu,\gamma W_\nu,B_\nu)|_R
        \lesssim_* M R^{-1/2}.
\end{align*}
For $s\geq T/2$, use $\|w_\nu\|_{\infty,2}\lesssim M$ and
\eqref{Eq-3.10}. In $L^2_{s,x}$, the products with a factor $Q$
are bounded by $CM^2Q/T$ and the others by $C_*M^2T^{-2}$.
Including the boundary term at $s=t$, we obtain
\[
    C_*M^2\big[\min(T,Q^{-1})(Q/T+T^{-2})+T^{-1}\big]
        \lesssim_* M^2/T.
\]
For $s<T/2$, Cauchy--Schwarz gives $CM^2TQ$ in $L^\infty_\xi$
for products with a factor $Q$. For the others, sum the preceding
$L^2$ bound times $\sqrt R$. Including the lower endpoint, we obtain
\[
    C_*M^2\sqrt T Q^{3/2}\langle TQ\rangle^{-m}(1+TQ)
        \lesssim_* M^2/T.
\]
On the low-frequency ball use the time interval length.
For $Q\geq1$ and $s\geq T/2$ use $\|E\|_{2,\infty}$,
$\|\nabla_v h_p(\cdot,\cdot,v)\|_{\infty,2}$ and the kernel mass $C/Q$.
For $s<T/2$ differentiate in $v$ before the spatial Fourier transform
and use the decay in $TQ$. This proves \eqref{Eq-4.17a}.

\medskip
\noindent\textit{Step 2. The regular field.}
Combining \eqref{Eq-4.6}, \eqref{Eq-4.12} and \eqref{Eq-4.17a} gives
\begin{align}\tag{\ref*{Eq-4.17}b}\label{Eq-4.17b}
    |\mathcal{O}_a h_*|_T\lesssim_* M T^{-1}(1+d_T(Q)).
\end{align}
We deduce that
\begin{equation*}\tag{\ref*{Eq-4.17}c}\label{Eq-4.17c}
    |P_Q E^{\mathrm{reg}}|_T\lesssim_* M T^{-1}
      \begin{cases}
          Q d_T(Q)&Q\leq 1,\\
          Q^{-1}&Q>1.
      \end{cases}
\end{equation*}
For $E_g^{\mathrm{reg}}$ use \eqref{Eq-3.22}. Near zero the
direct multiplier in \eqref{Eq-2.16}, including $q^{-1}$,
is $O(Q)$, and the kernel is $O(Q^2 e^{-cQb})$ by \eqref{Eq-2.8}.
For $s\geq T/2$ use its mass and \eqref{Eq-4.17b}.
For $s<T/2$, $d_R(Q)\leq\sqrt R$ gives
\begin{align*}
    C_*M\sqrt{T} Q^2 e^{-cTQ/2}
        \sum_{R\leq T}\sqrt{R}\,R^{-1}\sqrt{R}
        \lesssim_* M\sqrt{T} Q^2 e^{-cTQ/2}.
\end{align*}
Relative to $M Qd_T(Q)/T$ this is $O_*(TQ)$ for $TQ\leq1$
and decays exponentially for $TQ>1$. Away from zero the two bounds
are $O(Q^{-1})$ and $O(Q^{-2}e^{-cQb})$. This proves \eqref{Eq-4.17c}.

Sum geometrically below $T^{-1}$. The weighted sum in \eqref{Eq-4.16}
and the first derivative up to $2T$ cost at most a logarithm.
Above $2T$, \eqref{Eq-4.5} with $n=2$ gives
\[
    \sum_{Q>2T} Q|P_Q E^{\mathrm{reg}}|_T
        \lesssim T^{-1}|\nabla^2 E^{\mathrm{reg}}|_T
        \lesssim M T^{-3/2}.
\]
This proves \eqref{Eq-4.16}.

\medskip
\noindent\textit{Step 3. The velocity moments.}
By \eqref{Eq-2.21} and \eqref{Eq-4.6},
\begin{align*}
    \widetilde{h}-u
        &=h_*+\mathcal{U}_0(t,0)\widetilde{h}(0)\\
        &\quad+\mathcal{U}_0*\Big[\mu v\cdot\Big(E^{\mathrm{reg}}+
          \sum_\nu(\chi_\nu Y_\nu-F_\nu(B_\nu+C_\nu))\Big)\Big].
\end{align*}
For $T^{-1}\leq Q\leq1$, including the low-frequency ball, we have
\begin{align}\tag{\ref*{Eq-4.17}d}\label{Eq-4.17d}
    |P_Q(\widetilde{h}-u)_\psi|_T\lesssim_* M T^{-1}Q^{-1/2}.
\end{align}
Use \eqref{Eq-4.17b} for $h_*$. For the initial term,
integration in $v$ and \eqref{Eq-3.10} at $t=0$ give
$C_mM\sqrt T Q^{3/2}\langle TQ\rangle^{-m}$. For $s\geq T/2$ use
the $L^1$ bound $C/Q$ for the time kernel, \eqref{Eq-4.17c} and
\[
    \|q^{-1}(\widehat{B}_\nu,\widehat{C}_\nu)\|_{2,2}
       \lesssim_* M/T
\]
by \eqref{Eq-3.34}, \eqref{Eq-4.14} and $\sqrt\gamma\lesssim q$.
For $\chi_\nu Y_\nu$ apply \eqref{Eq-4.15} to $\sqrt\gamma Y_\nu$.
The Gaussian absorbs all inverse frequencies by \eqref{Eq-2.11}.

For $s<T/2$, \eqref{Eq-4.17c} and the preceding estimate bound the contributions of
$E^{\mathrm{reg}}$ and $(B_\nu,C_\nu)$, respectively, by
\[
    C_*M\sqrt T Q\langle TQ\rangle^{-m}
    \left(\sum_{R\leq T}1,\ \sum_{R\leq T}R^{-1/2}\right).
\]
For $Y_\nu$ use the Gaussian on $\operatorname{supp}\chi_\nu$
at small $Q$ and decay in $TQ$ otherwise.
On the low-frequency ball use the Gaussian and the interval length.
Above frequency one, the kernel mass $C/Q$ for the free sources,
\eqref{Eq-4.12} and \eqref{Eq-4.17a} give $C_*M/T$ after summation.

On the support of $L_t$ we have $q|v|\leq4/\Lambda_t$. Thus $L_tu=0$ and
\[
    (h_{\mathrm{lo}})_\psi=\varphi(\Lambda_t^2 D_x)\big((\widetilde{h}-u)_\psi-
        (\widetilde{h}-u)_{(1-\varphi(v/\Lambda_t))\psi}\big).
\]
The tail is rapidly decreasing by \eqref{Eq-3.29} and
$\|(h_p,u)/\sqrt\mu\|_{\infty,L^2_{x,v}}\lesssim M(1+T)$ from
\eqref{Eq-2.18}. Use \eqref{Eq-4.17d} for $(h_{\mathrm{lo}})_\psi$
and sum down to $Q\sim\Lambda_t^{-2}$ for $(h_{\mathrm{hi}})_\psi$.

In \eqref{Eq-2.22} use \eqref{Eq-3.35}, \eqref{Eq-3.34},
\eqref{Eq-4.16}, \eqref{Eq-4.14} and integration by parts in $v$.
The time derivative of the spatial cutoff is $O(T^{-1})$ on
$q\sim\Lambda_t^{-2}$, where \eqref{Eq-4.17d} applies. The differentiated
velocity cutoff gives a rapid tail. Thus $|(H_{\mathrm{lo}})_\psi|_T
\lesssim_* M/T$. By Bernstein's inequality,
\begin{align*}
    \|(h_{\mathrm{lo}})_\psi\|_{2,\infty}
         &\lesssim\sum_{T^{-1}\leq Q\leq1}Q^{3/2}|P_Q(h_{\mathrm{lo}})_\psi|_T
            \lesssim_* M/T,\\
    \partial_t(h_{\mathrm{lo}})_\psi
         &=(H_{\mathrm{lo}})_\psi-\operatorname{div}_x(h_{\mathrm{lo}})_{v\psi}.
\end{align*}
The same $L^2_tL^\infty_x$ bound holds for the time derivative.
Sobolev's inequality on $[t-1,t]$ for $t\geq2$ and Lemma~\ref{Lem-2.1}
for bounded times give \eqref{Eq-4.17}.
\end{proof}

In \eqref{Eq-2.23} the correction removes $W_{-\sigma}h_{\mathrm{lo}}$.
For $W_\sigma h_{\mathrm{lo}}$ the divisor $\Delta_2$ may vanish.
At fixed frequency $\ell$ of $h_{\mathrm{lo}}$ we use instead
\[
    \big|\nabla_\xi\{t\sigma(\Omega(\xi-\ell)-\Omega(\xi))\}\big|
       \lesssim T|\ell|.
\]
This gain at low frequencies allows two derivatives on $\mathsf{K}_{\sigma,T}$.

\bookmark[level=3,dest=theorem.4.6]{Proposition 4.6. Estimates for the amplitude equation}
\begin{proposition}[Estimates for the amplitude equation]\label{Prop-4.6}
For dyadic $T\geq1$ and $\sigma=\pm1$,
\begin{align}
    \|\mathsf{S}_\sigma\|_{1,L^2_\xi}&\lesssim(\varepsilon+M^2)T^{-1.495}, \nonumber\\
    \|\mathsf{S}_\sigma\|_{1,H^1_\xi}&\lesssim(\varepsilon+M^2)T^{-0.49}, \nonumber\\
    \|\mathsf{K}_{\sigma,T}\|_{\infty,H^2_\xi}
       &\lesssim(\varepsilon+M^2)T^{0.008}, \label{Eq-4.18}\\
    \|D_\sigma\|_{\infty,\infty}&\lesssim M^2T^{-2.4}. \nonumber
\end{align}
\end{proposition}
\begin{proof}
Write
\[
    \mathsf{H}_\sigma=\mathsf{S}_\sigma-e^{-it\sigma\Omega}\mathsf{J}_\sigma.
\]
For $\mathsf{H}_\sigma$ differentiate twice before time integration.
For the fast particles take the second derivative after integration
by Lemma~\ref{Lem-3.4}.

\medskip
\noindent\textit{Step 1. The quadratic correction.}
First omit $\Pi_0$. By Section~\ref{Subsec-2.3} the smooth symbols
give summable translates with polynomially bounded velocity tests,
also after differentiation. For $\mathcal{B}_\sigma$ without a divisor
both inputs may have high frequencies. Expand only in the output
frequency and retain the cutoff on $h_{\mathrm{lo}}$.

By \eqref{Eq-3.9}--\eqref{Eq-3.10}, (\rowref{V}) and \eqref{Eq-4.17},
the two factors in each product in $e^{it\sigma\Omega}\mathsf{D}_\sigma$
are bounded in $L^\infty_{t,x}$ by $CM T^{-3/2}$ and $C_*M T^{-1}$, respectively.
Above $T^{-1}$ the multiplier $\Pi_0$ has bounded kernel mass on
each of $O(\log(2+T))$ annuli. Below $T^{-1}$ use Bernstein's
inequality and \eqref{Eq-3.35}. Hence
\begin{align*}
    \|D_\sigma\|_{\infty,\infty}
       &\lesssim_* M^2 T^{-5/2}+T^{-3/2}\|D_\sigma\|_{\infty,2}
         \lesssim M^2T^{-2.4}.
\end{align*}

Expand $E=E^{\mathrm{reg}}+\sum_{\nu'}U_{\nu'}$ and
$h=h_p+u+h_{\mathrm{lo}}+h_{\mathrm{hi}}$.
Applying $\partial_t+\gamma$ to \eqref{Eq-2.20} cancels the divisors
and leaves terms with one factor replaced by its source.
The term from $\mathcal{D}_0 u_\nu$ cancels the $\Delta_3$ contribution
of the last product, as in Section~\ref{Subsec-2.4}. Thus
\begin{align*}
    \mathsf{H}_\sigma=e^{-it\sigma\Omega}
        \big(\mathcal{B}_\sigma(W_\sigma,h_{\mathrm{lo}})+\mathcal{B}_\sigma^g(E,g)\big)
        +\mathsf{H}_{\mathrm{rem}}.
\end{align*}
Except for $Y_\nu h_{\mathrm{lo}}$, each product in $\mathsf{H}_{\mathrm{rem}}$
pairs entries in the same row, with velocity tests understood.
\[
    \arraycolsep=8pt
    \begin{array}{@{}ll@{}}
        \toprule
        L^2_{t,x}& L^2_t L^\infty_x\\
        \midrule
        E^{\mathrm{reg}}&W_\nu,\ Y_\nu,\ h_{\mathrm{lo}},\ u_\nu\\
        h_{\mathrm{hi}}&W_\nu,\ Y_\nu,\ E^{\mathrm{reg}}\\
        B_\nu,\ C_\nu&W_{\nu'},\ Y_{\nu'},\ h_{\mathrm{lo}},\ u_{\nu'}\\
        H_{\mathrm{lo}}&W_{-\sigma}\\
        \bottomrule
    \end{array}
\]
Each norm is $O_*(M/T)$ by \eqref{Eq-3.9}--\eqref{Eq-3.10},
\eqref{Eq-3.34}, \eqref{Eq-4.4}, \eqref{Eq-4.14}--\eqref{Eq-4.17}
and (\rowref{V}). For $h_{\mathrm{lo}}$ sum with $Q^{3/2}$ for
$L^\infty_x$ and $Q^{1/2}$ for $L^3_x$. In particular,
\begin{align*}
    \|Y_\nu(h_{\mathrm{lo}})_\psi\|_{1,2}
        &\leq\|Y_\nu\|_{2,6}\|(h_{\mathrm{lo}})_\psi\|_{2,3}
            \lesssim_* M^2T^{-2}.
\end{align*}
Consequently $\|\mathsf{H}_{\mathrm{rem}}\|_{1,L^2_\xi}
\lesssim_* M^2 T^{-2}$.

\medskip
\noindent\textit{Step 2. Spatial weights.}
Fix $\alpha>0$ and $R\geq C_\alpha T^{1+\alpha}$.
By \eqref{Eq-3.26} and \eqref{Eq-3.28} each field $F$ in the table satisfies
\[
    \|F\|_{2;R}+\|F\|_{L^\infty(|x|\geq R)}
        \lesssim_{\alpha,\iota} MR^{-3/2+\iota}.
\]
For $B_\nu,C_\nu$ use bounded Fourier support. For the tested
polarizations and moments of $u_\nu$ use the kernel estimate in
Section~\ref{Subsec-3.1}. Translations larger than $R/8$ give rapid decay.

For $k=h,h_{\mathrm{lo}},h_{\mathrm{hi}},H_{\mathrm{lo}}$ we write
\[
    k_\psi=k_2+k_\infty,\qquad
    \|k_2\|_{2;R}+\|k_\infty\|_{L^\infty(|x|\geq R)}
         \lesssim_{\alpha,\iota} M R^{-3/2+\iota}.
\]
Use \eqref{Eq-3.27} for $h$. Apply the cutoff of $h_{\mathrm{lo}}$
on a slightly larger shell, with kernel moments polynomial in $\Lambda_t$.
Subtract for $h_{\mathrm{hi}}$ and integrate \eqref{Eq-2.22} by parts in $v$
for $H_{\mathrm{lo}}$. With $\iota/2$ on each factor,
\begin{align*}
    \|F k_\psi\|_{2;R}
        &\leq\|F\|_{L^\infty(|x|\geq R)}\|k_2\|_{2;R}
            +\|F\|_{2;R}\|k_\infty\|_{L^\infty(|x|\geq R)}\\
        &\lesssim_{\alpha,\iota}M^2R^{-3+\iota},
\end{align*}
also for $Eh$ in \eqref{Eq-2.22}. This gives the same bound for all
products in the table and for $\mathcal{B}_\sigma(W_\sigma,h_{\mathrm{lo}})$
before modulation. With a smooth enclosing cutoff the modulation kernel
decays rapidly beyond $R/4$. Sum outside and use Step~1 inside to get
\begin{align*}
    \|\mathsf{H}_{\mathrm{rem}}\|_{1,H^2_\xi}
        &\lesssim_\alpha T^{2+2\alpha}
           \|\mathsf{H}_{\mathrm{rem}}\|_{1,L^2_\xi}
          +C_{\alpha,\iota}M^2 T\sum_{R\gtrsim T^{1+\alpha}} R^{-1+\iota}\\
        &\lesssim_* M^2,
\end{align*}
where $\iota<\alpha/2$ and $\alpha$ is chosen for the prescribed loss.

\medskip
\noindent\textit{Step 3. The transported initial perturbation.}
On $\langle v\rangle\sim V$ the symbol $c_\sigma\beta^g_\sigma$ is supported
in $q\leq C/V$. By \eqref{Eq-2.12} after $a$ frequency derivatives
its kernel is bounded by $C V^a V^{-3}\langle x/V\rangle^{-4}$. For
$a+b\leq 2$, \eqref{Eq-3.21} gives
\begin{align*}
    \left\|\int\langle v\rangle^{a+1}\langle x\rangle^b|g(t,\cdot,v)|\,d v\right\|_\infty
        \lesssim M T^{b-3}.
\end{align*}
Using the spare velocity weight and $\|E(t)\|_2\lesssim M$ gives
$CM^2 V^{-1}T^{b-3}$ in $L^2_\xi$. With $j$ derivatives on the phase
and $a+b+j\leq2$, the integrated bound is
\[
    CM^2\sum_{V\geq1}V^{-1}T^{b+j-2}\lesssim M^2T^{b+j-2}.
\]

\medskip
\noindent\textit{Step 4. The same-sign interaction.}
Let
\[
    \mathsf{H}_Q=e^{-it\sigma\Omega}\mathcal{B}_\sigma
             (W_\sigma,P_Q h_{\mathrm{lo}}),\qquad T^{-1}\leq Q\leq1,
\]
including the low-frequency ball. By \eqref{Eq-4.17} and
Cauchy--Schwarz in frequency,
\begin{align*}
    |P_Q(h_{\mathrm{lo}})_\psi|_T&\lesssim_* M T^{-1}Q^{-1/2},\\
    \|\widehat{P_Q(h_{\mathrm{lo}})_\psi}\|_{2,L^1_\xi}
        &\lesssim Q^{3/2}|P_Q(h_{\mathrm{lo}})_\psi|_T
            \lesssim_* M T^{-1} Q.
\end{align*}
Thus by \eqref{Eq-3.10},
\begin{align*}
    \|\mathsf{H}_Q\|_{1,L^2_\xi}&\lesssim_* M^2 T^{-2}Q^{-1/2},\\
    \sum_Q\|\mathsf{H}_Q\|_{1,L^2_\xi}&\lesssim_* M^2T^{-3/2}.
\end{align*}
For the second moment take $1\leq R\leq C_\alpha T^{1+\alpha}$,
including the unit ball. If $R\leq T^\alpha(1+TQ)$, then
\[
    R^2\|\mathsf{H}_Q\|_{1,L^2_\xi}
        \lesssim_* M^2 T^{2\alpha}Q^{3/2}.
\]
For larger $R$ expand $\mathcal{B}_\sigma$ in $\xi$ to fix the velocity
tests. The coefficients remain summable after differentiation.
At fixed $\ell$ in the support of $P_Q$,
\[
    |\nabla_\xi^j e^{it\sigma(\Omega(\xi-\ell)-\Omega(\xi))}|
       \lesssim_j(1+TQ)^j.
\]
The multiplier is bounded on $L^2$ and its kernel has rapidly
decreasing mass beyond $R/4$. By \eqref{Eq-2.23}, \eqref{Eq-3.7}
and \eqref{Eq-3.35},
\begin{align*}
    \|\mathcal{F}^{-1}(e^{-it\sigma\Omega}\widehat{W}_\sigma(t))\|_{2;R/2}
        \lesssim_* M(R^{-3/2}+T^{-3/2}).
\end{align*}
Shifting frequency by $\ell$ preserves this norm.
The moment costs $C_*MT^{-1/2}Q$ in $L^1_tL^1_\xi$
by Cauchy--Schwarz. With weight $R^2$ this gives
\begin{align*}
    C_*M^2 R^2T^{-1/2}Q(R^{-3/2}+T^{-3/2})
        \lesssim_* M^2 T^{2\alpha}Q.
\end{align*}
Summing in $Q,R$ and using Step 2 for the exterior region gives
the $H^2_\xi$ bound with arbitrarily small loss.

\medskip
\noindent\textit{Step 5. The source and its time integral.}
The preceding estimates and interpolation give
\[
    \|\mathsf{H}_\sigma\|_{1,H^j_\xi}
        \lesssim_* M^2 T^{-3/2+3j/4},\qquad j=0,1,2.
\]
For the fast particles \eqref{Eq-3.24} gives
\[
    \|e^{-it\sigma\Omega}\mathsf{J}_\sigma\|_{1,H^j_\xi}
       \lesssim\varepsilon T^{-1.495+j},\qquad j=0,1.
\]
Taking the loss for $\mathsf{H}_\sigma$ smaller than $0.005$ gives
the two bounds for $\mathsf{S}_\sigma$.

Finally, for $b\in I_T$ and $J=[\inf I_T,b]$, \eqref{Eq-2.24} gives
\[
    \mathsf{K}_{\sigma,T}(b)=\mathcal{J}_\sigma(J,b)
         +\int_J e^{-(b-s)\gamma}\mathsf{H}_\sigma(s)\,d s.
\]
By \eqref{Eq-3.25} and \eqref{Eq-2.7},
\begin{align*}
    \|\mathsf{K}_{\sigma,T}(b)\|_{H^2_\xi}
        &\lesssim \varepsilon T^{0.008}
                +\ell_T^6\|\mathsf{H}_\sigma\|_{1,H^2_\xi}\\
        &\lesssim(\varepsilon+M^2)T^{0.008}.
\end{align*}
Here $T^{0.008}$ absorbs $\ell_T^6$ and the loss for $j=2$.
\end{proof}

This completes (\rowref{I})--(\rowref{IV}) in \eqref{Eq-2.25}.
We use the $H^1_\xi$ bound in \eqref{Eq-4.18} in Section~\ref{Subsec-5.5}
and \eqref{Eq-4.10} in Section~\ref{Subsec-5.7}.

\section{Two successive interactions with the field}\label{Sec-5}

To prove (\rowref{V}) of \eqref{Eq-2.25}, set
\begin{align}\label{Eq-5.1}
    \mathcal{Y}_T(A)=\sqrt{T}\,\|A\|_{\infty,\infty}+[A]_T.
\end{align}
In Sections~\ref{Sec-5}--\ref{Sec-7} we prove
\begin{align}\label{Eq-5.2}
    \mathcal{Y}_T(Y_\sigma)\lesssim M T^{-1-2\eta_0}.
\end{align}
Absolute integration gives only $[Y_\sigma]_T\lesssim MT^{-1/2-2\eta_0}$
from the pointwise estimate. To gain $T^{-1/2}$ we use oscillations
along $x=x_{\mathrm{o}}+tv_{\mathrm{o}}$. By \eqref{Eq-2.5},
\eqref{Eq-2.14} and \eqref{Eq-4.6},
\begin{align*}
    Y_\sigma=\mathcal{P}_\sigma\mathcal{M}_\sigma h_*,
    \qquad h_*=-\mathcal{U}_0*\operatorname{div}_v(Eh).
\end{align*}
Integrating $h$ along characteristics introduces a second interaction.
Write $u,s$ for the two interaction times and $t_1$ for the averaging time,
\begin{align*}
    0\leq u\leq s\leq t_1\leq t,\qquad a=t_1-s,\qquad b=t-t_1.
\end{align*}
After free transport from $s$ to $t_1$, the wave propagates to $t$.
We compare the motion on $[u,s]$ with free transport.
After estimating the free term and long intervals in
Sections~\ref{Subsec-5.5} and~\ref{Subsec-5.6},
Proposition~\ref{Prop-5.6} reduces \eqref{Eq-5.2} to two integrals
involving the smooth wave $Z$ of Section~\ref{Subsec-3.4}.

\subsection{The transport difference}\label{Subsec-5.1}

At time $s$ we use \eqref{Eq-4.1} with the shift $p_U$ from
Section~\ref{Subsec-4.2}. For a pair of waves $A=(A_+,A_-)$ write
$p_A=\sum_\nu L_\nu^1 A_\nu$, where
\begin{align}
    L_\nu^i&=(1-\widetilde{\chi}_\nu)d_\nu^{-i},\quad p=p_U,\quad
        p_2=\sum_\nu L_\nu^2 U_\nu,\quad p_3=\sum_\nu L_\nu^2(B_\nu+C_\nu), \nonumber\\
    H^0&=E^{\mathrm{reg}}+\sum_\nu\big(\widetilde{\chi}_\nu U_\nu-L_\nu^1(B_\nu+C_\nu)\big),
        \qquad H=H^0-E\cdot\nabla_v p. \label{Eq-5.3}
\end{align}

For a fixed convex combination $p'$ of $p,p_Z$ denote the inverse of
$v\mapsto v-p'(s,x,v)$ by $w\mapsto\mathcal{V}'(s,x,w)$.
Write $\mathcal{V},\mathcal{V}_Z$ for $p'=p,p_Z$, respectively. Then
\begin{align*}
    |p'|+|\partial_v p'|\lesssim M,\qquad |v\cdot p|\lesssim M,
    \qquad \big||\mathcal{V}|^2-|w|^2\big|\lesssim M.
\end{align*}
For $s\in I_S$ and fixed $i,j\geq 0$,
\begin{align}\label{Eq-5.4}
    |\partial_x^i\partial_w^j(p',p_2,\mathcal{V}'-w)(s,x,w)|
        \lesssim_{i,j}M S^{-3/2}\langle w\rangle^{C_{ij}}.
\end{align}
If $S\leq T$ and the absolutely continuous path $(x_s,v_s)$ satisfies
$|\dot x_s|+|v_s|\leq C\ell_T$ and $|\dot v_s|\leq C$, then
\begin{align*}
    \|(\partial_x^i\partial_v^j p')(s,x_s,v_s)\|_{V^2(I_S)}\lesssim_* M/S.
\end{align*}

Indeed, on $q\sim Q$ we have, uniformly in $v$,
\begin{align*}
    \|(L_\nu^1,Q\partial_v L_\nu^1,Q(v\cdot\mathbf{n})L_\nu^1)\|_{L^2_\xi}
        \lesssim Q^{1/2}.
\end{align*}
For $q|v|\geq1/2$ the angular measure has bounded density
in $\theta_\nu$. The first two squared norms are bounded by
\begin{align*}
    C Q^3\int_{\mathbb{R}}\big((Q^2+|z|)^{-2}
                 +Q^4(Q^2+|z|)^{-4}\big)\,d z\lesssim Q.
\end{align*}
For $q|v|<1/2$ the denominator stays away from zero.
For the last norm use $i(\xi\cdot v)L_\nu^1=1-\widetilde\chi_\nu-\lambda_\nu L_\nu^1$.

Since $\widehat U_\nu$ is parallel to $\xi$, the last bound controls
$v\cdot p$. By Cauchy--Schwarz, the contribution at scale $Q$ is at most
\begin{align*}
    C Q^{-1/2}\|\mathbf 1_{\{q\sim Q\}}\widehat A\|_{\infty,2}
        \lesssim M
        \begin{cases}
             Q, & A=W_\nu,Z_\nu,\\
             S^3 Q^4, & A=Y_\nu,\quad Q\leq S^{-1},\\
             Q^{-1/2}S^{-1+\delta}, & A=Y_\nu,\quad Q>S^{-1}.
        \end{cases}
\end{align*}
Sum in $Q$ using \eqref{Eq-3.10}, Proposition~\ref{Prop-3.7},
\eqref{Eq-3.23} and \eqref{Eq-2.26}. Hence $v\mapsto w+p'(s,x,v)$
is a contraction and
$|v|^2-|v-p|^2=2v\cdot p-|p|^2=O(M)$.

Implicit differentiation gives \eqref{Eq-5.4} by Section~\ref{Subsec-2.3}
and the wave bounds. For $F_s=(\partial_x^i\partial_v^j p')(s,x_s,v_s)$,
\eqref{Eq-2.14}, \eqref{Eq-3.34}, (\rowref{I}), Proposition~\ref{Prop-3.7}
and \eqref{Eq-3.1a} give
\begin{align*}
    |F_s|+|\dot F_s|\lesssim_* M S^{-3/2},\qquad
    [F]_{2,I_S}^2\lesssim\int_{I_S}|F_s|\,|\dot F_s|\,d s
       \lesssim_* M^2 S^{-2}.
\end{align*}
At the earlier interaction keep $v$. By \eqref{Eq-4.3},
\begin{align*}
    h=\mu v\cdot p+\mathcal{U}_E*(\mu\Psi),
\end{align*}
where
\begin{equation}\label{Eq-5.5}
    \Psi=-\delta_0\,v\cdot p(0)+v\cdot H^0-\mu^{-1}E\cdot\nabla_v(\mu v\cdot p).
\end{equation}
The mass at zero accounts for $p_U(0)$, which need not vanish.

At time $s$ use $w$. The $y,w$ derivatives of
$e^{-i\xi\cdot(y+aw)}\chi_\sigma(\xi,w)$ have coefficients
\[
    e_y=-i\xi\chi_\sigma(\xi,w),\qquad
    e_w=\nabla_w\chi_\sigma(\xi,w)+a e_y.
\]
Multiplication of the test function by $1+i\xi\cdot p_2$ cancels
$e_y\cdot p$ in the spatial flux since $\mathcal{D}_0p_2=p+p_3$. This gives
\begin{align}
    \Phi&=J\Big\{(1+i\xi\cdot p_2)e_w\cdot H^\sharp \nonumber\\
    &\qquad +e_y\cdot\big[p^\sharp-p-p_3
        -(p^\sharp\cdot\nabla_y+H^\sharp\cdot\nabla_w)p_2
        +i(\xi\cdot p^\sharp)p_2\big]\Big\}. \label{Eq-5.6}
\end{align}
All unmarked factors in \eqref{Eq-5.6} are evaluated at $(s,y,w)$.

For a force $E'$ and a shift $p'$ as above, set
\begin{align}
    &\mathcal{K}_\sigma(\Phi,\Psi;E',p')(t,x) \nonumber\\
    &\quad=\int_{0\leq s\leq t_1\leq t}\iiint
        e^{i\xi\cdot (x-y-aw)+b\lambda_\sigma(\xi)}m_\sigma(\xi)\,\Phi(s,y,w;\xi,a) \label{Eq-5.7}\\*
    &\qquad\quad{}\times\big[(\mathcal{U}_{E'}*(\mu\Psi))(s,y,\mathcal{V}')-(\mathcal{U}_0*(\mu\Psi))(s,y,w)\big]
        \frac{d \xi}{(2\pi)^3}\,d y\,d w\,d s\,d t_1. \nonumber
\end{align}
Here $\mathcal{V}'=\mathcal{V}'(s,y,w)$. Suppress $(E',p')$ for $(E,p)$.
Replacing the bracket by $(\mathcal{U}_0*(\mu\Psi))(s,y,w)$
defines $\mathcal{K}_\sigma^0(\Phi,\Psi)$.

In $\mathcal{K}_\sigma^0$ let $\kappa,\ell$ be the frequencies at $s,u$.
The velocity frequency is $a\kappa+(a+s-u)\ell$. On the three wave supports,
\[
    \theta_\sigma(\kappa+\ell,v)-\theta_{\nu'}(\kappa,v)-\theta_\nu(\ell,v)
        =\sigma-\nu'-\nu+O(q_0^2).
\]
The integer on the right is odd. Thus the three waves cannot resonate
at the same velocity. We use this in Section~\ref{Subsec-5.5}.

\subsection{Bounds for the coefficients}\label{Subsec-5.2}

For a pair of waves $A=(A_+,A_-)$ set
\[
    \Phi_A=e_w\cdot\sum_\nu\widetilde{\chi}_\nu A_\nu,\qquad
        \Psi_A=v\cdot\sum_\nu\widetilde{\chi}_\nu A_\nu.
\]
We write
\begin{align*}
    \Phi=\Phi_W+\Phi_{\mathrm{reg}},\qquad
    \Psi=\Psi_W+\Psi_{\mathrm{reg}}.
\end{align*}
Call the coefficients of $\Phi_{\mathrm{reg}}-\Phi_Y$ and
$\Psi_{\mathrm{reg}}-\Psi_Y$ \emph{ordinary}, including the mass at $u=0$.
We separate the $Y$ terms to exploit their velocity localization.

For $t\in I_T$ use the partition of Section~\ref{Subsec-3.4} with
\[
    \arraycolsep=4pt
    \begin{array}{c|ccccc}
        \text{variable} &u&s&t&a&b\\
        \hline
        \text{scale}    &U&S&T&A&B
    \end{array}
    \qquad 1\leq U\leq S\leq T,\qquad 1\leq A,B\leq 4T,\quad D=A+B.
\]
Keep the time ordering. Stop the $s$ partition at $T$ and the $u$
partition at $S$, with final cutoff $1-\chi(2u/S)$ for $S>1$ and
one for $S=1$. Thus $a\in[A/2,2A]$ for $A>1$ and $a\in[0,2]$
otherwise, and similarly for the other variables.
On $\operatorname{supp}\alpha_S$ sum over adjacent intervals.

Each term of $m_\sigma\Phi$ has the form $a^jm(\xi,w)\mathfrak{F}(s,y,w)$,
$j=0,1$, where $m$ is supported on $|\theta_\sigma|\leq 2q^2$ and its
derivatives grow at most polynomially in $w$. We also use $\mathfrak{F}$ for
an earlier coefficient and $v$ for either velocity. We impose a
smooth cutoff to $|v|\leq C\ell_T$, allowing a fixed
enlargement, and, where indicated, to $e^{|v|^2/2}\sim N$.
Write $\mathcal{T}_{I,m}$ for \eqref{Eq-3.47} with $m$ velocity derivatives.
Set $\psi_R(s,x)=\psi((x-x_s)/R)$, $\psi\in C_c^\infty$,
$1\leq R\leq S$, with arbitrary measurable centers $x_s$.
In the next lemma take $S=U$ for the earlier coefficient.
Recall $Z_\nu=\sum_L\alpha_L Z_{\nu,L}$.

\bookmark[level=3,dest=theorem.5.1]{Lemma 5.1. The interaction coefficients}
\begin{lemma}[The interaction coefficients]\label{Lem-5.1}
Fix $i,m\in\mathbb{N}_0$.
In \textup{(i)} and \textup{(ii)}, $\mathfrak{F}$ denotes an ordinary coefficient
or a $Y$ coefficient.

\textup{(i)} On $I_S$,
\begin{equation}\label{Eq-5.8}
    \begin{aligned}
        \|\partial_v^i\mathfrak{F}\|_{L^2_{s,v}H^1_x}
            +\|w_S\partial_v^i\mathfrak{F}\|_{L^2_{s,x,v}}
            &\lesssim_* M\begin{cases}
                S^{-1}   &\text{for ordinary coefficients},\\
                S^{-1/2} &\text{for $Y$ coefficients},
            \end{cases}\\
        \Big\|\sup_{v,\,|x'-x|\leq 1}|\partial_v^i\mathfrak{F}(s,x',v)|\Big\|_{2,2}
            +S\|\partial_v^i\mathfrak{F}\|_\infty
            &\lesssim_* M S^{-1/2}.
    \end{aligned}
\end{equation}
For the mass at $u=0$ take $S=1$ and omit the time norms.

\textup{(ii)} For $1\leq R\leq S$ and the part absolutely continuous in time,
\begin{equation}\label{Eq-5.9}
    \mathcal{T}_{I_S,m}(\psi_R \mathfrak{F})\lesssim_* M S^{-1/2}
     \begin{cases}
         (R/S)^{1/2}&\text{for ordinary coefficients},\\
         \min(1,N/S)^{1/2}&\text{for $Y$ coefficients}.
     \end{cases}
\end{equation}
For $R=S$ one may omit $\psi_R$. Without a velocity cutoff to a shell,
replace $\min(1,N/S)$ by $1$.

\textup{(iii)} If $S\geq T^{\tau_0}$ for some fixed $0<\tau_0<1$, the
coefficients of $\Phi_{W-Z}$ and $\Psi_{W-Z}$ satisfy
\begin{align}\label{Eq-5.10}
    \mathcal{T}_{I_S,m}(\mathfrak{F})+\|\partial_v^i \mathfrak{F}\|_{L^2_{s,v}H^1_x}
        \lesssim_* M S^{-0.512}.
\end{align}
\end{lemma}
\begin{proof}
\medskip
\noindent\textit{Step 1. Bounds for the coefficients.}
By \eqref{Eq-5.3} and \eqref{Eq-5.6},
\begin{align*}
    JH^\sharp-H^0&=(J-1)H^\sharp+H^0(\mathcal{V})-H^0(w)
                         -(E\cdot\nabla_v p)^\sharp,\\
    H^0(\mathcal{V})-H^0(w)&=\int_0^1(p^\sharp\cdot\nabla_v)
                           H^0(w+\tau p^\sharp)\,d\tau .
\end{align*}
The difference in $H^0$ eliminates $E^{\mathrm{reg}}$.
Expand $p^\sharp-p$ in the same way. Each term of $J-1$ contains
$(\nabla_v p)^\sharp$. By \eqref{Eq-5.4}, even after velocity differentiation,
ordinary terms are linear in $E^{\mathrm{reg}},B_\nu,C_\nu$ or contain
at least two fields, at most one of them $E^{\mathrm{reg}}$.

At bounded frequencies the kernels and their spatial derivatives
are $O_*(\langle x\rangle^{-10})$ before evaluation at $\mathcal{V}$.
For the waves, Proposition~\ref{Prop-3.2}, \eqref{Eq-2.26} and (\rowref{V}) give
\begin{align*}
    \|A_1 A_2\|_{2,2}
        \leq \|A_1\|_{2,\infty}\|A_2\|_{\infty,2}
        \lesssim M^2 S^{-1}.
\end{align*}
For the linear terms, \eqref{Eq-4.16}, \eqref{Eq-3.34},
\eqref{Eq-4.14} and \eqref{Eq-4.15} give
\begin{align*}
    \|(E^{\mathrm{reg}},B_\nu,C_\nu)\|_{2,H^1_x}
        \lesssim_* M S^{-1},\qquad
    \|Y_\nu\|_{2,H^1_x}+\|w_S Y_\nu\|_{2,2}
        \lesssim_* M S^{-1/2}.
\end{align*}
For any $\alpha>0$, $w_S\lesssim_\alpha S^\alpha$ on
$|x|\leq C_\alpha S^{1+\alpha}$. On larger shells \eqref{Eq-3.26}--\eqref{Eq-3.28} give
\begin{align*}
    \|w_S(E^{\mathrm{reg}},B_\nu,C_\nu,W_\nu)\|_{L^2_{s,x}(|x|\sim H)}
       \lesssim_{\alpha,\iota} M S^{-1/2} H^{-1/2+\iota}.
\end{align*}
Sum in $H$. For the local supremum apply Sobolev embedding on
enlarged unit balls of bounded overlap and \eqref{Eq-4.5} with $n=2$.
For the uniform bound use \eqref{Eq-4.4}, \eqref{Eq-3.10},
\eqref{Eq-3.34} and (\rowref{V}). For the mass at zero
apply \eqref{Eq-3.32} with $T=1$.

\medskip
\noindent\textit{Step 2. Localization in space and velocity.}
For an ordinary coefficient, at each time,
\begin{align*}
    \|P_\varrho(\psi_R\mathfrak{F})\|_2
      &\lesssim\min\{1,(\varrho R)^{3/2}\}\|\mathfrak{F}\|_2,\\
    \sum_{S^{-1}\leq\varrho\leq1}
        \varrho^{-1/2}\min\{1,(\varrho R)^{3/2}\}
      &\lesssim R^{3/2}\sum_{\varrho\leq R^{-1}}\varrho
         +\sum_{\varrho>R^{-1}}\varrho^{-1/2}\lesssim\sqrt R .
\end{align*}
Without $\psi_R$ the sum costs $\sqrt S$. Above frequency one use
the $H^1_x$ bound. This gives the first case of \eqref{Eq-5.9}.

On a shell $e^{|v|^2/2}\sim N$, the support of a $Y$ coefficient gives
\begin{align*}
    q^{-1}\lesssim\langle v\rangle,\qquad
    N^{-1}\lesssim\mu(v)\lesssim q^3\gamma(q).
\end{align*}
Hence, by \eqref{Eq-2.11}, \eqref{Eq-4.14} and \eqref{Eq-4.15},
\begin{align*}
    \|\partial_v^i\mathfrak{F}\|_{L^2_{s,x,v}}
       &\lesssim_*\min\big(\|Y_\nu\|_{2,2},
                   \sqrt N\|\sqrt\gamma\,\widehat Y_\nu\|_{2,2}\big)
        \lesssim_* M\min(S^{-1/2},\sqrt N/S).
\end{align*}
For an input $\mathfrak{F}_Q$ at frequency $Q$, the weights in
\eqref{Eq-3.47} down to $cQ$ sum to $O(Q^{-1/2})\lesssim_*1$.
If $\varrho<cQ$, the $L^2$ tail of $R^3\widehat\psi(R\xi)$ gives
\begin{align*}
    \|P_\varrho(\psi_R\mathfrak{F}_Q)\|_2
        &\lesssim_l(\varrho R)^{3/2}(1+QR)^{-l}\|\mathfrak{F}_Q\|_2,\\
    \sum_{\varrho<cQ}\varrho^{-1/2}(\varrho R)^{3/2}(1+QR)^{-2}
        &\lesssim Q^{-1/2}.
\end{align*}
Apply this to each velocity derivative. Without a shell cutoff use
$\|Y_\nu\|_{2,2}$. Above frequency one use boundedness of multiplication
by $\psi_R$ on $H^1_x$.

\medskip
\noindent\textit{Step 3. Replacing $W$ by $Z$.}
If $S\geq T^{\tau_0}$, then $q\gtrsim\ell_T^{-1}\gtrsim_{\tau_0} S^{-2\eta_0}$
on the support of the cutoffs. Summing \eqref{Eq-3.38} over $L\sim S$ gives
\begin{align*}
    \|\mathbf 1_{\{q\gtrsim\ell_T^{-1}\}}
        (\widehat W_\nu-\widehat Z_\nu)\|_{2,2}
        \lesssim_* S^{1/2} M S^{-1.012}=M S^{-0.512}.
\end{align*}
The weights in \eqref{Eq-3.47} cost at most a power of $\ell_T$
on this support. This proves \eqref{Eq-5.10}.
\end{proof}

\subsection{The kernel along a line}\label{Subsec-5.3}

Fix $x=x_{\mathrm{o}}+tv_{\mathrm{o}}$. We integrate in $t$ along this
line before taking the $2$-variation in $s$. For intervals $I,J$ set
\begin{align*}
    \|K\|_{V^2_s(I;\operatorname{Var}_J)}
        =\sup_{s\in I}\operatorname{Var}_J(K_s)
        +\sup_{(I_i)}\Big(\sum_i
            \operatorname{Var}_J(K_{\sup I_i}-K_{\inf I_i})^2\Big)^{1/2}.
\end{align*}
The $I_i\subset I$ have disjoint interiors. The supremum in
$\operatorname{Var}_J$ is taken separately for each $i$ on the same line.

Let $s_0\in I$, $1\leq D_{\mathrm{o}}\lesssim T$ and $|J|\lesssim D_{\mathrm{o}}$.
Since $a=t-s-b$,
\[
    y+(s-s_0)w+aw=y+(t-s_0)w-bw.
\]
Thus $s$ enters only through $\alpha(a)$ in the kernel
\begin{align}\label{Eq-5.11}
    K_s(t;y,w)=\int_0^\infty\alpha(a)\int
        e^{i\xi\cdot(x_{\mathrm{o}}+tv_{\mathrm{o}}-y-(t-s_0)w)+ib\theta_\sigma(\xi,w)-b\gamma}
        m(\xi,w,b/B)\,\frac{d\xi}{(2\pi)^3}\,d b.
\end{align}
Assume that $\operatorname{supp}\alpha\subset[0,2A]$ and
$\|\alpha\|_\infty+\operatorname{TV}\alpha\leq1$. The smooth symbol $m$
is supported where $q\leq q_0$, $|\theta_\sigma|\leq3q^2$ and
$B/2\leq b\leq2B$ ($0\leq b\leq2$ if $B=1$). Its derivatives of
any fixed order in $(\xi,w,b/B)$ are $O_*(1)$ on a fixed enlargement
of the velocity range. We may replace $\gamma$ in \eqref{Eq-5.11}
by any fixed positive multiple of $\gamma$.

Let $y_s,w_s$ have finite $2$-variation on $I$, with $|w_s|\leq C\ell_T$.
For $\Lambda'\geq\Lambda\geq A+|I|$ set
\begin{align*}
    K'_s(t)=\big[\partial_y^i(\Lambda^{-1}\partial_w)^j K_s\big](t;y_s,w_s),
    \qquad P'=1+[y]_{2,I}+\Lambda'[w]_{2,I}.
\end{align*}

\bookmark[level=3,dest=theorem.5.2]{Lemma 5.2. Integration along a line}
\begin{lemma}[Integration along a line]\label{Lem-5.2}
For fixed $i,j\geq0$,
\begin{align*}
    \sup_{t\in J}\|K'_\cdot(t)\|_{V^2(I)}
        \lesssim_* \frac{P'}{B},\qquad
    \|K'\|_{V^2_s(I;\operatorname{Var}_J)}
        \lesssim_* \frac{P'|J|}{B}.
\end{align*}
If $\Delta\sim\max(D_{\mathrm{o}}^{-1},|v_{\mathrm{o}}-w_s|)$
uniformly on $I$ and $\Lambda'\Delta\gtrsim1$, then
\begin{align}\label{Eq-5.12}
    \|K'\|_{V^2_s(I;\operatorname{Var}_J)}
        \lesssim_* \frac{P'}{\Delta\sqrt B}.
\end{align}
For constant $y_s,w_s$ we may omit the condition $\Lambda'\Delta\gtrsim1$.
\end{lemma}
\begin{proof}
First take $y,w$ constant and $i=j=0$. By conjugation and reflection take $\sigma=1$.

\medskip
\noindent\textit{Step 1. Variation in the two time variables.}
Let $G\in L^2(\mathbb{R}_s\times\mathbb{R}_t)$ have $s$-frequencies
$|h|\leq2H$. If its $t$-frequencies satisfy $|\varrho|\geq P>0$, then
\begin{align}\tag{\ref*{Eq-5.12}a}\label{Eq-5.12a}
    \|G\|_{V^2_s(I;\operatorname{Var}_J)}
        \lesssim (H/P)^{1/2}\|G\|_{L^2_{s,t}}.
\end{align}
Indeed, by \eqref{Eq-3.1a} and Plancherel,
\begin{align*}
    \|G\|_{V^2_s(I;L^2_t)}^2
        &\lesssim\|G\|_{L^\infty_sL^2_t}^2
          +\|G\|_{L^2_{s,t}}\|\partial_sG\|_{L^2_{s,t}}
        \lesssim H\|G\|_{L^2_{s,t}}^2,\\
    \operatorname{Var}_J(g)^2
        &\lesssim\|\partial_t^{-1}g\|_{L^2_t}\|g\|_{L^2_t}
        \leq P^{-1}\|g\|_{L^2_t}^2.
\end{align*}
Apply the second bound to $G_s$ and $G_{s'}-G_s$.
For $|J|\lesssim P^{-1}$ no frequency restriction in $t$ is needed,
since $\operatorname{Var}_J(g)\leq|J|^{1/2}\|g\|_2$.

\medskip
\noindent\textit{Step 2. The pointwise bound.}
Put
\begin{align*}
    x_*&=x_{\mathrm{o}}-y+s_0w,\qquad
        \zeta(t)=B^{-1}\big(x_*+t(v_{\mathrm{o}}-w)\big),\\
    \theta&=\Omega(\xi)+\xi\cdot w,\qquad
        \Delta=\max\{D_{\mathrm{o}}^{-1},|v_{\mathrm{o}}-w|\}.
\end{align*}
For $B=1$, integration by parts in $\xi$ and the bounded variation of
$\alpha$ give
\begin{align*}
    \|K_\cdot(t)\|_{V^2(I)}\lesssim_*\langle\zeta(t)\rangle^{-2},\qquad
    \int_J\langle\zeta(t)\rangle^{-2}\,d t\lesssim\min(|J|,\Delta^{-1}).
\end{align*}

Let $B>1$. Set $r=b/B$ and
$a_0=(2\pi)^{-3}m(\xi,w,r)e^{-Br\gamma(\xi)}$. By \eqref{Eq-2.7}
all fixed order derivatives of $a_0$ are $O_*(1)$. Fourier inversion
in $a$ gives
\begin{align}
    K_s(t)&=\int e^{-ish}c(h)L_h(t)\,d h,\qquad
          c(h)=(2\pi)^{-1}\widehat\alpha(h), \nonumber\\
    L_h(t)&=Be^{ith}\iint e^{iB(\xi\cdot\zeta(t)+r(\theta-h))}
          a_0(\xi,r)\,d\xi\,d r,\qquad
          |c(h)|\lesssim\min(A,|h|^{-1}). \tag{\ref*{Eq-5.12}b}\label{Eq-5.12b}
\end{align}

We use stationary phase in dimensions $n+1$, $n=2,3$.
Let $\phi(u,r)=l\cdot u+r\psi(u)$, $1/2\leq r\leq2$,
with $2\mathrm{Id}\leq\nabla^2\psi\leq4\mathrm{Id}$ and
$|\nabla\psi|\gtrsim1$ on the fixed compact support of $a$.
Assume $a,\nabla\psi$ and their derivatives are $O_*(1)$. Then
\[
    |\det\nabla^2_{u,r}\phi|
       =r^{n-1}\det(\nabla^2\psi)\,
          \nabla\psi\cdot(\nabla^2\psi)^{-1}\nabla\psi\gtrsim1 .
\]
By Taylor's formula, on $O_*(1)$ small balls covering the support,
$|\nabla\phi(z+z')-\nabla\phi(z)|\gtrsim_*|z'|$, $z=(u,r)$.
Square the integral on each ball and integrate by parts in $z$ to get
\[
    \left|\int e^{iB\phi(z)}a(z)\,d z\right|^2
       \lesssim_*\int\langle Bz'\rangle^{-n-2}\,d z'\lesssim B^{-n-1},
\]
uniformly in $l$ and additive constants in $\psi$.

For $\psi=\theta-h$, the Hessian bounds hold by the choice of $q_0$
and $|\xi\cdot w|\geq1/2$ gives $|\nabla_\xi\theta|\gtrsim|w|$.
Taking $n=3$ yields
\begin{align}\tag{\ref*{Eq-5.12}c}\label{Eq-5.12c}
    |L_h(t)|\lesssim_* B^{-1}\langle\zeta(t)\rangle^{-k}
\end{align}
for any fixed $k$. Indeed, $\langle w\rangle\lesssim\ell_T$, and
for $|\zeta(t)|>10\langle w\rangle$ integration by parts in $\xi$
gives rapid decay in $B$. For $|h|>h_c=10^{-4}$ integrate first
in $r$ using $|\theta-h|\gtrsim|h|$. Then
\[
    |L_h(t)|\lesssim_{*,k}(B\langle h\rangle)^{-k}
              \langle\zeta(t)\rangle^{-2},\qquad |h|>h_c.
\]
In particular, \eqref{Eq-5.12b} holds for $\alpha$ of bounded variation.

For dyadic $H>0$, let $K_H$ denote the part of \eqref{Eq-5.12b}
with $H\leq|h|<2H$, $|h|\leq h_c$. Put $c_H=\sup_{|h|\sim H}|c(h)|$.
By Step 1 in the $s$ variable and \eqref{Eq-5.12c},
\begin{align*}
    \|(K_H)_\cdot(t)\|_{V^2(I)}
    &\lesssim \sqrt H\|(K_H)_\cdot(t)\|_{L^2_s}
     \lesssim_* B^{-1}\langle\zeta(t)\rangle^{-2}Hc_H,\\
    \sum_{H\leq h_c} Hc_H
    &\lesssim \sum_{H\leq h_c}\min(AH,1)\lesssim\log(2+A).
\end{align*}
This proves the pointwise bound. By Minkowski's inequality,
\begin{align*}
    \|K\|_{V^2_s(I;\operatorname{Var}_J)}
       \leq\int_J\|K_\cdot(t)\|_{V^2(I)}\,d t
       \lesssim_* \min\{|J|/B,\Delta^{-1}\}.
\end{align*}
This gives \eqref{Eq-5.12} for $|v_{\mathrm{o}}-w|\leq D_{\mathrm{o}}^{-1}$
and for the rapid tails, using one more power of $B^{-1}$ there.
We need a gain of $B^{-1/2}$ when $|v_{\mathrm{o}}-w|>D_{\mathrm{o}}^{-1}$.

\medskip
\noindent\textit{Step 3. Low frequencies along the line.}
Write $v_{\mathrm{o}}-w=\Delta e$, $|e|=1$, and $\xi=z e+u$, $u\perp e$.
Taking the Fourier transform in $t$ on $\mathbb{R}$, we get
\begin{align*}
    \widehat L_h(\varrho)&=\frac{2\pi}{\Delta}
        G_h\left(\frac{\varrho-h}{\Delta}\right),\\
    G_h(z)&=B\iint e^{i(x_*\cdot\xi+Br(\theta-h))}
         a_0(\xi,r)\,d u\,d r.
\end{align*}
Set $P_{\mathrm{cut}}=\Delta/(32\langle w\rangle)$. For $|\varrho|\leq P_{\mathrm{cut}}$ we prove
\begin{align}\tag{\ref*{Eq-5.12}d}\label{Eq-5.12d}
    \int_{\{H\leq |h|<2H,\ |h|\leq h_c\}}
        |\widehat L_h(\varrho)|^2\,d h
        \lesssim_* \frac{H}{B\Delta^2}.
\end{align}

If $H\leq P_{\mathrm{cut}}$, then on the plane $z=(\varrho-h)/\Delta$,
\begin{align*}
    |z|\leq\frac{3}{32\langle w\rangle},\qquad
    |u\cdot w|\geq\Omega-3q^2-|z|\,|w|\geq\frac12 .
\end{align*}
Thus $|\nabla_u\theta|\gtrsim1$. Step 2 with $n=2$ gives
$|G_h(z)|\lesssim_* B^{-1/2}$, which proves \eqref{Eq-5.12d}.

If $H>P_{\mathrm{cut}}$, then $\Delta<32h_c\langle w\rangle$ and
$|v_{\mathrm{o}}|\gtrsim |w|$. Put $h=\varrho-\Delta z$. Since
$a_0$ is independent of $h$,
\begin{align*}
    \theta-h=\Omega(\xi)+\xi\cdot v_{\mathrm{o}}-\varrho,\qquad
    |\nabla\Omega+v_{\mathrm{o}}|\gtrsim |w|.
\end{align*}
Taking the Fourier transform in $z$ and applying Step 2 with $n=3$, we obtain
\begin{align*}
    &\left|\int e^{-i\tau z}G_{\varrho-\Delta z}(z)\,d z\right|\\
    &\quad=B\left|\iint e^{i((x_*-\tau e)\cdot\xi+Br(\Omega+\xi\cdot v_{\mathrm{o}}-\varrho))}
           a_0(\xi,r)\,d\xi\,d r\right|
       \lesssim_* B^{-1}\left\langle\frac{x_*-\tau e}{B}\right\rangle^{-2}.
\end{align*}
Changing variables from $h$ to $z$ and using Plancherel, we get
\begin{align*}
    \int_{\mathbb{R}}|\widehat L_h(\varrho)|^2\,d h
        =\frac{4\pi^2}{\Delta}\int_{\mathbb{R}}
            |G_{\varrho-\Delta z}(z)|^2\,d z
        \lesssim_* \frac1{B\Delta}\lesssim_*\frac{H}{B\Delta^2}.
\end{align*}
Here $\Delta<32\langle w\rangle H$. This proves \eqref{Eq-5.12d}.

\medskip
\noindent\textit{Step 4. Integration along the line.}
By Step~2 restrict to $J_0=J\cap\{|\zeta(t)|\leq10\langle w\rangle\}$,
where $|J_0|\lesssim B/P_{\mathrm{cut}}$. Project in time before
restriction to $J_0$. By \eqref{Eq-5.12c},
\[
    \|L_h\|_{L^2_t}^2\lesssim_* B^{-2}
       \int_{\mathbb{R}}\langle\zeta(t)\rangle^{-4}\,d t
       \lesssim(B\Delta)^{-1}.
\]
For $|\varrho|\geq P_{\mathrm{cut}}$, \eqref{Eq-5.12a} gives
\begin{align*}
    \|(K_H)_{|\varrho|\geq P_{\mathrm{cut}}}\|_{V^2_s(I;\operatorname{Var}_{J_0})}
        &\lesssim (H/P_{\mathrm{cut}})^{1/2}\|K_H\|_{L^2_{s,t}}\\
        &\lesssim_* (H/P_{\mathrm{cut}})^{1/2}c_H
            \left(\frac{H}{B\Delta}\right)^{1/2}
        \lesssim_*\frac{Hc_H}{\Delta\sqrt B}.
\end{align*}
Below $P_{\mathrm{cut}}$ take $P\leq|\varrho|<2P$ with
$P=2^{-j}P_{\mathrm{cut}}\geq P_{\mathrm{cut}}/B$, $j\geq1$,
and the ball $|\varrho|<P_{\mathrm{cut}}/B$.
On the ball take $P=P_{\mathrm{cut}}/B$, so $|J_0|\lesssim P^{-1}$.
By \eqref{Eq-5.12d} and \eqref{Eq-5.12a},
\begin{align*}
    \|(K_H)_P\|_{L^2_{s,t}}^2
        &\lesssim_* c_H^2 P\frac{H}{B\Delta^2},\\
    \|(K_H)_P\|_{V^2_s(I;\operatorname{Var}_{J_0})}
        &\lesssim (H/P)^{1/2}\|(K_H)_P\|_{L^2_{s,t}}
           \lesssim_*\frac{Hc_H}{\Delta\sqrt B}.
\end{align*}
Sum over the $O(\log(2+B))$ bands and then in $H$.

Finally, a scaled $w$ derivative of the phase gives a factor
\begin{align*}
    -\frac{i\xi}{\Lambda}(t-s_0-b)
        =-i\xi\left(\frac a\Lambda+\frac{s-s_0}{\Lambda}\right).
\end{align*}
Both $(a/\Lambda)\alpha(a)$ and $(s-s_0)/\Lambda$ have bounded
variation. A $y$ derivative inserts $-i\xi$.

For variable $y_s,w_s$ apply \eqref{Eq-3.2} to $(y_s,\Lambda'w_s)$
at fixed $t$ and with values in $\operatorname{Var}_J$.
Since $\Lambda'\geq\Lambda$ the four additional derivatives are allowed.
In \eqref{Eq-5.12}, $\Lambda'\Delta\gtrsim1$ keeps
$\max(D_{\mathrm{o}}^{-1},|v_{\mathrm{o}}-w|)\sim\Delta$ in a fixed
scaled neighborhood. This gives the factor $P'$.
\end{proof}

\subsection{Two successive velocity averages}\label{Subsec-5.4}

We apply Lemma~\ref{Lem-5.2} at $s$ before estimating the integral
in $u$. This leaves the transport difference in \eqref{Eq-5.7} intact.

Let $z'\mapsto(x_s,v_s)$ satisfy the hypotheses of Lemma~\ref{Lem-3.8}
on each dyadic interval from $I_U$ to $I_S$. We restrict the labels
to $|v_s|\leq C\ell_T$ throughout. On $I_S$ assume that
\begin{align*}
    |w_s|\leq C\ell_T,\qquad S\|w-v\|_{V^2(I_S)}\lesssim_*1.
\end{align*}
In \eqref{Eq-5.11} take
\begin{align*}
    y_s=x_s-(s-s_0)w_s,\qquad
    \alpha(a)=\mathbf 1_{\{a\geq0\}}a^j\alpha_A(a),\qquad j=0,1.
\end{align*}
Since $y_s+(t-s_0)w_s=x_s+(t-s)w_s$, the kernel is independent
of the choice of $s_0$. For $x=x_{\mathrm{o}}+tv_{\mathrm{o}}$ set
\begin{align}\label{Eq-5.13}
    \mathfrak{K}(t,x)=\int\!\int_{I_S}
        \mathfrak{f}_s(z')\mu(w_s)K_s(t;y_s,w_s)
        \int_{I_U\cap[0,s]}\mathfrak{g}_u(z')\,d u\,d s\,d z'.
\end{align}
We take $m_B=\min(1,B/N)$ if $\mu(w_s)\lesssim_* N^{-1}$
uniformly on the chosen labels, and $m_B=1$ otherwise. Recall
$D=A+B$ and put
\begin{align*}
    L_0=1+\frac AS,\qquad L_1=1+\frac{D}{SB},\qquad
    L_2=1+\frac{S+D}{UB},\qquad L_3=1+\frac{D}{S\sqrt B}.
\end{align*}
The velocity restrictions at $s$ and $u$ give $L_1$ and $L_2$, respectively.
Only the estimate along a line involves $L_3$.

Fix $\bar s\in I_S$, $I\subset I_S$, $J\subset I_T$ with
$|t-s|\lesssim D$ on $I\times J$. Along a line split
$v_{\bar s}-v_{\mathrm{o}}$ into annuli of radii $\omega$
and a ball of radius $\omega_0=C_\iota T^\iota/S$.
On the ball set $\omega=\omega_0$. Divide $J$ into
$O(1+D\omega/B)$ intervals $J'$ of length $\lesssim B/\omega$.
Fix $t_c\in J'$. At a point take $t_c=t$ and omit both partitions.
In each class we localize to
\begin{align}\label{Eq-5.14}
    |x_{\bar s}+(t_c-\bar s)v_{\bar s}-x_{\mathrm{o}}-t_cv_{\mathrm{o}}|
        \leq C_\iota T^{2\iota}(B+D/S).
\end{align}
Here $\iota>0$ is small relative to the allowed loss.
For a measurable subset $\mathcal{A}$ of the class write
$\mathfrak{K}_{I,\mathcal{A}}[G]$ for \eqref{Eq-5.13} restricted to
$I\times\mathcal{A}$, with inner integral replaced by $G_s(z')$. Put
\begin{align*}
    \mathfrak{N}_{I,\mathcal{A}}(\mathfrak{f})
      =\left\|\operatorname{Var}_I(\mathfrak{f})
        +T^{-10}\|\mathfrak{f}\|_{L^2(I)}\right\|_{L^2(\mathcal{A})}.
\end{align*}

For \eqref{Eq-5.16} we assume the bounds of \eqref{Eq-3.48}
with any or none of the restrictions in \eqref{Eq-3.44}, namely
\begin{align*}
    \mathfrak{N}_{I,\mathcal{A}}(\mathfrak{f})\lesssim_* b_* \mathsf{d}_{\mathfrak{f}}(I),
    \qquad
    \sum_k \mathsf{d}_{\mathfrak{f}}(I_k)^2\lesssim_* \mathsf{d}_{\mathfrak{f}}^2
\end{align*}
for subintervals $I_k\subset I_S$ of bounded overlap, and similarly
for $\mathfrak{g}$ on $I_U$. The sizes are independent of the label
restrictions.
For $U=1$ we also allow an initial mass
$\mathfrak{g}^{\mathrm{in}}(x_0,v_0)\delta_0$ of size
$\|\mathfrak{g}^{\mathrm{in}}\|_{L^2_xH^8_v}$. We include it in
$\mathsf{d}_{\mathfrak{g}}(I')$ only if $0\in I'$.

\bookmark[level=3,dest=theorem.5.3]{Proposition 5.3. Two velocity averages}
\begin{proposition}[Two velocity averages]\label{Prop-5.3}
\textup{(i)} For $G\in L^2(\mathcal{A};V^2(I))$ we have
\begin{align}
    |\mathfrak{K}_{I,\mathcal{A}}[G](t,x)|
        &\lesssim_* \frac{m_B A^j L_0}{B^2}
           \mathfrak{N}_{I,\mathcal{A}}(\mathfrak{f})
           \|G\|_{L^2(\mathcal{A};V^2(I))}, \nonumber\\
    \operatorname{Var}_{J'}(\mathfrak{K}_{I,\mathcal{A}}[G])
        &\lesssim_* \frac{m_B A^j L_0 L_3}{B^{3/2}\omega}
           \mathfrak{N}_{I,\mathcal{A}}(\mathfrak{f})
           \|G\|_{L^2(\mathcal{A};V^2(I))}. \label{Eq-5.15}
\end{align}
The second bound is along the line. Summed over all classes and $J'$,
the part outside \eqref{Eq-5.14} is bounded in either norm by
$C_k T^{-k}\|\mathfrak{f}\|_{L^2_{s,z'}}\|G\|_{L^2_{s,z'}}$ for every $k$.

\textup{(ii)} Under the above assumptions on $\mathfrak{f},\mathfrak{g}$,
\begin{align}\label{Eq-5.16}
    D^2\|\mathfrak{K}\|_{\infty,\infty}
       +\frac{D\sqrt B}{L_3}[\mathfrak{K}]_T
       \lesssim_* m_B A^j L_0L_1L_2\,\mathsf{d}_{\mathfrak{f}}\mathsf{d}_{\mathfrak{g}}.
\end{align}
\end{proposition}
\begin{proof}
\medskip
\noindent\textit{Step 1. The restricted integral.}
Put $k_s(t)=\mu(w_s)K_s(t;y_s,w_s)$. If $m_B<1$, insert a smooth
cutoff to $N\mu(w)\leq2C_*$, equal to one for $N\mu(w)\leq C_*$,
in the symbol $m$. By \eqref{Eq-2.11},
\begin{align*}
    q^{-1}\lesssim\ell_T,\qquad
    \mu(w)e^{-b\gamma/2}\lesssim_* \frac{m_B}{B}.
\end{align*}
Indeed, $\mu\lesssim q^3\gamma$ and $\gamma e^{-b\gamma/2}\lesssim B^{-1}$
for $B>1$. Since $|\partial_\xi^\beta\gamma|\lesssim_\beta
\ell_T^{3|\beta|}\gamma$ by \eqref{Eq-2.6}, we have, with $r=b/B$,
\begin{align*}
   \left|\partial_{\xi,w,r}^\beta
      \left[\frac{B}{m_B}\mu(w)e^{-Br\gamma/2}m(\xi,w,r)\right]\right|
        &\lesssim_*1,\\
   \|A^{-j}\alpha\|_\infty+\operatorname{TV}(A^{-j}\alpha)&\lesssim1 .
\end{align*}
We apply Lemma~\ref{Lem-5.2} with this symbol and damping $\gamma/2$.

Take $s_0=\inf I$. Since $\dot x_s=v_s$,
\begin{align*}
    y_s-x_{s_0}
        &=\int_{s_0}^s(v_r-v_{s_0})\,d r-(s-s_0)(w_s-v_{s_0}),\\
    [y]_{2,I}+S[w]_{2,I}
        &\lesssim S\big([v]_{2,I_S}+\|w-v\|_{V^2(I_S)}\big)
          \lesssim_*1.
\end{align*}
Take $\Lambda=\Lambda'=2S+A$. Then $P'\lesssim_*L_0$ and
$|w_s-v_{\bar s}|\leq\omega_0/4$ for large $C_\iota$.
On the annuli, $|v_{\mathrm{o}}-w_s|\sim\omega$. Use
\eqref{Eq-5.12} with $D_{\mathrm{o}}=D$ and
$\Delta=\max(D^{-1},\omega)$, so $\Lambda'\Delta\gtrsim1$.
On the ball use
\[
    |J'|/B\lesssim D/B\lesssim_\iota T^\iota L_3/(\omega_0\sqrt B).
\]
In either case,
\begin{align*}
    \sup_{t\in J}\|k_\cdot(t)\|_{V^2(I)}
        &\lesssim_* \frac{m_B A^j L_0}{B^2},\\
    \|k\|_{V^2_s(I;\operatorname{Var}_{J'})}
        &\lesssim_* \frac{m_B A^j L_0L_3}{B^{3/2}\omega}.
\end{align*}

Let $\mathcal{L} k_s$ be either $k_s(t)$ or
$\sum_i c_i\int_{J_i} k_s(t)\,d t$, where $J_i\subset J'$ have disjoint
interiors and $\sum_i|c_i|^2\leq1$. By \eqref{Eq-3.1} with
$h=T^{-20}$ and $L=4T$,
\begin{align*}
   \left|\int_I\mathfrak{f}_sG_s\mathcal{L} k_s\,d s\right|
       \lesssim_* \big(\operatorname{Var}_I(\mathfrak{f})
           +T^{-10}\|\mathfrak{f}\|_{L^2(I)}\big)
           \|G\|_{V^2(I)}\|\mathcal{L} k\|_{V^2(I)}.
\end{align*}
Cauchy--Schwarz in the labels and the supremum over $\mathcal{L}$
give \eqref{Eq-5.15}.

For \eqref{Eq-5.14} put
$R=x_{\bar s}+(t_c-\bar s)v_{\bar s}-x_{\mathrm{o}}-t_cv_{\mathrm{o}}$.
Then
\begin{align*}
    x_s+(t-s)w_s-x_{\mathrm{o}}-tv_{\mathrm{o}}-R
    &=\int_{\bar s}^s(v_r-v_{\bar s})\,d r
       +(t-s)(w_s-v_{\bar s})\\
    &\quad+(t-t_c)(v_{\bar s}-v_{\mathrm{o}}).
\end{align*}
The three terms are $O_*(1),O_*(D/S),O(B)$, respectively.
The last vanishes at a point. Outside \eqref{Eq-5.14} each integration
by parts in $\xi$ gains $C_*B/[T^{2\iota}(B+D/S)]\lesssim T^{-\iota}$.
Integrate absolutely in $t$ and use Cauchy--Schwarz in $s,z'$.
At fixed $t,z'$ at most one $J'$ contributes, uniformly in $v_{\mathrm{o}}$.

\medskip
\noindent\textit{Step 2. The two velocity restrictions.}
Partition $I_S$ into intervals $I$ of length $D/32$, shortening the last.
With $\bar s=\inf I$ and $D>2$, $D/4\leq a+b\leq2D$ gives
$J=I_T\cap[\bar s+D/4,\bar s+3D]$ as a containing interval.
For $D=2$ take $J=I_T\cap[\bar s,\bar s+3D]$.
Split $I_U\cap[0,\sup I]$ into intervals $I'$ by intersecting with
\begin{align*}
    [\bar s-2D,\sup I] \quad(H=D),\qquad
    [\bar s-2H,\bar s-H) \quad(H=2^jD,\ j\geq1).
\end{align*}
Then $D\leq H\lesssim S+D$ and, except for bounded distances,
$t_c-s\sim D$, $t_c-u\sim H$ on $I\times I'$.

Take $\mathcal{A}$ to be the labels in \eqref{Eq-5.14} in the
chosen class. For $r=s,u$ we have
\begin{align*}
    x_r+(t_c-r)v_r-x_{\bar s}-(t_c-\bar s)v_{\bar s}
       =\int_{\bar s}^r(v_l-v_{\bar s})\,d l
          +(t_c-r)(v_r-v_{\bar s}).
\end{align*}
The velocity changes by $O_*(1/S)$ on $I_S$ and by at most
$C_*\sum_{U\leq R\leq S}R^{-1}\lesssim_*1/U$ back to $I_U$.
Thus, for $x_c=x_{\mathrm{o}}+t_cv_{\mathrm{o}}$,
\begin{align*}
    |x_s+(t_c-s)v_s-x_c|&\lesssim_*B+D/S=L_1B,\\
    |x_u+(t_c-u)v_u-x_c|&\lesssim_*B+(S+D)/U=L_2B.
\end{align*}
The factors $b_*$ in \eqref{Eq-3.44} can therefore be taken to be
\begin{align*}
    b_S=\min(1,\omega,L_1B/D),\qquad
    b_U=\min(1,L_2B/H),
\end{align*}
omitting $\omega$ at a point. For bounded distances the corresponding
spatial restriction can be omitted up to a constant.

For the time density, $G_s=\int_{I'\cap[0,s]}\mathfrak{g}_u\,d u$
satisfies $\|G\|_{V^2(I)}\leq2\operatorname{Var}_{I'}(\mathfrak{g})$
by constant extension. Hence
\begin{align*}
    \mathfrak{N}_{I,\mathcal{A}}(\mathfrak{f})
        &\lesssim_* b_S \mathsf{d}_{\mathfrak{f}}(I),\\
    \|G\|_{L^2(\mathcal{A};V^2(I))}
        &\lesssim_* b_U \mathsf{d}_{\mathfrak{g}}(I').
\end{align*}
Assign the mass at zero to one $I'$ for each $I$. Its contribution
is constant in $s$ and the volume bound gives
\[
    \|\mathfrak{g}^{\mathrm{in}}(x_0,v_0)\|_{L^2(\mathcal{A})}
       \lesssim_* b_U^{3/2}\|\mathfrak{g}^{\mathrm{in}}\|_{L^2_xH^8_v}
       \lesssim_* b_U \mathsf{d}_{\mathfrak{g}}(I').
\]

\medskip
\noindent\textit{Step 3. Summation.}
At a point, $b_S b_U\leq L_1L_2B^2/(DH)$. Along a line we use
$b_S\leq\omega$ and $b_S\leq L_1B/D$ to sum over $J'$,
\begin{align*}
    \left(1+\frac{D\omega}{B}\right)
        \frac{b_S b_U}{\omega}
        \leq (1+L_1)b_U\leq 2L_1L_2\frac BH.
\end{align*}
Extend by zero off $J'$ and use the triangle inequality.
Only $O(\log(2+T))$ classes meet $|v_{\bar s}|\leq C\ell_T$,
uniformly in $v_{\mathrm{o}}$. For the contribution of $I\times I'$,
\eqref{Eq-5.15} gives, up to a rapid error,
\begin{align*}
    D^2\|\mathfrak{K}_{I,H}\|_{\infty,\infty}
      +\frac{D\sqrt B}{L_3}[\mathfrak{K}_{I,H}]_T
       \lesssim_* m_B A^jL_0L_1L_2\frac DH
                   \mathsf{d}_{\mathfrak{f}}(I)\mathsf{d}_{\mathfrak{g}}(I').
\end{align*}
At fixed $H$, the $I$ are disjoint and the $I'$ have overlap $O(H/D)$.
Split them into $O(H/D)$ disjoint families. By Cauchy--Schwarz,
\[
    \sum_I \frac DH\,\mathsf{d}_{\mathfrak{f}}(I)\mathsf{d}_{\mathfrak{g}}(I')
       \lesssim_*\frac DH\Big(\frac HD\Big)^{1/2}
          \mathsf{d}_{\mathfrak{f}}\mathsf{d}_{\mathfrak{g}}.
\]
Sum in $H$. For the errors take $b_*=1$ in the hypotheses and use
the $T^{-10}$ term in $\mathfrak{N}$. Cauchy--Schwarz in $u$ and volume
preservation for the initial mass give
\[
    \|\mathfrak{f}\|_2\lesssim_*T^{10}\mathsf{d}_{\mathfrak{f}},\qquad
    \|G\|_2\lesssim_*T^{11}\mathsf{d}_{\mathfrak{g}}.
\]
Since $|w_s|\leq C\ell_T$, $m_B^{-1}\lesssim T^{C'}$.
Taking $k$ large in \textup{(i)} gives \eqref{Eq-5.16}.
\end{proof}

To apply Proposition~\ref{Prop-5.3} to \eqref{Eq-5.7}, fix $\bar s$
in the later interval and use the labels
\begin{equation}\label{Eq-5.17}
    \Gamma=x_{\bar s}-\bar s v_{\bar s},\qquad v_*=v_{\bar s},\qquad
        e^{|v_*|^2/2}\sim N.
\end{equation}
For the characteristic of $E$ take $w_s=v_s-p(s,x_s,v_s)$ and
$J_s=J(s,x_s,w_s)$. For free transport take $w_s=v_s$ and $J_s=1$.
In either case $\,d y\,d w=J_s^{-1}\,d \Gamma\,d v_*$ at
$(y,w)=(x_s,w_s)$. After removing $a^jm(\xi,w)$ from the later factor,
the coefficients $\mathfrak{F},G$ at $s,u$ give
\begin{align}\label{Eq-5.18}
    {\mathfrak{f}}_s=\frac{\mathfrak{F}(s,x_s,w_s)}{J_s N \mu(w_s)},\qquad
        G_s=\int_{u\leq s} N \mu(v_u) G(u,x_u,v_u)\,d u.
\end{align}
The cutoffs in time and velocity are understood. By \eqref{Eq-3.11},
\eqref{Eq-3.29} and \eqref{Eq-5.4}, the scalar factors
multiplying $\mathfrak{F},G$ have $V^2$ norms $O_*(1)$ on the respective
intervals and $S\|w-v\|_{V^2(I_S)}\lesssim_* M$. To estimate the difference
directly we use the labels of the $E$ flow for both terms and
subtract the free integrand at $(x_s-(s-u)w_s,w_s)$ in $G_s$.

\subsection{The free term}\label{Subsec-5.5}

We estimate $\mathcal{K}_\sigma^0$ on the full simplex
$0\leq u\leq s\leq t_1\leq t$. Integrating in $t_1-u$ at fixed
$(t_1-s)/(t_1-u)$ will allow us to use \eqref{Eq-4.18}.
We suppress $(\Phi,\Psi)$.

\bookmark[level=3,dest=theorem.5.4]{Lemma 5.4. The free term and the velocity cutoff}
\begin{lemma}[The free term and the velocity cutoff]\label{Lem-5.4}
For dyadic $T\geq1$ and $\sigma=\pm1$,
\begin{align}\label{Eq-5.19}
    \mathcal{Y}_T(Y_\sigma-\mathcal{K}_\sigma-\mathcal{K}_\sigma^0)
       +\mathcal{Y}_T(\mathcal{K}_\sigma^0)\lesssim M^2T^{-1-4\eta_0}.
\end{align}
For $C$ large, inserting $\varphi(w/(C\ell_T))$ in $\mathcal{K}_\sigma$
or $\mathcal{K}_\sigma^0$ gives an error of $O(M^2T^{-5/4})$ in $\mathcal{Y}_T$.
The error satisfies the same bound on either side of the cutoff
\begin{equation}\label{Eq-5.20}
    A\leq8S T^{\eta_0/2}.
\end{equation}
\end{lemma}
\begin{proof}

\medskip
\noindent\textit{Step 1. Comparison of the two transports.}
Fix $t_1,\xi$. Write $u_*=Jh^\sharp$, $R_*=J\mu(\mathcal{V})\mathcal{V}\cdot E$,
$\chi_*=\chi_\sigma$ and $\Delta\chi=\chi_*(\xi,v)-\chi_*(\xi,v-p)$.
Test \eqref{Eq-4.2} for $u_*$ against
$e^{-i\xi\cdot(y+aw)}\chi_*(1+i\xi\cdot p_2)$. For the free solution
$h^0=\mathcal{U}_0*(\mu(w)w\cdot E)$ omit $1+i\xi\cdot p_2$.
The free test is constant along free trajectories. Along the transformed flow,
\[
    \frac{d}{d s}(y+aw)=p^\sharp+aH^\sharp,\qquad
    \frac{d}{d s}p_2=p+p_3+(p^\sharp\cdot\nabla_y+H^\sharp\cdot\nabla_w)p_2 .
\]
Thus the derivative of the first test is
$e^{-i\xi\cdot(y+aw)}\Phi/J$ by \eqref{Eq-5.6}.

Write $\mathcal{T}[m,F]$ for \eqref{Eq-5.7} with $\Phi$ times the
bracket replaced by $mF$, contracting vectors. For $\mathcal{T}_{t_1}$
set $s=t_1$ and omit integration in $s$.
Both initial values vanish. At $s=t_1$ use $u_*\,d w=h\,d v$ and
$\chi_*(1+i\xi\cdot p_2)=\chi_*-e_y\cdot p_2$.
Subtracting and using \eqref{Eq-4.6} and \eqref{Eq-5.5} gives
\begin{align*}
    Y_\sigma-\mathcal{K}_\sigma-\mathcal{K}_\sigma^0
       &=\mathcal{T}_{t_1}[\Delta\chi,h]+\mathcal{T}_{t_1}[e_y,p_2u_*]\\
       &\quad+\mathcal{T}[\chi_*,R_*-\mu(w)w\cdot E]-\mathcal{T}[e_y,p_2R_*]\\
       &\quad+\mathcal{T}[\Phi,\mu(\mathcal{V})\mathcal{V}\cdot p^\sharp].
\end{align*}

\par\smallskip\noindent\emph{Estimates for the remainders.}
For fixed $m$ and small $\iota>0$,
\begin{align}\tag{\ref*{Eq-5.20}a}\label{Eq-5.20a}
    \left\|\int\langle v\rangle^m \mu^{-1+\iota}|h|\,d v\right\|_{\infty,\infty}\lesssim_* M S^{-1},
        \qquad
        \sup_{s\in I_S}\int\langle v\rangle^m \mu^{-1+\iota}\|h(s,\cdot,v)\|_2\,d v
        \lesssim_* M\sqrt{S}.
\end{align}
Use \eqref{Eq-3.30} with $t=s$ and loss $\iota/2$ for the first bound.
For the second, set $z=x-sv$ and $R_v=C_\alpha S^{1+\alpha}\langle v\rangle$.
On $|z|\leq R_v$ use \eqref{Eq-3.31} and
$\|\langle z\rangle^{-1+\iota'}\|_{L^2(|z|\leq R_v)}
\lesssim R_v^{1/2+\iota'}$, $0<\iota'<\iota$.
For $|z|\sim R'>R_v$ we have $|X_r|\gtrsim R'$ by \eqref{Eq-3.18}.
Changing $x$ to $X_r$ at fixed $v$ gives, by \eqref{Eq-3.19},
\eqref{Eq-3.29} and \eqref{Eq-3.26},
\begin{align*}
    \|h(s,\cdot,v)\|_{L^2(|x-sv|\sim R')}
        &\lesssim \mu(v)\langle v\rangle
               \int_0^s\|E(r)\|_{2;cR'}\,d r\\
        &\lesssim_{\alpha,\iota'} M\mu(v)\langle v\rangle S (R')^{-3/2+\iota'}.
\end{align*}
Sum over $R'$ and take $\alpha,\iota'$ arbitrarily small.

On the observation cutoff, \eqref{Eq-2.11} gives
\begin{align*}
    \mu^{1-\iota/2} e^{-b\gamma}\lesssim_\iota
        \langle b\rangle^{-1+\iota} \mu^{\iota/2}.
\end{align*}
This holds on the segment $[v,v-p]$ since $|v\cdot p|+|p|^2\lesssim M$.
Reserve half the damping. Each frequency derivative costs a power of
$q^{-1}\lesssim\langle v\rangle$ by \eqref{Eq-2.6}. For the three
smooth terms integrate by parts in $w$ along $\xi$ to gain arbitrary
decay in $a$, also after four output frequency derivatives.

For the two endpoint terms $a=0$. Remove $e^{ib\sigma\Omega}$
and $\langle b\rangle^{-1+\iota}$ and use the spatial majorant
\begin{align*}
    K*\left[\left(\int\langle v\rangle^m \mu^{-1+\iota/2}|h|\,d v\right)
        \prod_j(K*|A_j|)\right],\qquad K(x)=\langle x\rangle^{-4},
\end{align*}
where $A_j$ are the fields and the inner convolution is omitted
for unmodified factors. Take kernels at fixed velocity first.
Section~\ref{Subsec-2.3} and \eqref{Eq-5.4} give uniform bounds up to
polynomial velocity weights. In the second bound of \eqref{Eq-5.20a}
apply Cauchy--Schwarz in $x$ before integrating in $v$.

For each spatial majorant $F$ it suffices to show
\begin{align}\tag{\ref*{Eq-5.20}b}\label{Eq-5.20b}
    \|F\|_{1,1}\lesssim_* M^2,\qquad \|F\|_{2,2}\lesssim_* M^2 S^{-2}.
\end{align}
Indeed, $a\geq T/4$ gives rapid decay. For $s,a<T/4$, $b\geq T/2$
and Lemma~\ref{Lem-3.1} gives the pointwise bound
$CT^{-5/2+\iota}\|F\|_{1,1}$. For $s\gtrsim T$ use bounded
Fourier support and put $k(b)=\mathbf 1_{[0,2T]}(b)\langle b\rangle^{-1+\iota}$.
The $L^\infty_t$ and $L^1_t$ norms of the spatial supremum are bounded by
\[
    C(\|k\|_2,\sqrt T\|k\|_1)\|F\|_{2,2}
       \lesssim_* M^2(T^{-2},T^{-3/2+\iota}).
\]
Take $\iota=0.01$ in \eqref{Eq-5.1}.

\par\smallskip\noindent\emph{The smooth terms.}
The linear part of $J\mu(\mathcal{V})\mathcal{V}-\mu(w)w$ is
\[
    \mu(w)\big((\operatorname{div}_w p)w+p-w(w\cdot p)\big).
\]
Both $J-1$ and the shift $\mathcal{V}-w$ contain a wave.
Quadratic terms therefore pair $U_\nu$ with
$U_{\nu'},E^{\mathrm{reg}},B_{\nu'}$ or $C_{\nu'}$.
For $U_\nu U_{\nu'}$ integrate once in $s$ at fixed $a$, using
$\Delta_3$ of Section~\ref{Subsec-2.4}. The lower endpoint has
mass $O(M^2)$. At the upper endpoint the product is
$O_*(M^2T^{-3})$ for $a<T/4$, with rapid decay for larger $a$.
Differentiating a wave gives $B_\nu+C_\nu$ by \eqref{Eq-2.14}.

For $A\in\{E^{\mathrm{reg}},B_{\nu'},C_{\nu'}\}$, \eqref{Eq-4.16},
\eqref{Eq-3.34} and \eqref{Eq-4.14} give
\begin{align*}
    \|U_\nu A\|_{1,1}&\leq\|U_\nu\|_{2,2}\|A\|_{2,2}
             \lesssim_* M\sqrt S\cdot M S^{-1},\\
    \|U_\nu A\|_{2,2}&\leq\|U_\nu\|_{\infty,\infty}\|A\|_{2,2}
             \lesssim_* M S^{-3/2}\cdot M S^{-1}.
\end{align*}
For cubic products use respectively one and two suprema and take the
remaining factors in $L^2_{s,x}$. Bound further factors in $L^\infty$.
This gives \eqref{Eq-5.20b}, also for differentiated multipliers up to
polynomial velocity weights.

\par\smallskip\noindent\emph{The endpoint terms.}
Change $u_*\,d w$ to $h\,d v$ and expand the two tests at $v$.
The linear terms in the waves give
\[
    \mathcal{T}_{t_1}[\nabla_v\chi_*,ph]+\mathcal{T}_{t_1}[e_y,p_2h].
\]
The remainders contain $h$ and at least two waves. Use the first
bound in \eqref{Eq-5.20a} with two $L^2_{s,x}$ norms, or one
supremum and one $L^2_{s,x}$ norm, to get \eqref{Eq-5.20b}.

Split smoothly at $4\leq q|v|\leq6$. For $q|v|\geq4$,
$\mu(v)^{3/4}\lesssim e^{-6/q^2}\lesssim\gamma^{10}$ by \eqref{Eq-2.6}.
This gives $\langle b\rangle^{-10}$ at a cost of at most
$\langle b\rangle^4$ for derivatives of the oscillation.
By \eqref{Eq-5.20a} and the wave supremum the bound is
\[
    C_* M^2\int_0^t\langle t-t_1\rangle^{-6}
          (1+t_1)^{-5/2}\,d t_1\lesssim_* M^2 T^{-5/2}.
\]

On the remaining support, let $\kappa$ be the wave frequency. We have
\begin{align*}
    \left|\operatorname{Im}
        \big(\lambda_\nu(\kappa)-i(\xi-\kappa)\cdot v-\lambda_\sigma(\xi)\big)\right|
        =|\theta_\nu(\kappa,v)-\theta_\sigma(\xi,v)|\geq q^2 .
\end{align*}
Otherwise $|\theta_\nu(\kappa,v)|\leq3q^2$ and $q|v|\leq6$ imply
\[
    |\kappa|\geq q/12,\qquad
    3q^2\leq432|\kappa|^2<K_*|\kappa|^2 .
\]
Then $\widetilde\chi_\nu=1$, contrary to the support of $L_\nu^i$.
The reciprocal and its derivatives grow at most polynomially in $v$.

Integrate by parts in $t_1$ at fixed $\kappa,\xi$.
Use $h(0)=0$ and the preceding product bound at the upper endpoint.
By \eqref{Eq-2.2}, moving the velocity derivative onto the symbol leaves
\[
    (B_\nu+C_\nu)h,\qquad U_\nu E h,\qquad U_\nu \mu v\cdot E.
\]
For the last term repeat the smooth estimate with $a=0$. The middle
term contains two fields and $h$. For the first term,
\eqref{Eq-5.20a} reduces the two bounds in \eqref{Eq-5.20b} to
\begin{align*}
    M\sqrt S\|B_\nu+C_\nu\|_{1,2}\lesssim_* M^2,\qquad
    M S^{-1}|B_\nu+C_\nu|_S\lesssim_* M^2 S^{-2}.
\end{align*}
This proves the first estimate in \eqref{Eq-5.19}.

\medskip
\noindent\textit{Step 2. Large velocities.}
Localize to $\langle w\rangle\sim L$. Let $R$ be either transported term
in \eqref{Eq-5.7} with $u$ at scale $U$. By \eqref{Eq-3.29} and
\eqref{Eq-5.4}, $\mu(v_u)\sim\mu(w)$. Preservation of phase volume gives
\begin{align*}
    \|\mu(w)^{-1}R(s)\|_{L^2_{y,w}(\langle w\rangle\sim L)}
       &\lesssim\int_{u\sim U}\|\Psi(u)\|_{L^2_{x,|v|\leq CL}}\,d u
         \lesssim_* L^{C_1} M U .
\end{align*}
This includes the mass at zero. Use \eqref{Eq-3.9}, \eqref{Eq-3.34},
\eqref{Eq-4.14} and \eqref{Eq-4.16} in \eqref{Eq-5.5}.
After removing $a^jm(\xi,w)$, \eqref{Eq-5.4}--\eqref{Eq-5.6} and
\eqref{Eq-4.4} bound the later coefficient by $C_*L^{C_1}MS^{-3/2}$.
Since $\mu(w)e^{-b\gamma}\lesssim\min(B^{-1},e^{-cL^2})$ by \eqref{Eq-2.11},
Plancherel in $y$ and Cauchy--Schwarz on the frequency and velocity supports give
\[
    C_*L^{C_2} M^2 T^2 S^{-1/2}U\min(1,Be^{-cL^2})
\]
in $\mathcal{Y}_T$. Summing absolutely for $L\gtrsim C\ell_T$ proves the cutoff estimate.

\medskip
\noindent\textit{Step 3. Two frequency estimates.}
For the two input frequencies $\varpi,\omega$, let $H_1\geq0$, $H_2\geq1$,
$h_i=1+H_i$ and $\eta=H_1\varpi+H_2\omega$. Assume
\[
    H_1/H_2\in[0,1/4]\quad(\nu'=\sigma),\qquad
    H_1/H_2\in[3/2,5/2]\quad(\nu'=-\sigma).
\]
Let $m$ be supported on $|\varpi|,|\varpi+\omega|\leq q_0$ with
\begin{align*}
    |\mathscr{D}_\eta^j m|\leq\langle \eta\rangle^{-4}\quad (0\leq j\leq 4),\qquad
        \mathscr{D}_\eta =\nabla_\varpi-(H_1/H_2)\nabla_\omega.
\end{align*}
Thus $\mathscr{D}_\eta$ acts at fixed $\eta$. For $b,s'\geq0$ set
\[
    R_0=1+b+s',\qquad
        \Phi_0=x\cdot (\varpi+\omega)+b\sigma\Omega(\varpi+\omega)+s'\nu'\Omega(\varpi).
\]
Put $I(f,g)=\iint e^{i\Phi_0}m f(\varpi)g(\omega)\,d \varpi\,d \omega$.
For $f\in H^1(\mathbb{R}^3)$ and $g\in L^2(\mathbb{R}^3)$,
\begin{align}\tag{\ref*{Eq-5.20}c}\label{Eq-5.20c}
    |I(f,g)|
        \lesssim (h_1 h_2)^{-3/2}\|g\|_2
        \min\big(\|f\|_2,(h_1/R_0)\|f\|_{H^1}\big).
\end{align}
If $\nu'=\sigma$, $H_1\geq 1$ and $g\in H^1$, then
\begin{align}\tag{\ref*{Eq-5.20}d}\label{Eq-5.20d}
    |I(f,g)|\lesssim (h_1h_2)^{-3/2}R_0^{-1}\|f\|_{H^1}\|g\|_{H^1}.
\end{align}

The masses of $\langle\eta\rangle^{-4}$ in $\varpi,\omega$
are $O(h_1^{-3}),O(h_2^{-3})$ on the support. Schur's test gives
the first bound in \eqref{Eq-5.20c}. For $R_0>4h_1$ we prove
\begin{align*}
    |I(e^{ip\cdot\varpi},g)|\lesssim (R_0 h_2)^{-3/2}\|g\|_2
        \quad(p\in\mathbb{R}^3).
\end{align*}
This suffices. Split $\widehat f$ at $K=R_0/h_1$. Use the plane wave
bound below $K$ and Schur's test above, with
\[
    K^{-1/2}\|\mathbf1_{|p|\leq K}\widehat f\|_1+
    K\|\mathbf1_{|p|>K}\widehat f\|_2\lesssim\|f\|_{H^1}.
\]

Put $\Phi_p=\Phi_0+p\cdot\varpi$. By the restrictions on $H_1/H_2$,
\[
    \mathscr{D}_\eta \nabla_\varpi\Phi_p=b\sigma(1-H_1/H_2)\nabla^2\Omega(\varpi+\omega)
        +s'\nu'\nabla^2\Omega(\varpi)
\]
is definite of size $R_0$. Square the $L^2_\omega$ norm after integrating
in $\varpi$. For $\delta_u\Phi_p=\Phi_p(\varpi+u,\omega)-\Phi_p(\varpi,\omega)$,
\[
    |u\cdot \mathscr{D}_\eta \delta_u\Phi_p|\gtrsim R_0|u|^2,\qquad
    |\mathscr{D}_\eta^j\delta_u\Phi_p|\lesssim R_0|u|,\qquad 1\leq j\leq5 .
\]
Since $\mathscr{D}_\eta$ fixes both $\eta$ and $\eta+H_1u$, four integrations by
parts for $R_0|u|>1$ bound the square by
\begin{align*}
    C\iiint_{|\varpi|\leq q_0}\langle H_1\varpi+H_2\omega\rangle^{-4}
        \langle R_0 u\rangle^{-4}\,d u\,d \omega\,d \varpi
        \lesssim (h_2R_0)^{-3},
\end{align*}
as required.

For \eqref{Eq-5.20d} fix $\eta$ and write $\lambda=H_1/H_2$,
$g_\eta(\varpi)=g(\eta/H_2-\lambda\varpi)$.
For $R_0\geq2$, $\nu'=\sigma$ and $\lambda\leq1/4$,
$\mathscr{D}_\eta^2\Phi_0$ is definite of size $R_0$.
Let $\varpi_0$ be the critical point for the convex extension of $\Omega$.
Then
\[
    |\mathscr{D}_\eta\Phi_0|\gtrsim R_0|\varpi-\varpi_0|,\qquad
    \|f/|\varpi-\varpi_0|\|_2\lesssim\|\nabla f\|_2,
\]
with the same Hardy bound for $g_\eta$.
Integrate once with $\mathscr{D}_\eta\Phi_0/|\mathscr{D}_\eta\Phi_0|^2$.
Put each inverse distance on an undifferentiated factor.
Hardy's inequality also justifies excision at $\varpi_0$.
Since $\|g_\eta\|_{H^1}\leq\lambda^{-3/2}\|g\|_{H^1}$,
\[
   |I(f,g)|\lesssim\frac{H_2^{-3}\lambda^{-3/2}}{R_0}
     \int\langle\eta\rangle^{-4}\,d\eta\,\|f\|_{H^1}\|g\|_{H^1}.
\]
This proves \eqref{Eq-5.20d}. For $R_0<2$ Schur's test suffices.

\medskip
\noindent\textit{Step 4. The free term.}
In $\mathcal{K}_\sigma^0$ keep the full simplex. Write $v$ for the free velocity and set
\[
    r=t_1-u,\qquad c=s-u,\qquad \xi=\kappa+\ell,\qquad
        \eta=a\kappa+r\ell,\qquad r=a+c.
\]
The velocity phase is $-\eta\cdot v$. At least one input is ordinary.
Indeed, simultaneous resonance would give, by Section~\ref{Subsec-5.1},
\[
    1-O(q_0^2)\leq|\theta_\sigma-\theta_{\nu'}-\theta_\nu|
       \leq 2(1+2K_*)q_0^2.
\]
Insert $\alpha_A(a)\alpha_R(r)$ and the velocity cutoff from Step~2.
Write $W_\nu=D_\nu+(W_\nu-D_\nu)$ and count $D_\nu$ as ordinary here.
Expand the ordinary inputs in $v$ on a slightly larger cube.
By \eqref{Eq-3.35}, \eqref{Eq-4.18} and \eqref{Eq-5.8}, their
Fourier coefficients satisfy on $I_S$
\begin{align}\tag{\ref*{Eq-5.20}e}\label{Eq-5.20e}
    \|F\|_{2,H^1_x}+|w_S F|_S\lesssim_* M/S,\qquad
        \|F\|_{\infty,\infty}\lesssim_* M S^{-3/2}.
\end{align}
Velocity differentiation gives summability with any fixed polynomial
weight in the mode. A frequency derivative costs $S$.
For $Y_\nu,W_\nu-D_\nu$ keep the velocity test in the symbol.
Write $\mathfrak{z}_1(s),\mathfrak{z}_2(u)$ for the spatial $L^2$ norms.
For the atom at zero take $U=1$ and evaluate at $u=0$.

\par\smallskip\noindent\emph{The velocity integral.}
Localize by $P_L^\gamma$, so $\gamma(\xi)\sim L^{-1}$.
After removing $a^j$, \eqref{Eq-2.11} and integration by parts along $\eta$
bound the velocity integral by
\begin{align*}
    C_{*,m}L^{-1}e^{-c_1 b/L}\langle \eta\rangle^{-m}
        \qquad(L\leq T^{100})
\end{align*}
for each fixed $m$. For $L>T^{100}$ the Gaussian bounds sum to
$O_*(T^{-100})$. By Cauchy--Schwarz in the convolution and bounded
output support the error is $O(M^2T^{-5})$.
Restrict smoothly to $|\eta|\leq2T^{\iota_1}$ up to rapid errors,
$0<\iota_1<0.01$. Including $a^j$, Schur's test gives
\begin{equation*}\tag{\ref*{Eq-5.20}f}\label{Eq-5.20f}
    C_*L^{-1}e^{-c_1 b/L} A^{-1/2}R^{-3/2}\mathfrak{z}_1(s)\mathfrak{z}_2(u).
\end{equation*}
Indeed, $a^j\lesssim A$ and the two masses of $\langle\eta\rangle^{-4}$
are $O(R^{-3}),O(A^{-3})$, using output support for lengths below one.

\par\smallskip\noindent\emph{Short travel times.}
Suppose $R<T^{0.1}$ and $t_1<T/2$. Before truncating $\eta$, the
product at fixed velocity costs $C_*\mathfrak{z}_1(s)\mathfrak{z}_2(u)$
in $L^1_x$, also after free translation. Since $b\sim T$, Lemma~\ref{Lem-3.1}
gives $O_*(T^{-3/2})$ at a point and $O_*(T^{-1})$ along a line.
By \eqref{Eq-2.7} retain $L^{-1}e^{-c_1T/L}\lesssim T^{-1}$.

Ordinary inputs cost $C_*M$ in $L^1_t L^2_x$ by \eqref{Eq-5.20e}.
A wave costs $C_*M$ in $L^\infty_tL^2_x$ by \eqref{Eq-3.9},
\eqref{Eq-3.35} and \eqref{Eq-4.15}, over a time interval of length
$O(R)$ at fixed ordinary time. The $t_1$ integral and $a^j$ cost $O(A^2)$.
The bound in $\mathcal{Y}_T$ is
\[
    C_*M^2 T^{-2} A^2 R\lesssim_* M^2 T^{-2} R^3 .
\]

For $t_1\geq T/2$ both input times are comparable to $T$.
Pair the ordinary input in $L^2_x$ with the other in $L^\infty_x$
at cost $C_*MT^{-3/2}$ for the latter by \eqref{Eq-5.20e},
\eqref{Eq-3.10}, \eqref{Eq-4.18} and (\rowref{V}).
Bounded output support and the kernel mass give the $L^\infty_t$
and $L^1_t$ bounds
\begin{align*}
    C_*MT^{-3/2}\cdot R^2\sqrt R\,MT^{-1}
       &\lesssim_* M^2 R^{5/2} T^{-5/2},\\
    C_*MT^{-3/2}\cdot R^3 MT^{-1/2}
       &\lesssim_* M^2 R^3 T^{-2},
\end{align*}
using Cauchy--Schwarz in the ordinary time over lengths $O(R)$
and $O(T)$, respectively.

\par\smallskip\noindent\emph{Comparison of the damping times.}
Let $R\geq T^{0.1}$ and $\lambda=a/r$. For a resonant input of
sign $\nu'$ we have
\begin{equation*}\tag{\ref*{Eq-5.20}g}\label{Eq-5.20g}
    \arraycolsep=4pt
    \begin{array}{@{}llll@{}}
        \text{Later}& \xi=(1-\lambda)\kappa+\eta/r,&
            \nu'=\sigma,\quad\lambda=O(q^2),&\gamma(\kappa)\sim 1/L,\\
        \text{Earlier}& \xi=-(1-\lambda)\ell/\lambda+\eta/a,&
            \nu'=-\sigma,\quad|1-2\lambda|=O(q^2),&\gamma(\ell)\sim 1/L.
    \end{array}
\end{equation*}
Since $q\gtrsim1/\ell_T$, $T^{\iota_1}|v|/r=o(q^2)$.
For a later wave take the scalar product with $v$ to get
\begin{align*}
    \sigma\Omega(\xi)
       &=(1-\lambda)\nu'\Omega(\kappa)
            +O\big(K_*(q^2+|\kappa|^2)+T^{\iota_1}|v|/r\big).
\end{align*}
This fixes the sign and gives $\lambda\ll1$. Hence $|\kappa|\sim q$
and $\lambda=O(q^2)$. For an earlier wave use $\eta=a\xi+c\ell$ to get
\begin{align*}
    |a\sigma\Omega(\xi)+c\nu'\Omega(\ell)|
        \lesssim K_*(a q^2+c|\ell|^2)+T^{\iota_1}|v|.
\end{align*}
Hence $a\sim c$, $\nu'=-\sigma$, $|\ell|\sim q$ and $|a-c|\lesssim rq^2$.
In both cases the input radius $q'$ satisfies
\[
    |q'-q|\lesssim q^3,\qquad |(q')^{-2}-q^{-2}|\lesssim1 .
\]
By \eqref{Eq-2.6}, $\gamma(q')\sim\gamma(q)$.
Localize the wave to a fixed enlargement of the output band in $\gamma$.

\par\smallskip\noindent\emph{Pairs without a principal wave.}
Exclude $W_\nu-D_\nu$ for now and partition $s,u$ at $S,U$.
In $L^1_tL^2_x$ a $Y$ input costs $C_*M$ by \eqref{Eq-4.14},
an ordinary input $C_*MS^{-1/2}$ at scale $S$ by \eqref{Eq-5.20e}.
For $t_1<T/2$ we have two bounds in $\mathcal{Y}_T$,
\begin{align}\tag{\ref*{Eq-5.20}h}\label{Eq-5.20h}
    C_*T^{-2} A^2\|\mathfrak{z}_1\|_1\|\mathfrak{z}_2\|_1,\qquad
        C_*T^{-1/2} R^{-1}\|\mathfrak{z}_1\|_1\|\mathfrak{z}_2\|_1\quad(A\geq 2).
\end{align}
For the first use the spatial product estimate with both time integrals.
For the second, \eqref{Eq-5.20f} integrated in $t_1$ gives the pointwise
bound with an extra factor $\sqrt{A/R}$. Along a line of velocity $V$,
the primitive of the damped exponential has variation at most
\begin{align*}
    C\sqrt{T}\,e^{-c_1 T/L}\min(\sqrt{T},|\omega(\xi)|^{-1/2}),
        \qquad \omega(\xi)=\sigma\Omega(\xi)+\xi\cdot V,
\end{align*}
by interpolation between a single primitive and absolute integration.
Include $t_1$ in Schur's test at fixed $s,u,\eta$.
Use $\xi=(c\kappa+\eta)/r$ at fixed $\kappa$ and
$\xi=(\eta-c\ell)/a$ at fixed $\ell$. For $h=r,a$, respectively,
\[
    h\partial_h\omega=\sigma(\Omega-q\Omega')-\omega.
\]
This has fixed sign and modulus bounded below for $|\omega|\leq 1/4$.
The $t_1$ interval has length $O(A)$ and $h\lesssim R$. Consequently,
\begin{align*}
    |\{t_1:|\omega(\xi)|\leq\varrho\}|&\lesssim\min(A,R\varrho),\\
    \int\min(\sqrt T,|\omega(\xi)|^{-1/2})\,d t_1
       &\lesssim\sqrt{AR}.
\end{align*}
The two masses are $O(R^{-3}\sqrt{AR})$ and $O(A^{-3}\sqrt{AR})$.
Their geometric mean times $A$ is $O(R^{-1})$, giving \eqref{Eq-5.20h}.

For $t_1\geq T/2$, $R\ll T$, both inputs are at scale $T$ and
$\|\mathfrak{z}_1\|_2\|\mathfrak{z}_2\|_2\lesssim_* M^2 T^{-3/2}$.
Apply Cauchy--Schwarz on intervals of lengths $O(A),O(R)$ at fixed
$t_1$ and use both convolution masses in $L^1_{t_1}$.
By \eqref{Eq-5.20f} the $L^\infty_t$ and $L^1_t$ bounds are
\[
    C_*M^2T^{-3/2}A^{-1/2}R^{-3/2}(\sqrt{AR},AR)
       \lesssim_* M^2T^{-3/2}(R^{-1},1).
\]
Convolution in $b$ preserves both bounds.
For $t_1\geq T/2$, $R\sim T$, the corresponding bounds are
\begin{align*}
    C_*\big(A^{-1/2}T^{-3/2},\,\sqrt{A/T}\,T^{-1}\big)
        \|\mathfrak{z}_1\|_1\|\mathfrak{z}_2\|_1.
\end{align*}

\par\smallskip\noindent\emph{The remaining resonant input.}
In \eqref{Eq-5.20h} use the first bound for $A\leq T^{0.49}$
and the second otherwise. For $A>T^{0.49}$, as well as for $R\sim T$
at late times, $R\gtrsim T^{0.49}$. It suffices to gain $T^{-0.05}$
in the product of the time norms. An ordinary input at scale
$\geq T^{0.1}$ gives this gain. If $S\leq T^{0.45}$, then $a\sim r$,
$c\lesssim T^{0.45}$. Since $q\gtrsim\ell_T^{-1}$ and $|\eta|\leq2T^{\iota_1}$,
\[
    c\kappa=r\xi-\eta,\qquad c\ell=\eta-a\xi,\qquad
    |\kappa|,|\ell|\geq T^{0.03}.
\]
Both inputs are ordinary and \eqref{Eq-5.20e} gains $T^{-0.06}$.

The only remaining case is a later $Y_{\nu'}$ with
$U<T^{0.1}$ and $S>T^{0.45}$. Then $c\sim S$, whence $S\sim R$
by \eqref{Eq-5.20g}. For $t_1\geq T/2$, $R\sim T$, we have $s\sim T$.
By \eqref{Eq-4.15} and \eqref{Eq-5.20f},
\begin{align*}
    \int_{0\leq t_1-s\leq2A}\mathfrak{z}_1(s)\,d s
       &\lesssim_* MA/T,\\
    A^{-1/2}T^{-3/2}(MA/T)\|\mathfrak{z}_2\|_1
       &\lesssim_* M^2T^{-2}.
\end{align*}
For $A\leq T^{0.49}$ the integrated bound gains $\sqrt{A/T}$,
and the early bound suffices. For $A>T^{0.49}$ retain this pair
on the full simplex for Step~5.

\medskip
\noindent\textit{Step 5. The principal wave.}
Let $s'$ be the time of $W_{\nu'}-D_{\nu'}$.
Partition only the ordinary time. On the enlarged band of
\eqref{Eq-5.20g} set $f=e^{-is'\nu'\Omega}(\widehat W_{\nu'}-\widehat D_{\nu'})$.
On $[0,\min(2T,t_*)]$,
\begin{align}\tag{\ref*{Eq-5.20}i}\label{Eq-5.20i}
    \sup_{s'}\|f(s')\|_{H^1}
        +\int\big(\|\partial_{s'}f\|_{H^1}+L^{-1}\|f\|_{H^1}\big)\,d s'\lesssim_* M.
\end{align}

Indeed, $(\partial_{s'}+\gamma)f=\Pi_0\mathsf{S}_{\nu'}$
on this band by \eqref{Eq-2.23}. Use \eqref{Eq-2.17}, \eqref{Eq-3.7}
and Hardy's inequality at zero. The $L^1_tH^1_\xi$ bounds in
\eqref{Eq-4.18} are summable. By \eqref{Eq-2.6}, derivatives
of the cutoff and $L\gamma$ cost powers of $\ell_T$ and
\[
    \int_0^\infty \big(|e^{-r\gamma}|+|\nabla_\xi e^{-r\gamma}|\big)\,d r
       \lesssim_* L.
\]
Duhamel's formula gives \eqref{Eq-5.20i}.

For the remaining $Y_{\nu'}$ take $s'=s$ and keep the cutoff
$\alpha_S(s)$. On the same band,
\begin{align*}
    (\partial_s+\gamma)
        (\alpha_S e^{-is\nu'\Omega}\widehat Y_{\nu'})
       =e^{-is\nu'\Omega}(\alpha_S\widehat C_{\nu'}
                       +\alpha_S'\widehat Y_{\nu'}).
\end{align*}
By \eqref{Eq-3.33} and \eqref{Eq-4.14} a frequency derivative
costs $O_*(S)$. Write $L^{-1}=(L\gamma)^{-1}\gamma$ on the band.
Cauchy--Schwarz in time and integration from zero give \eqref{Eq-5.20i}
with right-hand side $C_*MS^{1/2+\delta}$.

\par\smallskip\noindent\emph{Integration at fixed ratio of the travel times.}
Fix the time of the ordinary input and use $\lambda,r$ for the other
two times. The Jacobian is $r$. By \eqref{Eq-5.20g} we can apply
\eqref{Eq-5.20c} with
\[
    (\varpi,\omega,H_1,H_2)=
       \begin{cases}
           (\kappa,\ell,a,r)&\text{for a later wave},\\
           (\ell,\kappa,r,a)&\text{for an earlier wave}.
       \end{cases}
\]
At fixed frequencies we have
\[
    \arraycolsep=4pt
    \begin{array}{@{}lllll@{}}
        \text{Wave}&\text{Fixed}&s'&t_1&\partial_r\Phi_0\\
        \midrule
        \text{Later}&u&u+(1-\lambda)r&u+r&
            \sigma((1-\lambda)\Omega(\kappa)-\Omega(\xi))\\
        \text{Earlier}&s&s-(1-\lambda)r&s+\lambda r&
            \sigma((1-\lambda)\Omega(\ell)-\lambda\Omega(\xi)).
    \end{array}
\]
Put $\Delta=\partial_r\Phi_0$ and let $h=\lambda$ in the first row,
$h=|1-2\lambda|$ in the second. With $\mathscr{D}_\eta$ as defined before
\eqref{Eq-5.20c}, we have
\begin{align*}
    h\lesssim|\Delta|+|\eta|/R,\qquad
        |\mathscr{D}_\eta^i\Delta|\lesssim h+|\eta|/R\quad(1\leq i\leq 4).
\end{align*}
Indeed, use $\xi=(1-\lambda)\kappa+\eta/r$ in the first row
and $-\xi=((1-\lambda)/\lambda)\ell-\eta/a$ in the second.
At fixed $\eta$ the maps differ from the identity by
$O(q_0h+|\eta|/R)$ and their differentials by $O(h)$.
Evenness of $\Omega$ and $|\nabla\Omega|\lesssim q_0$ give
$|\Omega(\xi)-\Omega(\varpi)|\leq h/2+C|\eta|/R$.
Differentiate at fixed $\eta$ for the remaining bounds.

At fixed input frequencies $\Delta$ is independent of $r$. Use
\begin{align*}
    e^{i\Phi_0}=\frac{(\partial_r+R^{-1})e^{i\Phi_0}}{R^{-1}+i\Delta},
        \qquad
        |\mathscr{D}_\eta^i(R^{-1}+i\Delta)^{-1}|\lesssim
        \frac{\langle \eta\rangle^{i+1}}{R^{-1}+h}\quad (0\leq i\leq 4).
\end{align*}
Integrate by parts in $r$. The Jacobian, $a^j$ and the cutoffs in $a,r$
cost a relative factor $O(R^{-1})$, the damping $O(L^{-1})$.
Since $\partial_r\eta=\eta/r$ and $\mathscr{D}_\eta$ fixes $\eta$,
integration in $v$ still gives arbitrary decay in $\eta$.
After extracting $C_*L^{-1}e^{-c_1b/L}/(R^{-1}+h)$, apply
\eqref{Eq-5.20c} and sum the modes by \eqref{Eq-5.20e}.
The gains are
\[
    \begin{cases}
      O(A/T)&\text{for a later wave},\quad b+s'=t-a\gtrsim T,\\
      O(R/T)&\text{for an earlier wave},\quad b+s'=t-r .
    \end{cases}
\]
In the second row, for $R\gtrsim T$ use the bound without derivatives.

Since $|\partial_r s'|\gtrsim1$, \eqref{Eq-5.20i} implies
\begin{align*}
    \int_{r\sim R}\big((1/R+1/L)\|f(s')\|_{H^1}
        +\|\partial_{s'}f(s')\|_{H^1}\big)\,d r\lesssim_* M.
\end{align*}
For $L^1_t$ integrate the damping first at cost $O(L)$.
At $s'=0$ use the initial norm. At $t_1=t$ use $d t=d r$
or $d t=\lambda\,d r$ and \eqref{Eq-5.20i}.
These are the only endpoints. In both cases
$\int_0^1(R^{-1}+h)^{-1}\,d\lambda\lesssim\log(2+R)$.
Let $N_1=\max(\|\cdot\|_{1,\infty},L\|\cdot\|_{\infty,\infty})$
for this contribution.
For an earlier wave, $A\sim R$ and $s\sim t_1\gtrsim R$.
By \eqref{Eq-5.20e} the ordinary input costs $C_*MR^{-1/2}$
in $L^1_sL^2_x$. The Jacobian and $a^j$ cost $O(RA)$.
Thus \eqref{Eq-5.20c} gives
\[
    N_1\lesssim_* M^2 RA(AR)^{-3/2}\frac R T R^{-1/2}
        \lesssim_* M^2T^{-1}R^{-1/2}.
\]

For a later wave use \eqref{Eq-5.20c} and, for $A\geq2$, \eqref{Eq-5.20d}.
A derivative on the ordinary input improves $A/T$ to $1/T$ at cost $U$.
By \eqref{Eq-5.20e},
\begin{align*}
    N_1&\lesssim_* M^2 RA(AR)^{-3/2}
              \min\left(\frac{A}{T\sqrt U},\frac{\sqrt U}{T}\right)\\
       &=\frac{M^2}{T\sqrt R}
              \min\left(\sqrt{A/U},\sqrt{U/A}\right)
         \leq M^2 T^{-1.05}.
\end{align*}
For $A=1$ the first bound alone gives the minimum.
For $Y_{\nu'}$ use the second bound with the extra factor
$S^{1/2+\delta}$. Since $S\sim R$, $U<T^{0.1}$ and $A>T^{0.49}$,
\[
    N_1\lesssim_* M^2 T^{-1}S^\delta\sqrt{U/A}
        \lesssim_* M^2 T^{-1.195+\delta}\lesssim M^2 T^{-1.19}.
\]
This bounds the variation along every line. For $L\geq T^{0.48}$
the pointwise part of \eqref{Eq-5.1} costs at most
$\sqrt T/L\leq T^{0.02}$. For smaller $L$, the pointwise estimate
for $Y_{\nu'}$ follows from Step 4 when $t_1\geq T/2$, and from
exponential decay otherwise.

\par\smallskip\noindent\emph{Short damping times.}
For $L<T^{0.48}$ it remains to bound the principal wave at a point
when $t_1\geq T/2$. If $s'\geq T/16$, the initial term and source
before $T/32$ in \eqref{Eq-2.23} are exponentially small.
The later source costs $C_*MT^{-1.49}$ in $L^1_tL^2_\xi$ by \eqref{Eq-4.18}.
At fixed $t_1$ the wave time ranges over length $O(A)$ since $A\sim R$
for an earlier wave. By \eqref{Eq-5.20f} we get
\[
    C_*M^2 T^{-1.49} A^{1/2}R^{-3/2}
        \lesssim_* M^2 T^{-1.49}/R\lesssim_* M^2 T^{-1.59}.
\]
If $s'<T/16$, then by \eqref{Eq-5.20g} the wave is earlier and
$A\sim R\sim T$. Its $L^1_t L^2_x$ norm is $O_*(ML)$ by
\eqref{Eq-5.20i}. Thus \eqref{Eq-5.20f} gives
\[
    C_* M^2 T^{-2} L\lesssim_* M^2 T^{-1.52}.
\]
Summing in the dyadic scales gives \eqref{Eq-5.19}.
\end{proof}

\subsection{Long intervals of free transport}\label{Subsec-5.6}

With the cutoff $\varphi(w/(C\ell_T))$ of Lemma~\ref{Lem-5.4},
integration by parts in $w$ gains $S/A$ outside \eqref{Eq-5.20}.
We differentiate the flow of $E$ at most three times.

\bookmark[level=3,dest=theorem.5.5]{Lemma 5.5. Long intervals of free transport}
\begin{lemma}[Long intervals of free transport]\label{Lem-5.5}
Let $\mathcal{K}$ be a dyadic term of \eqref{Eq-5.7} with the velocity cutoff above.
Suppose $X=A/S>8T^{\eta_0/2}$.
If $S\leq T^{0.03}$, $U>S^{0.996}$ or $X>8T^{6\eta_0}$, then
\begin{align}\tag{\ref*{Eq-5.20}j}\label{Eq-5.20j}
    T\mathcal{Y}_T(\mathcal{K})\lesssim M^2T^{-4\eta_0}.
\end{align}
\end{lemma}
\begin{proof}
Take $T$ large, so $S\ll T$ and $t-s\sim A+B\sim T$.

\medskip
\noindent\textit{Step 1. Integration in velocity.}
At fixed $s,y$ integrate $n$ times with $i\xi\cdot\nabla_w/(aq^2)$.
Each derivative gives $X^{-1}S^{-1}\partial_w$, up to a multiplier.
Lemma~\ref{Lem-5.2} still applies since $q^{-1}\lesssim\ell_T$ and
$(A/a)^n(a/A)^j\alpha_A(a)$ has bounded variation.

Let $\mathcal{L}$ be one of the resulting integrals. After removing
the kernel, $a^jm(\xi,w)$ and $X^{-n}$, assume the integrand is
independent of $\xi,b,t$ and bounded by
\[
    C_*\mu(w)|F_1(l_1,x_1)F_2(l_2,x_2)|,\qquad
    D_i=\int\|F_i(l_i)\|_2\,d l_i .
\]
Here $x_i$ is the position at $l_i\leq s$ on the backward path from
$(y,\mathcal{V})$ or the free path from $(y,w)$. For $S>T^{0.03}$
and distinct integration variables $l_1,l_2$, we have
\begin{align}\tag{\ref*{Eq-5.20}k}\label{Eq-5.20k}
    T\mathcal{Y}_T(\mathcal{L})\lesssim_* X^{-n}\frac AT\sqrt B\,m_B D_1D_2 ,
\end{align}
with $m_B$ as in \eqref{Eq-5.13}. We integrate over all other times last,
including $s$ if $l_1,l_2<s$. If $l_1=l_2=l$, replace $D_1D_2$ by
$\int\|F_1(l)\|_2\|F_2(l)\|_2\,d l$.
We may switch once between forces satisfying \eqref{Eq-3.18}--\eqref{Eq-3.19}.

Fix the times. On a line split $|w-v_{\mathrm{o}}|\sim\omega$,
including the ball of radius $T^{-1}$. Divide $I_T$ into
$O(1+T\omega/B)$ intervals of length $\lesssim B/\omega$.
On each interval $J'$ fix $t_c\in J'$ and set $x_c=x_{\mathrm{o}}+t_cv_{\mathrm{o}}$.
At a point omit both partitions and take $(t_c,x_c,v_{\mathrm{o}})=(t,x,0)$.
Put $z=y+(t_c-s)w-x_c$. In \eqref{Eq-5.11} take
$s_0=s$ and $\alpha(a)=a^j(A/a)^n\alpha_A(a)$. The phase is
\[
    -\xi\cdot z+(t-t_c)\xi\cdot(v_{\mathrm{o}}-w)+b\theta_\sigma(\xi,w),
    \qquad |t-t_c|\,|v_{\mathrm{o}}-w|\lesssim B.
\]
At fixed $s,y,w$, factor out $e^{-i\xi\cdot z}$.
By \eqref{Eq-2.7} and the symbol bounds in the proof of \eqref{Eq-5.15},
each $\xi$ derivative costs $O_*(B)$. Integration by parts gives
\[
    \mu(w)|K_s(t;y,w)|\lesssim_{*,k} A^j m_B\langle z/B\rangle^{-k}
    \qquad(k\geq0).
\]
For any $\iota>0$ we may thus restrict to $|z|\leq T^\iota B$ up to rapid errors.
Integrate these absolutely in $t$ before summing over $J'$.
At fixed $t,w$ at most one $J'$ contributes.

For $S>T^{0.03}$, \eqref{Eq-5.4} gives $S|\partial_y\mathcal{V}|\lesssim M$.
Thus \eqref{Eq-3.19} gives
\[
    \partial_y x_i=\mathrm{Id}+O(M),\qquad
    \left.\partial_w x_i\right|_z=-(t_c-l_i)\mathrm{Id}+O(MT).
\]
At a switch time $r$ these identities hold for $x_r$, with errors
of the same size for the derivatives of $(1+r)(v_r-w)$. Apply
\eqref{Eq-3.19} again from $r$ to $l_i$.

Change $y$ at fixed $w$, then separately $w$ at fixed $z$.
Since $t_c-l_i\sim T$,
\[
    \iint_{\mathrm{restricted}} |F_i(l_i,x_i)|^2\,d y\,d w
       \lesssim_* h^3\|F_i(l_i)\|_2^2,\qquad h=\min(1,\omega,B/T),
\]
with $\omega$ omitted at a point. By \eqref{Eq-5.12} and the proof
of \eqref{Eq-5.15}, the kernel with $\mu(w)$ is bounded by
$C_*Am_B B^{-2}$ at a point and $C_*Am_B B^{-3/2}/\omega$ along a line.
Apply Cauchy--Schwarz in $(y,w)$ and use
\[
    (\omega^{-1}+T/B)h^3\lesssim (B/T)^2,\qquad
    \sqrt{T/B}\min(1,B/T)^3\lesssim (B/T)^2.
\]

For $S\leq T^{0.03}$ use the restricted volume only at $s$ and
phase volume at $u$. This costs $(T/B)^{3/2}$ in \eqref{Eq-5.20k}
since $(\omega^{-1}+T/B)h^{3/2}\lesssim(B/T)^{1/2}$.
Take $n=3$. By \eqref{Eq-3.19} and \eqref{Eq-5.4},
\[
    |(S^{-1}\partial_w)^i(x_u,(1+u)v_u)|\lesssim_*1,\qquad 1\leq i\leq3 .
\]
By \eqref{Eq-3.9} and \eqref{Eq-5.5}--\eqref{Eq-5.8}, $(D_1,D_2)\lesssim_* M(S,U)$,
including the mass at zero. For $E^{\mathrm{reg}}$ use \eqref{Eq-4.5}
and \eqref{Eq-4.16}. Since $X\gtrsim T/S$ for $B<T/16$,
\[
    T\mathcal{Y}_T(\mathcal{K})\lesssim_* M^2
       \begin{cases}
          T^{-1/2} S^3,&B\geq T/16,\\
          T^{-3/2} S^5,&B<T/16 .
       \end{cases}
\]
Henceforth $S>T^{0.03}$.

\medskip
\noindent\textit{Step 2. A smooth force.}
Let $\chi_{\mathrm{b}}$ be real and even, equal to one for $q\leq2$
and zero for $q\geq4$. Put
\[
    E_{\mathrm{b}}=\chi_{\mathrm{b}}(D_x)E,\qquad
    E_{\mathrm{h}}=E-E_{\mathrm{b}}=(1-\chi_{\mathrm{b}}(D_x))E^{\mathrm{reg}} .
\]
Write $(x_t^{\mathrm{b}},v_t^{\mathrm{b}})$ for a characteristic of $E_{\mathrm{b}}$.
The estimates \eqref{Eq-3.11}--\eqref{Eq-3.12},
\eqref{Eq-3.18}--\eqref{Eq-3.19} and the separation of derivatives in
Proposition~\ref{Prop-3.3} hold for $E_{\mathrm{b}}$ at every fixed order. Indeed, the waves
in Steps~3--5 of Proposition~\ref{Prop-3.2} are unchanged, and
\[
    \|\nabla^j\chi_{\mathrm{b}}(D_x)E^{\mathrm{reg}}\|_{L^1(I_L;L^\infty)}
       \lesssim_j ML^{-1-2\eta_0},\qquad
    |\dot v_t^{\mathrm{b}}|\lesssim M(1+t)^{-3/2}.
\]
Thus $|v_t^{\mathrm{b}}-v_0^{\mathrm{b}}|\lesssim M$ and the same summation applies.
Composing the forward maps as in \eqref{Eq-3.16} gives, at fixed
$x_r$ and $r\leq s\sim S$,
\begin{align}\tag{\ref*{Eq-5.20}l}\label{Eq-5.20l}
    \partial_{v_r}v_s^{\mathrm{b}}=\mathrm{Id}+O(M),\qquad
    |\partial_{v_r}^j(x_s^{\mathrm{b}},Sv_s^{\mathrm{b}})|\lesssim_j S^j,\qquad j\geq1 .
\end{align}
Here the errors are summable by \eqref{Eq-3.12}.

For $0\leq i\leq3$, \eqref{Eq-4.16} and \eqref{Eq-4.5} give
\begin{align}\tag{\ref*{Eq-5.20}m}\label{Eq-5.20m}
    \int_{I_L}\|\nabla^i E_{\mathrm{h}}\|_2\,d r
        \lesssim M L^{-1/2+\delta+(i-1)_+/4},\qquad
    \mathcal{T}_{I_L}(\nabla^i E_{\mathrm{h}})\lesssim M L^{-1/2}.
\end{align}
Interpolate for the first bound. For the second, sum
$Q^{-1/6}\log^2(2+Q)$ over dyadic $Q\geq1$ in \eqref{Eq-3.47}.

In \eqref{Eq-5.3}, \eqref{Eq-5.5} and \eqref{Eq-5.6}, cut off only
the explicit factors $E,E^{\mathrm{reg}}$ by $\chi_{\mathrm{b}}(D_x)$.
Write
\[
    \Phi=\Phi_{\mathrm{b}}+\Phi_{\mathrm{h}},\qquad
    \Psi=\Psi_{\mathrm{b}}+\Psi_{\mathrm{h}}.
\]
Both remainders are linear in $E_{\mathrm{h}}$ at the same point.

Let $P$ be a coefficient of $\Phi_{\mathrm{b}},\Psi_{\mathrm{b}}$ or
$\Psi_Z$, with $a^jm$ removed at $s$. Away from the mass at zero,
each fixed spatial or velocity derivative $P'$ satisfies
\begin{align*}
    \|P'\|_\infty\lesssim_* M L^{-3/2},\qquad
    \operatorname{Var}_{I_L}(P'(t,x_t^{\mathrm{b}},v_t^{\mathrm{b}}))\lesssim_* M/L .
\end{align*}
We may replace $v_t^{\mathrm{b}}$ in $P'$ by $v_t^{\mathrm{b}}-p(t,x_t^{\mathrm{b}},v_t^{\mathrm{b}})$.
Indeed, expand as in Lemma~\ref{Lem-5.1}. For $W,Y,Z$ integrate
the translated waves against kernels bounded by $C_*\langle y\rangle^{-5}$
and use \eqref{Eq-3.10}, \eqref{Eq-3.8}, (\rowref{V}) and \eqref{Eq-3.39}.
The velocity has bounded total variation. The shift contributes
a product by \eqref{Eq-5.4}. The remaining linear terms satisfy
\[
    \|(B_\nu,C_\nu,\chi_{\mathrm{b}}(D_x)E^{\mathrm{reg}})\|_{1,\infty}
       \lesssim_* M(L^{-3/2}+L^{-1-2\eta_0})
\]
by \eqref{Eq-3.34} and \eqref{Eq-4.4}. Products contribute $O_*(M^2L^{-2})$.

For $G=\Psi_{\mathrm{b}},\Psi_Z$ put
\[
    g_{\mathrm{b}}=\mathcal{U}_{E_{\mathrm{b}}}*(\alpha_U\mu G),\qquad D_L=(\nabla_x,L^{-1}\nabla_v).
\]
Let $(x_r,v_r)$ be a trajectory of $E$, $E_{\mathrm{b}}$ or free transport,
with $|v_r|\lesssim\ell_T$. For $L\gtrsim U$ and $j\geq0$,
\begin{align}\tag{\ref*{Eq-5.20}n}\label{Eq-5.20n}
    \|\mu(v_r)^{-1}(D_L^j g_{\mathrm{b}})(r,x_r,v_r)\|_{V^2_r(I_L)}
        \lesssim_{*,j} M/U .
\end{align}
Fix $l$ in the source interval. Let $z'=(x_l^{\mathrm{b}},Uv_l^{\mathrm{b}})$ label the
$E_{\mathrm{b}}$ trajectory through $(x_r,v_r)$. At fixed $z'$ the integral is a
primitive. By \eqref{Eq-3.15}, \eqref{Eq-3.1} and the preceding bounds,
its $V^2_r$ norm through $j+4$ derivatives in $z'$ is
$O_*(M\mu(v_l^{\mathrm{b}})/U)$. For the mass at zero use \eqref{Eq-5.4}.

Put $v_0'=v_{\inf I_L}$. In a unit neighborhood of the path $z'$,
\eqref{Eq-3.15} and \eqref{Eq-3.18} give
\[
   U|v_l^{\mathrm{b}}-v_0'|+L\|v_r-v_0'\|_{V^2_r(I_L)}\lesssim1,\qquad
   \frac{\mu(v_l^{\mathrm{b}})}{\mu(v_0')}+
       \left\|\frac{\mu(v_0')}{\mu(v_r)}\right\|_{V^2_r(I_L)}
       \lesssim_*1 .
\]
By \eqref{Eq-3.17}, $[z']_{2,I_L}$ and the $V^2_r$ norms of its
scaled derivatives are $O_*(1)$ for positive orders.
Apply \eqref{Eq-3.2} and the chain rule. The four extra derivatives
fall only on the smooth flow and source.

\medskip
\noindent\textit{Step 3. Terms with at most one factor of $E_{\mathrm{h}}$.}
For $g_{\mathrm{b}}$ integrate in $w$ at fixed $s,y$. By \eqref{Eq-5.20n}
each integration gains $O_*(X^{-1})$ even in the presence of $E_{\mathrm{h}}(s,y)$.

Now let the later coefficient be smooth and the earlier integral be
$\mathcal{U}_{E_{\mathrm{b}}}*(\mu E_{\mathrm{h}}\cdot H_0)$, with
$|D_L^jH_0|\lesssim_{*,j}1+L/U$ at $r\sim L$. Change variables by
\[
    y=x_s^{\mathrm{b}},\qquad w=v_s^{\mathrm{b}}-p(s,x_s^{\mathrm{b}},v_s^{\mathrm{b}}).
\]
Then $d y\,d w=\det(\mathrm{Id}-\partial_v p)(s,x_s^{\mathrm{b}},v_s^{\mathrm{b}})\,d x_r\,d v_r$.
For $\phi=\xi\cdot(y+aw)$, \eqref{Eq-5.4} and \eqref{Eq-5.20l} give
\[
    |\nabla_{v_r}\phi|\gtrsim Aq,\qquad
    |\partial_{v_r}^j\phi|\lesssim_{*,j} Aq S^{j-1},\qquad j\geq1 .
\]
At fixed $x_r$,
\[
    \nabla_{v_r}E_{\mathrm{h}}(r,x_r)=0,\qquad
    \frac{i\nabla_{v_r}\phi}{|\nabla_{v_r}\phi|^2}\cdot\nabla_{v_r}e^{-i\phi}
       =e^{-i\phi}.
\]
Each integration by parts thus gains $O_*(X^{-1})$.
For free transport take $p=0$ in the change of variables.

Apply Cauchy--Schwarz in phase space. By \eqref{Eq-3.19} for $E_{\mathrm{b}}$
and preservation of volume,
\[
   \|\mathbf1_{\{|v|\leq C\ell_T\}}D_S^j g_{\mathrm{b}}(s)\|_2
      \lesssim_{*,j}\sum_{i\leq j}\int_{u\sim U}
          \|\nabla_{x,v}^i(\mu G)(u)\|_2\,d u\lesssim_{*,j} M U .
\]
Here we used \eqref{Eq-3.9}, \eqref{Eq-3.34},
\eqref{Eq-4.14}--\eqref{Eq-4.16} and bounded frequencies.
In the second case put $E_{\mathrm{h}}(r)$ and the differentiated later coefficient
in $L^2$. Allowing $T^3$ for time integration, $T$ for $a^j$ and
$T^2$ for the two factors gives
\[
    T\mathcal{Y}_T(\mathcal{L})\lesssim T^2\|\mathcal{L}\|_{\infty,\infty}
         \lesssim_{*,n} M^2T^8 X^{-n}.
\]
Take $n\eta_0/2>9$. Only the smooth factors are differentiated $n$ times.

\medskip
\noindent\textit{Step 4. Nearby interaction times.}
Let $U>S^{0.996}$, $K=S/U\leq S^{0.004}$ and $G=\Psi_{\mathrm{b}}$
in \eqref{Eq-5.20n}. Write
\[
    \mu H_{\mathrm{h}}=\alpha_U\mu\Psi_{\mathrm{h}}-E_{\mathrm{h}}\cdot\nabla_v g_{\mathrm{b}},\qquad
    H_{\mathrm{h}}=E_{\mathrm{h}}\cdot H_0,\qquad |D_L^j H_0|\lesssim_{*,j}1+ML/U\lesssim K
\]
on $I_L$, $U\lesssim L\lesssim S$. Since $\mathcal{D}_E-\mathcal{D}_{E_{\mathrm{b}}}=E_{\mathrm{h}}\cdot\nabla_v$,
\begin{equation*}\tag{\ref*{Eq-5.20}o}\label{Eq-5.20o}
    \begin{aligned}
        \mathcal{U}_E*(\alpha_U\mu\Psi)
            &=g_{\mathrm{b}}+\mathcal{U}_E*(\mu H_{\mathrm{h}}),\\
        \mathcal{U}_E*(\mu H_{\mathrm{h}})
            &=\mathcal{U}_{E_{\mathrm{b}}}*(\mu H_{\mathrm{h}})
              -\mathcal{U}_{E_{\mathrm{b}}}*\big(E_{\mathrm{h}}\cdot\nabla_v[\mathcal{U}_E*(\mu H_{\mathrm{h}})]\big).
    \end{aligned}
\end{equation*}
Use the first line for $\Phi_{\mathrm{h}}$ and both for $\Phi_{\mathrm{b}}$.
By Step~3 only terms with two factors of $E_{\mathrm{h}}$ remain.

By \eqref{Eq-5.20m}, for $0\leq i\leq3$,
\[
    \mathcal{R}_i:=\sup_{U\lesssim L\lesssim S}\int_{I_L}\|\nabla^i E_{\mathrm{h}}\|_2\,d r
       \lesssim MK^{1/2} S^{-1/2+\delta+(i-1)_+/4}.
\]
For $\Phi_{\mathrm{h}}$, $\partial_w E_{\mathrm{h}}(s,y)=0$ and
$\int_{I_S}\|E_{\mathrm{h}}(s)\|_2\,d s\lesssim_* MS^{-1/2}$ by \eqref{Eq-4.16}.
Since $(A/T)\sqrt B\lesssim\sqrt{SX}$, \eqref{Eq-5.20k} with $n=2$
bounds $T\mathcal{Y}_T$ for both transports by
\[
    C_* X^{-2}\sqrt{SX}\,M S^{-1/2}K\max_{i\leq2}\mathcal{R}_i
        \lesssim_* M^2 X^{-3/2} S^{-0.24}.
\]

Let $\mathcal{L}$ denote the last term of \eqref{Eq-5.20o} paired
with $\Phi_{\mathrm{b}}$. For $l\leq r\leq s$ set
\[
    (x_r,v_r)=\mathcal{X}_{E_{\mathrm{b}}}(r,s)(y,\mathcal{V}),\qquad
    (x_l,v_l)=\mathcal{X}_E(l,r)(x_r,v_r),\qquad H_l=(\mu H_{\mathrm{h}})(l,x_l,v_l).
\]
For $n=0,1,2$, \eqref{Eq-3.19} gives
\begin{align*}
    \big|(S^{-1}\partial_w)^n\big[E_{\mathrm{h}}(r,x_r)\cdot\partial_{v_r}H_l\big]\big|
      &\lesssim_* SK\mu(w)
       \sum_{i+j\leq n+1}|\nabla^i E_{\mathrm{h}}(r,x_r)|\,|\nabla^j E_{\mathrm{h}}(l,x_l)|.
\end{align*}
Differentiate in $v_r$ at fixed $x_r$ before substitution.
This costs $O(S)$. Integrating the later supremum in $s$ gives
$O_*(M S^{-1/2})$. Hence, by \eqref{Eq-5.20k} with $n=2$,
\begin{align}
    T\mathcal{Y}_T(\mathcal{L})
       &\lesssim_* X^{-2}\frac AT\sqrt B\,M S^{-1/2} SK\max_{i+j\leq3}\mathcal{R}_i\mathcal{R}_j
          \nonumber\\
       &\lesssim_* M^3 S^{0.01} X^{-2}\frac AT\sqrt B .
          \tag{\ref*{Eq-5.20}p}\label{Eq-5.20p}
\end{align}

To use the oscillation at $s$, integrate once in $w$ at fixed $s,y$.
Fix $l,r$ and change to $(x_r,v_r)$ as in Step~3.
At fixed $(x_r,v_r)$, $(x_l,v_l)=\mathcal{X}_E(l,r)(x_r,v_r)$.
Thus both factors of $E_{\mathrm{h}}$ are independent of $s$. The terms have the form
\begin{align*}
   X^{-1}SK\iint &(\nabla^i E_{\mathrm{h}})(r,x_r)(\nabla^j E_{\mathrm{h}})(l,x_l)
       \int_{s\geq r} c_s P_s k_s(t)\,d s\,d x_r\,d v_r,\qquad i+j\leq2 .
\end{align*}
Here $k_s$ is the kernel of Proposition~\ref{Prop-5.3} with the modified
cutoff, and $P_s$ is a smooth later coefficient or its velocity derivative.
We have
\[
    \|c\|_{V^2_s}\lesssim_*1,\qquad
    \operatorname{Var}_s(P_s)+T^{-10}\|P_s\|_{L^2_s}\lesssim_* M/S .
\]
Indeed, the map from $r$ to $l$ is fixed. By Proposition~\ref{Prop-3.3},
$S^{-1}\partial_w(x_r,(1+r)v_r)$ has bounded $V^2_s$ norm on the
$E_{\mathrm{b}}$ trajectory. For $w_s=v_s^{\mathrm{b}}-p(s,x_s^{\mathrm{b}},v_s^{\mathrm{b}})$,
\[
    \partial_w\mathcal{V}(s,x_s^{\mathrm{b}},w_s)
       =(\mathrm{Id}-\partial_v p(s,x_s^{\mathrm{b}},v_s^{\mathrm{b}}))^{-1}.
\]
Thus \eqref{Eq-5.4} and \eqref{Eq-3.15} bound the Jacobian and
$\mu(v_l)/\mu(w_s)$ in $V^2_s$ by $O_*(1)$. For $P_s$ use Step~2.

Set $B'=B+T/U$. Repeat Step~1 with central radius $C_\iota T^\iota/U$
in $|v_r-v_{\mathrm{o}}|$ and $O(1+T\omega/B')$ observation intervals
of length $\lesssim B'/\omega$. Since $|w_s-v_{j'}|\lesssim_* U^{-1}$
and the displacements are $O_*(1)$, we may impose, for $j'=l,r$,
\[
    |x_{j'}+(t_c-j')v_{j'}-x_c|\lesssim_* B',\qquad
    |v_{j'}-v_{\mathrm{o}}|\lesssim_*\omega.
\]
Omit the second restriction at a point. As $t_c-j'\sim T$, the
volume factor is $h^3$, $h=\min(1,\omega,B'/T)$.
Apply \eqref{Eq-3.1} in $s$ as in \eqref{Eq-5.15}.
Use Lemma~\ref{Lem-5.2} with $s_0=\inf I$, $y_s=x_s^{\mathrm{b}}-(s-s_0)w_s$
and $\Lambda'=\Lambda=2S+A$. By \eqref{Eq-3.15} and \eqref{Eq-5.4},
\[
    [y]_{2,I}+S[w]_{2,I}\lesssim_*1,\qquad P'\lesssim_*1+A/S\lesssim X .
\]
Off the central ball, $\Lambda'\omega\gtrsim1$. On the ball use
$|J'|\leq T$ and $\omega\sim_* U^{-1}$. The point and line bounds
in $V^2_s$ are respectively
\[
    C_*AX B^{-2},\qquad
    \frac{C_* AX}{B^{3/2}\omega}\left(1+\frac{T}{U\sqrt B}\right).
\]
For the sum and the pointwise bound, respectively, use
\[
    (\omega^{-1}+T/B')h^3\lesssim(B'/T)^2,\qquad
    \sqrt{T/B}\min(1,B'/T)^3
       \lesssim(B'/T)^2\left(1+\frac{T}{U\sqrt B}\right).
\]
Integrating in $l,r$ now gives
\begin{align}
    T\mathcal{Y}_T(\mathcal{L})
       &\lesssim_* MK\max_{i+j\leq2}\mathcal{R}_i\mathcal{R}_j\,
          \frac AT\sqrt B\left(\frac{B'}B\right)^2
          \left(1+\frac{T}{U\sqrt B}\right) \nonumber\\
       &\lesssim_* M^3 S^{-0.72}(\sqrt{SX}+X)(1+X/B)^2 .
           \tag{\ref*{Eq-5.20}q}\label{Eq-5.20q}
\end{align}
Here $B'\lesssim B+KX$, $(A/T)\sqrt B+A/U\lesssim\sqrt{SX}+KX$ and
$K^5S^{2\delta}\leq S^{0.03}$.

For $X>S$ use \eqref{Eq-5.20p}. Otherwise \eqref{Eq-5.20p}--\eqref{Eq-5.20q} give
\[
   T\mathcal{Y}_T(\mathcal{L})\lesssim_* M^3
     \begin{cases}
       \min(S^{0.51}X^{-3/2},S^{-0.22}X^{1/2}),& B\geq X,\\
       \min(S^{0.01}X^{-3/2},S^{-0.22}X^{5/2}),& B<X .
     \end{cases}
\]
Take the geometric mean with weights $(1/4,3/4)$ and $(5/8,3/8)$,
respectively. Both bounds are $O_*(M^3 S^{-3/80})$.
Now use $S>T^{0.03}$.

\medskip
\noindent\textit{Step 5. Separated interaction times.}
Let $U\leq S^{0.996}$ and $X>8T^{6\eta_0}$. Write
$\Phi_{\mathrm{r}}=\Phi-\Phi_Z$, $\Psi_{\mathrm{r}}=\Psi-\Psi_Z$.
Consider the two transports separately for each pair
\[
    (\Phi_Z,\Psi),\qquad
    (\Phi_{\mathrm{r}},\Psi_{\mathrm{r}}),\qquad
    (\Phi_{\mathrm{r}},\Psi_Z).
\]
Combine the last two if $U<T^{\eta_0}$. We take $n=3$ in Step~1.

For the first two pairs the sizes in \eqref{Eq-5.20k} satisfy
\[
    (D_1,D_2)\lesssim_*
       \begin{cases}
          M(S,S^{-1}),&(\Phi_Z,\Psi),\\
          M(1,T^{\eta_0}),&(\Phi_{\mathrm{r}},\Psi_{\mathrm{r}}).
       \end{cases}
\]
Indeed, on the support of $\Phi_Z$, \eqref{Eq-2.11} and
Proposition~\ref{Prop-3.7} give $|y|\leq c_*s$ and $|w|\gtrsim\ell_S$
up to rapid errors. Hence $|x_u|\gtrsim S$. For $i+j\leq3$,
\eqref{Eq-3.26}--\eqref{Eq-3.28} give
\[
    \left\|\sup_{|v|\leq C\ell_T}|\partial_x^i\partial_v^j\Psi(u,x,v)|
        \right\|_{L^2(|x|\geq cS)}
        \lesssim_* M
        \begin{cases}
            S^{-3/2},&i=0,\\
            S^{-2},&i\geq1.
        \end{cases}
\]
No local supremum in $x$ is needed. If no derivative hits $x_u$,
a velocity variation gains $U^{-1}$ or a later derivative gains $S^{-1}$.
Thus $D_2\lesssim_* M(US^{-2}+S^{-3/2})$.
For the second pair use \eqref{Eq-5.8}--\eqref{Eq-5.10} and
\[
    \sum_{i=0}^3\int_{I_U}\|\nabla^i E^{\mathrm{reg}}(u)\|_2\,d u
        \lesssim M
\]
by \eqref{Eq-4.5} and \eqref{Eq-4.16}. All other spatial derivatives
fall on factors of bounded frequency. For $U<T^{\eta_0}$ use $D_2\lesssim_* MU$.

For the third pair let $U\geq T^{\eta_0}$ and let $g^Z$ be either
transport of $\alpha_U\mu\Psi_Z$ evaluated at $(s,y,\mathcal{V})$ or
$(s,y,w)$. Up to rapid errors,
\begin{align}\tag{\ref*{Eq-5.20}r}\label{Eq-5.20r}
    \sum_{i=0}^3|(S^{-1}\partial_w)^i g^Z|
       \lesssim_* M\mu(w)/U,\qquad
    |y-sw|\lesssim_* U,\qquad \mu(w)\lesssim_* U^{-1}.
\end{align}
Separate the endpoint derivatives by Proposition~\ref{Prop-3.3}
and apply \eqref{Eq-3.1} and \eqref{Eq-3.39} at $u$ as in Step~2.
The last two bounds follow from the exterior estimate for $Z$,
$\gamma\lesssim U^{-1}\ell_U^4$ and \eqref{Eq-2.11}.

For $B\leq X^2$, use $y-sw$ as the earlier position in the third pair.
Then $D_2\lesssim_* M\sqrt U$. Summing \eqref{Eq-5.20k} gives
\[
    T\mathcal{Y}_T(\mathcal{K})
       \lesssim_* M^2 X^{-3}\sqrt B
          \big(T^{\eta_0}+\min(1,B/U)\sqrt U\big)
       \lesssim_* M^2(X^{-2}T^{\eta_0}+X^{-1}).
\]

\medskip
\noindent\textit{Step 6. The case $B>X^2$.}
Use the labels \eqref{Eq-5.17} in \eqref{Eq-5.15}. Put
$h_0=\min(1,B/T)$ and $h=\min(\omega,h_0)$, with $h=h_0$ at a point.
Since $B+D/S\lesssim B$, \eqref{Eq-5.14} gives a factor $h$ in
\eqref{Eq-3.48} at $s$. Write
\[
    \mathfrak{N}_{I,\mathcal{A}}(\mathfrak{f})\lesssim_* Mh d_1,\qquad
    \|G_s\|_{L^2(\mathcal{A};V^2(I))}\lesssim_* M d_2 .
\]
After three integrations in $w$, Proposition~\ref{Prop-3.3} separates
the derivatives into $V^2$ factors at the two endpoints. Use
\eqref{Eq-3.48} at $s$ and split the Gaussian ratios as in \eqref{Eq-5.18}.
Since $B>X^2$ and $T\sim SX+B$,
\[
    L_0\lesssim X,\qquad L_3\lesssim1+\sqrt B/S,\qquad
    (\omega^{-1}+T/B)h\lesssim1.
\]
Summing \eqref{Eq-5.15} gives
\begin{align}\tag{\ref*{Eq-5.20}s}\label{Eq-5.20s}
    T\mathcal{Y}_T(\mathcal{L})
       \lesssim_* M^2 X^{-1}\frac S{\sqrt T}
          (1+\sqrt B/S)m_B d_1d_2 h_0^{-3/2}.
\end{align}
At a point use $\sqrt{T/B}\,h_0\lesssim1$.

For the first two pairs,
\[
    (d_1,d_2)\lesssim_*
    \begin{cases}
        (\sqrt S,S^{-1}h_0^{3/2}),&(\Phi_Z,\Psi),\\
        (S^{-1/2},T^{\eta_0}h_0^{3/2}),&(\Phi_{\mathrm{r}},\Psi_{\mathrm{r}}).
    \end{cases}
\]
For $d_1$ use \eqref{Eq-5.9}--\eqref{Eq-5.10} and, for $\Phi_Z$,
$q\gtrsim\ell_T^{-1}$ and $|Z|_S\lesssim M\sqrt S$ in \eqref{Eq-3.47}.
For $d_2$ change $(\Gamma,v_*)$ to $(x_u,v_*)$. By \eqref{Eq-3.18},
\eqref{Eq-3.19} and \eqref{Eq-5.14},
\[
   \partial_\Gamma x_u=\mathrm{Id}+O(M),\qquad
   |x_u+(t_c-u)v_*-x_c|\lesssim_* B.
\]
At fixed $x_u$ the admissible velocities have volume $O_*(h_0^3)$.
For $\Phi_Z$ restrict first to $|\Gamma|\gtrsim S$, independently of $s$.
The bound in \eqref{Eq-5.20s} is therefore at most
\[
    C_* M^2 X^{-1} T^{\eta_0}(\sqrt{S/T}+S^{-1/2}).
\]

For $(\Phi_{\mathrm{r}},\Psi_Z)$ we need $d_2\lesssim_* h_0$.
By \eqref{Eq-5.20r} we may restrict to
\[
    |\Gamma|\lesssim_* U,\qquad
    |\Gamma+t_cv_*-x_c|\lesssim_* B,\qquad N\gtrsim_* U .
\]
On this set of volume $O_*(U^3 h_0^3)$, \eqref{Eq-5.20r} holds in
$V^2_s$ after division by $\mu(w_s)$ since the earlier interval is fixed.
Thus $d_2\lesssim_*\sqrt U\,h_0^{3/2}\leq h_0$ if $Uh_0\leq1$.

Suppose $Uh_0>1$. Set aside $\Phi_{W-Z}$ when $B<S^{0.02}$.
For the other terms return to the original integral. Before taking
the three $w$ derivatives or restricting the labels, use \eqref{Eq-5.20n}
with $G=\Psi_Z$ and write
\[
    \mathcal{U}_E*(\alpha_U\mu\Psi_Z)
       =g_{\mathrm{b}}-\mathcal{U}_E*(E_{\mathrm{h}}\cdot\nabla_v g_{\mathrm{b}}).
\]
Step~3 bounds $g_{\mathrm{b}}$ and the free term. In the last term all three
derivatives of $\nabla_v g_{\mathrm{b}}$ are available by \eqref{Eq-5.20n}.
The path follows $E$ back to $r$ and $E_{\mathrm{b}}$ from $r$ to $u$.
The same label restrictions apply.
On $I_L$, $U\lesssim L\lesssim S$, the earlier factors are sums of
\[
    b(s)\int_{I_L\cap[0,s]} c(r)\nabla^i E_{\mathrm{h}}(r,x_r)\,d r,\qquad
    i\leq3,\quad \|b\|_{V^2_s}\lesssim_*1,\quad
    \|c\|_{V^2_r}\lesssim_* ML/U .
\]
Use \eqref{Eq-5.20n} for $\nabla_v g_{\mathrm{b}}$ and separate the endpoint
derivatives as above. By \eqref{Eq-3.18},
\[
    |x_r-rv_r|\lesssim_* U,\qquad
    |x_r+(t_c-r)v_r-x_c|\lesssim_* B+T/L .
\]
In \eqref{Eq-3.44} this gives $b_*\lesssim_*\min(U/L,h_0)$
since $L^{-1}\lesssim U^{-1}<h_0$. By \eqref{Eq-3.48} and \eqref{Eq-5.20m},
\[
    d_2\lesssim_*\frac1U\sum_{L\gtrsim U}\sqrt L\min(U/L,h_0)
       \lesssim\sqrt{h_0/U}\leq h_0 .
\]

It remains to estimate $d_1$. Since $|x_s-sx_c/t_c|\lesssim_* U+B$,
apply \eqref{Eq-5.9} on this ball for ordinary coefficients and on
the velocity shell for $Y$. Thus
\begin{align*}
    m_B d_1
       &\lesssim_* S^{-1/2}
          \begin{cases}
            \min(1,B/U)\min(1,\sqrt{(U+B)/S}) &\text{for ordinary coefficients},\\
            \min(1,B/N)\min(1,\sqrt{N/S}) &\text{for $Y$ coefficients},
         \end{cases}\\
       &\lesssim_* \min(S^{-1/2},\sqrt B/S).
\end{align*}
For $\Phi_{W-Z}$, $|\Gamma|\lesssim_*U$ and $|v_*|\gtrsim1$ give
$|x_s|\gtrsim S$. By \eqref{Eq-3.38}, $d_1\lesssim_* S^{-0.99}$.
The exterior cutoff gives rapid decay below half the input
frequency $q\gtrsim\ell_T^{-1}$. For $B\geq S^{0.02}$ we recover
the same bound for $m_B d_1$. Thus \eqref{Eq-5.20s} gives
\[
    T\mathcal{Y}_T(\mathcal{L})\lesssim_* M^2 X^{-1}(S/\sqrt B+1)
          \min(S^{-1/2},\sqrt B/S)\lesssim_* M^2 X^{-1}.
\]
For $\Phi_{W-Z}$ with $B<S^{0.02}$ use \eqref{Eq-5.20r} directly,
without changing the force. Then
\[
    m_B d_1d_2\lesssim_* S^{-0.99}\min(1,B/U)\sqrt U\,h_0^{3/2}
        \lesssim S^{-0.98}h_0^{3/2}.
\]
Insert this in \eqref{Eq-5.20s} and use $X>8T^{6\eta_0}$
to conclude \eqref{Eq-5.20j}.
\end{proof}

\subsection{Reduction to two integrals}\label{Subsec-5.7}

Let $\sum'$ denote the sum over $U,S,A,B$ satisfying \eqref{Eq-5.20} and
\begin{equation}\label{Eq-5.21}
    S>T^{0.03},\qquad U>S^{0.999}.
\end{equation}
In $\sum'$ we include the velocity cutoff of Lemma~\ref{Lem-5.4}.
For fixed $(E,p)$,
\begin{align*}
    \mathcal{K}_\sigma(\Phi,\Psi)
        &=\mathcal{K}_\sigma(\Phi-\Phi_Z,\Psi_Z)
          +\mathcal{K}_\sigma(\Phi_Z,\Psi)\\
        &\quad+\mathcal{K}_\sigma(\Phi-\Phi_Z,\Psi-\Psi_Z).
\end{align*}
We estimate the last term by Lemma~\ref{Lem-5.1} and
Proposition~\ref{Prop-5.3}.

\bookmark[level=3,dest=theorem.5.6]{Proposition 5.6. Reduction to the smooth wave}
\begin{proposition}[Reduction to the smooth wave]\label{Prop-5.6}
For dyadic $T\geq1$ and $\sigma=\pm1$,
\begin{align}\label{Eq-5.22}
    \mathcal{Y}_T\Big(Y_\sigma-\sum'\big[
        \mathcal{K}_\sigma(\Phi-\Phi_Z,\Psi_Z)
        +\mathcal{K}_\sigma(\Phi_Z,\Psi)\big]\Big)
        \lesssim M^2 T^{-1-3\eta_0}.
\end{align}
\end{proposition}
\begin{proof}
For bounded $T$ use \eqref{Eq-5.8} and the energy estimates.
For large $T$, Lemma~\ref{Lem-5.5} leaves two ranges to consider.
We first show that, for fixed $S,U$,
\begin{align}\tag{\ref*{Eq-5.22}a}\label{Eq-5.22a}
    \sum_{A\leq8ST^\alpha,\,B}\mathcal{Y}_T(\mathcal{K}_\sigma(\Phi,\Psi))
        \lesssim M^2 T^{-1-4\eta_0}
        \qquad\text{if}\quad S\leq T^{0.03}\quad\text{or}\quad U\leq S^{1-\beta},
\end{align}
where $(\alpha,\beta)=(\eta_0/2,20\eta_0)$ or $(6\eta_0,80\eta_0)$.
The second choice covers $8ST^{\eta_0/2}<A\leq8ST^{6\eta_0}$ for $U\leq S^{0.996}$.

\medskip
\noindent\textit{Step 1. The later interaction.}
For $S\leq T^{0.03}$ we have $B\sim T$. By Lemma~\ref{Lem-5.2}
and \eqref{Eq-2.11}, the point and line bounds for the kernel with $\mu(w)$ are
\[
    C_*A^j\left(T^{-2},\frac{T^{-3/2}}{\max(T^{-1},|v_{\mathrm{o}}-w|)}\right).
\]
Apply Cauchy--Schwarz in $y,w$ using
$\int_{|w|\leq C\ell_T}|v_{\mathrm{o}}-w|^{-2}\,d w\lesssim\ell_T$.
Take the velocity supremum at $s$. At $u$ use preservation of volume
and $\mu(v_u)\lesssim\mu(w)$ by \eqref{Eq-3.29} and \eqref{Eq-5.4}.
Proposition~\ref{Prop-3.2} and \eqref{Eq-5.8} give, including the mass at zero,
\[
    \mathcal{Y}_T(\mathcal{K}_\sigma)
        \lesssim_* T^{-3/2}A^j(MS)(MU)
        \lesssim_* M^2T^{-3/2+\alpha}S^3.
\]

Now let $S>T^{0.03}$ and $U\leq S^{1-\beta}\leq S/128$.
For $S'=S/2,S$ take $\bar s=\sup I_{S'}$ in \eqref{Eq-5.17}.
Use the intervals $I,J,J'$ of Proposition~\ref{Prop-5.3}.
Split $|\Gamma|$ into shells $H\geq U$, including the ball at $U$.
By \eqref{Eq-5.15} we may impose \eqref{Eq-5.14} up to rapid errors. Set
\[
    \mathcal{F}=\mathfrak{N}_{I,\mathcal{A}}(\mathfrak{f}),\qquad
    \mathcal{G}=\|G_s\|_{L^2(\mathcal{A};V^2(I))}
\]
and put $\omega_1=\min(1,\omega)$ on a line and $\omega_1=1$ at a point.
Write
\[
    P=B+D/S,\qquad h=\min(\omega_1,P/T),\qquad
    h_F=\min(\omega_1,P/D,H/S).
\]
By \eqref{Eq-3.18} and \eqref{Eq-5.14}, with $x_c=x_{\mathrm{o}}+t_cv_{\mathrm{o}}$,
\begin{align*}
    |x_s-sv_s|&\lesssim_* H,\\
    |\Gamma+t_cv_*-x_c|+|x_s+(t_c-s)v_s-x_c|&\lesssim_* P .
\end{align*}
Hence \eqref{Eq-3.44} and \eqref{Eq-3.48} give a factor $h_F$ in
$\mathcal{F}$. Since $t_c-u\sim T$, the velocity volume at fixed
$\Gamma$ or $\Gamma+uv_*$ is $O_*(h^3)$.

Split $\Phi_W$ smoothly at $|x_s|=c_*S$. By \eqref{Eq-3.10},
\eqref{Eq-3.38} and \eqref{Eq-3.47},
\[
    \mathcal{F}\lesssim_* Mh_F
    \begin{cases}
        S^{1/2} &\text{in the interior},\\
        S^{-0.99} &\text{in the exterior}.
    \end{cases}
\]
Indeed $q\gtrsim\ell_T^{-1}$ on the resonant support. The kernel moments
cost powers of $\ell_T$, and the cutoff gives rapid decay below $q/2$.

For the interior term use the labels of the $E$ flow for both transports.
Since $|w_s|\gtrsim q_0^{-1}$, $S\lesssim|\Gamma|\lesssim_* S$.
Both earlier positions are within $O(M)$ of $\Gamma+uv_*$, with
$|\Gamma+uv_*|\gtrsim S$. If $U\leq R^{1-\theta}$ for fixed
$0<\theta<1$, each coefficient $G$ in \eqref{Eq-5.5} satisfies
\begin{align}\tag{\ref*{Eq-5.22}b}\label{Eq-5.22b}
    \left\|\sup_{\substack{|x'-x|\leq 2,\ |v|\leq C\ell_T\\ j\leq1}}
        |\partial_x^i\partial_v^j G(u,x',v)|\right\|_{L^2(|x|\geq cR)}
        \lesssim_* MR^{-3/2-i/2},\qquad i=0,1.
\end{align}
Use \eqref{Eq-3.26} and \eqref{Eq-3.28} with $\theta/2$ and local
Sobolev embedding, placing the differentiated factor in the exterior norm.
Here $\lesssim_*$ allows an arbitrarily small power of $\max(R,T)$.
At zero take the coefficient of $\delta_0$.

By \eqref{Eq-3.11}, \eqref{Eq-3.18} and the bounds following \eqref{Eq-5.18},
\begin{align*}
    \|x_s-\Gamma-sv_*\|_{V^2(I)}+S\|w_s-v_*\|_{V^2(I)}&\lesssim_* M,\\
    \|x_u-x_s+(s-u)w_s\|_{V^2(I)}+U\|v_u-w_s\|_{V^2(I)}&\lesssim_* M.
\end{align*}
At fixed $u$ only the free point varies with $s$. Apply the mean value
theorem to $N\mu G$, use \eqref{Eq-5.22b} with $R=S$ and translate
$\Gamma$ by $uv_*$. This gives
\begin{equation*}\tag{\ref*{Eq-5.22}c}\label{Eq-5.22c}
    \begin{aligned}
        \mathcal{G}&\lesssim_* M^2 h^{3/2}(US^{-2}+S^{-3/2}),\\
        \mathcal{F}\mathcal{G}&\lesssim_* M^2 S^{-1/2-\beta}\min(\omega_1,P/D)h^{3/2}.
    \end{aligned}
\end{equation*}

\medskip
\noindent\textit{Step 2. The earlier interaction.}
If $U>S^{1/4}$, split the wave at $u$ as
\[
    \widetilde\chi_\nu W_\nu
       = (1-\vartheta(x/U))\widetilde\chi_\nu W_\nu
         +\vartheta(x/U)\widetilde\chi_\nu(W_\nu-Z_{\nu,U})
         +\vartheta(x/U)\widetilde\chi_\nu Z_{\nu,U}.
\]
For all but the last term estimate the transports separately.
Then $G_s$ is constant in $s$ and
\begin{align}\tag{\ref*{Eq-5.22}d}\label{Eq-5.22d}
    \mathcal{G}\lesssim_* M h^{3/2}(U/H)^{1.4}c_U,\qquad
    c_U=1+U\mathbf 1_{\{U\leq S^{1/4}\}}.
\end{align}
For $H\lesssim UT^\iota$, $\iota>0$ arbitrarily small, use the velocity
volume at fixed $\Gamma+uv_*$ and Cauchy--Schwarz in $u$. By
\eqref{Eq-3.9}, \eqref{Eq-3.38} and \eqref{Eq-5.8}, the local $L^2_{u,x}$ bounds are
\[
    C_*M
    \begin{cases}
        U^{-1/2} &\text{for the regular terms},\\
        U^{1/2} &\text{for the full wave if }U\leq S^{1/4},\\
        U^{-0.99}+U^{-0.512} &\text{for the first two terms above}.
    \end{cases}
\]
For $H\gg UT^\iota$ both positions have size $\sim H$. The interior term
vanishes, and \eqref{Eq-5.22b} gives $UH^{-3/2+\iota'}\lesssim(U/H)^{1.4}$
for $0<\iota'<0.1$.

For $\vartheta(x/U)\widetilde\chi_\nu Z_{\nu,U}$ keep the difference.
On each velocity shell the source with cutoff $\alpha_U$ is
$\widetilde G_{U,N}$ of Section~\ref{Subsec-4.2}. By \eqref{Eq-3.29}
and \eqref{Eq-5.4}, $G_s$ in the $E$ labels is a bounded linear
combination of $B_0$ on neighboring shells. Moreover,
\[
    (S')^{1/4}<U\leq S'/64,\qquad
    N\leq(S')^C,\qquad N^{-1}\lesssim q^3\gamma(q)\lesssim\ell_U^4/U
\]
by \eqref{Eq-2.11} and Proposition~\ref{Prop-3.7}. Enlarge the ball
$H=U$ to include $\mathcal{A}_0$, where $|\Gamma|\lesssim_* U$.
Since $|\mathcal{A}|\lesssim_* U^3h^3$, \eqref{Eq-4.10} with $D=U$ gives
\begin{equation*}\tag{\ref*{Eq-5.22}e}\label{Eq-5.22e}
    \begin{aligned}
        \mathcal{G}&\lesssim_* M\big(h^{3/2}+\min(\sqrt U h^{3/2},\mathcal{J})\big),\\
        \mathcal{J}&=\frac1U\sum_{U/4\leq R\leq S} b_R R^{0.51}
            \min\big(1,(U+N)/R\big)^{1/2}\lesssim U^{-0.49},
    \end{aligned}
\end{equation*}
where we used $b_R\leq\min(1,U/R)$.

\medskip
\noindent\textit{Step 3. Summation for separated times.}
First let $B\geq T/16$. In \eqref{Eq-5.15} the sum over $J'$ costs
$O(1/\omega_1)$ including the factor $1/\omega$. Since $h\leq\omega_1$,
\begin{align*}
    \frac{h_F h^{3/2}}{\omega_1}&\leq H/S,\qquad
    c_U\sum_{H\geq U}(U/H)^{1.4}H/S\lesssim c_U U/S\lesssim S^{-0.001},\\
    \frac{h_F}{\omega_1}\min(\sqrt U h^{3/2},\mathcal{J})
        &\lesssim\min(U^{3/2}/S,U^{-0.49})\lesssim S^{-0.24}
        \qquad(H=U).
\end{align*}
Outside the interior wave, Step~1 and \eqref{Eq-5.9} give
$\mathcal{F}\lesssim_* Mh_FS^{-1/2}$. Since
$A^j L_0\lesssim ST^{2\alpha}$ and $L_3\lesssim1+\sqrt T/S$,
\eqref{Eq-5.22c}--\eqref{Eq-5.22e} yield
\[
    \mathcal{Y}_T(\mathcal{K}_\sigma)
        \lesssim_* M^2 T^{2\alpha}(1+S^{0.499})(T^{-3/2}+T^{-1}/S)
        \lesssim_* M^2 T^{-1.001+2\alpha}.
\]

For $B<T/16$ we have $s+a\gtrsim T$, $S\gtrsim T^{1-\alpha}$ and
$P\lesssim BT^\alpha$. By \eqref{Eq-5.14}, $|x_s-sx_c/t_c|\lesssim_* H+P$.
Put $K_H=\max(H,B,N)$. Use \eqref{Eq-5.9} on this ball for ordinary
coefficients and on the velocity shell for $Y$. Outside the interior wave,
\[
    \mathcal{F}\lesssim_* Mh_F E_H,\qquad
    E_H=S^{-1/2}\min(1,T^\alpha K_H/S)^{1/2}+S^{-0.99}.
\]
Set $L=(\omega^{-1}+D/B)h_F$ on a line and $L=(D/B)h_F$ at a point.
Since
\[
    Lh\leq\min\left\{\left(1+\frac PB\right)\frac PT,
        \frac HS\left(1+\frac{DP}{BT}\right)\right\},
\]
we have
\begin{align}\tag{\ref*{Eq-5.22}f}\label{Eq-5.22f}
    L\lesssim T^\alpha,\qquad
    Lh^{3/2}\lesssim T^{5\alpha/2}(B/T)^{3/2}\min(1,H/B).
\end{align}
Sum \eqref{Eq-5.15} over $J'$ and the $O(T/D)$ intervals $I$.
At a point only $O(1)$ intervals contribute, and $(\sqrt B/T)\sqrt T\lesssim1$.
Since $A^j\leq D$ and $L_0L_3\lesssim T^{2\alpha}$, the bound in $\mathcal{Y}_T$ is
\[
    C_*M T^{1+2\alpha}B^{-3/2}m_B E_H L\,\mathcal{G}.
\]
For \eqref{Eq-5.22d} and the first term of \eqref{Eq-5.22e}, use
\[
    m_B\min(1,H/B)\leq H/K_H,\qquad
    (H/K_H)E_H\leq T^{\alpha/2}\sqrt H/S+S^{-0.99}.
\]
Use \eqref{Eq-5.22f} with $H\gtrsim S$ in \eqref{Eq-5.22c}.
Since $U\leq S^{1-\beta}$,
\[
    c_U\sqrt{U/S}
       =\sqrt{U/S}+\mathbf 1_{\{U\leq S^{1/4}\}}U^{3/2}/\sqrt S
       \lesssim S^{-\beta/2}+S^{-1/8}.
\]
Summing in $H$ and using $S\gtrsim T^{1-\alpha}$ gives
\begin{align*}
    &C_*M^2 T^{-1/2+5\alpha}
       \big(S^{-1/2-\beta}+c_U\sqrt U/S+c_U S^{-0.99}\big)\\
    &\qquad\lesssim_* M^2 T^{-1/2+5\alpha}S^{-1/2-\beta/2}
        \lesssim M^2 T^{-1-4\eta_0},
\end{align*}
since $\beta-(11+\beta)\alpha>8\eta_0$ in both cases.

For the minimum in \eqref{Eq-5.22e}, $H=U>S^{1/4}$.
Set $K=K_U$ and $r=B\min(1,U/B)^{3/2}$.
Since $N\gtrsim_*U$ and $m_B=\min(1,B/N)$,
\begin{align*}
    E_U&\lesssim T^{-1+3\alpha/2}\sqrt K,\qquad m_B K\lesssim_* B,\\
    m_B\sqrt{KU}\min(1,U/B)&\lesssim_* r,\qquad
    m_B\sqrt K\min(1,(U+N)/R)^{1/2}\lesssim_* B/\sqrt R .
\end{align*}
By \eqref{Eq-5.22f} this part is at most
\[
    C_*M^2T^{6\alpha}\min\left\{T^{-3/2}r,\,
        \frac{1}{U\sqrt B}\sum_{U/4\leq R\leq S} b_R R^{0.01}\right\}.
\]
For $r\leq T^{0.45}$ the first bound suffices. Otherwise, for $l\sim R$,
\eqref{Eq-3.18} gives
\[
    |x_l+(t_c-l)v_l-x_c|\lesssim_*P+T/R,\qquad
    b_R\lesssim_*
    \begin{cases}
        P/T+1/R &\text{if }R\leq T/8,\\
        U/R &\text{if }R>T/8 .
    \end{cases}
\]
Since $r\leq\min(B,U)$, \eqref{Eq-5.22a} follows from
\begin{align*}
    \frac1{U\sqrt B}\sum_R b_R R^{0.01}
        &\lesssim_* \frac{T^{0.01+\alpha}}{U\sqrt B}
            \left(\frac{\max(B,U)}{T}+\frac1U\right)\\
        &\leq T^{0.01+\alpha}\left(\frac{B^{1/6}}{Tr^{2/3}}+r^{-5/2}\right)
        \lesssim T^{-1.115+\alpha}.
\end{align*}

\medskip
\noindent\textit{Step 4. Terms without $Z$.}
Take $\alpha=\eta_0/2$ and assume \eqref{Eq-5.20}--\eqref{Eq-5.21}.
For $F\in\{\Phi_{\mathrm{reg}},\Phi_{W-Z}\}$
and $G\in\{\Psi_{\mathrm{reg}},\Psi_{W-Z}\}$ we prove
\begin{align}\tag{\ref*{Eq-5.22}g}\label{Eq-5.22g}
    \mathcal{Y}_T(\mathcal{K}_\sigma(F,G))\lesssim M^2T^{-1-4\eta_0}.
\end{align}
Fix $S,U,A,B$. Since $U>T^{0.029}$, \eqref{Eq-5.9}--\eqref{Eq-5.10}
give $(\mathsf{d}_{\mathfrak{f}},\mathsf{d}_{\mathfrak{g}})
\lesssim_* M(S^{-1/2},U^{-1/2})$.
For $B\geq T/16$, apply \eqref{Eq-5.16} to each transport to get
\[
    \mathcal{Y}_T(\mathcal{K}_\sigma(F,G))
        \lesssim_* M^2T^{2\alpha}\sqrt{S/U}\,(T^{-3/2}+T^{-1}/S)
        \lesssim M^2T^{-1-4\eta_0},
\]
since $\sqrt{S/U}\leq S^{10\eta_0}$ and $S>T^{0.03}$.
For $B<T/16$ set $\beta=20\eta_0$. Since $s+a=t-b\gtrsim T$,
\[
    S\gtrsim T^{1-\alpha},\qquad U>S^{1-\beta},\qquad T/U\lesssim T^{\alpha+\beta}.
\]
Restrict $\mathcal{K}=\mathcal{K}_\sigma(F,G)$ to a shell $\mu(w)\sim N^{-1}$.
Since $A^j\leq D$ and $L_0L_1L_2L_3\lesssim (T/S)^3(T/U)$, \eqref{Eq-5.16} gives
\begin{align}
    D\|\mathcal{K}\|_{\infty,\infty}+\sqrt B\,[\mathcal{K}]_T
        &\lesssim_* m_B(T/S)^3(T/U)\mathsf{d}_{\mathfrak{f}}\mathsf{d}_{\mathfrak{g}}
          \tag{\ref*{Eq-5.22}h}\label{Eq-5.22h}\\
        &\lesssim_* M^2 T^{-1}(T/S)^{7/2}(T/U)^{3/2}
          \lesssim_* M^2 T^{-1+2\beta}. \nonumber
\end{align}

Keeping the difference of the two transports, we prove
\[
    \|\mathcal{K}\|_{\infty,\infty}\lesssim_* M^2 B T^{-2-8\beta}.
\]
For $B>T^{2/3}$ this follows from $D\geq B$ and $B^2\geq T^{1+10\beta}$.
Suppose $B\leq T^{2/3}$.
At fixed $t,s,u$ put $d=1+t-u$ and
\[
    (z_0,v_0)=(y-(s-u)w,w),\qquad
    (z_1,v_1)=(X_{u,s},V_{u,s})(y,\mathcal{V}(s,y,w)).
\]
By \eqref{Eq-3.18}, \eqref{Eq-5.4} and $\dot X=V$,
\[
    |v_1-w|+\left|\frac{\mu(v_1)}{\mu(w)}-1\right|
       +d^{-1}|z_1-z_0|\lesssim_* U^{-1}.
\]
On $\mu(w)\sim N^{-1}$, Lemma~\ref{Lem-5.2} and \eqref{Eq-2.11} bound
the kernel with $\mu(w)$ by $C_*m_B DB^{-2}$. Up to rapid errors,
\[
    |y+(t-s)w-x|\lesssim_* B,\qquad
    |z_i+(t-u)v_i-x|\lesssim_* B+d/U\lesssim TB/U.
\]
The velocity volumes at fixed $y$ and fixed $z_i$ are therefore
$O_*((B/D)^3)$ and $O_*((TB/(Ud))^3)$, respectively.

Write $m_\sigma F=a^jm(\xi,w)\mathfrak{F}$ term by term.
By velocity Sobolev embedding and Lemma~\ref{Lem-5.1},
\begin{align*}
    F_*(s)&=m_B\Big\|\sup_{\mu(w)\sim N^{-1}}|\mathfrak{F}(s,\cdot,w)|\Big\|_2,
        &\|F_*\|_2&\lesssim_* MS^{-0.512},\\
    G_*(u)&=\Big\|\sup_v |(G,\nabla_x G,\nabla_v G)(u,\cdot,v)|\Big\|_2,
        &\|G_*\|_2&\lesssim_* MU^{-1/2}.
\end{align*}
For $Y$ at $s$ use bounded frequency support, \eqref{Eq-5.9} and
\[
    S^{-1/2}m_B\min(1,N/S)^{1/2}
        \leq \sqrt B/S\leq T^{1/3}/S\lesssim S^{-0.512}.
\]

Choose $\rho=C_\iota T^\iota d/U$ so that $|z_1-z_0|\leq\rho$.
Averaging over $B(z_0,\rho)\subset B(z_1,2\rho)$ gives
\begin{align*}
    |G(u,z_1,v)-G(u,z_0,v)|
       &\leq\sum_{i=0}^1 A_\rho(u,z_i),\\
    A_\rho(u,z)&=\frac{1}{|B(0,\rho)|}\int_{|a|\leq2\rho}
        \sup_v|G(u,z+a,v)-G(u,z,v)|\,d a,\\
    \|A_\rho(u)\|_2&\lesssim \rho G_*(u).
\end{align*}
The last bound follows by translation. Both maps $(y,w)\mapsto(z_i,v_i)$
have Jacobians comparable to one. On the restricted set, changing
variables at each endpoint gives
\[
    \left\|\frac{\mu(v_1)}{\mu(w)}G(u,z_1,v_1)-G(u,z_0,w)\right\|_{L^2_{y,w}}
        \lesssim_*\left(\frac{TB}{Ud}\right)^{3/2}\frac dU G_*(u).
\]
Apply Cauchy--Schwarz in $y,w$ and then in $s,u$. Since
$\int_0^t(1+t-u)^{-1}\,d u=\log(1+t)$, we obtain
\begin{align*}
    |\mathcal{K}(t,x)|
       &\lesssim_* \frac{B}{U\sqrt D}\left(\frac TU\right)^{3/2}
          \int_{0\leq t-s\lesssim D}F_*(s)\int_0^s\frac{G_*(u)}{\sqrt{1+t-u}}\,d u\,d s\\
       &\lesssim_* \frac BU\left(\frac TU\right)^{3/2}\|F_*\|_2\|G_*\|_2\\
       &\lesssim_* M^2 B T^{-2-12\beta}(T/S)^{0.512}(T/U)^3
          \lesssim_* M^2 B T^{-2-8\beta}.
\end{align*}

Since $D\geq B$ and $[\mathcal{K}]_T\leq T\|\mathcal{K}\|_{\infty,\infty}$,
interpolation with \eqref{Eq-5.22h} gives
\begin{align*}
    \sqrt T\,\|\mathcal{K}\|_{\infty,\infty}
        &\lesssim_* M^2 T^{-1-3\beta},\\
    [\mathcal{K}]_T
        &\lesssim_* M^2\min\{B^{-1/2}T^{-1+2\beta},BT^{-1-8\beta}\}
          \lesssim_* M^2 T^{-1-4\beta/3}.
\end{align*}
Here we take the geometric mean in the first line and use weights $2/3,1/3$ in the second.
Since $4\beta/3>4\eta_0$, summing over the $O(\log(2+T))$ shells gives \eqref{Eq-5.22g}.
Apply \eqref{Eq-5.22g} to the term without $Z$. By Lemmas~\ref{Lem-5.4}
and~\ref{Lem-5.5} and \eqref{Eq-5.22a}, the left-hand side of
\eqref{Eq-5.22} is bounded by
\[
    CM^2T^{-1-4\eta_0}\log^4(2+T)\lesssim M^2T^{-1-3\eta_0}.
    \qedhere
\]
\end{proof}

In \eqref{Eq-5.22}, $Z$ acts at $u$ in the first integral and at $s$
in the second. Both trajectories are still governed by $E$.

\section{Passage through resonance and wave propagation}\label{Sec-6}

In the first integral in \eqref{Eq-5.22}, the wave at $u$ is integrated
along the backward characteristic from $s$. For $t_1-s$ large we
integrate in $v$ against $e^{-i(t_1-s)\xi\cdot v}$. At a fixed endpoint
only the phase at resonance can cancel this oscillation. We use the
same observation when the wave acts at $s$.

\subsection{The earlier wave}\label{Subsec-6.1}

Fix the scales in \eqref{Eq-5.22}, allowing $U\geq S^{0.999}/16$
on individual pieces. Since $S>T^{0.03}$, we may take $S$ large.

Let $U/2\leq L\leq2S$, $|v|\sim\ell_L$ and
\[
    X^0(\theta)=y+(\theta-r)v=\Gamma+\theta v.
\]
Suppose $|X^0(\theta_0)|\leq c_*\theta_0$ for some $\theta_0\sim L$.
On $|X^0(\theta)|\leq c_0\theta$ define, as in \eqref{Eq-3.41},
\begin{align}\label{Eq-6.1}
    \kappa_\theta=\kappa(\theta,X^0(\theta)),\qquad
    \Theta_\theta=\Theta(\theta,X^0(\theta),v),\qquad
    \Theta_\tau=0.
\end{align}
We define $\tau$ on the entire ray $\theta>0$, even if $\tau>t_*$.
Since $X^0(\theta)/\theta=v+\Gamma/\theta$, the cone cuts out an
interval on which $\theta\sim L$. By \eqref{Eq-3.42},
\begin{align}\label{Eq-6.2}
    -\dot\Theta_\theta
       =\frac1\theta (v+\nabla\Omega(\kappa_\theta))\cdot
          (\nabla^2\Omega(\kappa_\theta))^{-1}
          (v+\nabla\Omega(\kappa_\theta))
       \sim |v|^2/L.
\end{align}
For large $L$, $|\Theta_{\theta_0}|\leq 2+c_*|v|/2\leq c_*|v|$.
On $|\theta-\theta_0|\leq16c_*\theta_0/|v|$ we have
\[
    |X^0(\theta)|/\theta\leq18c_*<c_0/2,\qquad
    -\dot\Theta_\theta\geq |v|^2/(8\theta_0).
\]
Thus $\Theta$ changes sign exactly once and $|X^0(\tau)|<c_0\tau/2$.

\par\smallskip\noindent\emph{Integration by parts away from resonance.}
The time derivative of $X^0(\theta)\cdot\xi+\nu\theta\Omega(\xi)$ is
$\theta_\nu(\xi,v)$, equal to $\nu\Theta_\theta$ at $\xi=\nu\kappa_\theta$.
Let $x_\theta=X^0(\theta)+e_\theta$, with
\[
    |e|+L|\dot e|+L^{3/2}|\ddot e|\lesssim_*1.
\]
Let $\mathfrak{B}=(m(D_x,v')Z_\nu)(\theta,x_\theta)$ with
$|v'|\leq C\ell_T$, $|\dot v'|\lesssim_* L^{-3/2}$ and
$m$ smooth with fixed derivatives $O_*(1)$ on the enlarged ball.
For $j,k\geq0$ and $L^{-0.48}\leq\delta_*\leq1$, define $\mathfrak{B}_{j,k}$
by replacing $m,Z_\nu$ with
\[
    m(\xi,v')\frac{1-\chi(\theta_\nu(\xi,v)/\delta_*)}{(i\theta_\nu(\xi,v))^j},
    \qquad (\partial_\theta-i\nu\Omega(D_x))^k Z_\nu .
\]
The velocity $v$ in the divisor is fixed.
Superscripts $x,v'$ replace $m$ by $i\xi m,\nabla_{v'}m$, respectively.
On any interval $I$ at scale $L$,
\begin{equation*}\tag{\ref*{Eq-6.2}a}\label{Eq-6.2a}
    \begin{aligned}
        L^{3/2}\|\mathfrak{B}_{j,k}\|_\infty+L\operatorname{Var}_I(\mathfrak{B}_{j,k})
           &\lesssim_* M\delta_*^{-j}L^{-k},\\
        \dot{\mathfrak{B}}_{j,k}&=\mathfrak{B}_{j-1,k}+\mathfrak{B}_{j,k+1}
                  +\dot e\cdot \mathfrak{B}^x_{j,k}+\dot v'\cdot \mathfrak{B}^{v'}_{j,k}
                  \qquad(j\geq1).
    \end{aligned}
\end{equation*}
For $j=0$ we may omit the cutoff in the first bound. In $|X^0(\theta)|\leq c_0\theta$,
\begin{equation*}\tag{\ref*{Eq-6.2}b}\label{Eq-6.2b}
    \begin{aligned}
        |\mathfrak{B}_{1,k}|&\lesssim_* M L^{-3/2-k}(\delta_*+|\Theta_\theta|)^{-1},\\
        \mathfrak{B}-\mathfrak{B}_{0,0}&=O_N(M L^{-N})\qquad (|\Theta_\theta|\geq4\delta_*).
    \end{aligned}
\end{equation*}
Outside this cone, $\mathfrak{B},\mathfrak{B}_{j,k}=O_N(M(L+|X^0(\theta)|)^{-N})$ for every $N$.

Differentiate along $x_\theta$ to get the identity. For the bound,
expand $m$ in a Fourier series in $\xi$. By \eqref{Eq-3.39} it suffices
to treat each translate, since the total variations of the coefficients
are summable with any polynomial weight up to the allowed losses.

Fourier inversion in $\theta_\nu/\delta_*$ gives $\delta_*^{-j}$
times a superposition of $e^{ia\theta_\nu}$. The transforms of $\chi$
and $(1-\chi(u))/(iu)^j$, $j\geq1$, are integrable with all moments
by Plancherel and Cauchy--Schwarz. Since $\delta_*\geq L^{-0.48}$, we
may restrict to $|a|\leq L^{0.49}$ up to rapid errors.
For $f=e^{-i\theta\nu\Omega}\widehat Z_\nu$, \eqref{Eq-3.39} gives
\[
    \partial_\theta^k f(\theta,\xi)
       =\sum_{i<n}\frac{(-a)^i}{i!}\partial_\theta^{k+i} f(\theta+a,\xi)
         +O_n\big(M L^{-k}(|a|/L)^n\big).
\]
Apply \eqref{Eq-3.39} at $(\theta+a,x_\theta+av)$, where the acceleration
bound is unchanged. The extension to $3t_*/2$ covers these times.
Take $n$ large to get \eqref{Eq-6.2a}.

If $|\Theta_\theta|\geq4\delta_*$, the set
$|\theta_\nu|\leq2\delta_*$ is at distance $\gtrsim\delta_*/\ell_L$
from $\nu\kappa_\theta$. There the frequency gradient has size
$\gtrsim L\delta_*/\ell_L$. Integration by parts gives rapid decay since
\[
    L^{0.515}/(L\delta_*)\leq L^{-0.005},\qquad
    (L\delta_*^2)^{-1}\leq L^{-0.04}.
\]
Thus in $\mathfrak{B}_{1,k}$ we may increase $\delta_*$ to
$\min(1,|\Theta_\theta|/4)$ whenever this is larger.
Now \eqref{Eq-6.2a} and $|\Theta_\theta|\lesssim\ell_L$ give
\eqref{Eq-6.2b}. Outside the cone the gradient is $\gtrsim L+|X^0(\theta)|$.

\par\smallskip\noindent\emph{The integral along the backward characteristic.}
With the cutoff at scale $U$ included in $\Psi_Z$, set
\[
    g_Z=\mathcal{U}_Z*(\mu\Psi_Z),\qquad
    g_Z^0=\mathcal{U}_0*(\mu\Psi_Z).
\]
We need $\nabla_v g_Z$ and $g_Z-g_Z^0$ in Section~\ref{Subsec-7.1}.
Let $J=I_L\cap[U/2,2S]$, $r_0\in J$. On $J$ let $(y_r,v_r)$ be
a characteristic of $E$, $Z$ or free transport with $|v_r|\leq C\ell_T$.

When $r\sim U\sim S$, put
\[
    H_c(v')=\frac1{\mu(v)}\int_0^r c(u)\mu(V_u)\Psi_Z(u,X_u,V_u)\,d u,
    \qquad (X_u,V_u)=\mathcal{X}_Z(u,r)(y,v').
\]
Here $S^{0.62}\lesssim D_1\lesssim_* S$ and $c$ is a smooth cutoff to
$u\sim S$, $r-u\lesssim_* D_1$, with $|c^{(i)}|\lesssim_*D_1^{-i}$.

\bookmark[level=3,dest=theorem.6.1]{Lemma 6.1. The earlier wave}
\begin{lemma}[The earlier wave]\label{Lem-6.1}
\textup{(i)} For $i,j\in\{0,1\}$, $r\in J$, $y\in\mathbb{R}^3$ and $|v|\leq C\ell_T$,
\begin{align}
    |\partial_y^i\partial_v^j g_Z(r,y,v)|
        &\lesssim_* \mu(v)M L^j/U, \nonumber\\
    \|(\partial_v^j g_Z)(r,y_r,v_r)\|_{V^2_r(J)}
        &\lesssim_* \mu(v_{r_0})M L^j/U . \label{Eq-6.3}
\end{align}
\textup{(ii)} If $S/2\leq s\leq2S$, $|v|\sim\ell_U$ and
$|v'-v|\lesssim_* M S^{-3/2}$, then
\begin{align}\label{Eq-6.4}
    |g_Z(s,y,v')-g_Z^0(s,y,v)|\lesssim_* \mu(v)M^2 U^{-1.48}.
\end{align}
\textup{(iii)} Suppose $|v|\sim\ell_S$ and the line in \eqref{Eq-6.1} meets
$|X^0(\theta)|\leq c_*\theta$ at scale $S$. For $|v'-v|\lesssim_*M/S$,
\begin{equation}\label{Eq-6.5}
    |\nabla_{v'}H_c(v')|\lesssim_* M
       \begin{cases}
           D_1/S,&\text{in general},\\
           D_1^{-1},&\tau-u\gtrsim_*D_1\ \text{on }\operatorname{supp}c.
       \end{cases}
\end{equation}
In the second case, if $c$ vanishes near $r$, then
$|H_c(v')|\lesssim_* M/(S D_1)$. The same bounds hold for free transport.
\end{lemma}

\begin{proof}
\textit{Step 1. Derivatives at the endpoint.}
Argue as in \eqref{Eq-5.20n} with $Z$ in place of $E_{\mathrm{b}}$.
Indeed, \eqref{Eq-3.39} gives \eqref{Eq-3.15}--\eqref{Eq-3.17} at
every fixed order. Fix $l\sim U$ in the support of the time cutoff.
For $z'_r=(X_l,UV_l)$ on the $Z$ trajectory through $(y_r,v_r)$,
\[
    [z']_{2,J}\lesssim_* M,\qquad
    \|\partial_y^i\partial_v^j z'\|_{V^2_r(J)}\lesssim_* L^j
       \quad(1\leq i+j\leq2).
\]
On a unit neighborhood of $z'(J)$, $U|V_u-v_{r_0}|\lesssim_*1$
for $u\sim U$. Since $U\gtrsim T^{0.029}$, \eqref{Eq-3.15} bounds
$\mu(V_u)/\mu(v_{r_0})$ and its first five $z'$ derivatives in $V^2_u$
by $O_*(1)$. As in \eqref{Eq-5.20n}, \eqref{Eq-3.1} and \eqref{Eq-3.39} give
\[
    \max_{k\leq5}\sup_{z'}\left\|
       \partial_{z'}^k\int_0^r\frac{\mu(V_u)}{\mu(v_{r_0})}
                       \Psi_Z(u,X_u,V_u)\,d u\right\|_{V^2_r(J)}
       \lesssim_* M/U.
\]
Apply \eqref{Eq-3.2} and the chain rule. At a fixed endpoint use the
constant denominator $\mu(v)$ before differentiating. This proves \eqref{Eq-6.3}.

\medskip
\noindent\textit{Step 2. Comparison with free transport.}
Let $(X_u,V_u)=\mathcal{X}_Z(u,s)(y,v')$ and $X^0(u)=y+(u-s)v$.
Then
\begin{align}\label{Eq-6.6}
    e_u:=X_u-X^0(u)=(u-s)(v'-v)+\int_u^s(t-u)Z(t,X_t)\,d t .
\end{align}
For $u\sim U$, $u\leq s$, \eqref{Eq-3.16} and \eqref{Eq-3.39} give
\[
    |e_u|+U|\dot e_u|+U^{3/2}|\ddot e_u|\lesssim_* M .
\]
Since $\dot e_u=V_u-v$, the mean value theorem gives
\begin{align*}
    \frac{g_Z(s,y,v')-g_Z^0(s,y,v)}{\mu(v)}
      &=\int_0^1\int_0^s e_u\cdot
          \nabla_x\Psi_Z(u,X^0(u)+\lambda e_u,v)\,d u\,d\lambda
          +O_*(M^2U^{-3/2}).
\end{align*}
Indeed, $|\nabla_w(\mu(w)\Psi_Z)(u,X_u,w)|\lesssim_*\mu(v)MU^{-3/2}$
between $v$ and $V_u$.

If $|X^0(u)|>c_*u$ on $[U/2,2U]$, the double integral is
$O_N(M^2U^{-N})$ by \eqref{Eq-3.39}. Otherwise set $\delta_*=U^{-0.48}$
and split $t\sim U$, $t\leq s$, about $\tau$ as follows.
\[
    I_{\delta_*}=\{|t-\tau|\leq U\delta_*\},\qquad
    I_p=\{Up/2<|t-\tau|\leq Up\},\qquad p=2^j\delta_*,\quad j\geq1 .
\]
For $A(t)=Z(t,X_t)$ or $\nabla_x\Psi_Z(t,X^0(t)+\lambda e_t,v)$,
$0\leq\lambda\leq1$, we have on each component $I$ of $I_p$
\begin{equation*}\tag{\ref*{Eq-6.6}a}\label{Eq-6.6a}
    \mathcal{I}_I(A)\lesssim_* M
       \begin{cases}
           U^{-1},&p=\delta_*,\\
           U^{-3/2}p^{-1},&p>\delta_* .
       \end{cases}
\end{equation*}
At the center use \eqref{Eq-6.2a} without the cutoff. For $p>\delta_*$,
\eqref{Eq-6.2} gives $|\Theta_t|\gtrsim |v|^2p\geq 4\delta_*$ in the
chart for large $U$. Integrating once by \eqref{Eq-6.2a}--\eqref{Eq-6.2b} gives
\begin{align*}
    \mathcal{I}_I(A)
       &\lesssim_* MU^{-3/2}p^{-1}
           \big(1+|I|(U^{-1}+\|\dot e\|_\infty)\big)
         \lesssim_* MU^{-3/2}p^{-1}.
\end{align*}

Put $u_0=\min(s,\tau)$. If $s\leq\tau$, then $e_{u_0}=0$.
Otherwise use the factor $t-\tau$ in \eqref{Eq-6.6} to obtain
\begin{align*}
    |e_\tau|
       &\lesssim_* MS^{-1/2}+U\delta_*\,\frac M U
          +\sum_{\delta_*<p\lesssim1}Up\,\frac{M}{U^{3/2}p}
        \lesssim_* M\delta_* .
\end{align*}
For $t\gg U$, $|X_t|\gtrsim t|v|$ and \eqref{Eq-3.39} gives rapid decay.
Since $|u-u_0|\leq |u-\tau|$ for $u\leq s$,
\[
    \|e\|_{L^\infty(I)}+\operatorname{TV}_{I}e
       \lesssim |e_{u_0}|+Up\|\dot e\|_\infty\lesssim_* Mp .
\]
Integrate against the primitive of $\nabla_x\Psi_Z$ on each $I$.
By \eqref{Eq-6.6a},
\begin{align*}
    \frac{|g_Z(s,y,v')-g_Z^0(s,y,v)|}{\mu(v)}
       &\lesssim_* M^2U^{-3/2}+M\delta_*\,\frac M U
          +\sum_{\delta_*<p\lesssim1}Mp\,\frac{M}{U^{3/2}p}\\
       &\lesssim_* M^2\delta_*/U=M^2U^{-1.48}.
\end{align*}

\medskip
\noindent\textit{Step 3. Truncated integrals.}
Write $b_1=\partial_{v'}X_u$, $b_1'=\partial_{v'}V_u$. On $u\sim S$,
$0\leq r-u\lesssim_*D_1$, \eqref{Eq-3.15} and \eqref{Eq-3.39} give
\[
    \|V-v\|_{V^2}\lesssim_* M/S,\qquad
    D_1^{-1}\|b_1\|_{V^2}+\|b_1'\|_{V^2}\lesssim_*1,\qquad b_1(r)=0.
\]
Absorb $\alpha_U$ into $c$ and put
\[
    G(u,x,w)=\frac{\mu(w)}{\mu(v)}\,w\cdot
          \sum_\nu\widetilde\chi_\nu(D_x,w)Z_\nu(u,x).
\]
Differentiating at fixed $v$, we obtain
\begin{align*}
    \nabla_{v'}H_c
       &=\int_0^r c(u)\big(b_1^{\mathsf{T}}\nabla_xG
                   +(b_1')^{\mathsf{T}}\nabla_wG\big)(u,X_u,V_u)\,d u .
\end{align*}
For $G,\nabla_x G,\nabla_w G$ take $x_u=X_u$, $v'=V_u$ in
\eqref{Eq-6.2a}, keeping $v$ fixed in the divisor. Cut off to
$|w-v|\leq 1/\ell_S$. For $a$ supported on $\operatorname{supp}c$,
\eqref{Eq-3.1} gives
\[
    \left|\int_0^r a \mathfrak{B}_{j,k}\,d u\right|
       \lesssim_* \frac M S \delta_*^{-j}S^{-k}\|a\|_{V^2}.
\]
With $j=k=0$ and no cutoff in $\theta_\nu$ this gives
$|\nabla_{v'}H_c|\lesssim_* MD_1/S$.

Now suppose $\tau-u\gtrsim_*D_1$ on $\operatorname{supp}c$.
By \eqref{Eq-6.2} choose $S^{-0.48}\leq\delta_*\sim_* D_1/S$ with
$|\Theta_u|\geq4\delta_*$ in the chart. By \eqref{Eq-6.2b},
$\mathfrak{B}=\mathfrak{B}_{0,0}$ up to rapid errors.
If $a$ vanishes at both endpoints, \eqref{Eq-6.2a} gives
\begin{align*}
    \int_0^r a \mathfrak{B}_{j,k}\,d u
       &=-\int_0^r(a'\mathfrak{B}_{j+1,k}+a\mathfrak{B}_{j+1,k+1})\,d u+R_{j,k}(a),\\
    R_{j,k}(a)
       &=-\int_0^r a\big((V_u-v)\cdot \mathfrak{B}^x_{j+1,k}
                           +\dot V_u\cdot \mathfrak{B}^w_{j+1,k}\big)\,d u .
\end{align*}
Using the preceding integral bound for the first term and
$|\dot V_u|\lesssim MS^{-3/2}$ for the second, we obtain
\begin{align*}
    |R_{j,k}(a)|
       &\lesssim_* M^2(S/D_1)^{j+1}S^{-k}
           (S^{-2}+D_1S^{-3})\|a\|_{V^2}
        \lesssim_*\frac{M^2}{SD_1}(S/D_1)^j S^{-k}\|a\|_{V^2}.
\end{align*}
Since $(cb_1)(r)=0$ and
\[
    D_1^{-1}\|cb_1\|_{V^2}+\|(cb_1)'\|_{V^2}+\|cb_1'\|_{V^2}
        \lesssim_*1,
\]
one integration by parts in the term with $cb_1$ gives
\[
    |\nabla_{v'}H_c|
       \lesssim_* \frac M{D_1}+\frac M S+\frac{M^2}S
       \lesssim_* \frac M{D_1} .
\]

If $c$ vanishes near $r$, integrate three times. After $j$ integrations
the remaining terms have the form $\int_0^r c^{(j-k)}\mathfrak{B}_{j,k}\,d u$,
$0\leq k\leq j$. Since $\|c^{(j-k)}\|_{V^2}\lesssim_* D_1^{k-j}$,
\begin{align*}
    |H_c|
       &\lesssim_*\frac M S\left(\frac S{D_1^2}\right)^3
          +\frac{M^2}{SD_1}\sum_{j=0}^2\left(\frac S{D_1^2}\right)^j
        \lesssim_*\frac M{SD_1},
\end{align*}
where $S^3/D_1^5\lesssim S^{-0.1}$. For free transport take $V_u=v'$
and $b_1=(u-r)\mathrm{Id}$.
\end{proof}

\subsection{The phases along a characteristic}\label{Subsec-6.2}

Differentiating the two terms in \eqref{Eq-6.4} separately costs
a factor $S$. We isolate their oscillations in $v$.

On the line $X^0(\theta)=\Gamma+\theta v$ put
\begin{align}\label{Eq-6.7}
    \phi_\theta=\kappa_\theta\cdot X^0(\theta)+\theta\Omega(\kappa_\theta),
        \qquad \phi_*=\phi_\tau.
\end{align}
Call $|X^0(\theta)|\leq c_0\theta$ the chart and
$|X^0(\theta)|\leq c_0\theta/2$ the smaller chart.
Extend $\phi_\theta$ by a smooth cutoff in $X^0(\theta)/\theta$
equal to one on $|X^0(\theta)|\leq3c_0\theta/4$.
We slightly enlarge the time and velocity ranges, keeping the crossing
in the smaller chart, and use the extension of $Z$ in \eqref{Eq-3.39}.

Write $\kappa=\kappa_\tau$. Differentiating \eqref{Eq-6.7} before extension
and using stationarity and $\Theta_\tau=0$ gives
\begin{equation}\label{Eq-6.8}
    \begin{aligned}
        \partial_\theta\phi_\theta&=\Theta_\theta,&
            (\nabla_\Gamma,\nabla_v)\phi_\theta&=(\kappa_\theta,\theta\kappa_\theta),\\
        \nabla_v\phi_*\big|_{r,y}&=(\tau-r)\kappa,&
            (\nabla_\Gamma,\nabla_v)\phi_*&=(\kappa,\tau\kappa).
    \end{aligned}
\end{equation}
At fixed $r,y$, $\phi_r$ is constant in $v$. Put
\begin{align*}
    l=\nabla\Omega(\kappa),\qquad
    \Pi_\tau^\perp=\mathrm{Id}-\frac{\kappa\otimes\kappa}{|\kappa|^2},
    \qquad \mathbf{b}=\Pi_\tau^\perp e_i,\qquad
    D_{\mathbf{b}}=\mathbf{b}\cdot\nabla_v .
\end{align*}
Here $e_i$ is a coordinate vector. At fixed $r,y$,
$D_{\mathbf{b}}=\mathbf{b}\cdot(\nabla_v-r\nabla_\Gamma)$
on functions of $\Gamma,v$. In particular,
\[
    D_{\mathbf{b}}\phi_*=D_{\mathbf{b}}\phi_r=0 .
\]
For $r\sim L$, $|\theta-r|\leq h\lesssim L$ and $j\geq1$,
\begin{align}
    |D_{\mathbf{b}}^j(\tau/L,\kappa,l,\mathbf{b})|&\lesssim_*|\tau-r|/L, \nonumber\\
    |D_{\mathbf{b}}^j\Theta_\theta|&\lesssim_*|\Theta_\theta|+h/L
                   \qquad\text{in the chart}. \tag{\ref*{Eq-6.8}a}\label{Eq-6.8a}
\end{align}
Indeed, with $H=\nabla^2\Omega(\kappa)$, implicit differentiation gives
\begin{align*}
    D_{\mathbf{b}}\tau&=\frac{\tau-r}{\tau\dot\Theta_\tau}
        (v+l)\cdot H^{-1}\mathbf{b},\\
    D_{\mathbf{b}}\kappa&=-\tau^{-1}H^{-1}
        \big((\tau-r)\mathbf{b}+(v+l)D_{\mathbf{b}}\tau\big).
\end{align*}
Since $|\kappa|^{-1}\lesssim\ell_L$, further derivatives preserve
the factor $|\tau-r|/L$. Moreover,
\[
    |\tau-r|/L\lesssim_*|\Theta_\theta|+h/L,\qquad
    \mathbf{b}\cdot\kappa_\theta
        =\mathbf{b}\cdot(\kappa_\theta-\kappa)=O_*(|\Theta_\theta|).
\]
At fixed $r,y$, positive order $v$ derivatives of $\kappa_\theta$ are
$O_*(h/L)$. This gives \eqref{Eq-6.8a}. After $k\geq1$ time derivatives
the second bound is $O_*(L^{-k})$. All fixed derivatives of
$\phi_\theta/L,\phi_*/L,\tau/L,\kappa$ in $\theta/L,\Gamma/L,v$
are $O_*(1)$, also after extension.

\par\smallskip\noindent\emph{The amplitudes.}
Treat $\alpha_*,\alpha,\alpha_0$ as independent $2\pi$-periodic
variables before setting
\[
    (\alpha_*,\alpha,\alpha_0)=(\phi_*,\phi_\theta,\phi_r).
\]
For $0.479\leq\varrho\leq1-\beta=0.485$, let
$\mathcal{S}_\varrho(B)$ consist of amplitudes bounded by $C_*B$
after any fixed number of the derivatives
\begin{align}\label{Eq-6.9}
    L^\varrho\partial_\theta,\quad L^\varrho\partial_r,\quad
        L^\varrho\nabla_\Gamma,\quad L^{\varrho-1}\nabla_v,\quad
        \partial_{\alpha_*},\quad\partial_\alpha,\quad\partial_{\alpha_0},
\end{align}
including order zero. Time derivatives hold $\Gamma,v$ fixed.
Additional times carry weight $L^\varrho$, bounded parameters weight one.

On segments of length $\leq Ch$ from $(r,y)$, $r\sim L$,
$L^{0.49}<h\lesssim L$, we also use transverse derivatives.
Keep $r,y$ fixed and replace the derivatives in $r,\Gamma,v$ by
\begin{equation}\label{Eq-6.10}
    \Lambda_\varrho^{-1}D_{\mathbf{b}},\qquad \Lambda_\varrho=1+hL^{-\varrho}.
\end{equation}
We take one coordinate vector at a time. In both conventions the
angles are held fixed when differentiating the amplitudes.

For a multiplier $a(\xi,v')$ with fixed derivatives $O_*(1)$ on
the enlarged ball and $|v'|\leq C\ell_L$, we have, for $|P|\lesssim_*1$,
\begin{equation}\label{Eq-6.11}
    (a(D_x,v')Z_\nu)(\theta,X^0(\theta)+P)
        =e^{i\nu\phi_\theta}z_\nu(\theta,\Gamma,v,P,v')+O_m(M L^{-m}).
\end{equation}
Here $z_\nu\in\mathcal{S}_\varrho(ML^{-3/2})$ for both sets of
derivatives, with weight one for $P,v'$. It is supported in the
smaller chart. Indeed, cut off to this chart, keeping
$|X^0(\theta)|\leq c_0\theta/4$. By \eqref{Eq-3.39} the error and
all fixed derivatives decay rapidly. After removing the phase we obtain
\[
    e^{-i\nu\phi_\theta}(m(D_x)Z_{\nu}^{j,k})(\theta,X^0(\theta)),\qquad
        Z_{\nu}^{j,k}=(L^{-\beta}\Gamma_\nu)^j
        (L(\partial_\theta-i\nu\Omega))^k Z_\nu,
\]
where $m$ and its fixed frequency derivatives belong to
$\mathcal{S}_\varrho(1)$. Include $e^{i\xi\cdot P}$ in $m$.
Convolution and \eqref{Eq-3.39} give $O_*(ML^{-3/2})$.

For each scaled derivative $D$, \eqref{Eq-6.8}--\eqref{Eq-6.8a} and
$h/\Lambda_\varrho\leq L^\varrho$ give
$D\theta,DX^0\in\mathcal{S}_\varrho(L^\varrho)$.
Differentiation acts on $m$, raises $k$ by one with factor $D\theta/L$,
or introduces the multiplier
\[
    i(\xi-\nu\kappa_\theta)\cdot D X^0
        +i\nu(\Omega(\xi)-\Omega(\kappa_\theta))D\theta.
\]
It vanishes at $\nu\kappa_\theta$. By \eqref{Eq-3.43} this costs
$O_*(L^{\varrho-1})$ in the same classes and at most one $\Gamma_\nu$.
The two operators defining $Z_\nu^{j,k}$ commute after conjugation
by $e^{i\theta\nu\Omega(D_x)}$. Since $\varrho+\beta\leq1$,
induction proves \eqref{Eq-6.11}.

\par\smallskip\noindent\emph{Integration in time.}
Let $0.479\leq\varrho'<\varrho\leq0.485$ and
$F(t,r,\Gamma,v,\alpha_*,\alpha,\alpha_0)\in\mathcal{S}_\varrho(B)$.
Assume that the nonzero Fourier modes in $\alpha$ are supported
in the smaller chart. Integrate the mean directly. For a mode
$e^{ij\phi_t}a_0(t)$, $j\neq0$, put
\[
    \chi_c=\chi(L^{\varrho'}\Theta_t),\qquad
    b_i=\frac{1-\chi_c}{ij\Theta_t}a_i,\qquad a_{i+1}=-\partial_t b_i .
\]
Then
\begin{equation}\label{Eq-6.12}
    e^{ij\phi_t}a_i=\partial_t(e^{ij\phi_t}b_i)
        +e^{ij\phi_t}(\chi_c a_i+a_{i+1}).
\end{equation}
The boundary terms have phases $\phi_\theta,\phi_r$. On
$\operatorname{supp}\chi_c$ use $\phi_t=\phi_*+(\phi_t-\phi_*)$.
For either order of $r,\theta$,
\begin{align}\tag{\ref*{Eq-6.12}a}\label{Eq-6.12a}
    \int_r^\theta F(t,r,\Gamma,v,\alpha_*,\phi_t,\alpha_0)\,d t
       &=D(\theta,r,\alpha_*,\alpha_0)
         +H(\theta,r,\alpha_*,\phi_\theta,\alpha_0)
         +O_m(BL^{-m})
\end{align}
at $\alpha_*=\phi_*$ and $\alpha_0=\phi_r$. We suppress $\Gamma,v$
on the right. For either set of derivatives,
\[
    D\in\mathcal{S}_{\varrho'}(BL),\qquad
    H\in\mathcal{S}_{\varrho'}(BL^{\varrho'}).
\]
Here $H$ has mean zero in $\alpha$ and vanishes outside the smaller chart.
If $F$ has mean zero in $\alpha$, then
$D\in\mathcal{S}_{\varrho'}(BL^{1-\varrho'})$.

Indeed, step $i$ contributes $e^{ij\alpha}b_i(\theta)$ to $H$ and
the following terms to $D$,
\begin{align}\tag{\ref*{Eq-6.12}b}\label{Eq-6.12b}
    -e^{ij\alpha_0}b_i(r)
        +e^{ij\alpha_*}\int_r^\theta e^{ij(\phi_t-\phi_*)}
        \chi_c a_i(t)\,d t.
\end{align}
Set $B_i=B L^{-i(\varrho-\varrho')}$. Then
\[
    a_i\in\mathcal{S}_\varrho(B_i),\qquad
    b_i\in\mathcal{S}_\varrho(B_i L^{\varrho'}),
\]
with rapid decay in $|j|$. For \eqref{Eq-6.9} use $\varrho+\varrho'<1$.
For \eqref{Eq-6.10} use \eqref{Eq-6.8a} and
$1+hL^{\varrho'-1}\lesssim\Lambda_\varrho$.
The remainder after $k$ steps is $O_*(BL^{1-k(\varrho-\varrho')})$.
Fix $\varrho-\varrho'$ first, then take $k$ large.

On the support of the integral in \eqref{Eq-6.12b},
$|t-\tau|\lesssim L^{1-\varrho'}$ by \eqref{Eq-6.2}.
The first derivatives of $\phi_t-\phi_*$ in \eqref{Eq-6.9} at
$\varrho'$ are $O_*(1)$ by \eqref{Eq-6.8}. At higher orders use
$2\varrho'<1$. For \eqref{Eq-6.10},
\[
    D_{\mathbf{b}}(\phi_t-\phi_*)=(t-r)\mathbf{b}\cdot(\kappa_t-\kappa)
        =O_*(hL^{-\varrho'}).
\]
Higher transverse derivatives are
$O_*(h(L^{-\varrho'}+h/L))=O_*(\Lambda_{\varrho'}^2)$ by
\eqref{Eq-6.8a}. Mixed derivatives follow from
$\partial_t(\phi_t-\phi_*)=\Theta_t$. The boundary terms obey
the same bounds since $L^{\varrho'}\leq L^{1-\varrho'}$.
This proves \eqref{Eq-6.12a}. Pairing opposite modes preserves reality.

\par\smallskip\noindent\emph{The characteristic.}
Suppose $|v|\sim\ell_L$ and $|X^0(t_0)|\leq c_*t_0$ for some
$t_0\sim L$. Fix $0<c<C$ and take $r,\theta\in[cL,CL]$ in the
domain of the flow. For the $Z$-characteristic with
$(X_r,V_r)=(X^0(r)+P_{\mathrm{in}},v+Q_{\mathrm{in}}/L)$ put
\[
    P_\theta=X_\theta-X^0(\theta),\qquad Q_\theta=L(V_\theta-v).
\]
Use the same notation for free transport. We suppress the bounded
parameters $P_{\mathrm{in}},Q_{\mathrm{in}}$. At fixed $X^0,P_{\mathrm{in}}$,
$\nabla_{V_r}=L\nabla_{Q_{\mathrm{in}}}$.

In $\Psi_Z$ take a smooth cutoff to $t\sim L$, vanishing near zero.
Additional cutoffs in $t,r$ have derivatives of order $j$ bounded by
$C_* L^{-0.485j}$. Let $I$ be the interval between $r,\theta$ in
\eqref{Eq-6.13}, and the union of the segments $[t,r]$ for $t$ in
the time support in $[0,r]$ in \eqref{Eq-6.14}.

\bookmark[level=3,dest=theorem.6.2]{Proposition 6.2. Phase expansions}
\begin{proposition}[Phase expansions]\label{Prop-6.2}
Fix $0.48\leq\varrho<0.485$ and integers $m,k\geq1$.
There exist real amplitudes
$P,Q\in\mathcal{S}_\varrho(1)$ and $a\in\mathcal{S}_{0.48}(ML^{-1/2})$ such that
\begin{align}
    (P_\theta,Q_\theta)
       &=(P,Q)(\theta,r,\Gamma,v,\phi_*,\phi_\theta,\phi_r)+O_{m,k}(L^{-m}), \label{Eq-6.13}\\
    \int_0^r\mu(V_t)\Psi_Z(t,X_t,V_t)\,d t
       &=a(r,\Gamma,v,\phi_*,\phi_r)+O_{m,k}(ML^{-m}). \label{Eq-6.14}
\end{align}
The remainders are estimated in $C^k_{\Gamma,v,P_{\mathrm{in}},Q_{\mathrm{in}}}$
and $C^1_{P_{\mathrm{in}},Q_{\mathrm{in}}}$, respectively.
The amplitude bounds also hold with the derivatives in \eqref{Eq-6.10} when $|I|\leq Ch$.

If $\operatorname{dist}(\tau,I)>L^{0.5205}$, the corresponding amplitudes
are independent of $\alpha_*$. At the endpoints we have
\begin{align*}
    \partial_{\alpha_0}(P,Q,a)&=0\qquad\text{if } |X^0(r)|>c_0r,\\
    \partial_\alpha(P,Q)&=0\qquad\text{if } |X^0(\theta)|>c_0\theta/2.
\end{align*}
\end{proposition}

\begin{proof}
\noindent\textit{Step 1. Picard iteration.}
Starting with $Q^{(0)}=Q_{\mathrm{in}}$ and
$P^{(0)}_s=P_{\mathrm{in}}+(s-r)Q_{\mathrm{in}}/L$, set
\begin{align*}
    Q^{(n+1)}_s&=Q_{\mathrm{in}}+L\int_r^s Z(t,X^0(t)+P^{(n)}_t)\,d t,\\
    P^{(n+1)}_s&=P_{\mathrm{in}}+L^{-1}\int_r^s Q^{(n+1)}_t\,d t .
\end{align*}
Since $|\ddot P^{(n)}|\lesssim ML^{-3/2}$, \eqref{Eq-3.39} gives
$|P^{(n)}|+|Q^{(n)}|\lesssim1$ on $I$, also for the solution.
Write $(\Delta P_n,\Delta Q_n)=(P^{(n)}-P,Q^{(n)}-Q)$ and put
\[
    E_n=\|\Delta Q_n\|_{L^\infty(I)},\qquad
    A_n(t)=\int_0^1\nabla_x Z(t,X_t+\lambda\Delta P_n(t))\,d\lambda .
\]
Then
\begin{align*}
    \Delta Q_{n+1}(s)&=L\int_r^s A_n(t)\Delta P_n(t)\,d t,\\
    \Delta P_{n+1}(s)&=\int_r^s(s-t)A_n(t)\Delta P_n(t)\,d t .
\end{align*}
Each interpolated path satisfies the bounds preceding \eqref{Eq-6.2a}.
Apply \eqref{Eq-6.6a} with $U=L$, $\delta_*=L^{-0.48}$ and multiplier
$i\xi$. On each component $J_p$ of $I_p\cap I$,
\[
    L\mathcal{I}_{J_p}(A_n)\lesssim_* M b_p,\qquad
    b_p=\begin{cases}
        1,&p=\delta_*,\\
        L^{-1/2}p^{-1},&p>\delta_* .
    \end{cases}
\]
Summing over $p=2^j\delta_*\lesssim1$ gives
\[
    \sum_p b_p\lesssim1,\qquad
    \sum_p p b_p\lesssim \delta_*+L^{-1/2}\log L\lesssim\delta_* .
\]

Since $L\partial_t\Delta P_n=\Delta Q_n$ and $\Delta P_n(r)=0$,
integration against the primitive of $A_n$ gives
\[
    \|\Delta P_n\|_\infty+\operatorname{TV}_I\Delta P_n\lesssim E_n,\qquad
    E_{n+1}\lesssim_* M E_n\sum_p b_p\lesssim_* M E_n .
\]
For $s\in J_q$ the factor $s-t$ in $\Delta P_{n+1}$ has supremum
and total variation $O(L(p+q))$ on $J_p$. Hence
\begin{align*}
    |\Delta P_{n+1}(s)|
       &\lesssim_* M E_n\sum_p(p+q)b_p\lesssim_* M q E_n,\\
    \operatorname{TV}_{J_q}\Delta P_{n+1}
       &\lesssim q E_{n+1}\lesssim_* M q E_n .
\end{align*}
Applying the first identity once more,
\[
    E_{n+2}\lesssim_* M^2 E_n\sum_q q b_q
        \lesssim_* M^2 L^{-0.48}E_n .
\]
For any $A>0$ a fixed number $N=N(A)$ of iterations therefore
gives an error $O(L^{-A})$ in both components.

\medskip
\noindent\textit{Step 2. The displacement and the velocity.}
Starting at $0.485$, decrease the exponent by $(0.485-\varrho)/(2N+1)$
at each of the $2N$ integrations. Denote three successive exponents
by $\varrho_1>\varrho_2>\varrho_3$.
Write $P=P_0+P_1$ for the current displacement amplitude, with $P_0$
its mean in $\alpha$. We propagate the bounds
\[
    P_0\in\mathcal{S}_{\varrho_1}(1),\qquad
    \operatorname{TV}_t P_0\lesssim_*1,\qquad
    P_1\in\mathcal{S}_{\varrho_1}(L^{-0.53}).
\]
This holds for free transport. By \eqref{Eq-6.11} and Taylor's formula in $P$,
\[
    L\sum_\nu e^{i\nu\alpha}z_\nu(P)
       =L\sum_\nu e^{i\nu\alpha}z_\nu(P_0)+R,\qquad
    R\in\mathcal{S}_{\varrho_1}(ML^{-1.03}),
\]
where we suppress $t,\Gamma,v$. By \eqref{Eq-6.12a} the integral
of $R$ has amplitudes in $\mathcal{S}_{\varrho_2}(ML^{-0.03})$.
For the term at $P_0$ the two endpoint contributions lie in
$\mathcal{S}_{\varrho_2}(ML^{-1/2+\varrho_2})$.

Denote the integral terms in \eqref{Eq-6.12b} for the mode $\nu$
by $e^{i\nu\alpha_*}C_\nu^{\mathrm{c}}$. Then
$C_\nu^{\mathrm{c}}\in\mathcal{S}_{\varrho_2}(ML^{1/2-\varrho_2})$.
To remove this loss, hold $\alpha_*,\alpha_0$ fixed in $P_0$.
Restore the phases only in the exponentials in \eqref{Eq-6.12b}. Thus
\begin{align*}
    e^{i\nu\phi_*}C_\nu^{\mathrm{c}}
       &=L\int_r^\theta Z_\nu(t,X^0(t)+P_0(t))\,d t+O_*(ML^{-0.015}),\\
    |C_\nu^{\mathrm{c}}|&\lesssim_* M(1+\operatorname{TV}_t P_0)\lesssim_* M
\end{align*}
by \eqref{Eq-3.1b} and \eqref{Eq-3.39}, uniformly in both angles.
For products $\mathcal{D}^j$ of scaled derivatives, interpolation gives
\[
    \|\mathcal{D}^j C_\nu^{\mathrm{c}}\|_\infty
       \lesssim_{*,j,K} M L^{(1/2-\varrho_2)j/K},\qquad K>j .
\]
For \eqref{Eq-6.10} interpolate along the flow of
$\Lambda_{\varrho_2}^{-1}D_{\mathbf{b}}$ at fixed $r,y$.
The enlarged ranges suffice since $\Lambda_{\varrho_2}\gtrsim L^{0.005}$.
Choose $K$ large for each prescribed loss. Thus
$C_\nu^{\mathrm{c}}\in\mathcal{S}_{\varrho_2}(M)$.

Denote the new amplitudes by $P^+,Q^+$. Splitting off the mean as above,
\[
    Q_0^+-Q_{\mathrm{in}}\in\mathcal{S}_{\varrho_2}(M),\qquad
    Q_1^+\in\mathcal{S}_{\varrho_2}(ML^{-0.015}).
\]
Integrate $Q_0^+/L$ directly. Since $Q_1^+$ has mean zero,
\eqref{Eq-6.12a} gives
\begin{align*}
    &P_0^+-P_{\mathrm{in}}-\frac1L\int_r^\theta Q_0^+(t)\,d t
        \in\mathcal{S}_{\varrho_3}(ML^{-0.015-\varrho_3}),\\
    &P_1^+\in\mathcal{S}_{\varrho_3}(ML^{-1.015+\varrho_3})
        \subset\mathcal{S}_{\varrho_3}(ML^{-0.53}).
\end{align*}
In \eqref{Eq-6.12b} only the upper limit depends on $\theta$. Thus
\[
    \partial_\theta P_0^+=L^{-1}Q_0^++O_*(ML^{-1.015}),\qquad
    \operatorname{TV}_\theta P_0^+\lesssim_*1 .
\]
This closes the induction.

One iteration amplifies an error in $P$ by at most
$CL^2\|\nabla Z\|_\infty\lesssim ML^{1/2}$.
Take enough terms in \eqref{Eq-6.12} to keep the total error $R_A$
of order $L^{-A}$. After substitution, \eqref{Eq-3.15} with $H=L$,
\eqref{Eq-6.8}--\eqref{Eq-6.9} and interpolation give
\[
    \|R_A\|_\infty\lesssim L^{-A},\qquad
    \|R_A\|_{C^{2k}}\lesssim_*L^{2k},\qquad
    \|R_A\|_{C^k}\lesssim_*L^{k-A/2}.
\]
Take $A>2(m+k+2)$. The error in \eqref{Eq-6.13} is then
$O_{m,k}(L^{-m-2})$ in $C^k$.

\medskip
\noindent\textit{Step 3. The integrated source.}
Let $\widehat\varrho>0.48$ be the last exponent in Step~2.
For $w=v+Q/L$ apply \eqref{Eq-6.11} with multiplier
$w\cdot\widetilde\chi_\nu(\xi,w)$. Including the time cutoffs,
\[
    F=\mu(w)\sum_\nu e^{i\nu\alpha}z_\nu^\Psi(t,\Gamma,v,P,w)
       \in\mathcal{S}_{\widehat\varrho}(ML^{-3/2}).
\]
Choose $t_-<r$, $t_-\sim L$, below the support of the cutoffs.
Apply \eqref{Eq-6.12a} to $F$ from $r$ to $t_-$ with $\varrho'=0.48$.
Since $H(t_-)=0$,
\[
    a(r,\Gamma,v,\alpha_*,\alpha_0)
       =-D(t_-,r,\Gamma,v,\alpha_*,\alpha_0)
          \in\mathcal{S}_{0.48}(ML^{-1/2}).
\]
Indeed the three contributions are bounded by
$C_*ML^{-3/2}(L+L^{0.52}+L^{0.48})$.
The phases are independent of $P_{\mathrm{in}},Q_{\mathrm{in}}$.
Differentiate \eqref{Eq-6.12} in either parameter and use the $C^1$
error from Step~2 to obtain the remainder in \eqref{Eq-6.14}.

Only segments $[t,r]$ meeting the time support at $t$ enter these
bounds. Thus \eqref{Eq-6.10} applies for $|I|\leq Ch$.
By \eqref{Eq-6.12b} the angle $\alpha_*$ occurs only if
$I$ meets $|t-\tau|\lesssim L^{0.52}$. The endpoint terms introduce
$\alpha_0,\alpha$ only in the smaller chart. Opposite modes give real
amplitudes. For free transport only Step~3 is needed.
\end{proof}

\subsection{Propagation from a fixed position}\label{Subsec-6.3}

Fix the position $y$ of the factor carrying no spatial regularity.
Its time $r$ may be $u$, $s$ or an intermediate time.
By \eqref{Eq-3.41} and \eqref{Eq-6.1},
\begin{equation}\label{Eq-6.15}
    d'=r-\tau,\qquad y=d'v-\tau l,\qquad
        l=\nabla\Omega(\kappa),\qquad \Omega(\kappa)+\kappa\cdot v=0.
\end{equation}

Let $0\leq r\lesssim S$, $|v|\sim\ell_S$. Suppose the line meets
$|X^0(\theta)|\leq c_*\theta$ at scale $S^{0.999}\lesssim L\lesssim S$.
At fixed $r,y$, $\Gamma=y-rv$ and $\phi_r$ is independent of $v$.
For $r\sim L$ a velocity shift of size $O_*(ML^{-3/2})$ with the same
derivative bounds is allowed in \eqref{Eq-6.14}. Multiplying by $L$
gives an admissible $Q_{\mathrm{in}}$.

If $cS^{0.999}\leq r,L\leq CS$ and $r$ lies outside a fixed enlargement
of the interval at scale $L$, follow the free line to the nearer
endpoint $r'$ of that interval. Along this segment,
\[
    |X^0(t)|\gtrsim(L+t)|v|.
\]
A shift $O_*(MS^{-3/2})$ with the same velocity derivative bounds
changes the position and scaled velocity by $O_*(MS^{-1/2})$.
By Proposition~\ref{Prop-3.7}, the force and its derivatives decay
rapidly within distance one of the line. Integrating up to the first
exit gives a displacement less than $1/2$. Hence no exit occurs.
By \eqref{Eq-3.15}--\eqref{Eq-3.16} the error and its derivatives
decay rapidly. The endpoint $r'$ is outside the chart and contributes
no phase. Free transport gives
\[
    \nabla_{V_r}=(r'-r)\nabla_{P_{\mathrm{in}}}+L\nabla_{Q_{\mathrm{in}}}
\]
at fixed line. Thus one initial velocity derivative costs $O_*(S)$
in both the amplitude and the remainder in \eqref{Eq-6.14}.

By \eqref{Eq-6.9}, before substituting $\phi_*$, the costs of
$\nabla_y$ and $\nabla_v$ are $O_*(L^{-0.48})$ and
$O_*((L+r)L^{-0.48})$, respectively. In particular,
\[
    C_* S L^{-0.48}\lesssim_* S^{1-0.48\cdot0.999}\leq S^{0.521}.
\]
We shall use expansions of the form
\begin{equation}\label{Eq-6.16}
    \begin{aligned}
        {\mathfrak{f}}(v)&=a(v,\phi_*)+O_m(F_0 S^{-m}),\\
        |\nabla_v^j\partial_{\alpha_*}^i a(v,\alpha_*)|&\lesssim_* F_0 S^{C+0.521j}.
    \end{aligned}
\end{equation}
Here $F_0$ is independent of $v$, $C$ is independent of $i,j$ and
$a$ is smooth and $2\pi$-periodic in its last variable.
The bounds include the cutoffs, whose support restrictions hold
at every angle. Use the same cutoffs in a difference. Each prescribed
loss and error order requires only finitely many derivatives.
We may choose $F_0$ after fixing their orders.

\bookmark[level=3,dest=theorem.6.3]{Lemma 6.3. Velocity localization}
\begin{lemma}[Velocity localization]\label{Lem-6.3}
Assume \eqref{Eq-6.16} and fix $0<\iota<10^{-5}$. If
\begin{align}\label{Eq-6.17}
    |(t_1-r)\xi+j d'\kappa|\geq S^{0.523}
        \qquad (j\in\mathbb{Z},\ |j|\leq S^\iota)
\end{align}
on the closed support of the cutoffs, then for every $m$,
\[
    \int e^{-i(t_1-r)\xi\cdot v}\mathfrak{f}(v)\,d v=O_m(F_0 S^{-m}).
\]
If $a$ is independent of $\alpha_*$, it suffices to take $j=0$.

For $t_1-r\sim H\gtrsim S^{0.54}$ and
$\ell_S^{-1}\lesssim|\xi|\lesssim1$, we may restrict the integral to
\begin{equation}\label{Eq-6.18}
    HS^{-2\iota}\leq |d'|\leq HS^{2\iota}
\end{equation}
up to the same error. Each $v$ derivative of the cutoff costs at most
$C_*S^{1+2\iota}/H$.
\end{lemma}
\begin{proof}
Expand in the remaining angle, so that
\begin{align*}
    a(v,\alpha_*)=\sum_{j\in\mathbb{Z}}a_j(v)e^{ij\alpha_*},\qquad
        |\nabla_v^i a_j|\lesssim_* F_0 S^{C+0.521i}\langle j\rangle^{-N}.
\end{align*}
For $N$ large the modes $|j|>S^\iota$ contribute $O_m(F_0 S^{-m})$.
For the remaining modes \eqref{Eq-6.8} gives
\[
    \varphi_j=j\phi_*-(t_1-r)\xi\cdot v,\qquad
    \nabla_v\varphi_j=-(t_1-r)\xi-jd'\kappa.
\]
Since $|\nabla_v^{i+1}\varphi_j|\lesssim_{*,i} S^{1+\iota}(S/L)^i$
for $i\geq1$, on \eqref{Eq-6.17} we have
\[
    b_j=\frac{\nabla_v\varphi_j}{i|\nabla_v\varphi_j|^2},\qquad
    |\nabla_v^k b_j|\lesssim_* S^{-0.523+0.48k}.
\]
Cut off $b_j$ below half the threshold.
By \eqref{Eq-6.16}, integration by parts with $b_j\cdot\nabla_v$
gains $O_*(S^{-0.002})$ at each step.

For the second assertion $H/\ell_S\gg S^{0.523}$ excludes $j=0$.
For $j\neq0$ failure of \eqref{Eq-6.17} implies
\[
    c S^{-\iota}/\ell_S\leq |d'|/H\leq C\ell_S .
\]
For $r\leq C_0L$ cut off $|d'|/H$ at $S^{\pm2\iota}$. Use
$|\nabla_v^j\tau|\lesssim_* L$ for $j\geq1$ and
$H\lesssim LS^{2\iota}$ on the transitions.
For $r>C_0L$ with $C_0$ large, $r/2<d'\leq r$.
Cut off $r/H$ to a fixed enlargement of
$[S^{-3\iota/2},S^{3\iota/2}]$. This costs no velocity derivatives.
Join the two cutoffs by a partition in $r/L$.
\end{proof}

\par\smallskip\noindent\emph{The propagated field.}
The particle travels from $r$ to $t_1$ and the wave from $t_1$ to $t$.
The phase is
\begin{equation}\label{Eq-6.19}
    \xi\cdot (x-y-(t_1-r)v)+b\sigma\Omega(\xi),\qquad b=t-t_1.
\end{equation}
Accordingly, set
\begin{align}
    \mathfrak{I}_\sigma(t,x)&=\iint_{r\leq t_1\leq t}\iiint
        e^{i\xi\cdot (x-y-(t_1-r)v)+b\lambda_\sigma(\xi)}
        \alpha_B(b)\mu(v) \nonumber\\
    &\qquad\qquad \times {\mathfrak{f}}(r,y,v,t_1,\xi)
        \frac{d \xi}{(2\pi)^3}\,d v\,d y\,d t_1\,d r. \label{Eq-6.20}
\end{align}
Here $0\leq r\lesssim S$, $r\leq t_1\leq t_*$ and $\mathfrak{f}$ is
independent of the observation point. We assume
\begin{align}\label{Eq-6.21}
    t_1\sim_* S,\quad |y|\lesssim_* S,\quad |v|\sim\ell_S,\quad \mu(v)\lesssim S^{-0.998},
        \quad 0<q\leq q_0,\quad |\theta_\sigma(\xi,v)|\leq 3q^2
\end{align}
on its support. Thus $T\sim_* S+B$. In the next two lemmas
$F_0=F_0(r,y)\geq0$. Derivatives at $t_1=r,t_*$ are one-sided.
We require no regularity in $r,y$.

For short flights, integration in $t_1$ gives a gain of $D_0^{-1/2}$
by slicing in velocity.

\bookmark[level=3,dest=theorem.6.4]{Lemma 6.4. Short flights}
\begin{lemma}[Short flights]\label{Lem-6.4}
Let $1\leq D_0\leq H\leq S^{0.62}$. In \eqref{Eq-6.20}--\eqref{Eq-6.21},
suppose $0\leq t_1-r\lesssim H$
on $\operatorname{supp}\mathfrak{f}$ and
\[
    |\nabla_\xi^i(D_0\partial_{t_1})^j\mathfrak{f}|\lesssim_*F_0
          \qquad (i\geq0,\ j=0,1).
\]
Then
\begin{align}\tag{\ref*{Eq-6.21}a}\label{Eq-6.21a}
    \mathcal{Y}_T(\mathfrak{I}_\sigma)
       \lesssim_*\frac ST S^{-0.498}\frac H{\sqrt{D_0}}
                \int\|F_0(r)\|_2\,d r .
\end{align}
\end{lemma}
\begin{proof}
\noindent\textit{Step 1. The spatial Fourier transform.}
Fix $r$. Write $\widehat{\mathfrak{f}}(t_1,\eta,v,\xi)$ for the Fourier transform in $y$.
For $j=0,1$ put ${\mathfrak{f}}_j=(D_0\partial_{t_1})^j {\mathfrak{f}}$. Then
\begin{align}\tag{\ref*{Eq-6.21}b}\label{Eq-6.21b}
    \|\widehat{\mathfrak{f}}_j(t_1,\xi,v,\xi)\|_{L^2_{\xi,v}}
        +S^{-3/2}\|\widehat{\mathfrak{f}}_j(t_1,\xi,v,\xi)\|_{L^\infty_\xi L^2_v}
        \lesssim_* \|F_0(r)\|_2.
\end{align}
For the first norm use Sobolev embedding in the last variable and
Plancherel in $y$. For the second use Cauchy--Schwarz on $|y|\lesssim_* S$.
The velocity volume is $O(\ell_S^3)$.

For $B=1$, \eqref{Eq-6.21b} with $j=0$ suffices. Indeed,
$\mu\lesssim S^{-0.998}$, the $b$ and frequency domains have bounded
volume, $0\leq t-r\lesssim H$ and $\sqrt T+H\lesssim_*\sqrt S\,H/\sqrt{D_0}$.

For $B>1$ fix a measurable path $t\mapsto x_t$. Put
\[
    m_0=\min(S^{-0.998},1/B),\qquad
        p=\min(1,\max(S/B,B^{-1/2})).
\]
If $B>S$, then $t-r\sim B$. Restrict to a ball of radius $O_*(p)$
about $\xi_t$, where $\nabla\Omega(\xi_t)=-\sigma x_t/(t-r)$
for the convex extension. Indeed, the phase $\Phi$ in \eqref{Eq-6.19} satisfies
\[
    \nabla_\xi\Phi=x_t+(t-r)\sigma\nabla\Omega(\xi)+O_*(S),\qquad
    |\nabla_\xi^j\Phi|\lesssim_j B\quad(j\geq2).
\]
Outside the enlarged ball the gradient dominates $S+\sqrt B$ by a small
power. Thus \eqref{Eq-2.7} and integration by parts give a rapid error
times $\|F_0(r)\|_2$. The cutoff is independent of $y,v,t_1$.
For $p=1$ use the full frequency support. Keep $t-r\lesssim B+H$.

\medskip
\noindent\textit{Step 2. Integration in $t_1$.}
For $B>1$, $\alpha_B^+(b)=\mathbf1_{\{b>0\}}\alpha_B(b)$ is smooth.
Four integrations by parts and \eqref{Eq-2.11} give
\begin{align*}
    \alpha_B^+(b)\mu(v)e^{-b\gamma(\xi)}
        =\int e^{ih b/B} c_h(\xi,v)\,d h,\qquad
        |c_h(\xi,v)|\lesssim_* m_0\langle h\rangle^{-4}.
\end{align*}
Since $\alpha_B^+$ vanishes for $b\leq0$, integrate first on
$r\leq t_1\leq t_*$. After removing $e^{i(t-r)(\sigma\Omega+h/B)}$
and the ball cutoff, the Fourier data are
\begin{align*}
    g_h(\xi)=\int c_h(\xi,v)\int_r^{t_*} e^{-i(t_1-r)\psi}
        \widehat{\mathfrak{f}}(t_1,\xi,v,\xi)\,d t_1\,d v,\qquad
        \psi=\theta_\sigma(\xi,v)+h/B.
\end{align*}
Integrate by parts using
$(1-D_0\partial_{t_1})e^{-i(t_1-r)\psi}=(1+iD_0\psi)e^{-i(t_1-r)\psi}$.
Since $q^{-1}\lesssim\ell_S$, slicing parallel to $\xi$ gives
\[
    \int_{|v|\lesssim\ell_S}\frac{d v}{1+D_0^2\psi^2}
        \lesssim\frac{\ell_S^2}{D_0|\xi|}\lesssim_*D_0^{-1}.
\]
Thus, by Cauchy--Schwarz and \eqref{Eq-6.21b},
\begin{align*}
    \|g_h\|_2+S^{-3/2}\|g_h\|_\infty
        \lesssim_* m_0\langle h\rangle^{-4}\frac{H}{\sqrt{D_0}}\|F_0(r)\|_2.
\end{align*}
Here each endpoint gives $D_0\leq H$ in place of the length $O(H)$.

\medskip
\noindent\textit{Step 3. Propagation.}
For $B\leq S^2$ use \eqref{Eq-3.4} with the moving frequency ball
and Cauchy--Schwarz on $t-r\lesssim B+H$. For $B>S^2$ use the
Fourier supremum. Relative to the last bound, the factors for the
pointwise estimate and the absolute time integral are
\[
    C_*\begin{cases}
        \big(p^{3/2},\sqrt{(B+H)p}\big), & B\leq S^2,\\
        \big(S^{3/2}p^3,B S^{3/2}p^3\big), & B>S^2.
    \end{cases}
\]
Weight the first entry by $\sqrt T$. Both are $O_*(\sqrt S)$ since
$p=S/B$ for $S<B\leq S^2$ and $p=B^{-1/2}$ for $B>S^2$.
Use $m_0\lesssim_* S^{-0.998}S/T$ and integrate in $h,r$.
The absolute time integral controls the variation.
\end{proof}

\subsection{Long flights}\label{Subsec-6.4}

Let $t_1-r\sim H\gtrsim S^{0.54}$. Lemma~\ref{Lem-6.3} reduces us to
$|r-\tau|\sim_* H$. We use $y+rl=(r-\tau)(v+l)$ to estimate the
velocity volume at $(t,x)$.

Retain \eqref{Eq-6.16}, \eqref{Eq-6.20} and \eqref{Eq-6.21}.
Let $H\leq D_1\lesssim_* S$, where $D_1$ bounds the earlier segment
up to small losses. Assume
\begin{align}\label{Eq-6.22}
    |\nabla_\xi^i(S^{0.49}\partial_{t_1})^j\mathfrak{f}|
        \lesssim_* F_0 H S^{-3/2}\mathfrak{w}
        \qquad(i,j\geq0),
\end{align}
where the admissible weights are
\[
    \mathfrak{w}=
    \begin{cases}
        S^{0.04}, & D_1=H,\\
        S^{0.502}/D_1, & D_1>H .
    \end{cases}
\]
When $D_1=H$ we also allow $\mathfrak{w}=S^{1/2}$ if $a$ in
\eqref{Eq-6.16} is independent of $\alpha_*$ wherever
\[
    r>\tau\qquad\text{or}\qquad |t_1-\tau|\leq S^{0.53}.
\]
For $D_1\leq S^{0.998}$ assume also that, at fixed $r,y,t_1,\xi$,
for each $m$ there is a smooth $\mathfrak{f}_{\mathrm{app}}$ such that
\begin{align}\label{Eq-6.23}
    \mathfrak{f}=\mathfrak{f}_{\mathrm{app}}+O_m(F_0S^{-m}),\qquad
    |D_{\mathbf{b}}^i\mathfrak{f}_{\mathrm{app}}|
        \lesssim_* F_0 S^C(D_1 S^{-0.479})^i\qquad(i\geq0).
\end{align}
Here $C$ is independent of $i$ and the bounds include the cutoffs.
We need no mixed derivatives in $v$ and $(t_1,\xi)$.
The approximations in \eqref{Eq-6.16} and \eqref{Eq-6.23} may differ.

\bookmark[level=3,dest=theorem.6.5]{Lemma 6.5. Long flights}
\begin{lemma}[Long flights]\label{Lem-6.5}
Let $S>T^{0.03}$ and $S^{0.54}\lesssim H\leq D_1\lesssim_* S$.
In \eqref{Eq-6.20} assume \eqref{Eq-6.16}, \eqref{Eq-6.21} and
\eqref{Eq-6.22} with one of the above weights. If $D_1\leq S^{0.998}$,
assume also \eqref{Eq-6.23}. Suppose
\[
    t_1-r\sim H,\qquad |r-\tau|\sim_* H
         \quad\text{on }\operatorname{supp}\mathfrak{f},\qquad
    \int\|F_0(r)\|_2\,d r\lesssim_* \mathcal{E} S^{0.001}.
\]
Then
\begin{align}\label{Eq-6.24}
    \mathcal{Y}_T(\mathfrak{I}_\sigma)\lesssim\mathcal{E} T^{-1-4\eta_0}.
\end{align}
The bound persists after summing the left-hand side over
$O(\log^2(2+T))$ terms with a common $\mathcal{E}$ and uniform constants.
\end{lemma}
\begin{proof}
With $B_0=\min(B,S)$, put
\begin{align*}
    p_0&=S^{-0.474}, & p_1&=(D_1/H)p_0,\\
    p&=\max\{p_0,B_0p_1/S\}, & P&=Tp\sim_* Tp_0+Bp_1,
\end{align*}
since $T\sim_* S+B$ and $p_1\geq p_0$. By \eqref{Eq-6.15} and
\eqref{Eq-6.21}, $|\xi|,|\kappa|\gtrsim\ell_S^{-1}$.
Fix the error order. For a loss $S^\epsilon$ and $k$ fixed, take
$(2k+1)\iota\leq\epsilon$ in Lemma~\ref{Lem-6.3}. On \eqref{Eq-6.18},
\[
    S^\iota\max\{|d'|/H,H/|d'|\}^k\leq S^\epsilon.
\]
Choose the Fourier decay order last. We omit rapid errors.

\medskip
\noindent\textit{Step 1. Transverse localization.}
We may restrict to $|\Pi_\tau^\perp\xi|\lesssim p_1$. For $D_1>S^{0.998}$
this follows from Lemma~\ref{Lem-6.3}, as
$S^{0.523}/(Hp_1)=S^{0.997}/D_1\leq S^{-0.001}$.
Otherwise $|r-\tau|\lesssim_*D_1=o(L)$, so $r\sim L$.
On $|\Pi_\tau^\perp\xi|>p_1$ choose $\mathbf{b}$ by a smooth partition
with $|\mathbf{b}\cdot\xi|\gtrsim|\Pi_\tau^\perp\xi|$.
Use \eqref{Eq-6.23} and
\[
    D_{\mathbf{b}}e^{-i(t_1-r)\xi\cdot v}
       =-i(t_1-r)(\mathbf{b}\cdot\xi)e^{-i(t_1-r)\xi\cdot v}.
\]
For $j\geq1$, \eqref{Eq-6.8a} gives
$|D_{\mathbf{b}}^j(\kappa,l,\mathbf{b})|\lesssim_* H/L$.
Since $\operatorname{div}_v\mathbf{b}$ and its derivatives are $O_*(1)$,
each integration by parts gives a factor
\[
    C_*\frac{D_1S^{-0.479}+1+H/(Lp_1)}{Hp_1}\lesssim_* S^{-0.005}.
\]

Suppose $B\leq S^{0.48}$. Then $T\sim_* S$ and $t-r\sim H$.
Integration by parts in $t_1$, then in $\xi$, reduces us to
\[
    |\theta_\sigma(\xi,v)|\lesssim_* B^{-1},\qquad
    |x-y-(t-r)v|\lesssim_* B+p_1^{-1}\lesssim S^{0.48}.
\]
Indeed, write the phase as $\xi\cdot(x-y-(t-r)v)+b\theta_\sigma$.
By \eqref{Eq-2.7} and \eqref{Eq-6.22} the costs per derivative are
$C_*/B$ in $t_1$ and $C_*(B+p_1^{-1})$ in $\xi$.
For $B=1$ the first restriction is automatic.

Since $\kappa\cdot v=-\Omega(\kappa)$, slicing parallel to $\kappa$
gives frequency volume $O_*(p_1^2/B)$. For the volume $V(y)$ of the
velocities $|v|\sim\ell_S$ satisfying the second restriction,
\[
    \|V\|_\infty\lesssim_* (S^{0.48}/H)^3,\qquad
    \|V\|_1\lesssim_* S^{1.44},\qquad
    \|V\|_2\lesssim_* S^{1.44}H^{-3/2}.
\]
At fixed $r$ the $t$ interval has length $O(H)$, the $t_1$ interval
at fixed $t$ length $O(B)$. Since $\sqrt T\lesssim_* H$ and
$[\mathfrak{I}_\sigma]_T\leq\|\mathfrak{I}_\sigma\|_{1,\infty}$,
Cauchy--Schwarz in $y$ gives
\begin{align*}
    \mathcal{Y}_T(\mathfrak{I}_\sigma)
       &\lesssim_* \mathcal{E} S^{0.001-0.998}H S^{-3/2}\mathfrak{w}
          \,p_1^2 S^{1.44}H^{-3/2} H\\
       &=\mathcal{E} S^{-1.057}\mathfrak{w} p_1^2\sqrt H
          \lesssim_* \mathcal{E} S^{-1.005}.
\end{align*}
Here $\mathfrak{w} p_1^2\sqrt H\lesssim_* S p_0^2$.
For $D_1>H$ use $S^{0.502}D_1H^{-3/2}\lesssim_* S$.

\medskip
\noindent\textit{Step 2. Localization for $B>S^{0.48}$.}
For $m\in\mathbb{Z}$, $1\leq |m|\leq S^\iota$, put $\upsilon=1+m$.
We may restrict to the union of the sets
\begin{equation*}\tag{\ref*{Eq-6.24}a}\label{Eq-6.24a}
    \begin{aligned}
        |t_1-r-md'|&\lesssim_* S^{0.523},\qquad |\xi-\sigma\kappa|\lesssim_* p_1,\\
        |x-\upsilon y+(t-\upsilon r)l|&\lesssim_* P .
    \end{aligned}
\end{equation*}
Indeed, for the phase $\Phi$ in \eqref{Eq-6.19}, integration by
parts in $t_1$ and then in $\xi$ reduces us to
\[
    |\partial_{t_1}\Phi|=|\theta_\sigma|\lesssim S^{-0.478},\qquad
    |\nabla_\xi\Phi|\lesssim P .
\]
There are no boundary terms since $t_1-r\sim H$ and $b\sim B$.
By \eqref{Eq-2.7} and \eqref{Eq-6.22} the respective factors are
\[
    S^{0.478}(S^{-0.49}+B^{-1})\lesssim S^{-0.002},\qquad
    \frac{S^{0.478}}P+\frac B{P^2}\lesssim_* S^{-0.048}.
\]
The cutoffs cost at most $C_*S^{0.478}$ per $v$ derivative.
By \eqref{Eq-6.16} and Lemma~\ref{Lem-6.3}, for some $1\leq |j|\leq S^\iota$,
\[
    |(t_1-r)\xi+jd'\kappa|\lesssim S^{0.523},\qquad
    |\Pi_\tau^\perp\xi|\lesssim_*\min\{p_1,S^{0.523}/H\}.
\]
Here $(t_1-r)|\xi|\gtrsim H/\ell_S\gg S^{0.523}$.
Since $\theta_\sigma(\sigma\kappa,v)=0$ and
$|\kappa\cdot\nabla_\xi\theta_\sigma|
=|\sigma\kappa\cdot\nabla\Omega(\xi)-\Omega(\kappa)|\gtrsim1$,
\[
    |\xi-\sigma\kappa|\lesssim_*|\theta_\sigma|+|\Pi_\tau^\perp\xi|
        \lesssim_* \min\{p_1,S^{0.523}/H\}.
\]
This gives the first line of \eqref{Eq-6.24a} with $m=-\sigma j$.
For the second, use $y+rl=d'(v+l)$ to write
\[
    x-\upsilon y+(t-\upsilon r)l
       =\nabla_\xi\Phi+(t_1-r-md')(v+l)+b(l-\sigma\nabla\Omega(\xi)).
\]

Take smooth cutoffs $\zeta_m$ to enlarged sets in \eqref{Eq-6.24a}.
Their supports are disjoint in $t_1$ since $|d'|\sim_*H$.
Each $t_1$ or $\xi$ derivative costs $C_*S^{-0.523}$ or $C_*p_1^{-1}$.
By \eqref{Eq-6.8a}, for $j\geq1$,
\begin{align*}
    |\nabla_v^j\zeta_m|^{1/j}
       &\lesssim_* (S/L)(S^{0.477}+p^{-1}+p_1^{-1})\lesssim_* S^{0.478},\\
    |D_{\mathbf{b}}^j\zeta_m|^{1/j}
       &\lesssim_* 1+HS^{-0.523}+H/(Lp)+H/(Lp_1)
           \lesssim_* D_1 S^{-0.476}\quad(r\sim L).
\end{align*}
Insert $1-\sum_m\zeta_m$ and repeat the integrations from Step~1.
The transverse gain is still $O_*(S^{-0.002})$.
At each stage we differentiate only the discarded term.
Hence no mixed derivatives of $\mathfrak{f}$ are needed.

For $\mathfrak{w}=S^{1/2}$ we may further restrict to $m\leq-2$. Indeed,
\[
    m>0\ \Longrightarrow\ r>\tau,\qquad
    m=-1\ \Longrightarrow\ |t_1-\tau|\lesssim_* S^{0.523}< S^{0.53}.
\]
In either case $a$ is independent of $\alpha_*$ and Lemma~\ref{Lem-6.3}
applies with $j=0$.

\medskip
\noindent\textit{Step 3. Volume in velocity space.}
Fix $r,t,x,m$. Let $\mathfrak{v}(y)$ be the volume of the velocities
$|v|\sim\ell_S$ satisfying \eqref{Eq-6.15} and
\begin{align}\tag{\ref*{Eq-6.24}b}\label{Eq-6.24b}
    |d'|\sim_* H,\qquad |x-\upsilon y+(t-\upsilon r)l|\lesssim_* P .
\end{align}
Put $d=t-\upsilon r$ and $\Lambda=(1+H|d|/(SP))^{-1}$.
By \eqref{Eq-6.24b} and $y+rl=d'(v+l)$,
\[
    |ty-rx|=|d(y+rl)-r(x-\upsilon y+dl)|\lesssim_* H|d|+SP=SP/\Lambda .
\]
At fixed $y$, $r\operatorname{diam}l\lesssim_* H$ and
$|d|\operatorname{diam}l\lesssim_*P$. Since $l$ is bounded and
$r+H\sim t_1\gtrsim_* S$,
\[
    (S/H+|d|/P)\operatorname{diam}l\lesssim_*1,\qquad
    \operatorname{diam}\kappa\lesssim\operatorname{diam}l\lesssim_*\Lambda H/S .
\]
As $\Omega(\kappa)-\kappa\cdot l\geq1/2$,
\[
    d'=-\frac{\kappa\cdot(y+rl)}{\Omega(\kappa)-\kappa\cdot l},\qquad
    v=\frac{y+rl}{d'}-l
    \quad\Longrightarrow\quad
    \operatorname{diam}d'\lesssim_*\Lambda H,\quad
    \operatorname{diam}v\lesssim_*\Lambda .
\]
Fix an admissible $(\kappa_0,v_0)$. Subtracting the resonance equations gives
\[
    |\kappa_0\cdot(v-v_0)|
      \leq|\Omega(\kappa)-\Omega(\kappa_0)|+|v|\,|\kappa-\kappa_0|
      \lesssim_*\Lambda H/S .
\]
Since $|\kappa_0|^{-1}\lesssim\ell_S$, the slab cuts out volume
$O_*(\Lambda^3 H/S)$ in this ball. Thus
\begin{align}\tag{\ref*{Eq-6.24}c}\label{Eq-6.24c}
    \|\mathfrak{v}\|_2\lesssim_* (Sp/\Lambda)^{3/2}\Lambda^3 H/S
       =(Sp)^{3/2}(H/S)\Lambda^{3/2}.
\end{align}

Suppose $\upsilon\leq-1$ and $Sp\leq H$. Let $\mathfrak{v}_h$ denote
the volume with the additional restriction
$|\Omega(\kappa)+\kappa\cdot v_{\mathrm{o}}|\lesssim_* h(1+|v_{\mathrm{o}}|)$, $h\geq p$.
Now $d\sim_* T$, $\Lambda\sim_* Sp/H$. Hence
\[
    \|\mathfrak{v}_h\|_\infty\lesssim_* p^3(S/H)^2,\qquad
    |y-rx/t|\lesssim_* H,\qquad |z-l|\lesssim_*p,\quad z=(\upsilon y-x)/d .
\]
The image in $z$ lies in a ball of radius $O_*(H/T)$.
This suffices if $h\gtrsim_* H/T$. Otherwise put $z=\nabla\Omega(\xi')$.
Then $|\xi'-\kappa|\lesssim_*p$ and $|v_{\mathrm{o}}|\gg1$. Thus
\[
    |\Omega(\xi')+\xi'\cdot v_{\mathrm{o}}|\lesssim_*h(1+|v_{\mathrm{o}}|),\qquad
    \frac{v_{\mathrm{o}}}{|v_{\mathrm{o}}|}\cdot(\nabla\Omega(\xi')+v_{\mathrm{o}})
       \gtrsim 1+|v_{\mathrm{o}}|.
\]
Slicing parallel to $v_{\mathrm{o}}$ gives
\begin{align}\tag{\ref*{Eq-6.24}d}\label{Eq-6.24d}
    |\operatorname{supp}\mathfrak{v}_h|\lesssim_* T^3(H/T)^2h,\qquad
    \|\mathfrak{v}_h\|_2\lesssim_* p^3 S^2\sqrt{Th}/H .
\end{align}

\medskip
\noindent\textit{Step 4. The first two weights.}
By \eqref{Eq-2.6}, \eqref{Eq-2.11} and \eqref{Eq-6.21}, for $0\leq j\leq4$,
\[
    \mu(v)|\nabla_\xi^j e^{-b\gamma/2}|
      \lesssim\ell_S^{3j}\mu(v)e^{-b\gamma/4}
      \lesssim_*\min(S^{-0.998},B^{-1})\lesssim_* S^{0.002}/T .
\]
For each $m$ the $t_1$ interval has length $O_*(S^{0.523})$.
The gain in $\xi$ is
\[
    \min(p_1^3,B^{-3/2})\lesssim_*(S/T)^{3/2}K,\qquad
    K=\min(p_1^3,B_0^{-3/2}).
\]
Use volume for $B\leq p_1^{-2}$ and Lemma~\ref{Lem-3.1} otherwise,
since then $p_1^{-1}\leq\sqrt B$. By \eqref{Eq-6.22} and
Cauchy--Schwarz in $y$, each $m$ contributes at most
\[
    C_*S^{0.523}\frac{S^{0.002}}T\left(\frac ST\right)^{3/2}
       HS^{-3/2}\mathfrak{w} K
       \int\|F_0(r)\|_2\|\mathfrak{v}\|_2\,d r .
\]
For $\mathfrak{w}\in\{S^{0.04},S^{0.502}/D_1\}$ use \eqref{Eq-6.24c}.
Integrating in $t$ before $r$ and using
\[
    \sqrt T+\int_{I_T}\Lambda^{3/2}\,d t
       \lesssim_* T\min\{1,Sp/H\},
\]
we obtain
\[
    \mathcal{Y}_T(\mathfrak{I}_\sigma)\lesssim_*
      \mathcal{E}(S/T)^{3/2} S^{0.526}H\mathfrak{w}
            \min\{H/S,p\}\,p^{3/2}K .
\]
For $D_1>H$, $B_0\geq S^{0.48}$ gives
$\mathfrak{w}\leq S^{0.04}\min(B_0,\sqrt S)/D_1$.
Use $K\leq p_1^3$, $K\leq p_1/B_0$ and
$p^{3/2}K\leq(p_1/S)^{3/2}$ in the three cases, respectively. Then
\begin{align*}
    H\mathfrak{w}\min\{H/S,p\}\,p^{3/2}K
       &\lesssim_* S^{0.04}
       \begin{cases}
           S p_0^{11/2}, & D_1=H,\\
           p_0^{7/2}, & D_1>H,\ p=p_0,\\
           S^{-2}\sqrt{HD_1}\,p_0^{3/2}, & p>p_0 .
       \end{cases}
\end{align*}
The first bound dominates since $Sp_0^2\geq1$ and
$\sqrt{HD_1}\lesssim_* S$. Hence
\[
    \mathcal{Y}_T(\mathfrak{I}_\sigma)
        \lesssim_* \mathcal{E}(S/T)^{3/2} S^{1.566}p_0^{11/2}
        =\mathcal{E}(S/T)^{3/2} S^{-1.041}.
\]

\medskip
\noindent\textit{Step 5. The weight $S^{1/2}$.}
Here $p=p_1=p_0$, $\upsilon\leq-1$ and $Sp\leq H$.
Let $x=x_{\mathrm{o}}+tv_{\mathrm{o}}$ and $W_0=1+|v_{\mathrm{o}}|$.
Split $|\Omega(\kappa)+\kappa\cdot v_{\mathrm{o}}|/W_0$ into dyadic
bands $h\geq h_0\sim_*p$, including zero in the lowest band.
Take $h_0$ large enough that $|\xi-\sigma\kappa|\leq h_0/10$
in \eqref{Eq-6.24a}. These bands are independent of $t$.
By Step~4 and \eqref{Eq-6.24d}, the contribution $F_h$ satisfies
\[
    \|F_h\|_\infty\lesssim_*\mathcal{E}(S/T)^{5/2}
       \frac{Hp^4}S\,\frac{p^3 S^2\sqrt{Th}}H
       =\mathcal{E}(S/T)^2 S^{-1.818}\sqrt h=:\mathcal{B}_h .
\]
Above the lowest band, \eqref{Eq-6.24a} gives
\[
    \omega=\sigma\Omega(\xi)+\xi\cdot v_{\mathrm{o}},\qquad
    |\omega|\gtrsim hW_0,\qquad
    |\nabla_\xi^j(hW_0/\omega)|\lesssim_j h^{-j}.
\]
Since $h\geq p$, the frequency bound is unchanged. Integrate once
in $t$ at fixed $r,y,v,t_1,\xi$. The cutoff in $b$ vanishes at zero.
By \eqref{Eq-2.7} a derivative of $\alpha_B$ or the damping costs
$C_*/B$, leaving half the damping. A derivative of $\zeta_m$ costs
$C_*W_0/P$. Since $B^{-1}+P^{-1}\lesssim_* p$, including the endpoints gives
\[
    \mathcal{I}_{I_T}(F_h)\lesssim_* \mathcal{B}_h
         \frac{1+T/B+TW_0/P}{hW_0}\lesssim_* T\mathcal{B}_h\,p/h .
\]
On the lowest band the last bound follows by absolute integration. Thus
\[
    \operatorname{Var}_{I_T}(F_h)^2
       \leq\mathcal{I}_{I_T}(F_h)\|F_h\|_1
       \lesssim_* (T\mathcal{B}_h)^2 p/h .
\]
As $\sqrt{T}\mathcal{B}_h\lesssim_* T\mathcal{B}_h\sqrt{p/h}$, summing
in $h$ gives $\mathcal{Y}_T(\mathfrak{I}_\sigma)\lesssim_* \mathcal{E}(S/T)S^{-1.055}$.

Combining Steps~1, 4 and 5,
\[
    \mathcal{Y}_T(\mathfrak{I}_\sigma)
       \lesssim_* \mathcal{E} T^{-1}(T^{-0.005}+S^{-0.041}).
\]
Since $S>T^{0.03}$ and $0.03\cdot0.041>4\eta_0$, this proves
\eqref{Eq-6.24} even after summation.
\end{proof}

\section{The resonant field and global existence}\label{Sec-7}

By \eqref{Eq-5.22}, to complete the proof of Proposition~\ref{Prop-2.3}
it suffices to show that
\begin{align}\label{Eq-7.1}
    \mathcal{Y}_T\big(\mathcal{K}(\Phi-\Phi_Z,\Psi_Z)\big)
       +\mathcal{Y}_T\big(\mathcal{K}(\Phi_Z,\Psi)\big)
       \lesssim M^2T^{-1-4\eta_0}
\end{align}
uniformly in $U,S,A,B$ satisfying \eqref{Eq-5.20}--\eqref{Eq-5.21}.
We keep the velocity cutoff of Lemma~\ref{Lem-5.4}, suppress
$\sigma$ in $\mathcal{K}$ and set $D=A+B$, $\zeta=10^{-8}$.

For the first term we integrate backwards from $s$ to $u$.
For the second we integrate forwards to $s$ from $u$ or an intermediate
time $r$. See Propositions~\ref{Prop-7.1} and~\ref{Prop-7.5}, respectively.

\subsection{The earlier wave and the change of force}\label{Subsec-7.1}

Set $R=E-Z$ and $g_Z=\mathcal{U}_Z*(\mu\Psi_Z)$. Then
\[
    \mathcal{U}_E*(\mu\Psi_Z)-g_Z
        =-\mathcal{U}_E*(R\cdot\nabla_v g_Z).
\]
For the shift put $p_\lambda=p_Z+\lambda(p-p_Z)$, $0\leq\lambda\leq1$.
By \eqref{Eq-3.38}, $W-Z$ decays faster away from the origin.
For $U\geq S/64$ split
\begin{equation}\label{Eq-7.2}
    R_c=\varphi(x/S^{1-\eta_0})(W-Z),\qquad R_e=R-R_c.
\end{equation}
In $p_{R_c}$ apply the cutoff to each sign before $L_\nu^1$.
For fixed $m\geq1$ write
\[
    \|P\|_{I,m}=\sum_{|j|\leq m}
       \Big\|\sup_v|\partial_v^jP|\Big\|_{L^2_{s,x}(I)},
\]
with $v$ on the enlarged velocity support.
For $S^{0.999}/64\leq L\leq2S$ we may take the sizes in
Section~\ref{Subsec-5.4} to satisfy
\begin{align}
    \|p-p_Z\|_{I_L,m}+\mathsf{d}_R(I_L)&\lesssim_* ML^{-0.269}, \nonumber\\
    |R_e|_L+\|p-p_Z-p_{R_c}\|_{I_L,m}&\lesssim_* MS^{-0.499}, \tag{\ref*{Eq-7.2}a}\label{Eq-7.2a}\\
    \mathsf{d}_{R_e}(I_L)&\lesssim_* MS^{-0.497}. \nonumber
\end{align}
Use the $E$ flow for $\mathsf{d}_R$ and the $Z$ flow for $\mathsf{d}_{R_e}$.
The last two bounds require $U\geq S/64$ and $L\sim S$.
All three hold in square sum over intervals of bounded overlap.
For $U\geq S/64$, $U/2\leq r\leq2S$, $|v|\leq C\ell_T$ and every $m$,
\begin{align}\tag{\ref*{Eq-7.2}b}\label{Eq-7.2b}
    \big(|R_c(r,y)|+|p_{R_c}(r,y,v)|\big)|\nabla_v g_Z(r,y,v)|
        \lesssim_m M^2(S+|y|)^{-m}.
\end{align}

Indeed, by \eqref{Eq-3.38},
\begin{align*}
    R&=E^{\mathrm{reg}}+Y+W-Z,\qquad p-p_Z=p_Y+p_{W-Z},\\
    |W-Z|_L&\lesssim ML^{-0.27},\qquad
    |W-Z-R_c|_L\lesssim MS^{-0.512}\quad(L\sim S).
\end{align*}
Use \eqref{Eq-4.14}, \eqref{Eq-4.16}, Section~\ref{Subsec-2.3}
and velocity Sobolev embedding for the shifts and $|R_e|_L$.
For the sizes use \eqref{Eq-3.48} for $E^{\mathrm{reg}}$ and
\eqref{Eq-3.49} for each sign of $Y,W-Z,W-Z-R_c$. The cutoff terms satisfy
\begin{align*}
    \sum_K\alpha_K' Z_{\nu,K}
        &=\sum_K\alpha_K'(Z_{\nu,K}-W_\nu),\\
    \big|[\lambda_\nu(D_x),\varphi(x/S^{1-\eta_0})](W_\nu-Z_\nu)\big|_L
        &\lesssim S^{-1+\eta_0}|W_\nu-Z_\nu|_L.
\end{align*}
By \eqref{Eq-3.34}, \eqref{Eq-3.38} and \eqref{Eq-4.14}
the sources are $O_*(ML^{-1+\delta})$ in $L^2_{s,x}$.
This gives \eqref{Eq-7.2a} since $b_*^{3/2}\leq b_*$.
Use Minkowski's inequality for the square sum.

For \eqref{Eq-7.2b} the kernel of $L_\nu^1$ reduces us to
$|y|\leq4S^{1-\eta_0}$. Along the $Z$ trajectory from $(y,v)$ at $r$,
\eqref{Eq-3.15} gives, for $u\sim U\sim S$, $u\leq r$,
\[
    x_u=y+(u-r)v+O(M),\qquad v_u=v+O(M/S),\qquad x_u\cdot v_u/u\leq o(1).
\]
On $\operatorname{supp}\widetilde\chi_\nu(\xi,v_u)$,
\[
    \nu\xi\cdot v_u\leq-3/4,\qquad
    \nu\nabla\Omega(\xi)\cdot v_u\leq-3/2,\qquad
    |x_u+\nu u\nabla\Omega(\xi)|\gtrsim S/\ell_T .
\]
Thus each integration by parts in $\xi$ gains $O_*(S^{-0.485})$
by Proposition~\ref{Prop-3.7}. This absorbs the cost of velocity
differentiation in \eqref{Eq-3.16}.

\bookmark[level=3,dest=theorem.7.1]{Proposition 7.1. Interaction with the earlier wave}
\begin{proposition}[Interaction with the earlier wave]\label{Prop-7.1}
For $F\in\{\Phi_{\mathrm{reg}},\Phi_{W-Z}\}$,
\begin{equation*}\tag{\ref*{Eq-7.2}c}\label{Eq-7.2c}
    \mathcal{Y}_T\big(\mathcal{K}(F,\Psi_Z)\big)
          \lesssim M^2T^{-1-4\eta_0}.
\end{equation*}
If $U\geq S/64$, then
\[
    \mathcal{Y}_T\big(\mathcal{K}(\Phi_Z,\Psi_Z;Z,p)
          -\mathcal{K}(\Phi_Z,\Psi_Z;Z,p_Z)\big)
          \lesssim M^2T^{-1-4\eta_0}.
\]
\end{proposition}
\begin{proof}
\noindent\textit{Step 1. The force and the velocity shift.}
In \eqref{Eq-5.17} take $\bar s$ at the right endpoint of the later
interval. Then $N\mu(v_*)\sim1$. The change of force contributes
\[
    -R(r,x_r)\cdot N\nabla_v g_Z(r,x_r,v_r),\qquad r\in I_L,\quad r\geq U/2.
\]
By \eqref{Eq-6.3} and \eqref{Eq-3.29},
\[
    \|N\nabla_v g_Z(r,x_r,v_r)\|_{V^2_r}\lesssim_* ML/U.
\]
By \eqref{Eq-3.48}, \eqref{Eq-5.9}, \eqref{Eq-5.10} and \eqref{Eq-7.2a},
\[
    \mathsf{d}_{\mathfrak{f}}\mathsf{d}_{\mathfrak{g}}
        \lesssim_* M^3S^{-1/2}L^{-0.269}L/U\lesssim_* M^3S^{-0.766}.
\]
For $B\geq T/16$, \eqref{Eq-5.16} and \eqref{Eq-5.20} give
\[
    C_*M^3 T^{\eta_0} S^{0.234}(T^{-3/2}+T^{-1}/S).
\]
For $B<T/16$, $S\gtrsim T^{1-\eta_0/2}$ and $U\gtrsim T^{0.998}$.
The velocity changes by $O_*(1/U)$. Thus \eqref{Eq-2.11} and
Proposition~\ref{Prop-3.7} give on $\operatorname{supp}\Psi_Z$
\[
    N\gtrsim U^{1-\zeta}\gtrsim T^{0.997},\qquad
    m_B/\sqrt B\leq N^{-1/2},\qquad m_B/D\leq N^{-1}.
\]
By \eqref{Eq-5.16}, as in \eqref{Eq-5.22h}, the bound is
\[
    C_*M^3 T^{0.004} S^{-0.766}
       \left(\frac{\sqrt T\,m_B}{D}+\frac{m_B}{\sqrt B}\right)
       \lesssim_* M^3 T^{-1.25}.
\]

For the shift differentiate $v'=w+p_\lambda(s,y,v')$ at fixed $w$.
By \eqref{Eq-5.4},
\[
    \partial_\lambda v'=(\mathrm{Id}-\partial_v p_\lambda)^{-1}
        (p-p_Z)(s,y,v'),\qquad |(\mathrm{Id}-\partial_v p_\lambda)^{-1}|\lesssim1.
\]
In $\partial_\lambda v'\cdot\nabla_v g_Z$ we may subtract $p_{R_c}$
from $p-p_Z$ by \eqref{Eq-7.2b}, since $S>T^{0.03}$.

\medskip
\noindent\textit{Step 2. Short flights.}
Remove $a^jm(\xi,w)$ as in Section~\ref{Subsec-5.2}.
The two remaining integrands have the form $\mathfrak{F}\mu(w)\mathfrak{b}$, with
\begin{align}\tag{\ref*{Eq-7.2}d}\label{Eq-7.2d}
    \mathfrak{b}=\frac{g_Z(s,y,v')-g_Z^0(s,y,w)}{\mu(w)}
        \quad\text{or}\quad
    \mathfrak{b}=\frac{P\cdot\nabla_v g_Z(s,y,v')}{\mu(w)}.
\end{align}
In the first case $v'=\mathcal{V}(s,y,w)$ and $\mathfrak{F}$ is a coefficient
of $F$. In the second $\mathfrak{F}$ is a component of
$(p-p_Z-p_{R_c})(s,y,v')$, and $P$ contains the inverse matrix and
the coefficient of $\Phi_Z$. By \eqref{Eq-3.39}, \eqref{Eq-5.4},
Lemma~\ref{Lem-5.1} and \eqref{Eq-7.2a},
\[
    |\partial_w^i(P,v'-w)|\lesssim_* MS^{-3/2},\qquad
    \|\mathfrak{F}\|_{I_S,m}\lesssim_* MS^{-0.499}.
\]
Put $\Gamma=y-sw$. By the earlier cutoff, \eqref{Eq-3.16} and
Proposition~\ref{Prop-3.7}, up to rapid errors we may assume
\[
    |w|\sim\ell_U,\qquad \mu(w)\lesssim S^{-0.998},\qquad
    |\Gamma+uw|\leq c_*u\quad\text{for some }u\in[U/2,2U].
\]
Indeed, the displacement is $O_*(1)$ and the exterior terms decay rapidly.
Smoothing the last cutoff in $(\Gamma,Sw)$ at scale $cU$ costs
$O_*(S/U)$ per $w$ derivative. In particular $|y|\lesssim_* S$.

Apply Lemma~\ref{Lem-6.1} to the difference in \eqref{Eq-7.2d}.
By \eqref{Eq-6.3} the other term is $O_*(M^2 S^{-3/2}S/U)$.
Thus, by Cauchy--Schwarz in $s$,
\begin{align}\tag{\ref*{Eq-7.2}e}\label{Eq-7.2e}
    |\mathfrak{b}|\lesssim_* M^2 U^{-1.48},\qquad
    \int\Big\|\sup_w|\partial_w^i\mathfrak{F}(s)|\Big\|_2\,d s
        \lesssim_* M S^{0.001},
\end{align}
where we differentiate $\mathfrak{F}$ before inserting the cutoffs.

For $A\leq S^{0.62}$ take $r=s$, $D_0=H=A$ and
$F_0=M^2 U^{-1.48}A\sup_w|\mathfrak{F}(s,y,w)|$.
Since $U\gtrsim S^{0.999}$, Lemma~\ref{Lem-6.4} gives
\[
    \mathcal{Y}_T(\mathfrak{I}_\sigma)
      \lesssim_* M^3(S/T)S^{-0.498+0.001} A^{3/2}U^{-1.48}
      \lesssim_* M^3(S/T)S^{-1.045}.
\]

\medskip
\noindent\textit{Step 3. Long flights.}
For $A>S^{0.62}$ take $(r,v,L)=(s,w,U)$ in Section~\ref{Subsec-6.3}.
Then $\tau\sim U$ and $\phi_s$ is independent of $w$ at fixed $s,y$.
By Proposition~\ref{Prop-6.2} each velocity derivative of the amplitude
costs $O_*(S U^{-0.48})=O_*(S^{0.521})$.
For $\nabla_v g_Z$ with $s\sim U$ apply $U\nabla_{Q_{\mathrm{in}}}$
at fixed line before setting $(P_{\mathrm{in}},Q_{\mathrm{in}})=(0,U(v'-w))$.
For $s\gg U$ propagate freely first. Thus \eqref{Eq-6.16} holds with
\[
    F_0=M\sum_{i\leq i_0}\sup_w|\partial_w^i\mathfrak{F}(s,y,w)|,\qquad
    \int\|F_0(s)\|_2\,d s\lesssim_* M^2 S^{0.001}
\]
for $i_0$ large. The multipliers, $a^j$ and $\mu(w)^{-1}$ cost at
most a fixed power of $S$.

Lemma~\ref{Lem-6.3} reduces the integral to
\[
    AS^{-2\iota}\leq s-\tau\leq AS^{2\iota},\qquad A\lesssim_* S.
\]
Indeed, if $\tau>s$ in \eqref{Eq-6.18}, then $\tau-u\geq\tau-s>U^{0.5205}$.
Only the zero mode remains by Proposition~\ref{Prop-6.2},
and $a|\xi|\gg S^{0.523}$ excludes it.

After differentiation split the earlier integral smoothly into
\[
    s-u\leq2S^{3\iota}A\quad(D_1=A),\qquad
    s-u\sim D_1\quad(D_1\geq S^{3\iota}A).
\]
With $H=A$ and $\mathfrak{w}$ as in Lemma~\ref{Lem-6.5}, each piece satisfies
\begin{align}\tag{\ref*{Eq-7.2}f}\label{Eq-7.2f}
    |\mathfrak{b}_i|\lesssim_* M S^{-3/2}\mathfrak{w} .
\end{align}
On the far intervals,
\[
    s-\tau=o(D_1),\qquad \tau-u\sim D_1\lesssim U,\qquad s\sim U.
\]
The cutoff vanishes near $s$ with derivatives $O_*(D_1^{-k})$ of order $k$.
By \eqref{Eq-6.5} each term in the difference is $O_*(M/(S D_1))$
and the derivative term is $O_*(M^2 S^{-3/2}/D_1)$.
For the near interval subtract these contributions from \eqref{Eq-7.2e}.
Use $U^{-1.48}\lesssim S^{-3/2+0.04}$ and $D_1\gtrsim S^{0.62}$
on each far interval.

The cutoffs preserve \eqref{Eq-6.16} by Proposition~\ref{Prop-6.2}.
Since $|\partial_{t_1}^k(a^j\alpha_A(a))|\lesssim_k A^{j-k}$,
\eqref{Eq-7.2f} gives \eqref{Eq-6.22}.
For $D_1\leq S^{0.998}$ we have $s\sim U$, $h=CS^{3\iota}D_1\leq U$ and
\[
    D_{\mathbf{b}}\phi_*=D_{\mathbf{b}}\phi_s=0,\qquad
    1+hU^{-0.48}\lesssim_* D_1S^{-0.479}.
\]
By \eqref{Eq-6.8a} the cutoff in \eqref{Eq-6.18} costs $O_*(1)$
per transverse derivative. Thus \eqref{Eq-6.10} gives \eqref{Eq-6.23}
also for the initial velocity derivative. Sum \eqref{Eq-6.24} in $D_1$
with $\mathcal{E}=M^2$.
\end{proof}

Since $\Phi-\Phi_Z=\Phi_{\mathrm{reg}}+\Phi_{W-Z}$, \eqref{Eq-7.2c}
gives the first bound in \eqref{Eq-7.1}.

In the second integral replace $(E,p)$ by $(Z,p_Z)$.
Set $\Psi'=\Psi-\mathbf1_{\{U<S/64\}}\Psi_Z$.
For $U\geq S/64$ let $\mathcal{L}(R_e)$ denote \eqref{Eq-5.7}
with $\Phi_Z$ at $s$ and the bracket replaced by
\begin{equation}\label{Eq-7.3}
    -\int_0^s\mathcal{U}_Z(s,r)(R_e(r)\cdot\nabla_v)g_Z(r)\,d r
    \qquad\text{at }(y,\mathcal{V}_Z(s,y,w)).
\end{equation}
For $U<S/64$ set $\mathcal{L}(R_e)=0$.
To estimate the error we first bound the integrals on either side of $r$.

Divide $[S/2,2S]\cap[0,t_*]$ and $I_T$ into intervals $I,J$ of
length $D/32$, shortening the last ones. On pairs meeting the time
support, $1+t-s\sim D$. Along a characteristic of $E$, $Z$ or
free transport, set
\[
    s_0=\inf I,\quad (x_*,v_*)=(x_{s_0},v_{s_0}),\quad
    \mu_*=\mu(v_*).
\]
Then $|v_*|\leq C\ell_T$ on the velocity support. Use the classes of
Section~\ref{Subsec-5.4} with $\omega_0=C_\iota T^\iota S^{-0.999}$
and $|J'|\lesssim B/\omega$. For $j=0,1$ write the point and line
bounds for the factor $a^j$ as a pair,
\begin{equation*}\tag{\ref*{Eq-7.3}a}\label{Eq-7.3a}
    \begin{aligned}
        \|\cdot\|_{\mathrm{obs}}&=(|\cdot|,\operatorname{Var}_{J'}),\qquad
              \mathfrak{m}=\min(S^{-1+2\eta_0},B^{-1}),\\
        P_j&=\mathfrak{m} A^j\left(B^{-1},\frac{1+\sqrt B/S}{\sqrt B\,\omega}\right).
    \end{aligned}
\end{equation*}
Take $t_c=t$ at a point and $t_c\in J'$ on a line.

Let $\mathfrak{t}_s^\lambda(t,x,v)$ be the $b,\xi$ integral in
\eqref{Eq-5.7} for $\Phi_Z$ at $x_{\mathrm{o}}+tv_{\mathrm{o}}$, with
$y=x$, $w=v-p_\lambda(s,x,v)$. Include the cutoffs and
$\det(\mathrm{Id}-\partial_v p_\lambda)$. Fix the power $a^j$ and
write $\mathfrak{t}_s=\mathfrak{t}_s^0$.
For $r\in I_L\cap[U/2,\sup I]$ and $i=0,1$ put
\begin{align}
    \mathcal{F}_i(r)&=\mu_*\int_{I\cap[r,\infty)}
      \partial_v^i(\mathfrak{t}_s\circ\mathcal{X}_Z(s,r))(x_r,v_r)\,d s, \nonumber\\
    \mathcal{G}_i(r)&=\mu_*^{-1}\partial_v^i g_Z(r,x_r,v_r). \tag{\ref*{Eq-7.3}b}\label{Eq-7.3b}
\end{align}
Differentiate before evaluation at $(x_r,v_r)$.
For $\mathcal{F}_0$ on a free path we also allow free transport with zero shift.
Take $V^2_r$ on $I_L\cap[U/2,\sup I]$, measuring increments of
$\mathcal{F}_i$ in $\|\cdot\|_{\mathrm{obs}}$.
For $H\sim D+(s_0-r)_+$ put $h_H=\min(1,\omega,B/H)$,
omitting $\omega$ at a point.

\bookmark[level=3,dest=theorem.7.2]{Lemma 7.2. Endpoint estimates}
\begin{lemma}[Endpoint estimates]\label{Lem-7.2}
For $i,j\in\{0,1\}$,
\begin{align}
    \|\mathcal{G}_i\|_{V^2_r}&\lesssim_* ML^i/U, \nonumber\\
    \|\mathcal{F}_i\|_{V^2_r}&\lesssim_* MT^{10\eta_0}S^{i-1+0.003}P_j . \tag{\ref*{Eq-7.3}c}\label{Eq-7.3c}
\end{align}
On the $Z$ flow, inserting $\chi((s-r)/S^{0.62})$ in \eqref{Eq-7.3b}
gains a factor $S^{-0.19}$ for $\mathcal{F}_1$ if $A\leq S^{0.62}$.

In estimating $\mathcal{F}_i$ we may restrict the labels to
\begin{equation*}\tag{\ref*{Eq-7.3}d}\label{Eq-7.3d}
    \begin{aligned}
        &\mu_*\lesssim S^{-1+2\eta_0},\qquad |x_*|\lesssim_* S,\\
        &|x_*+(t_c-s_0)v_*-x_{\mathrm{o}}-t_cv_{\mathrm{o}}|
            \lesssim_* BT^{\eta_0}S^{0.001}.
    \end{aligned}
\end{equation*}
On this set the factor in \eqref{Eq-3.48} satisfies
\begin{equation*}\tag{\ref*{Eq-7.3}e}\label{Eq-7.3e}
    b_*\lesssim_* T^{\eta_0}S^{0.001}h_H.
\end{equation*}
On the $E$ flow the same restriction applies to
$\mu_*\partial_\lambda\mathfrak{t}_s^\lambda$, and for $0\leq\lambda\leq1$,
\begin{align}\tag{\ref*{Eq-7.3}f}\label{Eq-7.3f}
    \left\|\int_I\mu_*
        \|\partial_\lambda\mathfrak{t}_s^\lambda(t,x_s,v_s)\|_{\mathrm{obs}}\,d s
    \right\|_{L^2_{x_*,v_*}}
        \lesssim_* MT^{4\eta_0} S^{0.002}P_j h_D\,\|p-p_Z\|_{I,m}.
\end{align}
In both cases the error is $O_k(MT^{-k}\langle x_*\rangle^{-4})$
for every $k$, even after summing the absolute time integrals over $J'$.
\end{lemma}
\begin{proof}
\noindent\textit{Step 1. Localization.}
For $\mathcal{G}_i$ use \eqref{Eq-6.3} and $\mu(v_r)\sim\mu_*$.
Let $z'_r=(X_{s_0},SV_{s_0})$ label the $Z$ trajectory through $(x_r,v_r)$.
By \eqref{Eq-3.17},
\[
    [z']_{2,I_L}\lesssim_* Mb',\qquad
    \|\partial_v z'\|_{V^2(I_L)}\lesssim_* L(b')^2,\qquad b'=\max(1,S/L).
\]
At fixed $z'$ let $w_s=V_s-p_Z(s,X_s,V_s)$. By \eqref{Eq-3.15}
and \eqref{Eq-5.4}, for $1\leq d\leq5$,
\begin{align*}
    \|\partial_{z'}^d(X,Sw,\det(\mathrm{Id}-\partial_v p_Z))\|_{V^2(I)}
        &\lesssim_* 1,\\
    \|(1,\partial_{z'}^d)(w-V)\|_{V^2(I)}&\lesssim_* M/S .
\end{align*}
On the support of $\Phi_Z$, $|w_s-v_*|\lesssim_*1/U$.
The first two restrictions in \eqref{Eq-7.3d} follow up to rapid errors
from \eqref{Eq-2.11} and Proposition~\ref{Prop-3.7}. For $t\in J'$,
\begin{align*}
   &|X_s+(t-s)w_s-x_*-(t_c-s_0)v_*-(t-t_c)v_{\mathrm{o}}|\\
   &\qquad\lesssim_* (S+D)S^{-0.999}+B\lesssim BT^{\eta_0}S^{0.001}
\end{align*}
by \eqref{Eq-5.20}. Outside a $T^{2\iota}$ enlargement of
\eqref{Eq-7.3d}, each integration by parts in $\xi$ gains $T^{-\iota}$
since the remaining phase and damping derivatives cost $O_*(B)$.
This persists at $s=r$ and after differentiation in $r$, as
\[
    \partial_r\mathcal{X}_Z(s,r)
       =-\nabla_{x,v}\mathcal{X}_Z(s,r)(v,Z(r,x))
\]
has polynomial growth. Use the exterior decay of $Z$ for
$\langle x_*\rangle^{-4}$ and disjointness of the $J'$ in each class.

Since $1+|t_c-r|\sim H$ and $|v_r-v_*|\lesssim_*1/U\ll\omega_0$,
the same extrapolation from $(x_r,v_r)$ gives \eqref{Eq-7.3e}
by \eqref{Eq-3.44}. For bounded $H$ omit the spatial restriction.

\medskip
\noindent\textit{Step 2. The integral in $s$.}
Insert $\chi(|w|^2-|v_*|^2)$, equal to one on the paths.
By \eqref{Eq-2.11}, $\mu_*e^{-b\gamma/2}\lesssim_*\mathfrak{m}$
on the output support. As in Proposition~\ref{Prop-5.3},
apply Lemma~\ref{Lem-5.2} with
\[
    y_s=X_s-(s-s_0)w_s,\qquad D_{\mathrm{o}}=D,\qquad
    \Lambda=\Lambda'=C(S+A).
\]
For $d\leq5$ derivatives in $z'$, $P'\lesssim_*1+A/S$ and the
chain rule give a total cost $O_*((1+A/S)^{d+1})=O_*(T^{3\eta_0})$.
On the outer annuli $\Delta=\max(D^{-1},\omega)$ satisfies
$\Lambda'\Delta\gtrsim1$. On the central ball integrate absolutely
in $t$, using
\[
    D\omega_0/\sqrt B\lesssim_* T^{\eta_0}S^{0.001}(1+\sqrt B/S).
\]
Thus the kernel with $\mu_*$ and its first five $z'$ derivatives
are bounded in $V^2(I)$ by $C_*T^{7\eta_0}S^{0.001}P_j$
in the observation norm.

Expand the wave coefficient in spatial translates. By \eqref{Eq-3.39}
each primitive has variation $O_*(M/S)$. For $z'=(y,Sw)$ set
\[
    \widetilde{\mathcal{F}}_0(r,z')
       =\mu_*\int_{I\cap[r,\infty)}
          \mathfrak{t}_s(t,\mathcal{X}_Z(s,s_0)(y,w))\,d s,\qquad
    \mathcal{F}_0(r)=\widetilde{\mathcal{F}}_0(r,z'_r).
\]
Keeping $\mu_*$ fixed, apply \eqref{Eq-3.1} with mesh $T^{-20}$
in the observation norm to obtain
\[
    \max_{d\leq5}\|\partial_{z'}^d\widetilde{\mathcal{F}}_0(\cdot,z')\|_{V^2(I_L)}
        \lesssim_* MS^{-1}T^{7\eta_0}S^{0.001}P_j .
\]
By \eqref{Eq-3.2}, evaluation at $z'_r$ and one velocity derivative
cost, respectively,
\[
    b'\lesssim S^{0.001},\qquad
    L(b')^3\lesssim S^{1.002},
\]
since $L\gtrsim S^{0.999}$. This proves \eqref{Eq-7.3c}, including
free transport with zero shift.

\medskip
\noindent\textit{Step 3. Short intervals.}
Let $A\leq H_0=S^{0.62}$. Divide the $r$ interval into pieces of length
$H_0$ and enlarge each by $2H_0$ for $s$. Expand a smooth extension
of $\chi((s-r)/H_0)$ on each rectangle in a Fourier series.
The coefficients are summable with both variation factors.

On the $Z$ flow the data $(x,H_0v)$ at a fixed time in each piece
are independent of $r$. By \eqref{Eq-3.15} the derivative matrix and
its inverse are bounded in $V^2$. Repeat Step~2 with this time as $s_0$,
the same velocity classes, $\Lambda=CH_0$ and $\Lambda'=C'S$.
A derivative costs $H_0$. At most two increments cross the endpoints
of each piece. Summing squares replaces $S$ by
\[
    H_0(S/H_0)^{1/2}=S^{1-0.19}.
\]

\medskip
\noindent\textit{Step 4. The shift.}
At fixed $s$,
\[
    \partial_\lambda w=-(p-p_Z),\qquad
    |\partial_\lambda\det(\mathrm{Id}-\partial_v p_\lambda)|
       \lesssim |\partial_v(p-p_Z)|.
\]
Since $|w-v_s|\lesssim_* MS^{-3/2}$, \eqref{Eq-7.3d} still holds.
A $w$ derivative costs $O_*(A)$ on the kernel by Lemma~\ref{Lem-5.2}
with $s_0=s$, $\Lambda=A$, $\Lambda'=C(S+A)$.
The wave coefficient and its derivative are $O_*(MS^{-3/2})$
by \eqref{Eq-3.39}. By \eqref{Eq-7.3e} the square root of the velocity
volume at fixed $x_s$ is at most $C_*T^{\eta_0}S^{0.001}h_D$.
Preservation of volume and Cauchy--Schwarz in $s$ bound
the left-hand side of \eqref{Eq-7.3f} by
\[
    C_*P_j T^{\eta_0}S^{0.001}AM S^{-3/2}
    \sqrt S\,T^{\eta_0}S^{0.001}h_D\,\|p-p_Z\|_{I,m}.
\]
Now use \eqref{Eq-5.20}.
\end{proof}

To sum \eqref{Eq-7.3e}, partition $r\leq\sup I$ into
\begin{align}\tag{\ref*{Eq-7.3}g}\label{Eq-7.3g}
    [s_0-2D,\sup I]\quad(H=D),\qquad
    [s_0-2H,s_0-H)\quad(H=2D,4D,\ldots).
\end{align}
For fixed $H$ the overlap as $I$ varies is $O(H/D)$.

\bookmark[level=3,dest=theorem.7.3]{Lemma 7.3. Change of force}
\begin{lemma}[Change of force]\label{Lem-7.3}
For either sign $\sigma$,
\begin{align}\label{Eq-7.4}
    \mathcal{Y}_T\big(\mathcal{K}(\Phi_Z,\Psi)
       -\mathcal{K}(\Phi_Z,\Psi';Z,p_Z)-\mathcal{L}(R_e)\big)
        \lesssim M^2T^{-1-4\eta_0}.
\end{align}
\end{lemma}
\begin{proof}
\noindent\textit{Step 1. The transport identities.}
For $U<S/64$, $|w|\gtrsim\ell_S$ on $\operatorname{supp}\Phi_Z$
by \eqref{Eq-2.11} and Proposition~\ref{Prop-3.7}.
The displacement on both paths is $(s-u)w+O_*(1)$ by \eqref{Eq-3.18}
and \eqref{Eq-5.4}. Thus one wave lies outside its cone.
By \eqref{Eq-3.39} we may replace $\Psi$ by $\Psi'$ up to rapid errors.
The free terms cancel.

Let $D_r=R(r)\cdot\nabla_v$. Differentiation in $r$ gives
\begin{align}
    \mathcal{U}_E(s,u)-\mathcal{U}_Z(s,u)
        &=-\int_u^s\mathcal{U}_Z(s,r)D_r\mathcal{U}_E(r,u)\,d r \nonumber\\
        &=-\int_u^s\mathcal{U}_E(s,r)D_r\mathcal{U}_Z(r,u)\,d r . \tag{\ref*{Eq-7.4}a}\label{Eq-7.4a}
\end{align}
Put
\[
    \widetilde g_Z=\mathbf1_{\{U\geq S/64\}}g_Z,\qquad
    \mu G(r)=\mu(\Psi_{\mathrm{reg}}+\Psi_{W-Z})(r)-D_r\widetilde g_Z(r).
\]
Apply $\alpha_U$ to the coefficients and the source of $g_Z$ only.
Using the second identity in \eqref{Eq-7.4a} and then the first gives
\begin{align*}
    \mathcal{U}_E*(\mu\Psi')&=\widetilde g_Z+\mathcal{U}_E*(\mu G),\\
    [(\mathcal{U}_E-\mathcal{U}_Z)*(\mu\Psi')](s)
        &=-\int_0^s\mathcal{U}_Z(s,r)D_r
            \big[\widetilde g_Z+\mathcal{U}_E*(\mu G)\big](r)\,d r .
\end{align*}

\medskip
\noindent\textit{Step 2. The velocity derivative.}
Proposition~\ref{Prop-7.1} controls the change of shift for $\widetilde g_Z$.
At fixed $p_Z$ keep $D_r$ on $\widetilde g_Z$. Replacing $R$ by $R_e$
gives \eqref{Eq-7.3} up to rapid errors by \eqref{Eq-7.2b}.

For $G$ use the $E$ flow in \eqref{Eq-7.3b}, keeping
$\mathcal{X}_Z(s,r)$ in $\mathcal{F}_1$. Put
\[
    g_u^*=\frac{\mu(v_u)}{\mu_*}(\Psi_{\mathrm{reg}}+\Psi_{W-Z})(u,x_u,v_u)
        -\mathbf1_{\{U\geq S/64\}}R(u,x_u)\cdot\mathcal{G}_1(u).
\]
Suppress integration in $(x_*,v_*)$. Changing from $w$ to $v$
at $s$ gives for the shift
\begin{align}\tag{\ref*{Eq-7.4}b}\label{Eq-7.4b}
    \int_0^1\int_I\mu_*\partial_\lambda\mathfrak{t}_s^\lambda(t,x_s,v_s)
        \int_{u\leq s}g_u^*\,d u\,d s\,d\lambda.
\end{align}
For the force, integration by parts in $v$ at $r$ gives
\begin{align}\tag{\ref*{Eq-7.4}c}\label{Eq-7.4c}
    \int R(r,x_r)\cdot\mathcal{F}_1(r)\int_{u\leq r}g_u^*\,d u\,d r.
\end{align}
Here $\nabla_vR=0$. Integrate by parts before restricting the labels
or inserting $\mu_*^{\pm1}$. Energy and preservation of volume allow
removal of spatial truncations. No derivative falls on $G$.

\medskip
\noindent\textit{Step 3. Summation.}
Use \eqref{Eq-7.3g} at both times, with $D\leq H\leq H'\lesssim S+D$.
Keep the time order and take $H=D$ in \eqref{Eq-7.4b}.
By \eqref{Eq-3.11}, \eqref{Eq-3.29} and \eqref{Eq-7.3c},
\[
    \|\mu(v_u)/\mu_*\|_{V^2_u}\lesssim_*1,\qquad
    \|\mathcal{G}_1\|_{V^2(I_L)}\lesssim_*M
        \quad(U\geq S/64,\ U/2\leq L\leq 2S).
\]
By \eqref{Eq-5.9}--\eqref{Eq-5.10} and \eqref{Eq-7.2a} the sizes
in \eqref{Eq-3.48} before restriction are bounded at scale $L$ by
\[
    C_*M
    \begin{cases}
        L^{-1/2} &\text{for }\Psi_{\mathrm{reg}},\\
        L^{-0.512} &\text{for }\Psi_{W-Z},\\
        L^{-0.269} &\text{for }R .
    \end{cases}
\]
Also $\|p-p_Z\|_{I,m}\lesssim_* MS^{-0.269}$.
These bounds hold in square sum over intervals of bounded overlap.

Apply \eqref{Eq-3.1} with mesh $T^{-20}$ to the inner integral.
Use \eqref{Eq-7.3f} in \eqref{Eq-7.4b}. In \eqref{Eq-7.4c}
apply \eqref{Eq-3.1} again to the primitive times $\mathcal{F}_1$.
By Lemma~\ref{Lem-7.2} and Cauchy--Schwarz in the labels, the product
of the two sizes is multiplied by at most
\[
    C_*MT^{16\eta_0}S^{0.005}P_jh_Hh_{H'} .
\]
Their product on the full intervals is $O_*(M^2S^{-0.537})$ since
$2(0.999)(0.269)>0.537$.

At a point only $O(1)$ pairs $I,J$ occur and
$B^{-1}h_Hh_{H'}\leq1/H'$. On a line use
\[
    (1+D\omega/B)\omega^{-1}h_H\leq2,\qquad h_{H'}\leq B/H'.
\]
Cauchy--Schwarz over $I$ costs $\sqrt{HH'}/D$ by \eqref{Eq-7.3g}.
Thus the point and line bounds are
\[
    C_*M^3T^{16\eta_0}S^{-0.532}\mathfrak{m}
    \left(\frac A{H'},\left(1+\frac{\sqrt B}S\right)
        \frac AD\sqrt{\frac{BH}{H'}}\right).
\]
Since $T\lesssim S+D$ and $A\lesssim ST^{\eta_0/2}$,
\[
    T\mathfrak{m}\lesssim (S+A)S^{-1+2\eta_0}+1
        \lesssim T^{5\eta_0/2}.
\]
Using $D\leq H\leq H'$ and $B\lesssim T$, we obtain
\begin{align*}
    \sqrt T\frac A{H'}+\left(1+\frac{\sqrt B}S\right)
        \frac AD\sqrt{\frac{BH}{H'}}
    &\lesssim \sqrt T\frac AD+\frac AS\\
    &\lesssim \frac{S+A}{\sqrt T}+\frac AS
        \lesssim T^{\eta_0/2}\left(1+\frac S{\sqrt T}\right).
\end{align*}
Since $T^{0.03}<S\leq T$, the total contribution of \eqref{Eq-7.4b}
and \eqref{Eq-7.4c} to $\mathcal{Y}_T$ is bounded by
\[
    C_*M^3T^{-1+19\eta_0}S^{-0.532}\left(1+\frac S{\sqrt T}\right)
        \lesssim M^3T^{-1-4\eta_0}.
\]
This proves \eqref{Eq-7.4}.
\end{proof}

\subsection{Integration along the smooth flow}\label{Subsec-7.2}

By Lemma~\ref{Lem-7.3} it remains to bound
$\mathcal{K}(\Phi_Z,\Psi';Z,p_Z)$ and $\mathcal{L}(R_e)$, where
\[
    \Psi'=\Psi_{\mathrm{reg}}+\Psi_{W-Z}
          +\mathbf1_{\{U\geq S/64\}}\Psi_Z.
\]
For $\Psi_Z$ compare the transports at fixed $s,y$.
For the other coefficients fix the position at $u$ and integrate
the difference in $s$.

In $\mathcal{L}(R_e)$ there is no free term.
Separate the part of $\Phi_Z$ linear in $a$,
\begin{equation}\label{Eq-7.5}
    -ia\chi_\sigma(\xi,w)\,\xi\cdot
      \sum_\nu\widetilde\chi_\nu(D_x,w)Z_\nu(s,y).
\end{equation}
Let $\mathcal{L}_1$ denote the contribution of \eqref{Eq-7.5} with weight
\[
    \varpi=
    \begin{cases}
        0 & A\leq S^{0.49},\\
        1-\chi((s-r)/S^{0.62}) & S^{0.49}<A\leq S^{0.62},\\
        1 & A>S^{0.62},
    \end{cases}
    \qquad \mathcal{L}_0=\mathcal{L}(R_e)-\mathcal{L}_1.
\]
Both terms vanish for $U<S/64$.

For $A>S^{0.49}$ fix $(y,v)$ at time $r$. Take $r=u$ for
$\Psi_{\mathrm{reg}},\Psi_{W-Z}$ and $r$ as in \eqref{Eq-7.3}
for $\mathcal{L}_1$. Put
\begin{align*}
    X^0(s)&=y+(s-r)v,\qquad (X_s,V_s)=\mathcal{X}_Z(s,r)(y,v),\\
    w_s&=V_s-p_Z(s,X_s,V_s),\qquad
    J_s^{-1}=\det(\mathrm{Id}-\partial_v p_Z(s,X_s,V_s)).
\end{align*}
Set $P_s=X_s-X^0(s)$ and $a=t_1-s$. Factoring out the phase in
\eqref{Eq-6.19} and $m_\sigma(\xi)\alpha_B(b)e^{-b\gamma(\xi)}$ leaves
\begin{equation}\label{Eq-7.6}
    \widetilde\Phi_Z=J_s^{-1}\mathfrak{e}_s\Phi_Z(s,X_s,w_s;\xi,a),\qquad
    \mathfrak{e}_s=e^{-i\xi\cdot[P_s+a(w_s-v)]}.
\end{equation}
Write
\[
    \widetilde\Phi_Z^0=\Phi_Z(s,X^0(s),v;\xi,a),\qquad
    (I_Z,I_Z^0)=\int_r^{t_1}(\widetilde\Phi_Z,\widetilde\Phi_Z^0)\,d s.
\]
Include the cutoffs in $s,a,w$ and consider the two powers of $a$ separately.

In the next lemma assume $|X^0(\theta_0)|\leq c_*\theta_0$
for some $\theta_0\sim S$ and
\begin{align*}
    cS^{0.999}\leq r\leq t_1\leq\min(2T,t_*),\qquad
        &0<|\xi|\leq q_0,\qquad |v|\sim\ell_S,\\
    S^{0.49}<A\leq S^{1+\iota'},\qquad
        &A\leq Q\lesssim A+S.
\end{align*}
Both integrands may contain a common cutoff $\beta(s,r)$ satisfying
\[
    \|\beta\|_\infty+\operatorname{TV}_s\beta\lesssim1,\qquad
    |\partial_s^i\beta|\lesssim_* S^{-0.49i}.
\]
Assume $s-r\lesssim Q$ on $\operatorname{supp}(\alpha_S\alpha_A\beta)$.
We allow $\beta(r,r)\neq0$. Fix the derivative and error orders.
For any prescribed loss $S^\epsilon$, choose $\iota'$ so small that
$(1+A/S)^k\leq 2^k S^\epsilon$ for all powers $k$ below.

\bookmark[level=3,dest=theorem.7.4]{Lemma 7.4. Comparison with free transport}
\begin{lemma}[Comparison with free transport]\label{Lem-7.4}
For fixed $i,j\geq0$,
\begin{align}
    |\nabla_\xi^i(A\partial_{t_1})^j(I_Z,I_Z^0)|
        &\lesssim_* MA/S, \nonumber\\
    |\nabla_\xi^i(A\partial_{t_1})^j(I_Z-I_Z^0)|
        &\lesssim_* M^2AQ/S^2. \label{Eq-7.7}
\end{align}
Both integrals admit \eqref{Eq-6.16} with $F_0=M$.
The amplitude $\mathfrak{a}$ is independent of $\alpha_*$
if $\operatorname{dist}(\tau,[r,s])>S^{0.522}$ on the time support.
For $r\sim S$ and $Q\lesssim S$ it may be chosen so that
\begin{align}\label{Eq-7.8}
    |D_{\mathbf{b}}^{\,j}[\mathfrak{a}(v,\phi_*)]|
        \lesssim_* MS^2(1+QS^{-0.48})^j.
\end{align}
\end{lemma}
\begin{proof}
\textit{Step 1. The transport difference.}
For $r\ll S$ follow the free line first as in Section~\ref{Subsec-6.3}.
By \eqref{Eq-3.39} and $\dot P_s=V_s-v$,
\begin{align}\tag{\ref*{Eq-7.8}a}\label{Eq-7.8a}
    \|V-v\|_{V^2}\lesssim_* M/S,\qquad
    \|P\|_\infty+\operatorname{TV}(P)\lesssim_* M\min(1,Q/S)
\end{align}
from $r$ to the end of the time support. For $s\in I_*$, where
$s\sim S$, $a\sim A$ and $0\leq s-r\lesssim Q$, \eqref{Eq-5.4} and
the bounds following it give
\[
    \|w-v\|_{V^2}+\|J^{-1}-1\|_{V^2}\lesssim_* M/S,\qquad
    |\dot w_s|+|\partial_s J_s^{-1}|\lesssim_* MS^{-3/2}.
\]

For $0\leq\lambda\leq1$ set
\[
    F_s^\lambda=F(s,X^0(s)+\lambda P_s,v+\lambda(w_s-v);\xi,a).
\]
Then
\begin{align*}
    \widetilde\Phi_Z-\widetilde\Phi_Z^0
        &=(J_s^{-1}\mathfrak{e}_s-1)(\Phi_Z)_s^1\\
        &\quad+\int_0^1\big(P_s\cdot(\nabla_x\Phi_Z)_s^\lambda
                    +(w_s-v)\cdot(\nabla_w\Phi_Z)_s^\lambda\big)\,d\lambda .
\end{align*}
Let $\mathcal{D}=\nabla_\xi^i(A\partial_{t_1})^j$. For
$F=\Phi_Z,\nabla_x\Phi_Z,\nabla_w\Phi_Z$ we have, uniformly in $\lambda$,
\begin{align*}
    \|\mathcal{D}(J_s^{-1}\mathfrak{e}_s-1)\|_{V^2(I_*)}
        &\lesssim_* M(Q+A)/S\lesssim_* MQ/S,\\
    \sqrt S\,\|\mathcal{D} F_s^\lambda\|_\infty
       +\operatorname{Var}_{I_*}(\mathcal{D} F_s^\lambda)&\lesssim_* MA/S.
\end{align*}
The first bound follows from \eqref{Eq-7.6} and \eqref{Eq-7.8a}.
Our choice of $\iota'$ absorbs powers of $1+A/S$.
For the second, $\ddot P_s=Z(s,X_s)$ allows us to use \eqref{Eq-6.2a}
on the interpolated paths without the cutoff in $\theta_\nu/\delta_*$.
The remaining factors are $O_*(A)$ in $V^2(I_*)$ by \eqref{Eq-2.9}
since $|\xi|^{-1}\lesssim\ell_S$ on their support.
Apply \eqref{Eq-3.1} with mesh $S^{-20}$ to these products and then
to the difference. This gives \eqref{Eq-7.7}. There is no boundary term
at $t_1$ since $\alpha_A$ vanishes near zero.

\medskip
\noindent\textit{Step 2. Dependence on the velocity.}
Fix $r,y,t_1,\xi$ and take $0.48<\varrho<0.485$. With $Q_s=S(V_s-v)$,
\[
    P_s+a(w_s-v)=P_s+\frac aS\big(Q_s-Sp_Z(s,X_s,V_s)\big).
\]
Apply \eqref{Eq-6.13} to $(P_s,Q_s)$ and \eqref{Eq-6.11} to
$Z_\nu,p_Z,\partial_v p_Z$ with $L=S$. Conjugacy makes the displacement
real before substitution. Each scaled derivative of $\mathfrak{e}_s$
costs $O_*(1+A/S)$ and each $s$ derivative of the cutoffs costs
$O_*(S^{-0.49})$. Thus the two amplitudes lie in
$\mathcal{S}_\varrho(MAS^{-3/2})$ at fixed $r$, also for \eqref{Eq-6.10}
with $h=Q$ if $r\sim S$ and $Q\lesssim S$.

Apply \eqref{Eq-6.12a} on the time support with $\varrho'=0.48$.
The upper endpoint gives no contribution and $\phi_r$ is independent
of $v$. Thus for $I=I_Z,I_Z^0$,
\[
    I(v)=\mathfrak{a}(v,\phi_*)+O_m(MS^{-m}),\qquad
    |\nabla_v^j\partial_{\alpha_*}^i\mathfrak{a}|
       \lesssim_* MAS^{-1/2} S^{0.52j}.
\]
Here $\nabla_v$ acts as $\nabla_v-r\nabla_\Gamma$ at fixed $r,y$.
If $\operatorname{dist}(\tau,[r,s])>S^{0.522}$ on the support, the integral
in \eqref{Eq-6.12b} vanishes. By Proposition~\ref{Prop-6.2} the amplitude
is then independent of $\alpha_*$. Finally, \eqref{Eq-6.10} and
$D_{\mathbf{b}}\phi_*=0$ give
\[
    |D_{\mathbf{b}}^{\,j}[\mathfrak{a}(v,\phi_*)]|
       \lesssim_* MAS^{-1/2}(1+QS^{-0.48})^j,
\]
which implies \eqref{Eq-7.8}.
\end{proof}

We return to the full range of scales in \eqref{Eq-5.20}--\eqref{Eq-5.21}.

\bookmark[level=3,dest=theorem.7.5]{Proposition 7.5. Interaction with the later wave}
\begin{proposition}[Interaction with the later wave]\label{Prop-7.5}
For either sign $\sigma$,
\[
    \mathcal{Y}_T\big(\mathcal{K}(\Phi_Z,\Psi)\big)
        \lesssim M^2 T^{-1-4\eta_0}.
\]
\end{proposition}
\begin{proof}
By Lemma~\ref{Lem-7.3} it suffices to estimate
$\mathcal{K}(\Phi_Z,\Psi';Z,p_Z)$, $\mathcal{L}_0$ and $\mathcal{L}_1$.
Fix the error and derivative orders needed in Lemmas~\ref{Lem-6.3}--\ref{Lem-6.5}.
Choose $\iota$ as in Lemma~\ref{Lem-6.5}, then $\iota'$ as in Lemma~\ref{Lem-7.4}.
Only for $A>S^{1+\iota'}$ will we choose the number of integrations
by parts after fixing $\iota'$.

\medskip
\noindent\textit{Step 1. Two smooth waves.}
For $U\geq S/64$ localize the two integrals in
$\mathcal{K}(\Phi_Z,\Psi_Z;Z,p_Z)$ before subtracting. Set
\[
    L=S^{0.525},\qquad d_A=S^{-0.478}+S^{0.001}/A.
\]
By \eqref{Eq-2.11} and Proposition~\ref{Prop-3.7},
$|w|\sim\ell_S$ and $\mu(w)\lesssim S^{-1+\zeta}$ on
$\operatorname{supp}\Phi_Z$. Up to rapid errors we may impose
\begin{equation*}\tag{\ref*{Eq-7.8}b}\label{Eq-7.8b}
    \begin{gathered}
        |y|\leq c_*s,\qquad A\leq S^{0.521},\qquad |y-(s/t)x|\lesssim L,\\
        |\xi-\sigma\kappa_s|\lesssim S^{-0.477},\qquad
        |\Theta_s|\lesssim d_A .
    \end{gathered}
\end{equation*}

The first restriction follows from the exterior decay of $Z$.
Put $\Gamma=y-sw$. Integrating by parts in the frequency $k$ of
$Z_\nu(s)$ gives $|k-\nu\kappa_s|\leq(\log S)^{-2}$ up to rapid errors.
The two resonance cutoffs then give
\[
    |\kappa_s\cdot w+1|<1/10,\qquad |\xi\cdot w+\sigma|<1/10.
\]
Apply Proposition~\ref{Prop-6.2} at $r=s$ with $P_{\mathrm{in}}=0$ and
$Q_{\mathrm{in}}=U(\mathcal{V}_Z(s,y,w)-w)$ on the $Z$ flow,
$Q_{\mathrm{in}}=0$ on the free flow.
In $\mathcal{V}_Z=w+p_Z(s,\Gamma+sw,\mathcal{V}_Z)$ use
\eqref{Eq-6.11} with $\alpha_0$ in place of $\phi_s$.
The sum over signs is real and $|\partial_v p_Z|\lesssim_* MU^{-3/2}$.
Implicit differentiation gives $Q_{\mathrm{in}}\in\mathcal{S}_{0.485}(MU^{-1/2})$
up to rapid errors.

Expand \eqref{Eq-6.14} and \eqref{Eq-6.11} in the two angles.
By smoothness retain $|n|,|m|\leq K=S^{2\eta_0}$.
At fixed $t,t_1,\xi$, \eqref{Eq-6.8} gives
\begin{align*}
    \psi&=\xi\cdot(x-y-aw)+n\phi_*+m\phi_s,\\
    \partial_s\psi\big|_{\Gamma,w}&=m\Theta_s,\\
    \nabla_y\psi\big|_{s,w}&=-\xi+n\kappa_\tau+m\kappa_s,\qquad
    \nabla_w\psi\big|_{s,y}=-a\xi+n(\tau-s)\kappa_\tau.
\end{align*}
Each derivative of the amplitude in $(y/S,w)$ costs $O_*(S^{0.52})$.
At fixed $\Gamma,w$ an $s$ derivative costs $O_*(S^{-0.48}+A^{-1})$
with $a^j$ bounded by $A^j$.

For $m\neq0$ restrict to $|\Theta_s|\lesssim KS^{-0.48}+S^{0.001}/A$.
On the complement each integration by parts in $s$ gains
\[
    \frac{S^{-0.48}+A^{-1}}{|\Theta_s|}
       +\frac{|\dot\Theta_s|}{|\Theta_s|^2}
       \lesssim_* K^{-1}.
\]
For $A=1$ the complement is empty. Otherwise the cutoffs vanish at
both endpoints, and \eqref{Eq-6.14} includes $u=s$.

Integration by parts in $(y/S,w)$ reduces us to
\begin{align}\tag{\ref*{Eq-7.8}c}\label{Eq-7.8c}
    S|\xi-n\kappa_\tau-m\kappa_s|
        +|a\xi-n(\tau-s)\kappa_\tau|\lesssim K^6 S^{0.52}.
\end{align}
Indeed, higher derivatives of the phase are $O_*(KS)$ and each cutoff
derivative costs $O_*(S^{0.48}/K)$. Thus each integration on the
complement gains $O_*(K^{-6})$.

Suppose $A>S^{0.521}$. If $m\neq0$, \eqref{Eq-6.2} gives
$|\tau-s|\lesssim_* KS^{0.52}$. By \eqref{Eq-7.8c},
\[
    A/\ell_T\lesssim a|\xi|\lesssim_* S^{0.52}(K^6+K^2)
        =o(S^{0.521}/\ell_T),
\]
a contradiction since $0.52+12\eta_0<0.521$.
If $m=0$, take the scalar product of the first relation in
\eqref{Eq-7.8c} with $w$. Since $\kappa_\tau\cdot w=-\Omega(\kappa_\tau)$,
we get $n=\sigma$. Now
\[
    (t_1-\tau)\xi
       =a\xi-\sigma(\tau-s)\kappa_\tau
         -(\tau-s)(\xi-\sigma\kappa_\tau).
\]
Thus $|t_1-\tau|\lesssim_* K^6 S^{0.52}$ and
$\tau-u\geq\tau-s\gtrsim A\gg U^{0.5205}$.
Proposition~\ref{Prop-6.2} excludes this nonzero mode.

Hence $A\leq S^{0.521}$ and \eqref{Eq-7.8c} gives
$|n||\tau-s|\lesssim_* S^{0.521}$.
For $m=0$ use $n=\sigma$ and \eqref{Eq-6.2} to obtain
$|\Theta_s|\lesssim d_A$. For $m\neq0$ we already have this bound. Thus
\[
    |n||\kappa_\tau-\kappa_s|\lesssim_* S^{-0.479},\qquad
    |\xi-(n+m)\kappa_s|\lesssim_* S^{-0.479}.
\]
Taking the scalar product with $w$ gives $n+m=\sigma$.

Return to the original integrals with just the $\xi,\Theta_s$ cutoffs
in \eqref{Eq-7.8b}. Their scaled data derivatives cost $O_*(S^{0.478})$,
and their time derivatives at fixed $\Gamma,w$ cost $O_*(S^{-0.522})$.
This avoids differentiating the cutoff in \eqref{Eq-7.8c} in $\xi$.
Since $\nabla\Omega(\kappa_s)=-y/s$,
\[
    x-y-aw+b\sigma\nabla\Omega(\xi)
       =x-(t/s)y+O_*(TS^{-0.477}).
\]
For $|y-(s/t)x|\gg L$ the gradient has size $\gtrsim TL/S$.
By \eqref{Eq-2.7} each integration by parts gains
\[
    C_*\left(\frac{S^{0.477}}{TL/S}+\frac{T}{(TL/S)^2}\right)
        \lesssim_* S^{-0.002}.
\]

We now subtract. By \eqref{Eq-6.4}, \eqref{Eq-5.4} and $U\sim S$,
\[
    |g_Z(s,y,\mathcal{V}_Z(s,y,w))-g_Z^0(s,y,w)|
       \lesssim_* \mu(w)M^2 S^{-1.48}.
\]
At fixed $s,y$ the velocity volume is $O_*(d_A)$ by slicing along
$\kappa_s$. By \eqref{Eq-2.11} and $T\sim S+B$,
\[
    \mu(w)e^{-b\gamma/2}\lesssim_*\min(S^{-1+\zeta},B^{-1})
        \lesssim S^\zeta/T,\qquad A^2 d_A\lesssim S^{0.564}.
\]
Use the frequency volume $O(S^{-3(0.477)})$ for $B\leq S$.
For $B>S$ Lemma~\ref{Lem-3.1} gives $O_*(B^{-3/2})$, as each of
the first four frequency derivatives costs $O_*(S^{0.477})$.
Let $K_{\mathrm{loc}}$ denote the difference on \eqref{Eq-7.8b}.
Since $|\Phi_Z|\lesssim_* MAS^{-3/2}$, integration over $a\sim A$ gives
\begin{align*}
    \|K_{\mathrm{loc}}\|_{\infty,\infty}
        &\lesssim_* M^3 S^{-1.48-3/2}\frac{S^\zeta}{T}
            S A^2d_A L^3 S^{-3(0.477)}(S/T)^{3/2}\\
        &\lesssim_* M^3(S/T)^{5/2}S^{-2.27+\zeta}.
\end{align*}
Both discarded integrals contain two waves and are $O_m(M^2 S^{-m})$
for every $m$. Since $[F]_T\leq T\|F\|_{\infty,\infty}$ and $S>T^{0.03}$,
\[
    \mathcal{Y}_T\big(\mathcal{K}(\Phi_Z,\Psi_Z;Z,p_Z)\big)
        \lesssim_* M^3 T^{-1}(S/T)^{1/2}S^{-0.27+\zeta}
           +M^2 T S^{-100}
        \lesssim M^2 T^{-1-4\eta_0}.
\]

\medskip
\noindent\textit{Step 2. The endpoint terms.}
We next prove
\begin{align}
    \mathcal{Y}_T\big(\mathcal{K}(\Phi_Z,\Psi';Z,p_Z)\big)
        &\lesssim M^2 T^{-1-4\eta_0}, \nonumber\\
    \mathcal{Y}_T(\mathcal{L}_0)&\lesssim M^3 T^{-1-4\eta_0}. \tag{\ref*{Eq-7.8}d}\label{Eq-7.8d}
\end{align}
By Step~1 only $G=\Psi_{\mathrm{reg}},\Psi_{W-Z}$ remain in $\Psi'$.
Take $A\leq S^{0.49}$ for these terms. Changing from $w$ to $v$
and using the labels at $s_0$ gives the difference of
\[
    \int \mathcal{F}_0(u)\frac{\mu(v_u)}{\mu_*}G(u,x_u,v_u)\,d u
\]
on the $Z$ and free flows.
Insert $\chi((s-r)/S^{0.62})$ in $\mathcal{F}_1$ to define $\mathcal{F}_1^{\mathrm{near}}$.
For $\mathcal{L}_0$ the two cases on the $Z$ flow give
\[
    \begin{cases}
        -\displaystyle\int R_e(r,x_r)\cdot\mathcal{G}_1(r)\mathcal{F}_0(r)\,d r
            & j=0\ \text{or}\ A\leq S^{0.49},\\[6pt]
        \displaystyle\int R_e(r,x_r)\cdot\mathcal{F}_1^{\mathrm{near}}(r)\mathcal{G}_0(r)\,d r
            & j=1,\quad S^{0.49}<A\leq S^{0.62}.
    \end{cases}
\]
In the second line integrate by parts in $v$ at $r$ before restricting
the labels or inserting $\mu_*^{\pm1}$. The gain in Lemma~\ref{Lem-7.2}
gives $AS^{-0.19}\leq S^{0.43}$.
Summing \eqref{Eq-3.39} on the $Z$ flow gives
$\|\mu(v_u)/\mu_*\|_{V^2_u}\lesssim_*1$. By \eqref{Eq-7.3c},
\begin{align*}
    \|\mathcal{F}_0\mu(v_u)/\mu_*\|_{V^2_u}
       &\lesssim_* MT^{10\eta_0} S^{-0.507}P_0,\\
    \|\mathcal{G}_{1-k}\mathcal{F}_k^{\mathrm{near}}\|_{V^2_r}
       &\lesssim_* M^2T^{10\eta_0} S^{-0.507}P_0,
\end{align*}
where $\mathcal{F}_0^{\mathrm{near}}=\mathcal{F}_0$ and $k=0,1$ in the
two cases, respectively.

By \eqref{Eq-5.9}--\eqref{Eq-5.10} and \eqref{Eq-7.2a},
both $G$ and $R_e$ have size $O_*(MS^{-0.497})$ in \eqref{Eq-3.48}.
Apply \eqref{Eq-3.1} on \eqref{Eq-7.3g} and use \eqref{Eq-7.3e}.
By \eqref{Eq-7.3d} the square root of the label volume is at most
\[
    C_*\big(T^{\eta_0}S^{0.001}\min(B,S)\min(1,\omega)\big)^{3/2}.
\]
At a point omit $\min(1,\omega)$ and sum over $O(1)$ intervals $I$.
On a line sum over $J'$ and use Cauchy--Schwarz in $I$.
By \eqref{Eq-7.3g},
\begin{align*}
    (1+D\omega/B)\omega^{-1}h_H\min(1,\omega)^{3/2}
       &\leq 2D/H,\\
    \frac{D}{H}\sqrt{(1+S/D)H/D}
       &\lesssim 1+\sqrt{S/B}.
\end{align*}
For $G$ and $R_e$ take $i=1,2$, respectively.
By \eqref{Eq-7.3a} the contribution to $\mathcal{Y}_T$ is at most
\begin{align*}
    &C_* M^{i+1} T^{14\eta_0} S^{-1-30\eta_0}\mathfrak{m}\min(B,S)^{3/2}
       \left[\frac{\sqrt T}{B}
            +\frac{1+\sqrt B/S}{\sqrt B}\left(1+\sqrt{S/B}\right)\right]\\
    &\qquad\lesssim_* M^{i+1}T^{14\eta_0}S^{-20\eta_0}
        \begin{cases}
           \sqrt T S^{-3/2}, & B<T/16,\\
           \sqrt S(T^{-3/2}+T^{-1}/S), & B\geq T/16
        \end{cases}\\
    &\qquad\lesssim_* M^{i+1}T^{-1-5\eta_0}\lesssim M^{i+1}T^{-1-4\eta_0}.
\end{align*}
Here we used $S\gtrsim T^{1-\eta_0/2}$ for $B<T/16$ and $T^{0.03}<S\leq T$
otherwise. In the last inequality we take the total loss to be at most
$T^{\eta_0}$. This proves the bound for $\mathcal{L}_0$.

\medskip
\noindent\textit{Step 3. The remaining coefficients for $A>S^{0.49}$.}
Fix $(y,v)$ at $u$ on both flows. For fixed $m$, velocity Sobolev
embedding, \eqref{Eq-5.8} and \eqref{Eq-5.10} give
\begin{align}\tag{\ref*{Eq-7.8}e}\label{Eq-7.8e}
    B_*(u,y)=\sum_{|j|\leq m}\sup_v|\partial_v^j G(u,y,v)|,\qquad
    \int\|B_*(u)\|_2\,d u\lesssim_* M S^{0.001}.
\end{align}
Split at $s-u\lesssim A$ ($Q=A$) and into shells $s-u\sim Q>A$.
Then $t_1-u\sim Q$ and the cutoff satisfies
$|\partial_s^i\beta|\lesssim_i Q^{-i}$. By preservation of volume
we obtain \eqref{Eq-6.20} with
\[
    r=u,\qquad \mathfrak{f}=m_\sigma(\xi)G(u,y,v)(I_Z-I_Z^0).
\]
By \eqref{Eq-2.11}, \eqref{Eq-5.4} and Proposition~\ref{Prop-3.7},
\begin{align*}
    |v|&\sim\ell_S,\qquad \mu(v)\lesssim S^{-1+2\eta_0},\qquad q^{-1}\lesssim\ell_S,\\
    |w_s-v|&\lesssim_* M/U,\qquad |X_s-X^0(s)|\lesssim_* MS/U .
\end{align*}
Insert common cutoffs to $|\theta_\sigma(\xi,v)|\leq3q^2$ and to
lines meeting $|X^0(\theta)|\leq c_*\theta$ at scale $S$.
The latter depends only on $y/S,v$. The exterior error decays
rapidly in $S+|y|$.

If $A>S^{1+\iota'}$, put $h=1+s-u$. Apply \eqref{Eq-3.15} in $(x,hv)$,
following the free line first for $u\ll S$ as in Section~\ref{Subsec-6.3}.
By \eqref{Eq-5.4},
\begin{align*}
    |\partial_v V_s-\mathrm{Id}|&\lesssim M h/S,\qquad
    |\partial_v^i X_s|+h|\partial_v^i V_s|\lesssim_i h^i\quad(i\geq1),\\
    |\nabla_v[\xi\cdot(X_s+a w_s)]|&\gtrsim Aq .
\end{align*}
Each integration by parts in $v$ gains $O_*(h/(Aq))$ on either flow.
Since $h\lesssim S$, choose $m$ in \eqref{Eq-7.8e} after $\iota'$
to obtain rapid decay. Only the $Z$ flow is differentiated.
At fixed $u,y$ the derivatives of $G$ act on the explicit velocity
factors in \eqref{Eq-5.3}, \eqref{Eq-5.5} and on cutoffs.

Let $A\leq S^{1+\iota'}$. Then \eqref{Eq-6.21} holds and \eqref{Eq-7.7} gives
\[
    |\nabla_\xi^i(A\partial_{t_1})^j\mathfrak{f}|
        \lesssim_* M^2 B_* A Q/S^2.
\]
For $Q\leq S^{0.54}$ use \eqref{Eq-6.21a} with $D_0=A$, $H=Q$.
By \eqref{Eq-7.8e},
\[
    \mathcal{Y}_T(\mathfrak{I}_\sigma)
       \lesssim_* M^3(S/T)S^{-2.497}\sqrt A Q^2
       \lesssim_* M^3 T^{-1} S^{-0.147}.
\]

For $Q>S^{0.54}$ take $H=D_1=Q$, $L=S$, $F_0=M B_*$.
By Lemmas~\ref{Lem-7.4} and~\ref{Lem-6.3} we have \eqref{Eq-6.16}
and may impose \eqref{Eq-6.18}, so $Q\lesssim_* S$.
If $Q\leq S^{0.998}$ then $u\sim S$, and \eqref{Eq-7.8} gives
\eqref{Eq-6.23}, including the cutoff by \eqref{Eq-6.8a}.
For \eqref{Eq-6.22} use
\[
    M^2 B_*\frac{A Q}{S^2}
       = F_0 H S^{-3/2}\frac{M A}{\sqrt S},\qquad
    \mathfrak{w}=
       \begin{cases}
          S^{0.04} & A\leq S^{0.54},\\
          S^{1/2} & A>S^{0.54}.
       \end{cases}
\]
In the second case,
\[
    d'>0\ \Longrightarrow\ u-\tau\geq Q S^{-2\iota},\qquad
    |t_1-\tau|\leq S^{0.53}\ \Longrightarrow\ \tau-s\geq A/4.
\]
In either case $[u,s]$ misses $|\theta-\tau|\leq S^{0.522}$.
Thus $\mathfrak{a}$ is independent of $\alpha_*$ by Lemma~\ref{Lem-7.4}.
Sum \eqref{Eq-6.24} in $Q$ with $\mathcal{E}=M^2$.
This completes \eqref{Eq-7.8d}.

\medskip
\noindent\textit{Step 4. The intermediate force.}
Let $U\geq S/64$. In $\mathcal{L}_1$ we gain from $[u,r]$ if $r<\tau$
and from $[r,s]$ if $r>\tau$.

Fix $(y,v)$ at $r$ in \eqref{Eq-7.3}. Split $s-r$ into dyadic scales
$J\geq S^{0.62}$, including zero in the lowest piece.
On $\operatorname{supp}\varpi$, $A>S^{0.49}$ and
$t_1-r\sim H=A+J\gtrsim S^{0.62}$.
Preservation of volume gives \eqref{Eq-6.20} with
\begin{align}\tag{\ref*{Eq-7.8}f}\label{Eq-7.8f}
    \mathfrak{f}=-m_\sigma(\xi)(R_e(r,y)\cdot G)I_Z,\qquad
    G=\mu(v)^{-1}\nabla_v g_Z(r,y,v),\qquad
    I_Z=\int_r^{t_1}\widetilde\Phi_Z\,d s.
\end{align}
In \eqref{Eq-7.6} keep only \eqref{Eq-7.5} times $\varpi$ and
the cutoff at scale $J$. Their product $\beta$ satisfies
$|\partial_s^i\beta|\lesssim_i J^{-i}$. By \eqref{Eq-7.2a},
\[
    F_0=M^2|R_e|,\qquad \int\|F_0(r)\|_2\,d r\lesssim_* M^3 S^{0.001}.
\]

Since $u,r,s\sim S$, \eqref{Eq-3.15} gives
$|X_\theta-X^0(\theta)|+S|V_\theta-v|\lesssim_*M$.
By convexity of the cone, \eqref{Eq-2.11}, \eqref{Eq-5.4} and
Proposition~\ref{Prop-3.7}, we may impose
\[
    |y|\leq c_*r,\qquad |v|\sim\ell_S,\qquad
    \mu(v)\lesssim S^{-1+2\eta_0},\qquad |\theta_\sigma(\xi,v)|\leq3q^2.
\]
The exterior error decays rapidly in $S+|y|$. Keep these cutoffs
before substituting the phases in \eqref{Eq-6.16}.

For $A>S^{1+\iota'}$ integrate by parts in $v$ as in Step~3.
Each derivative of $G$ costs $O_*(S)$ up to a fixed polynomial
by \eqref{Eq-3.15}. No derivative falls on $R_e$.
The gain $O_*(S/(Aq))$ gives rapid decay.

We may thus take $A\leq S^{1+\iota'}$, $H\lesssim_* S$ and $t_1\sim_* S$.
This gives \eqref{Eq-6.21}. For \eqref{Eq-6.16} use Lemma~\ref{Lem-7.4}
and Proposition~\ref{Prop-6.2}. In $G$ differentiate at fixed line
before substituting the phases. The factor $S/\mu(v)$ has polynomial
growth. By Lemma~\ref{Lem-6.3} impose \eqref{Eq-6.18}.

Split the differentiated integral at $r-u\leq2S^{3\iota}H$ ($D_1=H$)
and into shells $r-u\sim D_1\geq S^{3\iota}H$.
The $i$th cutoff derivative costs $O_*(D_1^{-i})$.
Since $HS^{-2\iota}\leq |r-\tau|\leq HS^{2\iota}$,
\[
    D_1>H\ \Longrightarrow\ \tau-u\sim D_1,\qquad
    D_1=H,\ r<\tau\ \Longrightarrow\ \tau-u\geq HS^{-2\iota}.
\]
Hence \eqref{Eq-6.5} gives, also for cutoffs meeting $u=r$,
\[
    |G|\lesssim_* M
    \begin{cases}
        H/S & D_1=H,\ r>\tau,\\
        D_1^{-1} & \text{otherwise}.
    \end{cases}
\]

For $\mathcal{D}=\nabla_\xi^i(A\partial_{t_1})^j$, $i,j\geq0$, we have
\begin{equation*}\tag{\ref*{Eq-7.8}g}\label{Eq-7.8g}
    |\mathcal{D} I_Z|\lesssim_* M
       \begin{cases}
          A/S & r<\tau,\\
          S^{-1/2} & r>\tau.
       \end{cases}
\end{equation*}
For $r<\tau$ use \eqref{Eq-7.7}. If $r>\tau$, then
$\theta-\tau\gtrsim_* H$ on $[r,s]$.
By \eqref{Eq-6.2} choose $\delta_*\sim_* H/S$ with
$|\Theta_\theta|\geq4\delta_*$ in the chart.
Using $\|V-v\|_{V^2}\lesssim_* M/S$ and integrating once
by \eqref{Eq-6.2a}--\eqref{Eq-6.2b} gives
\[
    \sup_{r\leq\theta\leq s}|V_\theta-v|
       \lesssim_* MS^{-3/2}\delta_*^{-1}
          (1+H/S+H\|V-v\|_\infty)\lesssim_* MS^{-1/2}/H .
\]
Since $s-r\lesssim H$ and $A\leq H\lesssim_* S$, \eqref{Eq-5.4} yields
\[
    |P_s|+A|w_s-v|+|\mathcal{D}(\mathfrak{e}_s-1)|\lesssim_* MS^{-1/2}.
\]

Put $p_s=p_Z(s,X_s,V_s)$. By \eqref{Eq-5.3} and Proposition~\ref{Prop-3.7},
\begin{align*}
    \dot w_s&=\sum_\nu(\widetilde\chi_\nu(D_x,V_s)Z_\nu)(s,X_s)
         -\sum_\nu L_\nu^1(\partial_s-\lambda_\nu)Z_\nu-Z\cdot\nabla_v p_Z\\
       &=\sum_\nu(\widetilde\chi_\nu(D_x,w_s)Z_\nu)(s,X_s)+O_*(MS^{-5/2}).
\end{align*}
Use \eqref{Eq-3.38} on translates for the second term.
The last term and the shift from $V_s$ to $w_s$ are $O_*(M^2 S^{-3})$.
Since $\dot P_s=V_s-v$ and $a=t_1-s$,
\[
    \partial_s[P_s+a(w_s-v)]=p_s+a\dot w_s,\qquad
    -ia\,\xi\cdot\dot w_s \mathfrak{e}_s=\partial_s(\mathfrak{e}_s-1)+i\xi\cdot p_s \mathfrak{e}_s.
\]
Let $C_s$ be $J_s^{-1}\chi_\sigma(\xi,w_s)$ times the cutoffs.
Inserting \eqref{Eq-7.5} into \eqref{Eq-7.6} and integrating by parts gives
\begin{align*}
    I_Z={}&-C_r(\mathfrak{e}_r-1)-\int_r^{t_1}\partial_s C_s(\mathfrak{e}_s-1)\,d s\\
       &\quad+i\int_r^{t_1}C_s\,\xi\cdot p_s \mathfrak{e}_s\,d s+O_*(MAJS^{-5/2}).
\end{align*}
Here $\mathfrak{e}_r=e^{i(t_1-r)\xi\cdot p_r}$.
By \eqref{Eq-5.4} and the cutoff bounds,
\begin{align*}
    \|\mathcal{D} C\|_\infty+\|\mathcal{D}\partial_s C\|_1
       &\lesssim_*1+\min(A,J)(A^{-1}+J^{-1}+S^{-1})\lesssim1,\\
    |\mathcal{D} I_Z|
       &\lesssim_* MS^{-1/2}+MJS^{-3/2}(1+A/S)\lesssim_* MS^{-1/2}.
\end{align*}

Multiply \eqref{Eq-7.8g} by the bound for $G$ and use
$A,\sqrt S\lesssim H$ to obtain
\begin{equation*}\tag{\ref*{Eq-7.8}h}\label{Eq-7.8h}
    |G\,\mathcal{D} I_Z|\lesssim_* M^2 H S^{-3/2}
       \begin{cases}
          1 & D_1=H,\ r>\tau,\\
          \sqrt S/D_1 & \text{otherwise}.
       \end{cases}
\end{equation*}
Since $H\gtrsim S^{0.62}$ and $A>S^{0.49}$, \eqref{Eq-7.8f} and
\eqref{Eq-7.8h} give \eqref{Eq-6.22} with the first two weights.
The cutoffs in $u$ preserve \eqref{Eq-6.16}. For $D_1\leq S^{0.998}$
take $h=CS^{3\iota}D_1\leq S$. By \eqref{Eq-7.8} with $Q=H$,
Proposition~\ref{Prop-6.2} and \eqref{Eq-6.8a}, each transverse derivative
costs $O_*(1+hS^{-0.48})=O_*(D_1S^{-0.479})$, also on the cutoff in $d'$.
This proves \eqref{Eq-6.23}. Summing \eqref{Eq-6.24} in $J,D_1$ gives
\[
    \mathcal{Y}_T(\mathcal{L}_1)\lesssim M^3 T^{-1-4\eta_0}.
\]
Now use \eqref{Eq-7.8d} and Lemma~\ref{Lem-7.3}.
\end{proof}

\subsection{Completion of the bootstrap argument}\label{Subsec-7.3}

\pdfbookmark[3]{Proposition 2.3}{finish.Prop-2.3}
We now prove Proposition~\ref{Prop-2.3}. Assume $M=M_{t_*}\leq c_{N_*}\leq1$.
\begin{proof}
Propositions~\ref{Prop-7.1} and~\ref{Prop-7.5} give \eqref{Eq-7.1}.
Summing in $U,S,A,B$ and using Proposition~\ref{Prop-5.6} yields \eqref{Eq-5.2},
\[
    \mathcal{Y}_T(Y_\sigma)
       \lesssim M^2T^{-1-3\eta_0}\big(1+T^{-\eta_0}\log^4(2+T)\big)
       \lesssim MT^{-1-2\eta_0}.
\]

Denote the five quantities in \eqref{Eq-2.25} on $I_T$ by
$\mathrm{I},\ldots,\mathrm{V}$. By \eqref{Eq-4.4}, \eqref{Eq-4.14},
\eqref{Eq-4.16}, \eqref{Eq-4.18} and \eqref{Eq-5.2},
with a loss of $\delta/2$ in \eqref{Eq-4.14} and \eqref{Eq-4.16},
\begin{align*}
    \mathrm{I}+\mathrm{V}&\lesssim M T^{-\eta_0},\\
    \mathrm{II}+\mathrm{III}&\lesssim M T^{-\delta/2},\\
    \mathrm{IV}&\lesssim(\varepsilon+M^2)T^{-0.002}.
\end{align*}
Since $\varepsilon\leq M$, choose $T_0=T_0(N_*)$ so that each
quantity is at most $M/2$ for $T\geq T_0$. For $T<T_0$ use the local
bound of Section~\ref{Subsec-2.5} on $[0,2T_0]$, decreasing $c_{N_*}$
if necessary. Thus
\[
    M_{t_*}\leq\max\{C_{N_*,T_0}\varepsilon,M_{t_*}/2\}
    \quad\Longrightarrow\quad M_{t_*}\leq C_{N_*}\varepsilon.
\]
The field bound in \eqref{Eq-2.27} follows from \eqref{Eq-3.9}.
\end{proof}

For sufficiently small $\varepsilon$, the continuation argument in
Section~\ref{Subsec-2.5} now gives
\begin{align}\label{Eq-7.9}
    t_{\max}=\infty,\qquad
    \sup_{t_*\geq0}M_{t_*}
        +\sup_{t\geq0}(1+t)^{3/2}\|E(t)\|_\infty
        \leq C_{N_*}\varepsilon.
\end{align}

\section{Scattering and sharp asymptotics}\label{Sec-8}
By \eqref{Eq-7.9} we may take $M=C_{N_*}\varepsilon$ on $[0,\infty)$.
We first prove decay and scattering. We then compute the leading term of $W_+$
at low frequencies. All limits are for fixed data.

\subsection{Decay of the field}\label{Subsec-8.1}
Set $r_t=(2\log t)^{-1/2}$ for $t>1$. By \eqref{Eq-2.6}, for fixed $u>0$,
\[
    t\gamma(r_tu)\sim_u(\log t)^{3/2}t^{1-1/u^2}.
\]
We first show that, for $j=0,1$,
\begin{align}\label{Eq-8.1}
    \ell_t^{3/2}\|\nabla^j W_\sigma(t)\|_2
        +(1+t)^{3/2}\|\nabla^j W_\sigma(t)\|_\infty
        \lesssim\varepsilon\ell_t^{-j}.
\end{align}
For $t\in I_T$, $T\geq2$, split \eqref{Eq-3.5} at $2R=t/2$.
By \eqref{Eq-3.6} and the bound on $\mathsf{A}_\sigma(0)$,
\[
    |\mathsf{A}_\sigma(t,\xi)|\lesssim\varepsilon
        \big(e^{-t\gamma(q)/2}+t^{-0.35}\big),\qquad 0<q\leq q_0.
\]
Since $t\gamma(q)\gtrsim t^{3/4}$ for $2r_t\leq q\leq q_0$ and $t$ large,
Plancherel, \eqref{Eq-2.23} and \eqref{Eq-3.10} give
\[
    \|\nabla^j W_\sigma(t)\|_2
        \lesssim\|D_\sigma(t)\|_2+\varepsilon(r_t^{3/2+j}+t^{-0.35})
        \lesssim\varepsilon\ell_t^{-3/2-j}.
\]
For $b=0$ or $b=2R\leq t/2$, keep half the damping in Lemma~\ref{Lem-3.1}.
The other half gives
\[
    \big|\partial_\xi^\alpha\big(\ell_t\xi e^{-(t-b)\gamma/2}\big)\big|
        \lesssim_\alpha T^{0.27|\alpha|}
        \qquad (q\leq q_0,\ |\alpha|\leq3).
\]
For $\alpha=0$ split at $2r_t$. Otherwise use \eqref{Eq-2.7}.
The terms with $2R>t/2$ gain $T^{-0.35}$ by \eqref{Eq-3.6}.
As in Proposition~\ref{Prop-3.2},
\[
    \|\nabla^j W_\sigma(t)\|_\infty
        \lesssim\|D_\sigma(t)\|_\infty+
           \varepsilon T^{-3/2}(\ell_t^{-j}+T^{-0.35}).
\]
Now use (\rowref{IV}) and bounded Fourier support.

The other two fields satisfy
\begin{align}\label{Eq-8.2}
    \|(E^{\mathrm{reg}},Y)(t)\|_{H^1_x}
        +(1+t)^{3/2}\|(E^{\mathrm{reg}},Y)(t)\|_{W^{1,\infty}_x}
        \lesssim\varepsilon(1+t)^{-\eta_0}.
\end{align}
For $Y$ use \eqref{Eq-2.26}, \eqref{Eq-5.2} and bounded Fourier support.
For $E^{\mathrm{reg}}$ take $R=(2T)^{1+\eta_0}$, $\theta=\eta_0/2$.
Then $2T\leq R^{1-\theta}$. By \eqref{Eq-4.4} and \eqref{Eq-3.26},
\begin{align*}
    \|E^{\mathrm{reg}}(t)\|_{W^{1,\infty}}&\lesssim\varepsilon T^{-1.51},\\
    \|E^{\mathrm{reg}}(t)\|_{H^1}
        &\lesssim\varepsilon\big(R^{3/2}T^{-1.51}+R^{-1}\big)
        \lesssim\varepsilon T^{-\eta_0}.
\end{align*}
For bounded $t$ use Section~\ref{Subsec-2.5}. Since
$E=E^{\mathrm{reg}}+2\Re(W_++Y_+)$ and $\rho=\operatorname{div}E$,
\eqref{Eq-8.1}--\eqref{Eq-8.2} give \eqref{Eq-1.8} and the field bound in \eqref{Eq-1.10}.

\subsection{Scattering to free transport}\label{Subsec-8.2}
Let $(X_s,V_s)=(X_{s,0},V_{s,0})(y,w)$. By \eqref{Eq-3.18} at $(X_T,V_T)$, for $T\geq t\geq0$,
\[
    |(X_T-TV_T)-(X_t-tV_t)|+(1+t)|V_T-V_t|
        \lesssim\varepsilon/\ell_t.
\]
Hence $\Xi_t\to\Xi_\infty=(Z_\infty,V_\infty)$ uniformly and
\begin{align}\label{Eq-8.3}
    |X_t-Z_\infty-tV_\infty|+(1+t)|V_t-V_\infty|
        \lesssim\varepsilon\ell_t^{-1}.
\end{align}

Write $(X_s^T,V_s^T)=(X_{s,T},V_{s,T})(z+Tv,v)$.
For $0\leq s\leq t\leq T$, \eqref{Eq-3.18}--\eqref{Eq-3.19} give
\[
    \Delta_s:=|X_s^T-X_s^t|+(1+s)|V_s^T-V_s^t|
        \lesssim\Delta_t\lesssim\varepsilon/\ell_t.
\]
Taking $s=0$ gives uniform convergence of $\Xi_t^{-1}$. Passing to the limit
in both compositions identifies the limit as $\Xi_\infty^{-1}$.
With $\mu$ acting on the velocity component, set
\begin{equation}\label{Eq-8.4}
    g_\infty=f_0\circ\Xi_\infty^{-1},\qquad
        h_\infty=\mu\circ\Xi_\infty^{-1}-\mu,\qquad
        f_\infty=g_\infty+h_\infty.
\end{equation}
In particular, $\mu+f_\infty=(\mu+f_0)\circ\Xi_\infty^{-1}\geq0$.

The upper endpoint of the wave integral determines the $L^2$ scattering rate.
For $\operatorname{supp}\widehat H\subset\{q\leq q_0\}$ set
\begin{align*}
    \widehat{\mathcal{A}_\sigma H}(\xi,v)
        =\mu(v)\frac{v\cdot\widehat{H}(\xi)}{d_\sigma(\xi,v)},\qquad
        \mathcal{A}_\sigma^0 H=\mu(v)\frac{v\cdot H}{i\sigma}.
\end{align*}
Write $\mathscr{P}_s=\sum_\sigma\mathcal{A}_\sigma U_\sigma(s)$.
For each $N\geq0$,
\begin{align}\label{Eq-8.5}
    \|e^{|v|^2/8}\langle v\rangle^N\mathcal{A}_\sigma H\|_2\lesssim_N\|H\|_2,\qquad
        \|\langle v\rangle^N(\mathcal{A}_\sigma-\mathcal{A}_\sigma^0)H\|_2
        \lesssim_N\|\nabla H\|_2.
\end{align}
Write $v=a\mathbf{n}+w$, $w\perp\mathbf{n}$. On $|\sigma\Omega+qa|\leq2q^2$, \eqref{Eq-2.6} gives
\[
    \int_{\mathbf{n}^\perp}\mu(v)|v|^2\,d w
        =\frac{a^2+2}{\sqrt{2\pi}}e^{-a^2/2}\lesssim q\gamma.
\]
Off this layer $d_\sigma^{-1}=F_\sigma$. Thus Section~\ref{Subsec-2.3} gives
\[
    \|\sqrt\mu\,v/d_\sigma\|_{L^2_v}^2\lesssim
         1+q\gamma\int_{\mathbb{R}}\frac{d a}{\gamma^2+(\sigma\Omega+qa)^2}=1+\pi.
\]
The remaining factor $\sqrt\mu$ absorbs the weights.
Now use $|d_\sigma-i\sigma|\lesssim q\langle v\rangle$ and Plancherel.

\bookmark[level=3,dest=theorem.8.1]{Proposition 8.1. Scattering}
\begin{proposition}[Scattering]\label{Prop-8.1}
Let $f_\infty$ be given by \eqref{Eq-8.4}. Then $f_\infty\in L^\infty_{z,v}$,
$\langle v\rangle^6 f_\infty\in L^2_{z,v}$ and, for all $t\geq0$,
\begin{align}
    \|f^\flat(t)-f_\infty\|_\infty
        &\lesssim\varepsilon(1+t)^{-\eta_0}, \label{Eq-8.6}\\
    \|\langle v\rangle^6(f^\flat(t)-f_\infty-\mathscr{P}_t^\flat)\|_2
        &\lesssim\varepsilon(1+t)^{-\eta_0/2}. \label{Eq-8.7}
\end{align}
\end{proposition}
\begin{proof}
Write $\|b\|_{(6)}=\|\langle v\rangle^6 b\|_2$ and take $T\geq t\geq2$.

\medskip
\noindent\textit{Step 1. Comparison of trajectories.}
For $0\leq s\leq t$ we have
\[
    \Delta_s\lesssim\varepsilon t^{-\eta_0}
        \qquad\text{if }\quad |v|^2\leq\log t\quad\text{or}\quad |z|\leq t.
\]
For $|v|^2\leq\log t$ use \eqref{Eq-3.18} with $\omega=1/2$.
Otherwise, if $|z|\leq t$, take $t_*=T$. For large $t$, on each $I_S$ meeting $[t,T]$,
\[
    |X_r^T|\geq r\sqrt{\log t}-t-C\varepsilon\geq2C_1S
        \qquad(r\in I_S).
\]
Integrating by parts and using \eqref{Eq-3.13},
\[
    \Delta_t\lesssim\sum_{S\geq t/2}S\mathcal{I}_{I_S}(E;X^T)
        \lesssim\varepsilon\sum_{S\geq t/2}S^{-\eta_0}
        \lesssim\varepsilon t^{-\eta_0}.
\]
For bounded $t$ use \eqref{Eq-3.18}. Both inverse images lie in $B_1(z,v)$.
By the mean value formula and \eqref{Eq-3.20},
\begin{align*}
    |g^\flat(T,z,v)-g^\flat(t,z,v)|
        &\lesssim\varepsilon A(z,v)\big(t^{-\eta_0}+\mathbf1_{\{|z|>t\}}\big),\\
    \|\langle z\rangle^4 A\|_\infty+\|\langle z\rangle^4 A\|_{(6)}
        &\lesssim\varepsilon.
\end{align*}
For $h^\flat$ use \eqref{Eq-2.1} and $\Delta_0$ on $|v|^2\leq\log t$.
Elsewhere \eqref{Eq-3.29} gives $|h^\flat|\lesssim\varepsilon\mu(v)\lesssim\varepsilon t^{-1/2}$.
Letting $T\to\infty$ proves \eqref{Eq-8.6} and
$\|g^\flat(t)-g_\infty\|_{(6)}\lesssim\varepsilon^2 t^{-\eta_0}$.

\medskip
\noindent\textit{Step 2. The upper endpoint.}
Set $L(v)=\mu(v)v$ and
\[
    R_s=L(v)\cdot E^{\mathrm{reg}}(s)
        -\sum_\sigma\mathcal{A}_\sigma(B_\sigma+C_\sigma)(s).
\]
Fix $v$ to avoid differentiating $d_\sigma^{-1}$ in velocity.
By \eqref{Eq-2.14}--\eqref{Eq-2.15} and $d_\sigma=\lambda_\sigma+i\xi\cdot v$,
\[
    (\partial_s+v\cdot\nabla)\mathscr{P}_s=L(v)\cdot E(s)-R_s.
\]
For fixed $v$, $|d_\sigma|$ is bounded below on the pole ball.
Integrate along $X_s^T$ and use \eqref{Eq-2.2} to obtain
\begin{align*}
    h^\flat(T)-\mathscr{P}_T^\flat&=-\mathscr{P}_0(X_0^T,v)+\int_0^T F_s^T\,d s,\\
    F_s^T&=R_s(X_s^T,v)+\big(L(V_s^T)-L(v)\big)\cdot E(s,X_s^T)\\*
        &\quad -(V_s^T-v)\cdot\nabla \mathscr{P}_s(X_s^T,v).
\end{align*}

\medskip
\noindent\textit{Step 3. The weighted $L^2$ estimate.}
Put $G(v)=e^{-|v|^2/8}$. Splitting at $|v|^2=\log t$ in Step~1 gives
\[
    G(v)\Delta_s\lesssim\varepsilon t^{-\eta_0}\quad(s\leq t),\qquad
    G(v)|V_s^T-v|\lesssim\varepsilon(1+s)^{-1-\eta_0}\quad(s\leq T).
\]
In the second bound take $t=s$ and use \eqref{Eq-3.18} for $s<2$.
For $\overline X_s=(1-\lambda)X_s^t+\lambda X_s^T$, $0\leq\lambda\leq1$, \eqref{Eq-3.19} gives
\[
    \partial_z \overline X_s=\mathrm{Id}+O(\varepsilon),\qquad
    \|H(\overline X_s,v)\|_{(6)}\lesssim\|H\|_{(6)}.
\]

Write $b(s)=\|E^{\mathrm{reg}}(s)\|_{H^1_x}
+\sum_\sigma\|(B_\sigma,C_\sigma)(s)\|_2$.
By \eqref{Eq-2.26}, \eqref{Eq-3.34}, \eqref{Eq-4.16} and Cauchy--Schwarz,
\[
    \int_{I_S}b(s)\,d s\lesssim\varepsilon S^{-1/2+\delta}.
\]
By \eqref{Eq-8.1}--\eqref{Eq-8.2}, \eqref{Eq-8.5} and bounded wave frequencies,
\begin{align*}
    \|E(s)\|_{H^1_x}+\sum_{j=0}^2\|G^{-1}\nabla^j\mathscr{P}_s\|_{(6)}
        &\lesssim\varepsilon,\\
    \sum_{j=0}^1\|G^{-1}\nabla^jR_s\|_{(6)}&\lesssim b(s).
\end{align*}
On $|w-v|\leq1$, $|L(w)|+|\nabla_w L(w)|\lesssim G(v)^2$.
The mean value formula now gives
\begin{align*}
    \|F_s^T\|_{(6)}
        &\lesssim b(s)+\varepsilon^2(1+s)^{-1-\eta_0},\\
    \|F_s^T-F_s^t\|_{(6)}
        &\lesssim\varepsilon t^{-\eta_0}\big(b(s)+\varepsilon(1+s)^{-1}\big)
            \qquad(s\leq t).
\end{align*}
Here spatial differences in the last two terms retain $|V_s^T-v|\lesssim\varepsilon/(1+s)$,
and $|V_s^T-V_s^t|\leq\Delta_s/(1+s)$. The initial terms differ by
$O(\varepsilon^2 t^{-\eta_0})$ in $\|\cdot\|_{(6)}$. Integrating on $[0,t]$ and $[t,T]$ gives
\[
    \|(h^\flat(T)-\mathscr{P}_T^\flat)-(h^\flat(t)-\mathscr{P}_t^\flat)\|_{(6)}
        \lesssim\varepsilon t^{-1/2+\delta}
            +\varepsilon^2 t^{-\eta_0}(1+\log t)
        \lesssim\varepsilon t^{-\eta_0/2}.
\]
By \eqref{Eq-2.26}, \eqref{Eq-8.1} and \eqref{Eq-8.5},
$\|\mathscr{P}_T^\flat\|_{(6)}\lesssim\varepsilon\ell_T^{-3/2}\to0$.
Thus $h^\flat(T)\to h_\infty$ in weighted $L^2$ by Step~1. Adding the bound for $g$
proves \eqref{Eq-8.7}. By \eqref{Eq-3.20}, \eqref{Eq-3.29} and Fatou's lemma,
$\|f_\infty\|_\infty+\|f_\infty\|_{(6)}\lesssim\varepsilon$. This also covers $t\leq2$.
\end{proof}

Lemma~\ref{Lem-2.1} and \eqref{Eq-7.9} give global existence, uniqueness and $\mu+f\geq0$.
Proposition~\ref{Prop-8.1} and the bound on $\mathscr{P}_t^\flat$ give
\eqref{Eq-1.9}--\eqref{Eq-1.10} with $\eta=\eta_0$. This proves Theorem~\ref{Thm-1.1}.
Remark~\ref{Rem-1.5} follows from \eqref{Eq-8.3}.

\subsection{The leading term of the principal wave}\label{Subsec-8.3}
Since $E\rho=\operatorname{div}(E\otimes E-|E|^2\mathrm{Id}/2)$, the quadratic source
gains a factor of $q$. Its contribution is of the same order as the second moments
of $f_0$. Write $a_{\mathbf{n}}=a\cdot\mathbf{n}$ and set
\begin{align}
    a_{\sigma,0}(\mathbf{n})&=-\tfrac{1}{2} \mathbf{n}(\mathbf{n}\cdot P_*-i\sigma \mathbf{n}\cdot J_*),\qquad \sigma=\pm1, \label{Eq-8.8}\\
    a_{\sigma,1}(\mathbf{n})&=\frac{\mathbf{n}}{4}\iint
        (2\sigma x_{\mathbf{n}} v_{\mathbf{n}}+i x_{\mathbf{n}}^2-2i v_{\mathbf{n}}^2)f_0\,d x\,d v \nonumber\\
    &\quad -\mathbf{n}\int_0^\infty e^{-i\sigma s}\!\int
        \left[\tfrac{\sigma}{2}(E_{\mathbf{n}}^2-|E|^2/2)+iE_{\mathbf{n}} j_{\mathbf{n}}\right](s,x)\,d x\,d s. \label{Eq-8.9}
\end{align}
Let $m=0$ if $(P_*,J_*)\neq(0,0)$ and $m=1$ otherwise. Put
\begin{align}\label{Eq-8.10}
    \mathfrak{E}(t,x)=\frac{1}{(2\pi)^3}
        \int_{q\leq q_0} e^{i\xi\cdot x+t\lambda_+(q)}\chi_0(\xi)q^m a_{+,m}(\mathbf{n})\,d \xi.
\end{align}
For $m=0$, $2\Re\mathfrak{E}=E_{\mathrm{as}}$. For $m=1$, $E_{\mathrm{as}}=0$
and \eqref{Eq-8.10} gives the next term. Set
\[
    \|H\|_{X(t)}=\ell_t^{3/2}\big(\|H\|_2+\ell_t\|\nabla H\|_2\big)
        +(1+t)^{3/2}\big(\|H\|_\infty+\ell_t\|\operatorname{div} H\|_\infty\big).
\]

\bookmark[level=3,dest=theorem.8.2]{Proposition 8.2. The leading term of the principal wave}
\begin{proposition}[The leading term of the principal wave]\label{Prop-8.2}
The improper integral in \eqref{Eq-8.9} converges uniformly in
$\mathbf{n}\in\mathbb{S}^2$ and is $O(\varepsilon^2)$. Moreover,
\begin{align}
    \|W_+(t)\|_{X(t)}&\lesssim\varepsilon\ell_t^{-m}
        \qquad(t\geq0),\label{Eq-8.11}\\
    \|W_+(t)-\mathfrak{E}(t)\|_{X(t)}&=o(\ell_t^{-m})
        \qquad(t\to\infty).\label{Eq-8.12}
\end{align}
\end{proposition}
\begin{proof}
For $0<q\leq q_0$ we first prove
\begin{align}
    |\widehat W_\sigma(t,q\mathbf{n})|&\lesssim\varepsilon q^m,\nonumber\\
    q^{-m}\widehat W_\sigma(t,q\mathbf{n})&=e^{t\lambda_\sigma(q)}a_{\sigma,m}(\mathbf{n})+o(1).
        \label{Eq-8.13}
\end{align}
The limit is joint as $q\downarrow0$ and $t\to\infty$, uniformly in $\mathbf{n}$.

\medskip
\noindent\textit{Step 1. The initial data and the fast particles.}
For $0<\iota<1/2$, Cauchy--Schwarz and \eqref{Eq-1.7} give
\[
   \iint(\langle x\rangle+\langle v\rangle)^{2+\iota}|f_0|\,d x\,d v
       \lesssim_\iota\varepsilon.
\]
For $q\langle v\rangle\leq1/2$, \eqref{Eq-2.6} and \eqref{Eq-2.10} give
\[
    F_\sigma^g=-i\sigma+iqv_{\mathbf{n}}+i\sigma q^2(3/2-v_{\mathbf{n}}^2)
        +O(q^3\langle v\rangle^3).
\]
Expand $e^{-iqx_{\mathbf{n}}}F_\sigma^g$ to order two. By \eqref{Eq-2.12}, the error is
$O_\iota(q^{2+\iota}(\langle x\rangle+\langle v\rangle)^{2+\iota})$ for all $x,v$.
By neutrality and \eqref{Eq-2.14},
\[
    \widehat W_\sigma(0,q\mathbf{n})=a_{\sigma,0}(\mathbf{n})
        +\frac{q\mathbf{n}}{4}\iint(2\sigma x_{\mathbf{n}}v_{\mathbf{n}}
        +ix_{\mathbf{n}}^2-2iv_{\mathbf{n}}^2)f_0\,d x\,d v
        +O_\iota(\varepsilon q^{1+\iota}).
\]

For $J=I_S\cap[0,t]\neq\varnothing$ take $b=\min(t,4S)$.
By \eqref{Eq-3.20} and interpolation in \eqref{Eq-3.25},
\[
    \iint_{|v|\gtrsim q^{-1}}|g(s,x,v)|\,d x\,d v\lesssim\varepsilon q^{9/2},
    \qquad
    \|\mathcal{J}_\sigma(J,b)\|_{H^{1.52}_\xi}\lesssim\varepsilon S^{-0.47}.
\]
Since $|v|\gtrsim q^{-1}$ on $\operatorname{supp}a_g$, \eqref{Eq-2.13} and Sobolev embedding give,
on splitting at $S=q^{-9/4}$,
\[
    \left|\int_0^t e^{(t-s)\lambda_\sigma}\widehat J_\sigma(s,q\mathbf{n})\,d s\right|
        \lesssim\varepsilon\sum_S\min(Sq^{7/2},S^{-0.47})
        \lesssim\varepsilon q^{1.05}.
\]

\medskip
\noindent\textit{Step 2. The quadratic source.}
At $\xi=q\mathbf{n}$ set
\[
    \mathbb{T}=E\otimes E-\tfrac12|E|^2\mathrm{Id},\qquad
    \psi=\frac{\beta_\sigma+1}{q},\qquad
    \psi_g=\frac{\beta_\sigma^g+\mathrm{Id}}q .
\]
Since $E\rho=\operatorname{div}\mathbb{T}$, \eqref{Eq-2.14} gives
\begin{align}\tag{\ref*{Eq-8.13}a}\label{Eq-8.13a}
    \frac{\widehat B_\sigma-\widehat J_\sigma}{q}
        =\chi_0c_\sigma\Pi\left(i\widehat{\mathbb{T}}\mathbf{n}
        -\widehat{E h_\psi}-\int\psi_g\widehat{Eg}\,d v\right).
\end{align}
By Section~\ref{Subsec-2.3}, $\psi$ and its velocity derivatives grow at most polynomially,
$|\psi_g|\lesssim\langle v\rangle$ and $(\psi,\psi_g)\to2\sigma v_{\mathbf{n}}(1,\mathrm{Id})$
for fixed $v$. The last integral is $O(\varepsilon^2 S^{-3/2})$ on $I_S$
by \eqref{Eq-3.9} and \eqref{Eq-3.21}.

Write the right-hand side of \eqref{Eq-8.13a} as
$(\partial_s-\lambda_\sigma)\widetilde D+\widetilde H$.
Expand $E=E^{\mathrm{reg}}+\sum_{\nu'}U_{\nu'}$ and $h=h_p+u+h_{\mathrm{lo}}+h_{\mathrm{hi}}$.
In $\widetilde D$ divide the wave products in $\mathbb{T}$ and $E(h_p)_\psi$
by $\Delta_3$ as in Section~\ref{Subsec-2.4}. For $U_{\nu'}u_\nu$ take
\[
    \widehat U_{\nu'}(\xi-\ell)
        \left(\frac{\widehat u_\nu(\ell,v)}{\Delta_2}
          -\frac{\mu v\cdot\chi_\nu(\ell,v)\widehat W_\nu(\ell)}
                 {\Delta_2\Delta_3}\right),
\]
with the coefficients in \eqref{Eq-8.13a}. The second term cancels the source of $u_\nu$.
Thus $\widetilde H$ consists of the undivided terms minus the divided products
with one wave replaced by its source. Uniformly in $q,\mathbf{n}$,
\begin{align}\tag{\ref*{Eq-8.13}b}\label{Eq-8.13b}
    |\widetilde D(s)|\lesssim\varepsilon\sum_\nu\|U_\nu(s)\|_2,\qquad
    \int_{I_S}|\widetilde H(s)|\,d s\lesssim\varepsilon^2 S^{-0.49}.
\end{align}
Indeed, \eqref{Eq-2.26}, \eqref{Eq-3.34} and \eqref{Eq-4.16} give
\[
    \int_{I_S}\|(E^{\mathrm{reg}},B_\nu,C_\nu)(s)\|_2\,d s
        \lesssim\varepsilon S^{-1/2+\delta}.
\]
Insert $\chi_\nu$ in $\mathcal{A}_\nu$ and denote the result by $\mathcal{A}_{\nu,\chi}$.
By \eqref{Eq-2.14} and \eqref{Eq-2.18},
\[
    u_\nu^\flat(t)=\big[(\mathcal{A}_{\nu,\chi}W_\nu)^\flat(s)\big]_{s=0}^{s=t}
        -\int_0^t(\mathcal{A}_{\nu,\chi}B_\nu)^\flat(s)\,d s .
\]
The first bound in \eqref{Eq-8.5} still holds. With \eqref{Eq-2.18}, \eqref{Eq-3.9}
and \eqref{Eq-3.29} it gives
\[
    \|\langle v\rangle^N(u_\nu,h,h_p)(s)\|_2\lesssim_N\varepsilon
        \qquad(N\geq0).
\]
Since $|\Delta_j|\geq1/2$, Cauchy--Schwarz in $\ell$ bounds $\widetilde D$
and the terms in $\widetilde H$ containing $E^{\mathrm{reg}},B_\nu$ or $C_\nu$.

For fixed $q,\mathbf{n}$, apply \eqref{Eq-4.17} and Bernstein's inequality to obtain
\begin{align*}
    |(h_{\mathrm{hi}})_\psi|_S&\lesssim\varepsilon S^{-1+\delta},\\
    |(h_{\mathrm{lo}})_\psi|_S
        &\lesssim\varepsilon S^{-1+\delta}\sum_{S^{-1}\leq Q\leq1}Q^{-1/2}
        \lesssim\varepsilon S^{-1/2+\delta},\\
    \|\widehat{(h_{\mathrm{lo}})_\psi}\|_{2,1}
        &\lesssim\varepsilon S^{-1+\delta}\sum_{S^{-1}\leq Q\leq1}Q
        \lesssim\varepsilon S^{-1+\delta}.
\end{align*}
Pair the first bound with $|U_{\nu'}|_S\lesssim\varepsilon\sqrt S$ and
the second with $|Y_{\nu'}|_S\lesssim\varepsilon S^{-1/2+\delta}$ by (\rowref{II}).
For $W_{\nu'}$, \eqref{Eq-3.10} gives
\[
    \int_{I_S}|\widehat{W_{\nu'}(h_{\mathrm{lo}})_\psi}(s,\xi)|\,d s
        \lesssim\sqrt S\,\|\widehat W_{\nu'}\|_{\infty,\infty}
          \|\widehat{(h_{\mathrm{lo}})_\psi}\|_{2,1}
        \lesssim\varepsilon^2 S^{-1/2+\delta}.
\]
This proves \eqref{Eq-8.13b}.

\medskip
\noindent\textit{Step 3. The limit at zero frequency.}
For a.e.\ $s$, $\widetilde D$ and $\widetilde H$ extend continuously to $q=0$ in $(q,\mathbf{n})$.
Indeed, the velocity weights absorb the multipliers. Approximate by smooth compactly
supported inputs and use continuity of translations in $L^2_\xi$.
The same bounds give a majorant integrable on bounded time intervals.
Denote the right-hand side of \eqref{Eq-8.13a} by $R_\sigma$. Then
\[
    R_\sigma(s,0,\mathbf{n})
       =-\mathbf{n}\int\left[\tfrac{\sigma}{2}\mathbf{n}\cdot\mathbb{T}\mathbf{n}
           +iE_{\mathbf{n}}j_{\mathbf{n}}\right](s,x)\,d x.
\]
By \eqref{Eq-8.1}, \eqref{Eq-2.26} and \eqref{Eq-8.13b}, $\widetilde D(t)\to0$ uniformly.
Integrate on a finite interval, let $q\downarrow0$ and then send its upper endpoint to infinity. Thus
\begin{align*}
    \int_t^\infty e^{-i\sigma s}R_\sigma(s,0,\mathbf{n})\,d s
        &=-e^{-i\sigma t}\widetilde D(t,0,\mathbf{n})
          +\int_t^\infty e^{-i\sigma s}\widetilde H(s,0,\mathbf{n})\,d s\\
        &=O\left(\varepsilon\sum_\nu\|U_\nu(t)\|_2
           +\varepsilon^2(1+t)^{-0.49}\right).
\end{align*}
This proves uniform convergence in \eqref{Eq-8.9}. The truncated integrals are polynomials
of degree at most three in $\mathbf{n}$. Hence the limit is $O_k(\varepsilon^2)$ in $C^k(\mathbb{S}^2)$.

For $q>0$,
\begin{align*}
    \int_0^t e^{(t-s)\lambda_\sigma}R_\sigma(s,q,\mathbf{n})\,d s
        &=\widetilde D(t)-e^{t\lambda_\sigma}\widetilde D(0)
          +\int_0^t e^{(t-s)\lambda_\sigma}\widetilde H(s)\,d s\\
        &=e^{t\lambda_\sigma(q)}
           \int_0^\infty e^{-i\sigma s}R_\sigma(s,0,\mathbf{n})\,d s+o(1).
\end{align*}
For the last equality pass to the limit on a fixed interval and use \eqref{Eq-8.13b}
on the tail. The first line is $O(\varepsilon^2)$ uniformly in $t,q$.
Together with Step~1 and \eqref{Eq-2.14}, this proves \eqref{Eq-8.13}.

\medskip
\noindent\textit{Step 4. The projection at the origin.}
For $a\in H^2_\xi$, $\Pi_0 a=b+c$ and $t\geq2$, we have
\begin{align}\tag{\ref*{Eq-8.13}c}\label{Eq-8.13c}
    t^{3/2}\|\mathcal{F}^{-1}(e^{it\Omega}\Pi_0a)\|_\infty
        \lesssim\|b\|_\infty+t^{3/4}\|c\|_2+t^{-1/4}\|a\|_{H^2_\xi}.
\end{align}
Put $d=t^{-1/2}$. Average over $q\leq c'd$, where $\chi_0=1$.
Since $\int_{\mathbb{S}^2}|\Pi(\mathbf{n})z|^2\,d\mathbf{n}=4\pi|z|^2/3$ and $H^2\subset C^{0,1/2}$,
\[
    |a(0)|\lesssim\|b\|_\infty+d^{-3/2}\|c\|_2+d^{1/2}\|a\|_{H^2_\xi}.
\]
Apply Lemma~\ref{Lem-3.1} with $\gamma=0$ to $\Pi_0 a(0)$.
For $h'=\Pi_0(a-a(0))$, Hardy's inequality along rays and then in $\mathbb{R}^3$ gives
\[
    \|(a-a(0))/q^2\|_2\lesssim\|\nabla_\xi a/q\|_2
       \lesssim\|\nabla_\xi^2a\|_2,\qquad
    \|h'\|_{H^2_\xi}\lesssim\|a\|_{H^2_\xi}.
\]
Here one first takes $a$ smooth and passes to the limit by density.
Set $\mathcal{F}^{-1}h'_d(y)=\varphi(dy)\mathcal{F}^{-1}h'(y)$. Then
\begin{align*}
    \|\nabla_\xi^j h'_d\|_\infty
       &\lesssim_j d^{-j}\big(\|b\|_\infty+d^{-3/2}\|c\|_2+|a(0)|\big)
            \qquad(0\leq j\leq4),\\
    \|\mathcal{F}^{-1}(h'-h'_d)\|_1
       &\lesssim\|\langle y\rangle^{-2}\|_{L^2(|y|\geq1/d)}\|h'\|_{H^2_\xi}
        \lesssim d^{1/2}\|a\|_{H^2_\xi}.
\end{align*}
Insert a smooth cutoff supported in the enlarged ball and equal to one on the pole ball.
Apply the last assertion of Lemma~\ref{Lem-3.1} to $h'_d$ and the $O(t^{-3/2})$ kernel bound to $h'-h'_d$.
This proves \eqref{Eq-8.13c}.

\medskip
\noindent\textit{Step 5. Comparison with the leading wave.}
Put $p_0=-(P_*-iJ_*)/2$, $p_1(\xi)=q a_{+,1}(\mathbf{n})$.
With $\chi_{\mathrm{ext}}$ the cutoff in Step~4, set
\[
    a=\chi_{\mathrm{ext}}(\mathsf{A}_+(t)-e^{-t\gamma}p_m),\qquad
    c=-\mathbf1_{\{q\leq2r_t\}}e^{-it\Omega}\widehat D_+,\qquad
    b=\Pi_0 a-c.
\]
By Step~3, $|\nabla_\xi^2p_1|\lesssim\varepsilon/q$ near zero. Hence
$\|a\|_{H^2_\xi}\lesssim\varepsilon t^{0.02}$ by \eqref{Eq-2.7} and \eqref{Eq-3.7}.
By \eqref{Eq-2.23} and Section~\ref{Subsec-8.1},
\[
    b=\begin{cases}
        e^{-it\Omega}(\widehat W_+-\widehat{\mathfrak{E}}),&q\leq2r_t,\\
        \Pi_0 a=O(\varepsilon t^{-0.35}),&q>2r_t.
    \end{cases}
\]
By \eqref{Eq-8.13} and \eqref{Eq-3.10}, for $j=0,1$,
\[
    \|q^jb\|_\infty=o(r_t^{m+j}),\qquad
    \|q^jb\|_2=o(r_t^{3/2+m+j}),\qquad
    \|q^jc\|_2\lesssim\varepsilon t^{-3/2}.
\]
The second bound uses the volume of $q\leq2r_t$. Apply \eqref{Eq-8.13c}
to $a$ and $i\xi_k a$, and Plancherel for the $L^2$ bounds. Since
$\|D_+(t)\|_{X(t)}=o(\ell_t^{-m})$ by \eqref{Eq-3.10}, \eqref{Eq-4.18} and bounded Fourier support,
this proves \eqref{Eq-8.12}. For \eqref{Eq-8.11} omit $e^{-t\gamma}p_m$ and use
the first bound in \eqref{Eq-8.13}. For bounded $t$ use \eqref{Eq-8.1}.
\end{proof}

Now \eqref{Eq-8.2} and Proposition~\ref{Prop-8.2} give \eqref{Eq-1.12}.
By \eqref{Eq-2.26}, \eqref{Eq-8.5} and \eqref{Eq-8.11},
\begin{align*}
    \Big\|\langle v\rangle^6\big(\mathscr{P}_t-\sum_\sigma\mathcal{A}_\sigma^0W_\sigma(t)\big)\Big\|_2
        &\lesssim\|Y_+(t)\|_2+\|\nabla W_+(t)\|_2
        \lesssim\varepsilon\ell_t^{-5/2-m}.
\end{align*}
Since $W_-=\overline{W_+}$, the sum equals $2\mu v\cdot\Im W_+(t)$.
Thus \eqref{Eq-8.7} yields
\begin{align}\label{Eq-8.14}
    \|\langle v\rangle^6(f^\flat(t)-f_\infty-2\mu(v)v\cdot\Im W_+(t,z+tv))\|_2
        \lesssim\varepsilon\ell_t^{-5/2-m}.
\end{align}
For $m=1$, \eqref{Eq-8.2}, \eqref{Eq-8.11} and \eqref{Eq-8.14} give
the extra factor $\ell_t^{-1}$ in Remark~\ref{Rem-1.4}.

\subsection{The mean square limits}\label{Subsec-8.4}
By Section~\ref{Subsec-8.1}, $e^{-t\gamma(r_tu)}\to\mathbf1_{\{u<1\}}$ for fixed $u>0$.
Dominated convergence on $0<u<2$ and monotonicity of $\gamma$ on $[2r_t,q_0]$ give
\[
    \big\|\chi_0 e^{-t\gamma}-\mathbf1_{\{q<r_t\}}\big\|_{L^2_\xi}=o(r_t^{3/2}).
\]
Thus \eqref{Eq-8.10}--\eqref{Eq-8.12} yield
\[
    \widehat W_\sigma(t,\xi)=
        \mathbf1_{\{q<r_t\}}e^{it\sigma\Omega(q)}a_{\sigma,0}(\mathbf{n})
        +o_{L^2_\xi}(r_t^{3/2}).
\]
Here $a_{\sigma,0}=0$ if $m=1$. The two signs are asymptotically orthogonal.
Indeed, $\Omega'(q)=3q+O(q^3)$ gives
\[
    \left|\int_0^{r_t}e^{2it\Omega(q)}q^2\,d q\right|
        \lesssim\frac1t\left(\frac{r_t^2}{\Omega'(r_t)}
             +\int_0^{r_t}\left|\left(\frac{q^2}{\Omega'(q)}\right)'\right|\,d q\right)
        \lesssim\frac{r_t}{t}=o(r_t^3).
\]
The diagonal terms agree for $2\Re W_+$ and $2\Im W_+$.
In \eqref{Eq-8.14} set $x=z+tv$. By radial symmetry,
\[
    \int\langle v\rangle^{12}\mu^2 v\otimes v\,d v
        =\mathrm{Id}\int\langle v\rangle^{12}\mu^2 v_1^2\,d v.
\]
By Plancherel, \eqref{Eq-8.2} and \eqref{Eq-8.14},
\begin{equation}\label{Eq-8.15}
    \lim_{t\to\infty}r_t^{-3}
    \begin{pmatrix}
        \|E(t)\|_2^2\\
        \|\langle v\rangle^6(f^\flat(t)-f_\infty)\|_2^2
    \end{pmatrix}
    =
    \frac{\sum_\sigma\int_{\mathbb{S}^2}|a_{\sigma,0}(\mathbf{n})|^2\,d \mathbf{n}}{3(2\pi)^3}
    \begin{pmatrix}
        1\\
        \displaystyle\int_{\mathbb{R}^3}\langle v\rangle^{12}\mu(v)^2v_1^2\,d v
    \end{pmatrix}.
\end{equation}
By \eqref{Eq-8.8},
\[
    \sum_\sigma\int_{\mathbb{S}^2}|a_{\sigma,0}(\mathbf{n})|^2\,d\mathbf{n}
        =\frac12\int_{\mathbb{S}^2}\big((\mathbf{n}\cdot P_*)^2+(\mathbf{n}\cdot J_*)^2\big)\,d\mathbf{n}
        =\frac{2\pi}{3}\big(|P_*|^2+|J_*|^2\big).
\]
This proves \eqref{Eq-1.13}. For $(P_*,J_*)\neq(0,0)$ both limits in \eqref{Eq-8.15}
are positive, so both rates in \eqref{Eq-1.10} are sharp.

\subsection{The maximum of the electric field}\label{Subsec-8.5}
Assume $m=0$ and put $b=-(P_*-iJ_*)/2$. For $|x|\lesssim\sqrt t$, the stationary point
in \eqref{Eq-8.10} lies within $O(t^{-1/2})$ of the singularity of
$a_{+,0}=\Pi(\mathbf{n})b$ at $\xi=0$. The quadratic part of the phase gives
\begin{equation}\label{Eq-8.16}
    I(u)=\int_0^1 s^2e^{-ius^2}\,d s,\qquad
        \mathcal{J}(u,\omega)=e^{-iu}\Pi(\omega)+I(u)(\mathrm{Id}-3\Pi(\omega))
\end{equation}
with $u=|x|^2/(6t)$ and $\omega=x/|x|$. Since $\mathcal{J}(0,\omega)=\mathrm{Id}/3$,
any $\omega$ will do at $x=0$. Set
\begin{align*}
    \mathfrak{d}&=(6\pi)^{-3/2},\qquad A_0=\max_{\omega\in\mathbb{S}^2}|\Pi(\omega)b|,\\
    \mathfrak{M}_b(\theta)&=\sup_{u\geq0,\,\omega\in\mathbb{S}^2}
        |\Re(e^{i\theta}\mathcal{J}(u,\omega)b)|.
\end{align*}

\bookmark[level=3,dest=theorem.8.3]{Lemma 8.3. The maximum of the leading field}
\begin{lemma}[The maximum of the leading field]\label{Lem-8.3}
Assume $(P_*,J_*)\neq(0,0)$. As $t\to\infty$,
\begin{align}
    t^{3/2}\|2\Re\mathfrak{E}(t)\|_\infty
        &=2\mathfrak{d}\,\mathfrak{M}_b(t+3\pi/4)+o(1), \label{Eq-8.17}\\
    t^{3/2}r_t^{-1}\|2\Re\operatorname{div}\mathfrak{E}(t)\|_\infty
        &=2\mathfrak{d} A_0+o(1). \label{Eq-8.18}
\end{align}
The function $\mathfrak{M}_b$ is positive, continuous and $\pi$-periodic.
It is constant precisely when $P_*\cdot J_*=0$ and $|P_*|=|J_*|$.
\end{lemma}
\begin{proof}
Write $H_0=\mathfrak{E}$, $H_1=\operatorname{div}\mathfrak{E}$ and
$A^{[0]}(\mathbf{n})=\Pi(\mathbf{n})b$, $A^{[1]}(\mathbf{n})=i\mathbf{n}\cdot b$.
With $y=x/\sqrt t$ and $\zeta=\sqrt t\,\xi$, \eqref{Eq-8.10} gives
\begin{align*}
    t^{3/2}r_t^{-j}e^{-it}H_j(t,x)
        &=(2\pi)^{-3}\int e^{i\Phi_y(\zeta)}a_{j,t}(\zeta)\,d\zeta,\qquad j=0,1,\\
    \Phi_y(\zeta)&=y\cdot\zeta+t(\Omega(\xi)-1),\qquad
    a_{j,t}(\zeta)=(q/r_t)^j\chi_0(\xi)e^{-t\gamma(q)}A^{[j]}(\mathbf{n}).
\end{align*}

\medskip
\noindent\textit{Step 1. The region $|y|\to\infty$.}
Extend $\Omega$ as in Section~\ref{Subsec-2.3}, uniformly convex and quadratic at infinity.
At the stationary point,
\[
    \nabla\Omega(\xi_*)=-x/t,\qquad \xi_*=-q_*\omega,\qquad
    \zeta_*=\sqrt t\,\xi_*,\qquad |\zeta_*|\sim |y|.
\]
Splitting at $q=2r_t$ and using \eqref{Eq-2.6}--\eqref{Eq-2.7} gives
\[
    |\partial_\zeta^\alpha a_{j,t}(\zeta)|
        \lesssim_\alpha |b|\big(|\zeta|^{-1}+t^{-1/2}\ell_t^4\big)^{|\alpha|}
        \qquad(\zeta\neq0).
\]
Let $\psi(\zeta)=1-\chi(|\zeta|)$. Since $|\nabla\Phi_y|\gtrsim|\zeta-\zeta_*|$,
$N>3$ integrations by parts give, for $R\geq2$,
\[
    \left|\int e^{i\Phi_y}a_{j,t}(\zeta)\psi(\zeta)
            \psi\big((\zeta-\zeta_*)/R\big)\,d\zeta\right|
        \lesssim_N |b|\int_R^\infty r^{2-N}\,d r
        \lesssim_N |b|R^{3-N}.
\]
On the support of $1-\psi$ one integration by parts gives $O(|b|/|\zeta_*|)$
since $|\zeta|^{-1}$ is locally integrable.

For $|z|\leq2R$ and fixed $R$,
\begin{align*}
    a_{j,t}(\zeta_*+z)&=a_{j,t}(\zeta_*)+o(1),\\
    \Phi_y(\zeta_*+z)&=\Phi_y(\zeta_*)+\tfrac12 z\cdot\nabla^2\Omega(\xi_*)z
        +O_R(t^{-1/2}).
\end{align*}
Let $t,|y|\to\infty$, then $R\to\infty$. The same tail bound holds for the quadratic phase.
Since $a_{j,t}(\zeta_*)=o(1)$ away from $q_*=0$, we may replace
$\det\nabla^2\Omega(\xi_*)$ by $\det\nabla^2\Omega(0)=27$ in the Gaussian integral. Thus
\begin{align}\tag{\ref*{Eq-8.18}a}\label{Eq-8.18a}
    t^{3/2}r_t^{-j}H_j(t,x)
        =\mathfrak{d}\,e^{it(\Omega(q_*)-q_*\Omega'(q_*))+3\pi i/4}
            a_{j,t}(\zeta_*)+o(1).
\end{align}

\medskip
\noindent\textit{Step 2. Bounded $y$.}
By the tail estimate and dominated convergence on compact sets,
\begin{align*}
    t^{3/2}r_t^{-1}H_1(t,\sqrt t\,y)&=o(1),\\
    t^{3/2}e^{-it}H_0(t,\sqrt t\,y)&=
        \left(\int e^{iy\cdot\zeta+3i|\zeta|^2/2}\Pi(\zeta)
              \frac{d\zeta}{(2\pi)^3}\right)b+o(1).
\end{align*}
Insert $e^{-\alpha|\zeta|^2}$ in the matrix integral and call it $B_\alpha(y)$.
Replacing $\Pi(\zeta)$ by $-|\zeta|^{-2}$ gives a radial function with Hessian $B_\alpha$.
For $r=|y|$ the tangential eigenvalue $F_\alpha(r)$ satisfies
\begin{align*}
    B_\alpha&=F_\alpha\mathrm{Id}+rF_\alpha'\Pi(\omega),\qquad
        (r^3F_\alpha)'=r^2\operatorname{tr}B_\alpha,\\
    \operatorname{tr}B_\alpha&\longrightarrow
        \mathfrak{d}\,e^{3\pi i/4-ir^2/6}\qquad(\alpha\downarrow0).
\end{align*}
The tail bound is uniform in $\alpha$. Integrating from $0$ to $r$ yields
$F_\alpha(r)\to\mathfrak{d}\,e^{3\pi i/4}I(r^2/6)$. Thus, by \eqref{Eq-8.16}, locally uniformly in $y$,
\begin{align}\tag{\ref*{Eq-8.18}b}\label{Eq-8.18b}
    t^{3/2}H_0(t,\sqrt t\,y)
        =\mathfrak{d}\,e^{i(t+3\pi/4)}\mathcal{J}(|y|^2/6,\omega)b+o(1).
\end{align}

\medskip
\noindent\textit{Step 3. The two suprema.}
Boundedness of $\mathcal{J}$ gives Lipschitz continuity of $\mathfrak{M}_b$.
Periodicity is immediate. Choose $|\omega\cdot b|=A_0$ and let $u\to\infty$
with $e^{i(\theta-u)}\omega\cdot b$ real. Since $I(u)\to0$, $\mathfrak{M}_b(\theta)\geq A_0>0$.

Let $t\to\infty$ with $t+3\pi/4\to\theta$ modulo $2\pi$.
At maximizing points for $|2\Re H_0|$ pass to a subsequence realizing the upper limit.
For bounded $y$ use \eqref{Eq-8.18b}. For $|y|\to\infty$ use \eqref{Eq-8.18a} and $A_0\leq\mathfrak{M}_b(\theta)$.
In both cases the upper limit is at most $2\mathfrak{d}\,\mathfrak{M}_b(\theta)$.
Conversely, take $x=\sqrt{6ut}\,\omega$ with $u,\omega$ fixed. Then
\[
    \liminf t^{3/2}\|2\Re H_0(t)\|_\infty
       \geq 2\mathfrak{d}|\Re(e^{i\theta}\mathcal{J}(u,\omega)b)|.
\]
Taking the supremum proves \eqref{Eq-8.17}.

For every $\alpha>0$, $(q/r_t)e^{-t\gamma(q)}=o(1)$ uniformly for
$(1+\alpha)r_t\leq q\leq q_0$. Letting $\alpha\downarrow0$ in the bound from Steps~1 and~2 gives
\[
    \limsup_{t\to\infty}t^{3/2}r_t^{-1}\|2\Re H_1(t)\|_\infty\leq 2\mathfrak{d} A_0.
\]
For the reverse bound, fix $0<c<1$ and $\omega$ with $|\omega\cdot b|=A_0$.
Set $x=t\Omega'(q_*)\omega$. Since
\[
    \frac{d}{d q}\big[t(\Omega(q)-q\Omega'(q))\big]=-tq\Omega''(q),
\]
we may take $q_*=cr_t+O_c((tr_t)^{-1})$ so that the leading term in \eqref{Eq-8.18a} is real.
Then $|y|\to\infty$ and $t\gamma(q_*)\to0$. The lower limit is at least $2\mathfrak{d} cA_0$.
Let $c\uparrow1$ to obtain \eqref{Eq-8.18}.

\medskip
\noindent\textit{Step 4. Dependence on the phase.}
A phase change of $b$ translates $\theta$ and a real rotation preserves $\mathfrak{M}_b$.
Diagonalizing the Gram matrix of $\Re b,\Im b$ by a phase change and dividing by $A_0$, we reduce to
\[
    b=e_1+i\varkappa e_2,\qquad 0\leq\varkappa\leq1.
\]
If $\varkappa=1$, every phase change is a rotation. This is precisely the
case $P_*\cdot J_*=0$, $|P_*|=|J_*|$.

Suppose $\varkappa<1$. The tangential and radial eigenvalues of $\mathcal{J}$
are $F=I(u)$ and $G=e^{-iu}-2F$. Integration by parts gives
\begin{align*}
    2iuF&=I_0-e^{-iu},\qquad G=e^{-iu}(1-i/u)+iI_0/u,\\
    I_0&=\int_0^1 e^{-ius^2}\,d s
        =\frac{\sqrt\pi}{2\sqrt u}e^{-\pi i/4}+O(u^{-1}),
\end{align*}
where the error comes from the Fresnel tail. Take $u=2k\pi-\pi/4$, $\theta=u$ and $\omega=e_1$.
For large $k$,
\[
    \mathfrak{M}_b(u)\geq\Re(e^{iu}G)
        =1+\frac{\sqrt\pi}{2u^{3/2}}+O(u^{-2})>1.
\]
Thus $K=\max_\theta\mathfrak{M}_b(\theta)^2>1$. As $\mathcal{J}(0,\omega)=\mathrm{Id}/3$
and $F\to0$ at infinity, the maximizing $u$ lie in a compact subinterval of $(0,\infty)$.

Put $a=\Re(e^{i\theta}Fb)$, $c=\Re(e^{i\theta}Gb)$. Then
\[
    |\Re(e^{i\theta}\mathcal{J} b)|^2
        =|a|^2+(\omega\cdot c)^2-(\omega\cdot a)^2.
\]
In the $e_1,e_2$ plane a direction orthogonal to $a$ makes the last two terms
nonnegative. Thus the maximum over $\omega$ is attained in this plane.
It equals the larger eigenvalue of $cc^{\mathsf{T}}+(Ja)(Ja)^{\mathsf{T}}$, where $J$ is rotation by $\pi/2$.
Evaluating the characteristic polynomial at $K$ gives
\[
    (K-|c|^2)(K-|a|^2)-\varkappa^2\big(\Im(G\overline F)\big)^2\geq0,
\]
since $|c\cdot Ja|=\varkappa|\Im(G\overline F)|$. Equality holds at every maximizer.

Replace $e^{i\theta}$ in $a,c$ by $X+iY$ and put $r^2=X^2+Y^2$. The
corresponding homogeneous quartic is
\[
    p_u(X,Y)=(Kr^2-|c|^2)(Kr^2-|a|^2)-\varkappa^2r^4(\Im(G\overline F))^2.
\]
By nonnegativity each maximizing direction is a multiple root.
The discriminant is real analytic in $u$. Along $u=2k\pi$, $F\to0$ and $G\to1$. Hence
\[
    p_{2k\pi}(X,Y)\longrightarrow
       K(X^2+Y^2)\big((K-1)X^2+(K-\varkappa^2)Y^2\big).
\]
The limit has four distinct complex projective roots. Thus the discriminant has only
finitely many zeros in the maximizing interval. For each $u>0$, the coefficient of
$e^{4i\theta}$ in $p_u(\cos\theta,\sin\theta)$ is $(1-\varkappa^2)^2F^2G^2/16\neq0$,
since $|I_0|<1$ and $|F|\leq1/3$.
Only finitely many phases modulo $\pi$ maximize $\mathfrak{M}_b$.
\end{proof}

By \eqref{Eq-8.2} and \eqref{Eq-8.12}, for $m=0$,
\[
    t^{3/2}\left(\|E-2\Re\mathfrak{E}\|_\infty
       +r_t^{-1}\|\rho-2\Re\operatorname{div}\mathfrak{E}\|_\infty\right)=o(1).
\]
By Lemma~\ref{Lem-8.3}, \eqref{Eq-1.14} holds with
$\mathcal{M}(t)=2\mathfrak{d}\,\mathfrak{M}_b(t+3\pi/4)$ and
$t^{3/2}r_t^{-1}\|\rho(t)\|_\infty\to2\mathfrak{d} A_0$.
This proves Remark~\ref{Rem-1.4} and Theorem~\ref{Thm-1.2}.

\medskip
\noindent\textbf{Acknowledgement.}
Feimin Huang is partially  supported by the National Key
R\&D Program of China (Grant No.~2021YFA1000800), and the National Natural Science Foundation of China (Grant No.~12288201). Jingpeng Wu is  supported by the National Natural Science Foundation of China (Grant No.~12501282). Hang Xiong is supported by the National Natural Science Foundation of China (Grant No.~12601438). 

\medskip
\noindent\textbf{Conflict of Interest.}
The authors declare that they have no conflict of interest.

\medskip
\noindent\textbf{AI Disclosure.}
This work was carried out with substantial assistance from generative AI tools.
Some of the ideas presented here were inspired by the treatment of wave--particle resonance in the authors' recent paper~\cite{Huang-Wu-Xiong-VM-2026} on the nonrelativistic Vlasov--Maxwell system.
The authors take full responsibility for the validity of the mathematical results, the accuracy of the references, and the final version of the manuscript.

\renewcommand{\bibliofont}{\small}


\begin{thebibliography}{99}
\setlength{\itemsep}{0.20\baselineskip plus 1pt minus 1pt}

\bibitem{Bedrossian-AnnPDE-2017}
Bedrossian, J.: Suppression of plasma echoes and Landau damping in Sobolev
spaces by weak collisions in a Vlasov--Fokker--Planck equation.
{\it Ann. PDE} {\bf 3}, Paper~No.~19,~2017.

\bibitem{Bedrossian-TJM-2021}
Bedrossian, J.: Nonlinear echoes and Landau damping with insufficient
regularity.
{\it Tunis. J. Math.} {\bf 3}, 121--205,~2021.

\bibitem{Bedrossian-Ionescu-Masmoudi-Pausader-Wang-Widmayer-prep}
Bedrossian, J., Ionescu, A.~D., Masmoudi, N., Pausader, B., Wang, X.
and Widmayer, K.: Landau damping for the Vlasov--Poisson system in
$\mathbb{R}^3$, I: Slowly decaying equilibria.
{\it In preparation}.

\bibitem{Bedrossian-Masmoudi-Mouhot-AnnPDE-2016}
Bedrossian, J., Masmoudi, N. and Mouhot, C.: Landau damping: paraproducts
and Gevrey regularity.
{\it Ann. PDE} {\bf 2}, Paper~No.~4,~2016.

\bibitem{Bedrossian-Masmoudi-Mouhot-CPAM-2018}
Bedrossian, J., Masmoudi, N. and Mouhot, C.: Landau damping in finite
regularity for unconfined systems with screened interactions.
{\it Comm. Pure Appl. Math.} {\bf 71}, 537--576,~2018.

\bibitem{Bedrossian-Masmoudi-Mouhot-JMA-2022}
Bedrossian, J., Masmoudi, N. and Mouhot, C.: Linearized wave-damping
structure of Vlasov--Poisson in $\mathbb{R}^3$.
{\it SIAM J. Math. Anal.} {\bf 54}, 4379--4406,~2022.

\bibitem{Bedrossian-Zhao-Zi-CMP-2025}
Bedrossian, J., Zhao, W. and Zi, R.: Landau damping, collisionless limit,
and stability threshold for the Vlasov--Poisson equation with nonlinear
Fokker--Planck collisions.
{\it Comm. Math. Phys.} {\bf 406}, Paper~No.~166,~2025.

\bibitem{Benedetto-Caglioti-Gagnebin-Iacobelli-Rossi-AIHP-2026}
Benedetto, D., Caglioti, E., Gagnebin, A., Iacobelli, M. and Rossi, S.:
Scattering problem for Vlasov-type equations on the $d$-dimensional torus
with Gevrey data.
{\it Ann. Inst. H. Poincar\'e C Anal. Non Lin\'eaire} {\bf 43}, 835--881,~2026.

\bibitem{Boltzmann-1872}
Boltzmann, L.: Weitere Studien \"uber das W\"armegleichgewicht unter
Gasmolek\"ulen.
{\it Sitzungsber. Akad. Wiss. Wien, Abt. II} {\bf 66}, 275--370,~1872.

\bibitem{Cercignani-1988}
Cercignani, C.: {\it The Boltzmann Equation and Its Applications}.
Applied Mathematical Sciences, Vol.~67, Springer-Verlag, New York 1988.

\bibitem{Chaturvedi-Luk-Nguyen-JAMS-2023}
Chaturvedi, S., Luk, J. and Nguyen, T.~T.: The Vlasov--Poisson--Landau
system in the weakly collisional regime.
{\it J. Amer. Math. Soc.} {\bf 36}, 1103--1189,~2023.

\bibitem{Desvillettes-Villani-IM-2005}
Desvillettes, L. and Villani, C.: On the trend to global equilibrium for
spatially inhomogeneous kinetic systems: the Boltzmann equation.
{\it Invent. Math.} {\bf 159}, 245--316,~2005.

\bibitem{Gagnebin-Iacobelli-JDE-2023}
Gagnebin, A. and Iacobelli, M.: Landau damping on the torus for the
Vlasov--Poisson system with massless electrons.
{\it J. Differential Equations} {\bf 376}, 154--203,~2023.

\bibitem{Glassey-1996}
Glassey, R.~T.: {\it The Cauchy Problem in Kinetic Theory}.
Society for Industrial and Applied Mathematics, Philadelphia 1996.

\bibitem{Glassey-Schaeffer-TTSP-1994}
Glassey, R. and Schaeffer, J.: Time decay for solutions to the
linearized Vlasov equation.
{\it Transport Theory Statist. Phys.} {\bf 23}, 411--453,~1994.

\bibitem{Glassey-Schaeffer-CPDE-1995}
Glassey, R. and Schaeffer, J.: On time decay rates in Landau damping.
{\it Comm. Partial Differential Equations} {\bf 20}, 647--676,~1995.

\bibitem{Grenier-Nguyen-Rodnianski-MRL-2021}
Grenier, E., Nguyen, T.~T. and Rodnianski, I.: Landau damping for analytic
and Gevrey data.
{\it Math. Res. Lett.} {\bf 28}, 1679--1702,~2021.

\bibitem{Grenier-Nguyen-Rodnianski-JMA-2022}
Grenier, E., Nguyen, T.~T. and Rodnianski, I.: Plasma echoes near stable
Penrose data.
{\it SIAM J. Math. Anal.} {\bf 54}, 940--953,~2022.

\bibitem{Han-Kwan-Nguyen-Rousset-AnnPDE-2021}
Han-Kwan, D., Nguyen, T.~T. and Rousset, F.: Asymptotic stability of
equilibria for screened Vlasov--Poisson systems via pointwise dispersive
estimates.
{\it Ann. PDE} {\bf 7}, Paper~No.~18,~2021.

\bibitem{Han-Kwan-Nguyen-Rousset-CMP-2021}
Han-Kwan, D., Nguyen, T.~T. and Rousset, F.: On the linearized
Vlasov--Poisson system on the whole space around stable homogeneous
equilibria.
{\it Comm. Math. Phys.} {\bf 387}, 1405--1440,~2021.

\bibitem{Han-Kwan-Nguyen-Rousset-AnnPDE-2025}
Han-Kwan, D., Nguyen, T.~T. and Rousset, F.: Linear Landau damping for
the Vlasov--Maxwell system in $\mathbb{R}^3$.
{\it Ann. PDE} {\bf 11}, Paper~No.~26,~2025.

\bibitem{Hoefer-Winter-APDE-2024}
H\"ofer, R.~M. and Winter, R.: A fast point charge interacting with the
screened Vlasov--Poisson system.
{\it Anal. PDE} {\bf 17}, 2451--2507,~2024.

\bibitem{Huang-Wu-Xiong-VM-2026}
Huang, F., Wu, J. and Xiong, H.: Finite-time blowup in the
nonrelativistic Vlasov--Maxwell system.
{\it Submitted to arXiv}, 2026.

\bibitem{Huang-Nguyen-Xu-KRM-2025}
Huang, L., Nguyen, Q.-H. and Xu, Y.: Sharp estimates for screened
Vlasov--Poisson system around Penrose-stable equilibria in
$\mathbb{R}^d$, $d\geq 3$.
{\it Kinet. Relat. Models} {\bf 18}, 186--251,~2025.

\bibitem{Huang-Nguyen-Xu-JMA-2025}
Huang, L., Nguyen, Q.-H. and Xu, Y.: Nonlinear Landau damping for the 2D
Vlasov--Poisson system with massless electrons around Penrose-stable
equilibrium.
{\it SIAM J. Math. Anal.} {\bf 57}, 1939--1963,~2025.

\bibitem{Ionescu-Nguyen-arXiv-2026}
Ionescu, A.~D. and Nguyen, Q.-H.: Nonlinear Landau damping for the
unconfined Vlasov--Poisson system in 2D.
{\it Preprint}, \href{https://arxiv.org/abs/2609.28251}{arXiv:2609.28251}, 2026.

\bibitem{Ionescu-Pausader-Wang-Widmayer-CQG-2023}
Ionescu, A.~D., Pausader, B., Wang, X. and Widmayer, K.: On the stability
of homogeneous equilibria in the Vlasov--Poisson system on $\mathbb{R}^3$.
{\it Classical Quantum Gravity} {\bf 40}, Paper~No.~185007,~2023.

\bibitem{Ionescu-Pausader-Wang-Widmayer-AnnPDE-2024}
Ionescu, A.~D., Pausader, B., Wang, X. and Widmayer, K.: Nonlinear Landau
damping for the Vlasov--Poisson system in $\mathbb{R}^3$: the Poisson
equilibrium.
{\it Ann. PDE} {\bf 10}, Paper~No.~2,~2024.

\bibitem{Ionescu-Pausader-Wang-Widmayer-arXiv-2024}
Ionescu, A.~D., Pausader, B., Wang, X. and Widmayer, K.: Nonlinear Landau
damping and wave operators in sharp Gevrey spaces.
{\it Preprint}, \href{https://arxiv.org/abs/2405.04473}{arXiv:2405.04473}, 2024.

\bibitem{Landau-JPhys-1946}
Landau, L.~D.: On the vibrations of the electronic plasma.
{\it J. Phys. (USSR)} {\bf 10}, 25--34,~1946.

\bibitem{Li-Nguyen-Xue-arXiv-2026}
Li, H., Nguyen, Q.-H. and Xue, Z.: Pointwise wave--damping for
linearized Vlasov--Poisson: compactly supported radial equilibria
and relativistic applications.
{\it Preprint}, \href{https://arxiv.org/abs/2610.26600}{arXiv:2610.26600}, 2026.

\bibitem{Lin-Zeng-CMP-2011}
Lin, Z. and Zeng, C.: Small BGK waves and nonlinear Landau damping.
{\it Comm. Math. Phys.} {\bf 306}, 291--331,~2011.

\bibitem{Lions-Perthame-IM-1991}
Lions, P.-L. and Perthame, B.: Propagation of moments and regularity for
the 3-dimensional Vlasov--Poisson system.
{\it Invent. Math.} {\bf 105}, 415--430,~1991.

\bibitem{Malmberg-Wharton-PRL-1964}
Malmberg, J.~H. and Wharton, C.~B.: Collisionless damping of electrostatic
plasma waves.
{\it Phys. Rev. Lett.} {\bf 13}, 184--186,~1964.

\bibitem{Mouhot-Villani-ActaMath-2011}
Mouhot, C. and Villani, C.: On Landau damping.
{\it Acta Math.} {\bf 207}, 29--201,~2011.

\bibitem{Nguyen-Wei-Zhang-AMS-2025}
Nguyen, Q.-H., Wei, D. and Zhang, Z.: A new proof of nonlinear Landau
damping for the 3D Vlasov--Poisson system near Poisson equilibrium.
{\it Acta Math. Sci. Ser. B (Engl. Ed.)} {\bf 45}, 2669--2684,~2025.

\bibitem{Nguyen-arXiv-2024a}
Nguyen, Toan T.: A new framework for particle-wave interaction.
{\it Preprint}, \href{https://arxiv.org/abs/2410.13703}{arXiv:2410.13703}, 2024.

\bibitem{Nguyen-arXiv-2024b}
Nguyen, Toan T.: Landau damping below survival threshold.
{\it Preprint}, \href{https://arxiv.org/abs/2412.18620}{arXiv:2412.18620}, 2024.

\bibitem{Nguyen-arXiv-2025}
Nguyen, Toan T.: Remarks on Landau damping.
{\it Preprint}, \href{https://arxiv.org/abs/2505.10058}{arXiv:2505.10058}, 2025.

\bibitem{Nguyen-JFA-2026}
Nguyen, Toan T.: Landau damping and survival threshold.
{\it J. Funct. Anal.} {\bf 290}, Paper~No.~111357,~2026.

\bibitem{Nguyen-KRM-2020}
Nguyen, Trinh T.: Derivative estimates for screened Vlasov--Poisson system
around Penrose-stable equilibria.
{\it Kinet. Relat. Models} {\bf 13}, 1193--1218,~2020.

\bibitem{Pausader-ICM-2026}
Pausader, B.: Stability problems in collisionless kinetic systems.
In {\it Proceedings of the International Congress of Mathematicians
2026}, Vol.~5, \href{https://doi.org/10.1137/25M1805825}{516--533},
SIAM, Philadelphia 2026.

\bibitem{Pfaffelmoser-JDE-1992}
Pfaffelmoser, K.: Global classical solutions of the Vlasov--Poisson system
in three dimensions for general initial data.
{\it J. Differential Equations} {\bf 95}, 281--303,~1992.

\bibitem{Rein-HDE-2007}
Rein, G.: Collisionless kinetic equations from astrophysics---the
Vlasov--Poisson system. In {\it Handbook of Differential Equations:
Evolutionary Equations}, Vol.~3, Dafermos, C.~M. and Feireisl, E. (eds.),
383--476, Elsevier, Amsterdam 2007.

\bibitem{Toscani-Villani-CMP-1999}
Toscani, G. and Villani, C.: Sharp entropy dissipation bounds and explicit
rate of trend to equilibrium for the spatially homogeneous Boltzmann
equation.
{\it Comm. Math. Phys.} {\bf 203}, 667--706,~1999.

\bibitem{Wang-Xiao-Xiong-arXiv-2026}
Wang, Y., Xiao, M. and Xiong, H.: Nonlinear Landau damping for the
two-species screened Vlasov--Poisson system with large initial
distributions.
{\it Preprint}, \href{https://arxiv.org/abs/2603.16767}{arXiv:2603.16767}, 2026.

\end{thebibliography}
\end{document}